\documentclass[11pt, a4paper, reqno]{amsart}
\usepackage[margin=1.2in]{geometry}

\usepackage{amsmath}
\usepackage{amssymb}
\usepackage{amsthm}
\usepackage{tikz}
\usepackage{mathtools}
\usepackage[mathscr]{euscript}
\usepackage[shortlabels]{enumitem}          
\setlist[enumerate]{leftmargin=*}
\usepackage[noadjust]{cite}
\usepackage{lmodern}
\usepackage{comment}
\usepackage{color}
\usepackage{bm}
\usepackage[protrusion=true,expansion=false]{microtype}
\usepackage{xcolor}
\definecolor{linkblue}{HTML}{123DBC}
\definecolor{citegreen}{HTML}{25B21C}
\definecolor{urlteal}{HTML}{197F6C}
\usepackage[colorlinks=true,linkcolor=linkblue,citecolor=citegreen,urlcolor=urlteal]{hyperref}
\usepackage[noabbrev]{cleveref}
\usepackage{float}

\usepackage{fouriernc}

\numberwithin{equation}{section}
\numberwithin{table}{section}

\theoremstyle{plain}
\newtheorem{theorem}{Theorem}[section]
\newtheorem{proposition}[theorem]{Proposition}
\newtheorem{lemma}[theorem]{Lemma}
\newtheorem{corollary}[theorem]{Corollary}
\newtheorem{introtheorem}{Theorem}

\theoremstyle{definition}
\newtheorem{definition}[theorem]{Definition}
\newtheorem{example}[theorem]{Example}
\newtheorem{problem}[theorem]{Problem}

\theoremstyle{remark}
\newtheorem{remark}[theorem]{Remark}

\DeclareMathOperator{\Sph}{Sph}
\DeclareMathOperator{\supp}{supp}
\DeclareMathOperator{\diam}{diam}
\DeclareMathOperator{\relint}{relint}
\DeclareMathOperator{\co}{co}
\DeclareMathOperator{\card}{card}
\newcommand{\ext}[1]{\partial_e\left(#1\right)}
\newcommand{\tr}{\operatorname{tr}}
\newcommand{\face}{\operatorname{face}}
\newcommand{\interior}{\operatorname{int}}

\newcommand{\sa}{\mathrm{sa}}
\newcommand{\K}{\mathbb{K}}
\newcommand{\R}{\mathbb{R}}
\newcommand{\C}{\mathbb{C}}
\newcommand{\T}{\mathbb{T}}
\newcommand{\D}{\mathbb{D}}
\newcommand{\Asa}{A_{\sa}}
\newcommand{\SA}{S_{A_{\sa}}}

\newcommand{\one}{\mathbf{1}}
\newcommand{\Ree}{\operatorname{Re}}
\newcommand{\ust}{\operatorname{u}}

\renewcommand{\emptyset}{\varnothing}

\title[Double spheres, measures of eccentricity and tripotents]
      {Double spheres, measures of eccentricity, \\ partial isometries and tripotents}

\author[A.M. Peralta and P. Saavedra]{Antonio M. Peralta \and Pedro Saavedra}

\address[A. M. Peralta]{Instituto de Matem{\'a}ticas de la Universidad de
	Granada (IMAG), Departamento de An{\'a}lisis Matem{\'a}tico, Facultad
	de Ciencias, Universidad de Granada, 18071 Granada, Spain.}
\email{aperalta@ugr.es}

\address[Pedro Saavedra]{Departamento de An\'{a}lisis Matem\'{a}tico,
	Facultad de Ciencias, Universidad de Granada, 18071 Granada, Spain.}
\email{psaavedraortiz@ugr.es}



\date{December 23, 2026}

\begin{document}

\begin{abstract}
For a point $e$ of the unit sphere $S_X$ of a Banach space $X$, the double
sphere around $e$ is $\Sph_{_{X}}^2\left(\Sph_{_{X}}^2\left(e\right)\right)$, where
$\Sph_{_{X}}^2\left(M\right) = \left\{x \in S_X : \|x - y\| = 2 \text{ for all } y \in M\right\}$
for $M \subseteq S_X$ and $\Sph_{_{X}}^2\left(e\right) = \Sph_{_{X}}^2\left(\left\{e\right\}\right)$.
We say that $X$ has the double sphere property if, for every $e \in S_X$,
\[
\Sph_{_{X}}^2\left(\Sph_{_{X}}^2\left(e\right)\right) = \left\{e\right\}
\iff e \text{ is an extreme point of } B_X.
\]
Every C$^*$-algebra, every real or complex JB$^*$-triple and the predual of
every JBW$^*$-triple or von Neumann algebra has this property, which may fail
even for the disk algebra. For a norm-one element $x$ of a JB$^*$-triple $E$
with triple spectrum $\Omega_x$, we consider the measures of eccentricity of
the double sphere and of the first sphere,
\[
\rho_{_{E}}(x) = \sup\left\{\|z - x\| : z \in \Sph_{_{E}}^2\left(\Sph_{_{E}}^2\left(x\right)\right)\right\},
\qquad
\kappa_{_{E}}(x) = \sup\left\{\|y + x\| : y \in \Sph_{_{E}}^2\left(x\right)\right\},
\]
and we prove that
\[
\rho_{_{E}}(x) = 0,\ 1 \ \text{or}\ 1 + \sup\left(\Omega_x \setminus \left\{1\right\}\right),
\]
according as $x$ is a complete tripotent, another tripotent, or not a
tripotent, and that, in a C$^*$-algebra $A$,
\[
\rho_{_{A}}(a) = 1 + \sup\left(\sigma(|a|) \setminus \left\{1\right\}\right)
\]
for every $a \in S_A$ which is not a maximal partial isometry. This
characterizes tripotents, and partial isometries, using only distances in the
unit sphere. Similarly, $\kappa_{_{E}}$ is at most $1$ exactly at the minimal
tripotents, and $\kappa_{_{E}} \equiv 2$
exactly when $E$ has the Daugavet property. For the predual $W_*$ of a
JBW$^*$-triple $W$, $\rho_{_{W_*}}(\varphi) = 2(1 - m(\varphi))$, with $m(\varphi)$
the infimum of $\varphi$ over the non-zero tripotents below its support
tripotent; thus $\rho_{_{W_*}}$ vanishes exactly at the extreme points and is
below $2$ exactly when the support tripotent has finite rank. The
$\lambda$-function of Aron and Lohman satisfies $2\lambda(x) \le \rho_{_{E}}(x)$
unless $x$ is a complete tripotent, and on the unit sphere of a unital
C$^*$-algebra or a JBW$^*$-triple it is determined by the metric. Finally, a
uniform version of the property holds in uniformly convex spaces, $C(K)$,
$L_1$, $L_\infty$ and finite-dimensional C$^*$-algebras, but not in every space
with the property.
\end{abstract}

\maketitle

\section{Introduction}
\label{sec:intro}

In operator algebras, algebraic objects are often determined by the norm: the
extreme points of the closed unit ball of a C$^*$-algebra are its maximal
partial isometries \cite{Kadison1951}, those of a JB$^*$-triple are its complete
tripotents \cite[Theorem~4.2.34]{CabreraRodriguez2014}, and partial isometries and tripotents admit
metric characterizations \cite{AkemannWeaver2002,
	FernandezPoloMartinezPeralta2004}. The facial structure of the unit ball
\cite{AkemannPedersen1992, EdwardsRuttimann1988,
	EdwardsFernandezPoloHoskinPeralta2010} has also been the main tool in the
study of Tingley's problem \cite{Tingley1987} for operator algebras
\cite{FernandezPoloPeralta2018, Mori2018}, recently solved in general by other
methods \cite{OpenAI2026}. We show that a single construction, which
only uses the relation of being at maximal distance, detects extreme points,
tripotents, minimal tripotents and their rank, and controls the
$\lambda$-function, in a wide range of Banach spaces.

Let $X$ be a Banach space with closed unit ball $B_X$ and unit sphere $S_X$, let
$K \subseteq B_X$ be a convex set with $P = K \cap S_X \neq \emptyset$, and let
$\alpha = \diam\left(P\right)$. For $M \subseteq P$, the \emph{sphere around $M$
with respect to $K$} is
\begin{equation}\label{eq:sph}
\Sph_{_{P}}^{\alpha}\left(M\right)
\coloneqq \left\{x \in P : \|x - y\| = \alpha \text{ for all } y \in M\right\}.
\end{equation}
We write $\Sph_{_{P}}^{\alpha}\left(e\right)$ instead of
$\Sph_{_{P}}^{\alpha}\left(\left\{e\right\}\right)$, and call
$\Sph_{_{P}}^{\alpha}\left(\Sph_{_{P}}^{\alpha}\left(e\right)\right)$ the
\emph{double sphere} around $e \in P$. We say that $X$ has the \emph{double
sphere property} (DSP) with respect to $K$ if
\begin{equation}\label{eq:dsp}
\Sph_{_{P}}^{\alpha}\left(\Sph_{_{P}}^{\alpha}\left(e\right)\right) = \left\{e\right\}
\iff e \in \ext{K} \qquad (e \in P).
\end{equation}
Unless otherwise stated, $K = B_X$; then $P = S_X$, $\alpha = 2$, we write
$\Sph_{_{X}}^2$ for $\Sph_{_{S_X}}^2$, and the \emph{first sphere} $\Sph_{_{X}}^2\left(e\right)$ is the
set of antipodes of $e$, which contains $-e$. With radius $1$, the double sphere
characterizes the projections in the positive part of the unit sphere of a
C$^*$-algebra \cite{Peralta2018, PeraltaSaavedra2026, PeraltaSaavedra2026bis};
here it tests extreme points in arbitrary Banach spaces.

The implication ``$\Rightarrow$'' in \eqref{eq:dsp} always holds, and the double
sphere around $e \in S_X$ is the intersection of the maximal proper faces of
$B_X$ containing $e$ (Propositions~\ref{prop:dsp-implies-extreme}
and~\ref{prop:double-sphere-maximal}). Strictly convex and real polyhedral
spaces, $C(K)$ and $C(K,Z)$ for a compact Hausdorff space $K$ and a strictly
convex space $Z$, and scalar $L_p$ spaces have the DSP. We also prove
permanence results for sums and for Lebesgue--Bochner spaces over complete
$\sigma$-finite measure spaces (Section~\ref{sec:classical}). The DSP fails
for some planar norms, a smooth three-dimensional space, the disk algebra
and some operator spaces $B(Y)$ (Sections~\ref{sec:prelim},
\ref{sec:classical} and~\ref{sec:operators}). It need not pass along bijections between unit
spheres preserving distance $2$ (Example~\ref{ex:dsp-not-preserved}).

Our first main result concerns operator algebras.

\begin{introtheorem}
	\label{thm:A}
	Every real or complex JB$^*$-triple $E$, in particular every C$^*$-algebra,
	has the DSP: the double sphere around $x \in S_E$ is the smallest norm-closed
	face of $B_E$ containing $x$, and it reduces to $\left\{x\right\}$ if and only if
	$x$ is a complete tripotent \textup{(}Proposition~\ref{prop:jb-double-sphere}
	and Corollary~\ref{cor:jb-dsp}\textup{)}. The predual of every real or complex
	JBW$^*$-triple, in particular that of every von Neumann algebra, also has
	the DSP \textup{(}Theorem~\ref{thm:JBW-predual}\textup{)}.
\end{introtheorem}

A C$^*$-algebra $A$ also has the DSP with respect
to $B_{\Asa}$ and $B_{A^+}$, where the double sphere detects the symmetries and
the projections (Theorem~\ref{thm:sa} and \cite{PeraltaSaavedra2026bis}).

For $e \in S_X$, we introduce the \emph{measures of eccentricity} of the double
sphere and of the first sphere,
\begin{equation}\label{eq:eccentricities}
\rho_{_{X}}(e) \coloneqq \sup_{x \in \Sph_{_{X}}^2\left(\Sph_{_{X}}^2\left(e\right)\right)} \|x - e\|,
\qquad
\kappa_{_{X}}(e) \coloneqq \sup_{x \in \Sph_{_{X}}^2\left(e\right)} \|x + e\|.
\end{equation}
We always have $\rho_{_{X}} \le \kappa_{_{X}}$, with equality at the smooth points, and
$\kappa_{_{X}}(e) = 0$ exactly at the rotund points.

\begin{introtheorem}
	\label{thm:B}
	Let $E$ be a real or complex JB$^*$-triple and let $x \in S_E$. Then
	\[
	\rho_{_{E}}(x) = \begin{cases}
	0, & \text{if $x$ is a complete tripotent},\\
	1, & \text{if $x$ is a non-complete non-zero tripotent},\\
	1 + \beta(x), & \text{if $x$ is not a tripotent},
	\end{cases}
	\]
	where $\beta(x) = \sup\left(\Omega_x \setminus \left\{1\right\}\right)$ for the
	triple spectrum $\Omega_x$ of $x$ \textup{(}Theorem~\ref{thm:jb-eccentricity}\textup{)}.
	In particular, $x$ is a tripotent if and only if $\rho_{_{E}}(x) \le 1$, and every
	bijection $\Delta : S_E \to S_F$ onto the unit sphere of a JB$^*$-triple $F$
	preserving the distances $\ge 1$ in both directions satisfies
	$\rho_{_{F}}\circ\Delta = \rho_{_{E}}$ and maps tripotents onto tripotents
	\textup{(}Corollary~\ref{cor:jb-tingley}\textup{)}. In a C$^*$-algebra $A$,
	$\rho_{_{A}}(a) = 1 + \sup\left(\sigma(|a|) \setminus \left\{1\right\}\right)$ for
	every $a \in S_A$ which is not a maximal partial isometry
	\textup{(}Corollary~\ref{cor:cstar-eccentricity}\textup{)}.
\end{introtheorem}

The characterizations obtained by Akemann and Weaver
\cite{AkemannWeaver2002} and Fern\'andez-Polo, Mart\'{\i}nez Moreno and Peralta
\cite{FernandezPoloMartinezPeralta2004} test $x$ along the lines $x + \R y$ and
thus use the linear structure of the underlying space. In contrast,
Theorem~\ref{thm:B} characterizes tripotents in
JB$^*$-triples, and partial isometries in C$^*$-algebras, through distances in the unit sphere
alone. It is also quantitative: $\rho_{_{E}}(x) - 1$ is exactly the defect of $x$
in those characterizations when $x$ is not a complete tripotent
(Corollary~\ref{cor:AW-tripotents}).

\begin{introtheorem}
	\label{thm:C}
	Let $E$ be a real or complex JB$^*$-triple and $W$ a real or complex
	JBW$^*$-triple.
	\begin{enumerate}[$(a)$]
		\item For $x \in S_E$, we have $\kappa_{_{E}}(x) = \rho_{_{E}}(x)$ if the support
		tripotent of $x$ is minimal in $E^{**}$, and $\kappa_{_{E}}(x) = 2$
		otherwise. Thus $x$ is a minimal tripotent if and only if
		$\kappa_{_{E}}(x) \le 1$, and $E$ has the Daugavet property if and only if
		$\kappa_{_{E}} = 2$ on $S_E$ \textup{(}Theorem~\ref{thm:jb-first-eccentricity}
		and \cite[Proposition~3.9]{BecerraMartin2005}\textup{)}.
		\item For $\varphi \in S_{W_*}$ with support tripotent $s(\varphi)$,
		$\rho_{_{W_*}}(\varphi) = 2\bigl(1 - m(\varphi)\bigr)$, where $m(\varphi)$ is the
		infimum of $\varphi$ over the non-zero tripotents below $s(\varphi)$
		\textup{(}Theorem~\ref{thm:predual-eccentricity}\textup{)}. Thus
		$\rho_{_{W_*}}(\varphi) = 0$ if and only if $\varphi$ is an extreme point, and
		$\rho_{_{W_*}}(\varphi) < 2$ if and only if $s(\varphi)$ has finite rank $r$, in
		which case $\rho_{_{W_*}}(\varphi) \ge 2 - \frac2r$
		\textup{(}Theorem~\ref{thm:predual-rank}\textup{)}. The rank itself
		can be read from finite sets of points at mutual distance $2$ within the
		double sphere
		\textup{(}Proposition~\ref{prop:rank-distances}\textup{)}.
		Moreover,
		$\kappa_{_{W_*}}(\varphi) = \rho_{_{W_*}}(\varphi)$ if $s(\varphi)$ is complete,
		and $\kappa_{_{W_*}}(\varphi) = 2$ otherwise
		\textup{(}Theorem~\ref{thm:predual-first-eccentricity}\textup{)}.
	\end{enumerate}
\end{introtheorem}

For instance, if $H$ is a Hilbert space and $b \in S_{C_1(H)}$, then
$\rho_{_{C_1(H)}}(b) = 2\bigl(1 - s_{\min}(b)\bigr)$, where $s_{\min}(b)$ is the
smallest non-zero singular value of $b$ if $b$ has finite rank and $0$
otherwise, while $\kappa_{_{C_1(H)}}(b) = \rho_{_{C_1(H)}}(b)$ if $b$ or $b^*$ is
injective, and $\kappa_{_{C_1(H)}}(b) = 2$ otherwise
(Corollary~\ref{cor:vN-predual-eccentricity}).

For $X = E$ or $X = W_*$ and $x \in S_X$, the inequalities
$\rho_{_{X}}(x)<2$ and $\kappa_{_{X}}(x)<2$
characterize strong subdifferentiability and Fr\'echet differentiability
of the norm at $x$, respectively
(Theorem~\ref{thm:eccentricity-differentiability}).

The double sphere also controls the $\lambda$-function of Aron and Lohman
\cite{AronLohman1987} (see \cite{Pedersen1991, BrownPedersen1995,
BrownPedersen1997, JamjoomSiddiquiTahlawiPeralta2015} for operator algebras):
only the extreme points in the double sphere of $x \in S_X$ contribute to
$\lambda(x)$ (Proposition~\ref{prop:lambda-face}). In JB$^*$-triples this leads
to a spectral domination theorem and, in several classes, a metric description of $\lambda$
(Theorem~\ref{thm:lambda-domination} and Proposition~\ref{prop:lambda-distance}),
and in a unital C$^*$-algebra $A$ to $2\lambda(a) - 1 = \min\sigma(|a|)$ for
invertible non-unitary $a \in S_A$ (Corollary~\ref{cor:lambda-rho-cstar}).
Finally, Section~\ref{sec:udsp} studies a uniform version of the DSP, which
holds in uniformly convex spaces, $C(K)$, $L_p$ spaces and finite-dimensional
C$^*$-algebras, and Section~\ref{sec:open} collects further questions.

\section{Spheres and the double sphere property}
\label{sec:prelim}

Unless otherwise stated, $X$ will denote a non-zero Banach space over
$\K \in \left\{\R, \C\right\}$, with
closed unit ball $B_X$ and unit sphere $S_X$. For $M \subseteq B_X$ and
$G \subseteq B_{X^*}$, we will write
\begin{equation}\label{eq:polar}
M' \coloneqq \left\{\varphi \in B_{X^*} : \varphi(x) = 1\ \forall x \in M\right\},
\qquad
G_{\prime} \coloneqq \left\{x \in B_X : \varphi(x) = 1\ \forall \varphi \in G\right\}.
\end{equation}
We adopt the convention that the empty set is a face. Then $M'$ is a
weak$^*$-closed face of $B_{X^*}$, and $G_{\prime}$ is a norm-closed face
of $B_X$. Over either scalar field, each defining equality determines either
a closed exposed face or the empty set, and the assertions follow by
intersection. This is the standard facial polar
calculus; see
\cite[\S2]{FernandezPoloPeralta2018} for background.
A face $F$ of $B_X$ is \emph{norm-semi-exposed} if $F = (F')_{\prime}$, and a
face $G$ of $B_{X^*}$ is \emph{weak$^*$-semi-exposed} if $G = \left(G_{\prime}\right)'$.

We write $\ext{C}$ for the set of extreme points of a convex set $C$.

\subsection{The double sphere construction}

\begin{remark}
	\label{rem:polarity}
	With $K$, $P$ and $\alpha$ as in \eqref{eq:sph}, the map
	$M \mapsto \Sph_{_{P}}^{\alpha}\left(M\right)$ reverses inclusions,
	$\Sph_{_{P}}^{\alpha}\left(\emptyset\right) = P$, and
	\begin{equation}\label{eq:double-inclusion-universal}
		M \subseteq \Sph_{_{P}}^{\alpha}\left(\Sph_{_{P}}^{\alpha}\left(M\right)\right) \qquad (M \subseteq P);
	\end{equation}
	in particular, every $e \in P$ belongs to its double sphere. Applying
	$\Sph_{_{P}}^{\alpha}$ to \eqref{eq:double-inclusion-universal}, and
	\eqref{eq:double-inclusion-universal} to $\Sph_{_{P}}^{\alpha}\left(M\right)$, we get
	$\Sph_{_{P}}^{\alpha}\left(\Sph_{_{P}}^{\alpha}\left(\Sph_{_{P}}^{\alpha}\left(M\right)\right)\right)=\Sph_{_{P}}^{\alpha}\left(M\right)$, so
	further iterations carry no new information.
\end{remark}

\begin{proposition}
	\label{prop:dsp-implies-extreme}
	Let $X$ be a Banach space, $K \subseteq B_X$ a convex subset with $P = K \cap S_X \neq \emptyset$, and let $\alpha = \diam \left(P\right)$. If $e \in P$ satisfies
	$\Sph_{_{P}}^{\alpha}\left(\Sph_{_{P}}^{\alpha}\left(e\right)\right) = \left\{e\right\}$, then $e \in \ext{K}$.
\end{proposition}

\begin{proof}
	Suppose $e \notin \ext{K}$, so $e = \tfrac{1}{2}(u + v)$ with
	$u, v \in K$, $u \neq v$. From
	$1 = \|e\| \le \tfrac{1}{2}(\|u\|+\|v\|) \le 1$ we get
	$\|u\| = \|v\| = 1$, so $u, v \in P$. For any
	$z \in \Sph_{_{P}}^{\alpha}\left(e\right)$,
	\[
	\alpha = \|z - e\|
	\le \tfrac{1}{2}(\|z - u\| + \|z - v\|)
	\le \alpha,
	\]
	so $\|z - u\| = \|z - v\| = \alpha$. Since $z$ was arbitrary,
	we deduce that $u, v \in \Sph_{_{P}}^{\alpha}\left(\Sph_{_{P}}^{\alpha}\left(e\right)\right) = \left\{e\right\}$,
	contradicting $u \neq v$.
\end{proof}

\begin{remark}
	\label{rem:universal}\label{rem:trivial}
	Due to the previous result, it suffices to test the singleton condition at the extreme
	points of $B_X$. In particular, if $\ext{B_X}=\emptyset$, the DSP
	holds vacuously.
\end{remark}

\subsection{Polar description and isometric invariance}

\begin{lemma}[Polar description]
	\label{lem:polar}
	Let $X$ be a Banach space. For every $e \in S_X$, we have
	\begin{equation}\label{eq:polar-description-identities}
	\Sph_{_{X}}^2\left(e\right) = \bigcup_{\varphi \in \left\{e\right\}'} \left\{-\varphi\right\}_{\prime}, \qquad
	\Sph_{_{X}}^2\left(\Sph_{_{X}}^2\left(e\right)\right)
	= \bigcap_{\varphi \in \left\{e\right\}'} \Sph_{_{X}}^2\left(\left\{-\varphi\right\}_{\prime}\right),
	\end{equation}
	where $\left\{-\varphi\right\}_{\prime}
	= \left\{x \in B_X : \varphi(x) = -1\right\}$ is the polar face where
	$-\varphi$ attains its norm.
\end{lemma}

\begin{proof}
	Let $y \in S_X$. By the Hahn--Banach theorem, $\|e - y\| = 2$ if and only if
	there is $\varphi \in B_{X^*}$ with $\varphi(e-y) = 2$. For such a $\varphi$,
	\[
	2 = \Ree \varphi(e) - \Ree \varphi(y)
	\le |\varphi(e)| + |\varphi(y)| \le 2,
	\]
	so $\varphi(e) = 1$ and $\varphi(y) = -1$, that is, $\varphi \in \left\{e\right\}'$ and
	$y \in \left\{-\varphi\right\}_{\prime}$; the converse is clear. This proves the first
	identity in \eqref{eq:polar-description-identities}.
	The second one follows from the first:
	\[
	\Sph_{_{X}}^2\left(\Sph_{_{X}}^2\left(e\right)\right) = \Sph_{_{X}}^2\!\left(\bigcup_{\varphi\in\left\{e\right\}'}\left\{-\varphi\right\}_{\prime}\right) 
	=\bigcap_{\varphi\in\left\{e\right\}'}\Sph_{_{X}}^2\left(\left\{-\varphi\right\}_{\prime}\right). \qedhere
	\]
\end{proof}

The double sphere property is an isometric invariant.

\begin{lemma}[Isometric invariance]
	\label{lem:iso-invariance}
	Let $T : X \to Y$ be a surjective real-linear isometry between Banach
	spaces. Then, for every $e \in S_X$,
	\begin{gather*}
	T\left(\Sph_{_{X}}^2\left(e\right)\right) = \Sph_{_{Y}}^2\left(T(e)\right),\\
	T\left(\Sph_{_{X}}^2\left(\Sph_{_{X}}^2\left(e\right)\right)\right)
	= \Sph_{_{Y}}^2\left(\Sph_{_{Y}}^2\left(T(e)\right)\right),
	\end{gather*}
	and $T\left(\ext{B_X}\right) = \ext{B_Y}$. Consequently, $X$ has the DSP if and
	only if $Y$ has the DSP; the same holds for the uniform double sphere property, which we will abbreviate as UDSP
    (see Definition~\ref{def:udsp}).
\end{lemma}

\begin{proof}
	A surjective real-linear isometry maps $S_X$ onto $S_Y$, preserves distances
	and maps $B_X$ affinely onto $B_Y$, so all the assertions follow. For the
	UDSP, $\|a - e\| = \|T(a) - T(e)\|$ and $\|a - v\| = \|T(a) - T(v)\|$, so a modulus
	valid for one space is valid for the other.
\end{proof}

Since the double sphere only involves the relation of being at distance $2$,
it is preserved by surjective isometries between unit spheres (as in
Tingley's problem), and more generally by any bijection between unit spheres
preserving distance $2$ in both directions.

\begin{corollary}
	\label{cor:isometry}
	Let $X$ and $Y$ be Banach spaces, and let $\Delta : S_X \to S_Y$ be a
	bijection such that
	\begin{equation}\label{eq:preserves-distance-two}
		\|x - y\| = 2 \iff \|\Delta(x) - \Delta(y)\| = 2
		\qquad (x, y \in S_X).
	\end{equation}
	Then
	\[
	\Delta\left(\Sph_{_{X}}^2\left(M\right)\right) = \Sph_{_{Y}}^2\left(\Delta\left(M\right)\right)
	\qquad (M \subseteq S_X),
	\]
	so $\Delta$ carries double spheres to double spheres. Consequently, if both
	$X$ and $Y$ have the double sphere property, then
	$\Delta\left(\ext{B_X}\right) = \ext{B_Y}$, with no affinity or continuity assumed.
\end{corollary}

\begin{proof}
	By \eqref{eq:preserves-distance-two} and the surjectivity of $\Delta$, we
	have $\Delta\left(\Sph_{_{X}}^2\left(M\right)\right) = \Sph_{_{Y}}^2\left(\Delta\left(M\right)\right)$. Applied twice, this
	shows that $\Delta$ maps the double sphere of $e$ onto that of $\Delta(e)$,
	so the former is $\left\{e\right\}$ if and only if the latter is $\left\{\Delta(e)\right\}$. Under
	the DSP in both spaces, this means that $e \in \ext{B_X}$ is equivalent to
	$\Delta(e) \in \ext{B_Y}$.
\end{proof}

\begin{remark}
	\label{rem:isometry-needs-dsp}
	Bijections preserving distance $2$ do not detect extreme points by
	themselves. In the space $X$ of Example~\ref{ex:type1}, let $e = (0,1)$ and
	$m = (\tfrac12, 1)$. Every $\psi \in \left\{m\right\}'$ equals $1$ on the segment
	$\left\{\varphi_0\right\}_{\prime}$, of which $m$ is a relative interior point; hence
	$\left\{m\right\}' = \left\{e\right\}' = \left\{\varphi_0\right\}$, and $e$ and $m$ have the same first sphere
	by Lemma~\ref{lem:polar}. As $\|e - m\| = \tfrac12$, the bijection $\Delta$ of $S_X$
	exchanging $e$ and $m$ satisfies \eqref{eq:preserves-distance-two}, but it
	maps an extreme point to a non-extreme one (compare
	Remark~\ref{rem:jb-tingley-distance-two}).

	If only $X$ has the DSP, the proof of Corollary~\ref{cor:isometry} and
	Proposition~\ref{prop:dsp-implies-extreme} still give us the inclusion
	$\Delta\left(\ext{B_X}\right) \subseteq \ext{B_Y}$, but the DSP need not pass from $X$
	to $Y$ (Example~\ref{ex:dsp-not-preserved}). We first need a lemma on smooth
	spaces.
\end{remark}

\begin{lemma}
	\label{lem:smooth-double-sphere}
	Let $X$ be a Banach space in which every element $x \in S_X$ has a unique norming
	functional $\varphi_x \in S_{X^*}$, that is, $\left\{x\right\}' = \left\{\varphi_x\right\}$. Then, for
	$x, y \in S_X$,
	\[
	\|x - y\| = 2 \iff \varphi_y = -\varphi_x,
	\qquad\text{and}\qquad
	\Sph_{_{X}}^2\left(\Sph_{_{X}}^2\left(x\right)\right) = \left\{\varphi_x\right\}_{\prime}.
	\]
	In particular, the non-empty sets $\left\{\varphi\right\}_{\prime}$ with
	$\varphi \in S_{X^*}$ form a partition of $S_X$, and $X$ has the DSP if and
	only if $\left\{\varphi_e\right\}_{\prime} = \left\{e\right\}$ for every $e \in \ext{B_X}$.
\end{lemma}

\begin{proof}
	Let $y \in S_X$ and $\varphi \in S_{X^*}$. If $\varphi(y) = 1$, then
	$\varphi \in \left\{y\right\}' = \left\{\varphi_y\right\}$; hence $y \in \left\{\varphi\right\}_{\prime}$ if and only
	if $\varphi = \varphi_y$. Thus every $y \in S_X$ lies in exactly one of the
	sets $\left\{\varphi\right\}_{\prime}$, namely $\left\{\varphi_y\right\}_{\prime}$, which proves the
	assertion on the partition. Since $\left\{x\right\}' = \left\{\varphi_x\right\}$,
	Lemma~\ref{lem:polar} gives
	\[
	\Sph_{_{X}}^2\left(x\right) = \left\{-\varphi_x\right\}_{\prime}
	= \left\{y \in S_X : \varphi_y = -\varphi_x\right\},
	\]
	which is the first equivalence. Applied to any $y \in \Sph_{_{X}}^2\left(x\right)$,
	for which $-\varphi_y = \varphi_x$, the same identity gives
	$\Sph_{_{X}}^2\left(y\right) = \left\{\varphi_x\right\}_{\prime}$. Since
	$-x \in \Sph_{_{X}}^2\left(x\right)$, we conclude that
	\[
	\Sph_{_{X}}^2\left(\Sph_{_{X}}^2\left(x\right)\right)
	= \bigcap_{y \in \Sph_{_{X}}^2\left(x\right)} \Sph_{_{X}}^2\left(y\right)
	= \left\{\varphi_x\right\}_{\prime}.
	\]
	The characterization of the DSP follows from this identity and
	Proposition~\ref{prop:dsp-implies-extreme}.
\end{proof}

\begin{example}
	\label{ex:dsp-not-preserved}
	We work over $\R$ and write $\mathfrak{c} = \card\left(\R\right)$. Let $Z$ be $c_0$ with
	an equivalent $C^1$-smooth norm that depends locally on finitely many
	coordinates away from the origin (Kuiper; see the introduction of
	\cite{Johanis2009}): every $z \neq 0$ has a neighbourhood $U_z$ and
	$f_1, \ldots, f_k \in Z^*$ such that $\|w\| = \|w'\|$ whenever
	$w, w' \in U_z$ and $f_i(w) = f_i(w')$ for all $i$. Taking
	$0 \neq v \in \bigcap_i \ker f_i$, we get $\|z \pm t v\| = 1$ for $z \in S_Z$
	and small $t > 0$, so every point of $S_Z$ is the midpoint of a non-trivial
	segment of $S_Z$.

	Let $X = \ell_2^2 \oplus^{\ell_2} Z$, which is smooth. If $(h,z) \in S_X$ and
	$z \neq 0$, the previous paragraph applied to $z/\|z\|$ shows that $(h,z)$ is
	the midpoint of a non-trivial segment of $S_X$, while for $\|h\|_2 = 1$ the
	functional $\psi_h(k,w) = \langle k, h\rangle$ exposes $(h,0)$. Hence
	$\ext{B_X} = \left\{(h,0) : \|h\|_2 = 1\right\}$, $\left\{(h,0)\right\}' = \left\{\psi_h\right\}$ and
	$\left\{\psi_h\right\}_{\prime} = \left\{(h,0)\right\}$, so $X$ has the DSP by
	Lemma~\ref{lem:smooth-double-sphere}.

	Let $Y = \R^3$ with $B_Y = B_{\ell_2^3} + [-e_3, e_3]$. Every $y \in S_Y$ lies
	on the boundary of a translate $\lambda e_3 + B_{\ell_2^3} \subseteq B_Y$, so
	$Y$ is smooth. For $u \in S_{\ell_2^3}$, the face of $B_Y$ exposed by
	$\langle \cdot, u\rangle$ is $\left\{u + e_3\right\}$ if $u_3 > 0$, $\left\{u - e_3\right\}$ if
	$u_3 < 0$, and $u + [-e_3, e_3]$ if $u_3 = 0$. Thus
	$p = e_1 + e_3 \in \ext{B_Y}$, but its double sphere is
	$e_1 + [-e_3,e_3]$ by Lemma~\ref{lem:smooth-double-sphere}, and $Y$ fails the
	DSP.

	For $W \in \left\{X, Y\right\}$, Lemma~\ref{lem:smooth-double-sphere} shows that the
	non-empty sets $F = \left\{\varphi\right\}_{\prime}$ partition $S_W$, and that two points
	of $S_W$ are at distance $2$ exactly when they lie in the two members of a
	pair $\left\{F, -F\right\}$. Each $F$ is convex and $\card\left(S_W\right) = \mathfrak{c}$, so
	$\card\left(F\right) \in \left\{1, \mathfrak{c}\right\}$. Let $A_W$ (resp.\ $C_W$) be the set of
	pairs $\left\{F,-F\right\}$ with $F$ a singleton (resp.\ $\card\left(F\right) = \mathfrak{c}$).
	
	Then $\card\left(A_W \cup C_W\right) \le \mathfrak{c}$, and each of $A_X$, $C_X$, $A_Y$,
	$C_Y$ has cardinality $\mathfrak{c}$. Indeed, for $A_X$ use the pairs
	$\left\{\left\{(h,0)\right\}, \left\{(-h,0)\right\}\right\}$ with $\|h\|_2 = 1$. For $C_X$, fix $z_0 \in S_Z$
	with norming functional $\zeta$; the points
	$x_h = \frac{\sqrt{2}}{2}(h, z_0)$ have distinct and non-opposite norming
	functionals $\frac{\sqrt{2}}{2}(\langle \cdot, h\rangle + \zeta)$, and their
	faces are not singletons because $x_h \notin \ext{B_X}$. For $A_Y$ use
	$\left\{\left\{u + e_3\right\}, \left\{-u - e_3\right\}\right\}$ with $u_3 > 0$, and for $C_Y$ use
	$\left\{u + [-e_3, e_3], -u + [-e_3, e_3]\right\}$ with $u_3 = 0$.

	Choose a bijection $\Sigma : A_X \cup C_X \to A_Y \cup C_Y$ with
	$\Sigma\left(A_X\right) = A_Y$ and $\Sigma\left(C_X\right) = C_Y$ and, for each pair $\left\{F,-F\right\}$, a
	member $G$ of $\Sigma\left(\left\{F,-F\right\}\right)$ and a bijection $b : F \to G$. The odd
	extensions $\pm x \mapsto \pm b(x)$ glue to an odd bijection
	$\Delta : S_X \to S_Y$ satisfying \eqref{eq:preserves-distance-two}. Since
	$p$ lies in a non-singleton face, $\Delta^{-1}(p) \notin \ext{B_X}$, and the
	inclusion $\Delta\left(\ext{B_X}\right) \subseteq \ext{B_Y}$ is strict.

	Infinite dimension is essential for examples of this kind, in which $X$ is
	smooth: if a finite-dimensional smooth space
	$X$ has the DSP, each non-empty $\left\{\varphi\right\}_{\prime}$ contains an extreme
	point $e$, so $\left\{\varphi\right\}_{\prime} = \left\{\varphi_e\right\}_{\prime} = \left\{e\right\}$. Hence
	$X$ is strictly convex, $C_X = \emptyset$, and no such matching with $Y$
	exists.
\end{example}

\subsection{Maximal faces and the double sphere}
\label{subsec:maximal-faces}

We now show that, in every Banach space, the double sphere around a point is
the intersection of the maximal convex subsets of the sphere passing through
that point.

Given $x \in S_X$, let
$\mathcal{M}_{_{X}}(x)$ denote the family of all maximal convex subsets of
$S_X$ that contain $x$. The union of an increasing family of convex subsets of $S_X$
containing $x$ is again such a set, so Zorn's lemma shows that every convex
subset of $S_X$ containing $x$ is a subset of a member of
$\mathcal{M}_{_{X}}(x)$; in particular, $\mathcal{M}_{_{X}}(x) \neq \emptyset$.

\begin{lemma}
	\label{lem:maximal-faces}
	Let $X$ be a Banach space, and let $M$ be a maximal convex subset of $S_X$.
	\begin{enumerate}[$(a)$]
		\item There is $\varphi \in S_{X^*}$ such that
		$M = \left\{\varphi\right\}_{\prime}$. Thus $M$ is a norm-closed
		exposed face of $B_X$.
		\item The set $-M$ is also a maximal convex subset of $S_X$, and
		$\Sph_{_{X}}^2\left(-M\right) = M$.
	\end{enumerate}
	Moreover, every non-empty proper face of $B_X$ is contained in $S_X$, and the
	maximal convex subsets of $S_X$ are precisely the maximal proper faces of
	$B_X$.
\end{lemma}

\begin{proof}
	Part $(a)$ is \cite[Lemma~3.3]{Tanaka2016}, a consequence of Eidelheit's
	separation theorem. The map $x \mapsto -x$ preserves convexity, so $-M$ is a
	maximal convex subset of $S_X$, and the identity in $(b)$ is shown in the
	proof of \cite[Proposition~2.3$(a)$]{Mori2018}, where it is proved that
	$\Sph_{_{X}}^2\left(F\right) = -F$ for every maximal convex subset $F$ of $S_X$.
	If $F$ is a face of $B_X$ containing a point $x$ with $\|x\| < 1$, then every
	$y \in B_X \setminus \left\{x\right\}$ lies in $F$, since $x$ lies in the open segment
	between $y$ and $x + t(x - y)$, which belongs to $B_X$ for small $t > 0$;
	hence $F = B_X$. Consequently, every proper face of $B_X$ is contained in a
	maximal convex subset of $S_X$ (by Zorn's lemma), which is a proper face by
	$(a)$, and the last assertion follows; see also
	\cite[pp.~9 and~41]{PeraltaSvarc2025},
	\cite[p.~4]{CamposJimenezGarciaPacheco2021} and
	\cite[Proposition~2.3]{FernandezPoloGarcesPeraltaVillanueva2017}.
\end{proof}

The following formula is the double-sphere formulation of the inclusion
criterion for starlike sets in \cite[Lemma~9(3)]{CamposJimenezGarciaPacheco2021}.
We give a direct proof.
\begin{proposition}
	\label{prop:double-sphere-maximal}
	Let $X$ be a Banach space. For every $e \in S_X$,
	\begin{equation}
		\label{eq:double-sphere-maximal}
		\Sph_{_{X}}^2\left(\Sph_{_{X}}^2\left(e\right)\right) = \bigcap_{M \in \mathcal{M}_{_{X}}(e)} M.
	\end{equation}
\end{proposition}

\begin{proof}
	By Lemma~\ref{lem:polar}, $y$ is an antipode of $e$ precisely when
	$e$ and $-y$ belong to a common exposed face, or equivalently to a
	common maximal face. Thus
	\[
	\Sph_{_{X}}^2\left(e\right)=\bigcup_{M\in\mathcal M_{_{X}}(e)}(-M).
	\]
	Applying $\Sph_{_{X}}^2$ again turns this union into the intersection of the
	sets $\Sph_{_{X}}^2\left(-M\right)=M$ by Lemma~\ref{lem:maximal-faces}$(b)$.
\end{proof}

\begin{corollary}
	\label{cor:double-sphere-face}
	Let $X$ be a Banach space, and let $e \in S_X$.
	\begin{enumerate}[$(a)$]
		\item The double sphere $\Sph_{_{X}}^2\left(\Sph_{_{X}}^2\left(e\right)\right)$ is a
		norm-closed face of $B_X$ contained in $S_X$, and
		${\left\{e\right\}'}_{\prime} \subseteq \Sph_{_{X}}^2\left(\Sph_{_{X}}^2\left(e\right)\right)$.
		\item $\Sph_{_{X}}^2\left(\Sph_{_{X}}^2\left(e\right)\right) = \left\{e\right\}$ if and only if $\left\{e\right\}$ is the intersection of all maximal convex subsets of $S_X$ containing it.
		Consequently, $X$ has the double sphere property if and only if
		every extreme point $e$ of $B_X$ satisfies
		$\bigcap_{M \in \mathcal{M}_{_{X}}(e)} M = \left\{e\right\}$.
	\end{enumerate}
\end{corollary}

\begin{proof}
	$(a)$ By Lemma~\ref{lem:maximal-faces}$(a)$, every $M \in \mathcal{M}_{_{X}}(e)$
	is a norm-closed face of $B_X$, and so is the intersection $\bigcap_{M \in \mathcal{M}_{_{X}}(e)} M$, which contains $e$. Moreover, each $M \in \mathcal{M}_{_{X}}(e)$ has the form
	$\left\{\varphi\right\}_{\prime}$ with $\varphi \in S_{X^*}$; since $e \in M$, we
	have $\varphi \in \left\{e\right\}'$, and therefore
	${\left\{e\right\}'}_{\prime} \subseteq \left\{\varphi\right\}_{\prime} = M$. Both assertions
	now follow from Proposition~\ref{prop:double-sphere-maximal}.

	$(b)$ The first assertion is Proposition~\ref{prop:double-sphere-maximal}. The 
	second one is a consequence of the universal implication
	of Proposition~\ref{prop:dsp-implies-extreme}.
\end{proof}

\begin{remark}
	\label{rem:chain}
	Since ${\left\{e\right\}'}_{\prime}$ is a face containing $e$,
	Corollary~\ref{cor:double-sphere-face}$(a)$ yields
	\begin{equation}\label{eq:face-contained-in-double-sphere}
	{\left\{e\right\}'}_{\prime}
	\subseteq \Sph_{_{X}}^2\left(\Sph_{_{X}}^2\left(e\right)\right) \qquad (e \in S_X)
	\end{equation}
	and the chain of implications
	\begin{equation}\label{eq:chain}
	\Sph_{_{X}}^2\left(\Sph_{_{X}}^2\left(e\right)\right) = \left\{e\right\}
	\;\Longrightarrow\;
	{\left\{e\right\}'}_{\prime} = \left\{e\right\}
	\;\Longrightarrow\;
	e \in \ext{B_X}.
	\end{equation}
	The inclusion \eqref{eq:face-contained-in-double-sphere} can be strict, and
	neither implication reverses in general
	(Examples~\ref{ex:type1} and~\ref{ex:type2}).
\end{remark}

\begin{remark}
    \label{rem:starlike}
    A proper face of $B_X$ is \emph{pre-maximal} if it is the intersection of
    the maximal faces containing it; a pre-maximal singleton is a \emph{proper
    exposed point} \cite[Definition~6]{CamposJimenezGarciaPacheco2021},
    \cite[Definition~3.2]{Tanaka2016}; such points are extreme and, in separable
    spaces, exposed \cite{Tanaka2016}, but an exposed point need not be proper
    exposed (Example~\ref{ex:type2}). By Corollary~\ref{cor:double-sphere-face},
    the DSP says that every extreme point of $B_X$ is a proper exposed point;
    this follows from Property~P of
    \cite[Definition~7]{CamposJimenezGarciaPacheco2021} (every proper face is
    pre-maximal). In terms of the \emph{starlike set}
    $\mathrm{st}\left(x,B_X\right)=\left\{y\in B_X:\|x+y\|=2\right\}$
    \cite[Definition~9]{CamposJimenezGarciaPacheco2021}, we have
    $\Sph_{_{X}}^2\left(e\right)=-\mathrm{st}\left(e,B_X\right)$ and
    $\Sph_{_{X}}^2\left(\Sph_{_{X}}^2\left(e\right)\right)
    =\left\{x\in S_X:\mathrm{st}\left(e,B_X\right)\subseteq\mathrm{st}\left(x,B_X\right)\right\}$.
\end{remark}

Equality holds in \eqref{eq:face-contained-in-double-sphere} at every point as
soon as the extreme points of $B_{X^*}$ are determined by the faces they expose;
we adapt an argument from
\cite[Proposition~2.4]{FernandezPoloGarcesPeraltaVillanueva2017}.

\begin{proposition}
	\label{prop:premaximal}
	Let $X$ be a Banach space such that, for every $\varphi_0 \in \ext{B_{X^*}}$, the face
	$\left\{\varphi_0\right\}$ of $B_{X^*}$ is weak$^*$-semi-exposed, that is,
	$\left(\left\{\varphi_0\right\}_{\prime}\right)' = \left\{\varphi_0\right\}$. Then every non-empty
	proper norm-semi-exposed face $C$ of $B_X$ is the intersection of the
	maximal convex subsets of $S_X$ containing it. Consequently,
	\[
	\Sph_{_{X}}^2\left(\Sph_{_{X}}^2\left(x\right)\right) = {\left\{x\right\}'}_{\prime}
	\qquad (x \in S_X).
	\]
\end{proposition}

\begin{proof}
	By Krein--Milman applied to the weak$^*$-compact face $C'$,
	\[
	 C=(C')_{\prime}
	   =\bigcap_{\varphi\in\ext{C'}}\left\{\varphi\right\}_{\prime}.
	\]
	Each $\varphi$ here is extreme in $B_{X^*}$. Any maximal face
	$\left\{\psi\right\}_{\prime}$ containing $\left\{\varphi\right\}_{\prime}$ satisfies
	$\psi\in\left(\left\{\varphi\right\}_{\prime}\right)'=\left\{\varphi\right\}$.
	Thus every face in this intersection is already maximal.
	Apply this to $C={\left\{x\right\}'}_{\prime}$, which is contained in every
	maximal face through $x$, and use Proposition~\ref{prop:double-sphere-maximal}.
\end{proof}

\subsection{First examples}
\label{subsec:first-examples}
\label{sec:polyhedral}

In the Euclidean plane, the only antipode of a unit vector $e$ is $-e$, and the
double sphere of $e$ is $\left\{e\right\}$. Figure~\ref{fig:plane} below shows the
polyhedral case (Example~\ref{ex:eccentricity-ellinfty2}) and a failure of the
DSP (Example~\ref{ex:type1}).

\begin{figure}[H]
	\centering
	\begin{tikzpicture}[scale=1.0, line cap=round,
		sq/.style={thick},
		anti/.style={line width=2.2pt, red!70!black},
		dsph/.style={line width=2.2pt, blue!70!black}]
		\begin{scope}
			\draw[sq] (-1,-1) rectangle (1,1);
			\draw[anti] (-1,1) -- (-1,-1) -- (1,-1);
			\fill[blue!70!black] (1,1) circle (3pt) node[above right] {$e$};
			\node at (0,-1.8) {(a)};
		\end{scope}
		\begin{scope}[xshift=3.8cm]
			\draw[sq] (-1,-1) rectangle (1,1);
			\draw[anti] (-1,-1) -- (-1,1);
			\draw[dsph] (1,-1) -- (1,1);
			\fill (1,0) circle (2.2pt) node[right] {$m$};
			\node at (0,-1.8) {(b)};
		\end{scope}
		\begin{scope}[xshift=7.8cm]
			\draw[sq] (-1,0) -- plot[domain=-1:0, samples=20] (\x,{1-\x*\x})
				-- (1,1) -- (1,0) -- plot[domain=1:0, samples=20] (\x,{-1+\x*\x})
				-- (-1,-1) -- cycle;
			\draw[anti] (-1,-1) -- (0,-1);
			\draw[dsph] (0,1) -- (1,1);
			\fill[blue!70!black] (0,1) circle (3pt) node[above left] {$e$};
			\node at (0,-1.8) {(c)};
		\end{scope}
	\end{tikzpicture}
	\caption{Antipodes (red) and double spheres (blue): (a) a vertex $e$ of the
	unit ball of $\ell_\infty^2$; (b) a point $m$ in the relative interior of an
	edge; (c) the extreme point $e$ of Example~\ref{ex:type1}.}
	\label{fig:plane}
\end{figure}
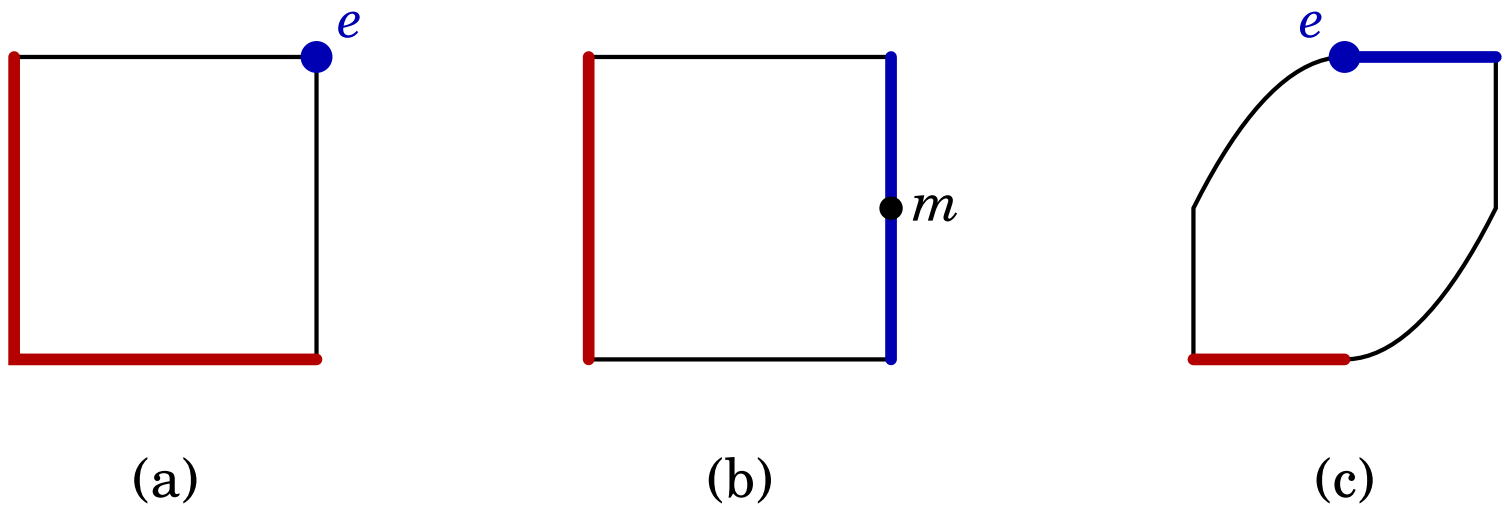

In a strictly convex space every unit vector has only one antipode, and in a
polyhedral space every vertex is the intersection of the facets containing it.
Both facts give the DSP.

\begin{proposition}
	\label{prop:strict-convex}
	Every non-zero strictly convex Banach space has the DSP.
\end{proposition}

\begin{proof}
	If $v, e \in S_X$ and $\|v - e\| = 2$, strict convexity gives $v = -e$. Hence
	\[
	\Sph_{_{X}}^2\left(\Sph_{_{X}}^2\left(e\right)\right) = \Sph_{_{X}}^2\left(-e\right) = \left\{e\right\}
	\qquad (e \in S_X = \ext{B_X}). \qedhere
	\]
\end{proof}

\begin{corollary}
	\label{cor:Lp-spaces}
	Let $1 < p < \infty$, let $\Gamma$ be a non-empty set, and let
	$(\Omega, \Sigma, \mu)$ be a measure space with $L_p(\mu)\neq\left\{0\right\}$.
	Then $\ell_p(\Gamma)$ and $L_p(\mu)$ have the double sphere property.
\end{corollary}

Recall that a \emph{polytope} is the convex hull of finitely many points of a
real space; its maximal proper faces are its \emph{facets}, its extreme points
are its \emph{vertices}, and every face, in particular every vertex, is the
intersection of the facets containing it \cite[Theorem~2.7]{Ziegler1995}. We
write $\relint\left(F\right)$ for the relative interior of a face $F$.

The double sphere property can be tested on two-dimensional subspaces.

\begin{lemma}[Local principle]
	\label{lem:local}
	Let $X$ be a Banach space, let $x \in S_X$, and let $F$ be a real-linear
	subspace of $X$ containing $x$, with the induced norm. Then
	$\Sph_{_{F}}^2\left(x\right) = \Sph_{_{X}}^2\left(x\right) \cap F$,
	\[
	\Sph_{_{X}}^2\left(\Sph_{_{X}}^2\left(x\right)\right) \cap F \subseteq \Sph_{_{F}}^2\left(\Sph_{_{F}}^2\left(x\right)\right),
	\]
	and $x \in \ext{B_F}$ whenever $x \in \ext{B_X}$. Consequently, if every
	two-dimensional real subspace of $X$ has the DSP, then $X$ has the DSP.
\end{lemma}

\begin{proof}
	Since $S_F = S_X \cap F$ and $B_F = B_X \cap F$, the identity and the
	assertion on extreme points are clear, and a point of $F$ at distance $2$
	from every antipode of $x$ in $X$ is at distance $2$ from every antipode of
	$x$ in $F$. For the last assertion, let $e \in \ext{B_X}$ and let $y \neq e$
	lie in the double sphere of $e$. Then $y \neq -e$, because $-e$ is an antipode
	of $e$, so $F = \operatorname{span}_{\R}\left(\left\{e, y\right\}\right)$ is two-dimensional, and
	$y \neq e$ lies in the double sphere of $e \in \ext{B_F}$ in $F$, so $F$
	fails the DSP. Hence, if all two-dimensional subspaces have the DSP, the
	double sphere of every extreme point $e$ of $B_X$ is $\left\{e\right\}$, and
	Proposition~\ref{prop:dsp-implies-extreme} gives the converse implication.
\end{proof}

The converse of the last assertion of the previous lemma fails: every two-dimensional space $Y$
embeds isometrically into $C(K)$, with $K = B_{Y^*}$ in the weak$^*$ topology,
via the map $y \mapsto (f \mapsto f(y))$, and $C(K)$ has the DSP
(Corollary~\ref{cor:CK}) even if $Y$ does not (Example~\ref{ex:type1}).

Following Klee \cite{Klee1960}, a real Banach space is \emph{polyhedral} if
the unit ball of each of its finite-dimensional subspaces is a polytope. This
is the most general of the notions of infinite-dimensional polyhedrality
compared by Fonf and Vesel\'y \cite{FonfVesely2004}; for instance, $c_0$ and
all its subspaces are polyhedral \cite{Klee1960}, and so is every
finite-dimensional real space whose unit ball is a polytope.

For a convex set $C$ and $x \in C$, we write
$\face_C(x)$ for the smallest face of $C$ containing $x$; it need not be
norm-closed.

\begin{lemma}
	\label{lem:CKX-minimal-face}
	Let $C$ be a convex set and let $x,y\in C$. Then
	\[
	y\in\face_C(x)
	\quad\Longleftrightarrow\quad
	\text{there is }r>0\text{ such that }x+r(x-y)\in C.
	\]
\end{lemma}

\begin{proof}
	Let $G_x$ be the set of all $y \in C$ with $x + r(x - y) \in C$ for some
	$r > 0$. If a face of $C$ contains $x$ and $z = x + r(x - y) \in C$, then
	$x = \frac{r}{1+r}y + \frac{1}{1+r}z$, so the face contains $y$; hence
	$G_x \subseteq \face_C(x)$. The set $G_x$ is convex: if
	$z_j = x + r_j(x - y_j) \in C$ for $j = 1,2$ and $r = \min\left\{r_1,r_2\right\}$,
	then $x + r(x - y_j) = (1 - \frac{r}{r_j})x + \frac{r}{r_j}z_j \in C$, and
	convexity of $C$ gives the claim for convex combinations of $y_1$ and $y_2$.
	It is also a face: if $y = \lambda u + (1-\lambda)v \in G_x$ with $u, v \in C$,
	$0 < \lambda < 1$ and $z = x + r(x - y) \in C$, then
	$x = \frac{r}{1+r}y + \frac{1}{1+r}z = \alpha u + (1 - \alpha)q$, where
	\[
	\alpha=\frac{r\lambda}{1+r} \in (0,1),
	\qquad
	q=\frac{r(1-\lambda)v+z}{1+r(1-\lambda)} \in C,
	\]
	so $q = x + \frac{\alpha}{1-\alpha}(x - u) \in C$ and $u \in G_x$; by symmetry,
	$v \in G_x$. Since $x \in G_x$, minimality gives $G_x = \face_C(x)$.
\end{proof}

\begin{proposition}
	\label{prop:polyhedral}\label{prop:polyhedral-infinite}\label{prop:polyhedral-face}
	Let $X$ be a real polyhedral Banach space, for instance a non-zero
	finite-dimensional real space whose unit ball is a polytope. Then
	\[
	\Sph_{_{X}}^2\left(\Sph_{_{X}}^2\left(x\right)\right) = \face_{B_X}(x) \qquad (x \in S_X).
	\]
	In particular, $X$ has the double sphere property.
\end{proposition}

\begin{proof}
	The face ${\left\{x\right\}'}_{\prime}$ contains $x$, so
	$\face_{B_X}(x) \subseteq {\left\{x\right\}'}_{\prime}$, which is contained in the
	double sphere of $x$ by \eqref{eq:face-contained-in-double-sphere}.
	Conversely, let $y \neq x$ lie in the double sphere of $x$. Then
	$y \neq -x$, so $F = \operatorname{span}\left(\left\{x, y\right\}\right)$ is two-dimensional and
	$B_F$ is a polygon. By Lemma~\ref{lem:local}, $y$ lies in the double sphere
	of $x$ in $F$, which, by Lemma~\ref{lem:maximal-faces} and
	Proposition~\ref{prop:double-sphere-maximal}, is the intersection of the
	edges of $B_F$ containing $x$, that is, $\face_{B_F}(x)$
	\cite[Theorem~2.7]{Ziegler1995}. By Lemma~\ref{lem:CKX-minimal-face}, there
	is $r > 0$ with $x + r(x - y) \in B_F \subseteq B_X$, so
	$y \in \face_{B_X}(x)$, again by Lemma~\ref{lem:CKX-minimal-face}. If $x$ is
	an extreme point, then $\face_{B_X}(x) = \left\{x\right\}$, which gives the DSP.
\end{proof}

In infinite dimension the unit ball of a polyhedral space may have no extreme
points, as for $c_0$, but this is not always the case. For instance,
$X = \R \oplus^{\ell_1} c_0$ is polyhedral, with $\ext{B_X} = \left\{(\pm 1, 0)\right\}$:
a finite-dimensional subspace of $X$ lies in $\R \oplus^{\ell_1} G$ for a
finite-dimensional subspace $G$ of $c_0$, whose unit ball, the convex hull of
$\left\{(\pm1, 0)\right\} \cup (\left\{0\right\} \times B_G)$, is a polytope. De Bernardi
\cite{DeBernardi2017}, answering a question of Lindenstrauss, constructed a
polyhedral space whose unit ball is the closed convex hull of its extreme
points.

\subsection{A sufficient criterion and counterexamples}
\label{sec:general}

\subsubsection{A sufficient criterion}

Remark~\ref{rem:chain} and Lemma~\ref{lem:polar} suggest a sufficient
condition for the DSP in terms of exposed faces. For every
$\varphi \in S_{X^*}$ we have
\begin{equation}\label{eq:universal-polar-inclusion}
\left\{\varphi\right\}_{\prime} \subseteq
\Sph_{_{X}}^2\left(\left\{-\varphi\right\}_{\prime}\right),
\end{equation}
since $\varphi(x - v) = 2$ whenever $\varphi(x) = 1 = -\varphi(v)$. \newpage

\begin{proposition}
	\label{prop:sufficient}
	Let $X$ be a Banach space such that, for every extreme point
	$e \in \ext{B_X}$,
	\begin{enumerate}[$(i)$]
		\item ${\left\{e\right\}'}_{\prime} = \left\{e\right\}$ \textup{(}$e$ is determined by its
		norming functionals; in other words, $\left\{e\right\}$ is a norm-semi-exposed
		face of $B_X$ \textup{\cite[p.~8]{PeraltaSvarc2025}}\textup{)}, and
		\item $\Sph_{_{X}}^2\left(\left\{-\varphi\right\}_{\prime}\right) = \left\{\varphi\right\}_{\prime}$ for every 
		$\varphi \in \ext{\left\{e\right\}'}$ \textup{(a \emph{facial sphere identity})}.
	\end{enumerate}
	Then $X$ has the double sphere property.
\end{proposition}

\begin{proof}
	Fix $e \in \ext{B_X}$. By Lemma~\ref{lem:polar} and $(ii)$,
	\[
	\Sph_{_{X}}^2\left(\Sph_{_{X}}^2\left(e\right)\right)
	= \bigcap_{\varphi \in \left\{e\right\}'} \Sph_{_{X}}^2\left(\left\{-\varphi\right\}_{\prime}\right)
	\subseteq \bigcap_{\varphi \in \ext{\left\{e\right\}'}} \left\{\varphi\right\}_{\prime}.
	\]
	Since $\left\{e\right\}'$ is a weak$^*$-compact face of $B_{X^*}$, it is the
	weak$^*$-closed convex hull of $\ext{\left\{e\right\}'}$, and evaluation at a point is
	affine and weak$^*$-continuous; hence the last intersection is
	${\left\{e\right\}'}_{\prime} = \left\{e\right\}$, by $(i)$.
\end{proof}

\begin{remark}
	\label{rem:sufficient}\label{rem:facial-identity-maximal}
	Condition $(i)$ is necessary for the DSP by Remark~\ref{rem:chain}; no
	necessity of $(ii)$ is asserted. For $\varphi \in S_{X^*}$ with
	$\left\{\varphi\right\}_{\prime} \neq \emptyset$,
	\[
	\Sph_{_{X}}^2\left(\left\{-\varphi\right\}_{\prime}\right) = \left\{\varphi\right\}_{\prime}
	\iff
	\left\{\varphi\right\}_{\prime} \text{ is a maximal convex subset of } S_X.
	\]
	Indeed, ($\Leftarrow$) is Lemma~\ref{lem:maximal-faces}$(b)$; conversely, if
	$M \supseteq \left\{\varphi\right\}_{\prime}$ is a maximal convex subset of $S_X$, then
	$M = \Sph_{_{X}}^2\left(-M\right) \subseteq \Sph_{_{X}}^2\left(\left\{-\varphi\right\}_{\prime}\right)
	= \left\{\varphi\right\}_{\prime}$. Thus $(ii)$ asks every extreme norming functional of
	$e$ to expose a maximal face, and Proposition~\ref{prop:sufficient} can also
	be read off Proposition~\ref{prop:double-sphere-maximal}.
\end{remark}

\subsubsection{\texorpdfstring{Counterexamples in $\R^2$}
	{Counterexamples in R2}}
\label{subsec:R2}

We construct two norms on $\R^2$ failing the DSP. Failures of this kind are
implicit in \cite{CamposJimenezGarciaPacheco2021}: if $e \in \ext{B_X}$ is a
smooth point and $\left\{e\right\}$ is not a maximal face, then $e$ lies in exactly one
maximal face, which is not $\left\{e\right\}$ (see the proof of
\cite[Lemma~2]{CamposJimenezGarciaPacheco2021}), so $X$ fails the DSP by
Corollary~\ref{cor:double-sphere-face}$(b)$. By
\cite[Theorem~6 and Corollary~3]{CamposJimenezGarciaPacheco2021}, every real
reflexive or separable Banach space of dimension at least $2$ admits such an
equivalent smooth norm, hence an equivalent norm failing the DSP.
Example~\ref{ex:type1} is of this kind; in Example~\ref{ex:type2} the point $e$
is not smooth.

\begin{example}[Extreme point with ${\left\{e\right\}'}_{\prime} \neq \left\{e\right\}$]
	\label{ex:type1}
	Let $f(s) = 1 - s^2$ for $s \in [-1,0]$ and $f(s) = 1$ for $s \in [0,1]$.
	Since $f'$ is non-increasing on $(-1,1)$, $f$ is concave, and
	\[
		B=\left\{(s,t):s\in[-1,1],\ -f(-s)\leq t\leq f(s)\right\}
	\]
	is a compact, convex, centrally symmetric set with $0$ in its interior, that
	is, the unit ball of a norm on $\R^2$. Let $X$ be the resulting space and
	$e=(0,1)$. Every norming functional of $e$ has the form
	$\varphi_\lambda(s,t)=t-\lambda s$, and, by the symmetry of $B$,
	$\|\varphi_\lambda\|\leq1$ if and only if $f(s)-\lambda s\leq1$ for
	$s\in[-1,1]$. For $s>0$ this forces $\lambda\geq0$; for $s<0$ it reads
	$-s^2-\lambda s\leq0$, and letting $s\uparrow0$ gives $\lambda\leq0$. Hence
	$\left\{e\right\}' = \left\{\varphi_0\right\}$, with $\varphi_0(s,t)=t$, and
	$\left\{\varphi_0\right\}_{\prime}=\left\{(s,1):0\leq s\leq1\right\}$. As an endpoint of this face,
	$e$ is extreme, while ${\left\{e\right\}'}_{\prime}=\left\{\varphi_0\right\}_{\prime}\neq\left\{e\right\}$, so
	$\Sph_{_{X}}^2\left(\Sph_{_{X}}^2\left(e\right)\right)\supseteq \left\{\varphi_0\right\}_{\prime}\neq\left\{e\right\}$ by
	\eqref{eq:face-contained-in-double-sphere}.
\end{example}

\begin{example}[${\left\{e\right\}'}_{\prime} = \left\{e\right\}$ but
	$\Sph_{_{X}}^2\left(\Sph_{_{X}}^2\left(e\right)\right) \neq \left\{e\right\}$]
	\label{ex:type2}
	Let $f(s) = 1 + \tfrac{1}{2}s - \tfrac{1}{4}s^2$ for $s \in [-1,0]$ and
	$f(s) = 1$ for $s \in [0,1]$. Now $f'$ decreases from $1$ to $\tfrac12$ on
	$(-1,0)$ and jumps down to $0$ at $0$, so $f$ is concave; define $B$, $X$ and
	$e = (0,1)$ as in Example~\ref{ex:type1}. The inequality
	$f(s)-\lambda s\leq1$ forces $\lambda\geq0$ for $s>0$, and for $s<0$ it reads
	$\left(\tfrac12-\lambda\right)s-\tfrac14s^2\leq0$, which holds on $[-1,0]$
	exactly when $\lambda\leq\tfrac12$. Thus
	$\left\{e\right\}'=\left\{\varphi_\lambda:0\leq\lambda\leq\tfrac12\right\}$, and since these
	inequalities are strict for $s \neq 0$ when $0<\lambda\leq\tfrac12$,
	\[
		\left\{\varphi_0\right\}_{\prime}=\left\{(s,1):0\leq s\leq1\right\},
		\qquad
		\left\{\varphi_\lambda\right\}_{\prime}=\left\{e\right\}\quad\left(0<\lambda\leq\tfrac12\right).
	\]
	Hence ${\left\{e\right\}'}_{\prime}=\left\{e\right\}$, and $e$ is an exposed point of $B$. On the
	other hand, Lemma~\ref{lem:polar} gives
	$\Sph_{_{X}}^2\left(e\right) =\bigcup_{\lambda}\left\{-\varphi_\lambda\right\}_{\prime}
	=\left\{-\varphi_0\right\}_{\prime}$, and $\varphi_0(x-y)=2$ for
	$x\in \left\{\varphi_0\right\}_{\prime}$ and $y\in \left\{-\varphi_0\right\}_{\prime}$, so
	$\Sph_{_{X}}^2\left(\Sph_{_{X}}^2\left(e\right)\right) \supseteq \left\{\varphi_0\right\}_{\prime}\neq\left\{e\right\}$.
	Finally, $\varphi_{\frac12} \in \ext{\left\{e\right\}'}$, but
	$\Sph_{_{X}}^2\left(\left\{-\varphi_{\frac12}\right\}_{\prime}\right) =\Sph_{_{X}}^2\left(-e\right)
	=\left\{\varphi_0\right\}_{\prime} \neq\left\{\varphi_{\frac12}\right\}_{\prime}$, so condition
	$(ii)$ of Proposition~\ref{prop:sufficient} fails at $e$.
\end{example}

In two-dimensional spaces, the failure of the DSP can be described completely.

\begin{proposition}
	\label{prop:plane}
	Let $X$ be a two-dimensional real Banach space. Then $X$ fails the DSP if
	and only if there is an extreme point $e$ of $B_X$ such that exactly one
	maximal convex subset of $S_X$ contains $e$, and this subset is not $\left\{e\right\}$.
	In that case, the double sphere of $e$ is a non-degenerate segment of $S_X$
	having $e$ as an endpoint.
\end{proposition}

\begin{proof}
	A convex subset of $S_X$ has empty interior, so it is contained in a line;
	therefore the maximal convex subsets of $S_X$ are points and closed segments. Two
	distinct maximal segments lie on different lines: if $\ell$ is a line
	containing a segment of $S_X$, then $\ell$ is a supporting line of $B_X$
	(if $\varphi \in S_{X^*}$ norms a relative interior point of the segment, then
	$\varphi = 1$ on the whole segment, so $\ell = \left\{\varphi = 1\right\}$),
	and $\ell \cap B_X = \ell \cap S_X$ is convex, so it is the only maximal
	convex subset of $S_X$ contained in $\ell$. Thus two distinct maximal convex
	subsets meet in at most one point.

	Let $e \in \ext{B_X}$. By Proposition~\ref{prop:double-sphere-maximal},
	$\Sph_{_{X}}^2\left(\Sph_{_{X}}^2\left(e\right)\right) = \bigcap_{M \in \mathcal{M}_{_{X}}(e)} M$. If
	$\mathcal{M}_{_{X}}(e)$ has two distinct members, this intersection is $\left\{e\right\}$, by
	the previous paragraph. If $\mathcal{M}_{_{X}}(e) = \left\{M\right\}$ for some maximal
	convex set $M$, then $\Sph_{_{X}}^2\left(\Sph_{_{X}}^2\left(e\right)\right) = M$. Since the
	converse implication of the DSP is always true
	(Proposition~\ref{prop:dsp-implies-extreme}), $X$ fails the DSP exactly when
	some extreme point $e$ has $\mathcal{M}_{_{X}}(e) = \left\{M\right\}$ with $M \ne \left\{e\right\}$; and
	then $M$ is a segment containing $e$, which must be one of
	its endpoints.
\end{proof}

Examples~\ref{ex:type1} and~\ref{ex:type2} are the two ways in which this can
happen. Indeed, if $\mathcal{M}_{_{X}}(e)=\left\{M\right\}$ with $M=\left\{\varphi_0\right\}_{\prime}$,
and $\psi\in\left\{e\right\}'\setminus\left\{\varphi_0\right\}$, then $\left\{\psi\right\}_{\prime}$ is a convex
subset of $S_X$ containing $e$, so it lies in $M$ and on the line
$\left\{\psi = 1\right\} \neq \left\{\varphi_0 = 1\right\}$, whence $\left\{\psi\right\}_{\prime}=\left\{e\right\}$. Thus
either $\left\{e\right\}'=\left\{\varphi_0\right\}$, $e$ is smooth and
${\left\{e\right\}'}_{\prime}=M\ne\left\{e\right\}$ (Example~\ref{ex:type1}), or $e$ has at least two
norming functionals and ${\left\{e\right\}'}_{\prime}=\left\{e\right\}$ (Example~\ref{ex:type2}).

\section{Classical Banach spaces with the double sphere property}
\label{sec:classical}

We now prove the double sphere property for several families of classical
Banach spaces. Spaces with $\ext{B_X} = \emptyset$, such as $c_0$ and
$C_0(L)$ for a non-compact locally compact Hausdorff space $L$, have the DSP
trivially (Remark~\ref{rem:trivial}). The space $L_\infty(\mu)$ is a unital
commutative C$^*$-algebra, and $L_1(\mu)$ is the predual of the von Neumann
algebra $L_\infty(\mu)$ when $\mu$ is $\sigma$-finite, so their DSP follows
from the results of Section~\ref{sec:cstar} (Corollaries~\ref{prop:Linfty}
and~\ref{prop:L1}). We
also show that the disk algebra fails the DSP, and we study permanence
properties. The proofs follow a common pattern: a point
of the double sphere of an extreme point $e$ is tested against well-chosen
antipodes of $e$, each of which confines it to a smaller region, until only
$e$ is left.

\subsection{Contact sets and contact separators}
\label{sec:contact}

Let $K$ be a non-empty compact Hausdorff space, let $Z$ be a strictly
convex Banach space, and let $X$ be a closed subspace of $C(K,Z)$.  For
$x\in S_X$, let
\begin{equation}\label{eq:contact-set}
	M_x:=\left\{\omega\in K:\|x(\omega)\|=1\right\}.
\end{equation}
We call the non-empty set $M_x$ the \emph{contact set} of $x$.

\begin{lemma}[First sphere and contact set]
	\label{lem:contact-first-sphere}
	Let $K$ be a non-empty compact Hausdorff space, let $Z$ be a strictly convex
	Banach space, and let $X$ be a closed subspace of $C(K,Z)$. For $x,z\in S_X$,
	\[
	z\in\Sph_{_{X}}^2\left(x\right)
	\quad\Longleftrightarrow\quad
	z(\omega)=-x(\omega)\quad\hbox{for some }\omega\in M_x.
	\]
\end{lemma}

\begin{proof}
	$(\Leftarrow)$ is immediate.  Conversely, if $\|x-z\|=2$,
	compactness gives $\omega\in K$ such that
	\[
	2=\|x(\omega)-z(\omega)\|
	\leq\|x(\omega)\|+\|z(\omega)\|\leq2.
	\]
	Thus $\|x(\omega)\| = \|z(\omega)\| = 1$, and strict convexity of $Z$ implies that $z(\omega)=-x(\omega)$.
\end{proof}

The norming functionals of $x$ only see its values on $M_x$:

\begin{theorem}
	\label{thm:contact-face}
	Let $X$ be a closed subspace of $C(K,Z)$, as in Lemma~\ref{lem:contact-first-sphere}. For $x\in S_X$,
	\begin{equation}
		\label{eq:contact-face}
		{\left\{x\right\}'}_{\prime}
		=
		\left\{a\in B_X:a(\omega)=x(\omega)\text{ for every }\omega\in M_x\right\}.
	\end{equation}
\end{theorem}

\begin{proof}
	Let $\varphi\in\ext{\left\{x\right\}'}\subseteq\ext{B_{X^*}}$. By the Hahn--Banach
	theorem, the restriction map
	\[
	q:B_{C(K,Z)^*}\longrightarrow B_{X^*}
	\]
	is a weak$^*$-continuous affine surjection, so $q^{-1}\left(\left\{\varphi\right\}\right)$ is a
	non-empty weak$^*$-compact face of $B_{C(K,Z)^*}$. By the Krein--Milman
	theorem it has an extreme point $\psi$, which is extreme in
	$B_{C(K,Z)^*}$, and the vector-valued Arens--Kelley theorem of Cunningham
	and Roy \cite[Theorem~1(a)]{CunninghamRoy1974} (whose
	upper-semicontinuity hypothesis holds since $\omega\mapsto\|u(\omega)\|$ is
	continuous) gives $\psi=z^*\circ\operatorname{ev}_\omega$ with $\omega\in K$
	and $z^*\in\ext{B_{Z^*}}$. Consequently,
	\begin{equation}
	\label{eq:cunningham-roy-representation}
	\varphi = (z^*\circ\operatorname{ev}_\omega)|_X,
	\qquad z^*(x(\omega))= \varphi(x) = 1,
	\end{equation}
	and in particular $\omega\in M_x$.

	If $a\in{\left\{x\right\}'}_{\prime}$ and $\omega\in M_x$, choose $z^*\in S_{Z^*}$
	with $z^*(x(\omega))=1$; then $(z^*\circ\operatorname{ev}_\omega)|_X\in\left\{x\right\}'$,
	so $z^*(a(\omega))=1$, and strict convexity of $Z$ gives
	$a(\omega)=x(\omega)$. Conversely, if $a \in B_X$ and $a|_{M_x}=x|_{M_x}$,
	then \eqref{eq:cunningham-roy-representation} gives $\varphi(a)=1$ for every
	$\varphi\in\ext{\left\{x\right\}'}$, hence for every $\varphi\in\left\{x\right\}'$ by the
	Krein--Milman theorem, and $a\in{\left\{x\right\}'}_{\prime}$.
\end{proof}

To obtain equality in
${\left\{x\right\}'}_{\prime} \subseteq \Sph_{_{X}}^2\left(\Sph_{_{X}}^2\left(x\right)\right)$ (Remark~\ref{rem:chain})
we need a separation property. We say that a closed subspace $X$ of $C(K,Z)$, as in
Lemma~\ref{lem:contact-first-sphere}, has the
\emph{contact-separator property} if, whenever $x,a\in S_X$ and
$\omega\in M_x$ satisfy $a(\omega)\neq x(\omega)$, there exists $b\in S_X$
(a \emph{contact separator}) such that
\begin{equation}
	\label{eq:contact-separator}
	b(\omega)=-x(\omega),\qquad \|b-a\|<2;
\end{equation}
thus $b \in \Sph_{_{X}}^2\left(x\right)$ by Lemma~\ref{lem:contact-first-sphere}, but
$b \notin \Sph_{_{X}}^2\left(a\right)$. Even then, the DSP requires that an extreme point be
determined by its values on its contact set, which fails for the disk algebra
(Proposition~\ref{prop:disk-algebra-fails-dsp}).

\begin{proposition}[Contact separators]
	\label{prop:contact-separators}
	Let $X$ be a closed subspace of $C(K,Z)$, as in
	Lemma~\ref{lem:contact-first-sphere}, with the contact-separator property. Then, for every
	$x\in S_X$,
	\begin{equation}
		\label{eq:contact-double-sphere}
		\Sph_{_{X}}^2\left(\Sph_{_{X}}^2\left(x\right)\right)
		={\left\{x\right\}'}_{\prime}
		=\left\{a\in B_X:a|_{M_x}=x|_{M_x}\right\}.
	\end{equation}
	The set on the right is automatically contained in $S_X$.
	Moreover, for every $\varphi\in\ext{\left\{x\right\}'}$,
	\begin{equation}
		\label{eq:contact-facial-identity}
		\Sph_{_{X}}^2\left(\left\{-\varphi\right\}_{\prime}\right)=\left\{\varphi\right\}_{\prime}.
	\end{equation}
	Consequently, $X$ has the DSP if and only if every
	$e\in\ext{B_X}$ is the unique element of $B_X$ agreeing with $e$ on
	$M_e$.
\end{proposition}

\begin{proof}
	The right-hand side of \eqref{eq:contact-double-sphere} is contained in
	the double sphere by Theorem~\ref{thm:contact-face} and
	\eqref{eq:face-contained-in-double-sphere}. A separator excludes every
	other $a\in S_X$. For $\varphi\in\ext{\left\{x\right\}'}$, write
	$\varphi=(z^*\circ\mathrm{ev}_{\omega})|_X$ as in
	Theorem~\ref{thm:contact-face}. If $\varphi(a)\ne1$, then
	$a(\omega)\ne x(\omega)$ and the same separator belongs to
	$\left\{-\varphi\right\}_{\prime}$. This proves \eqref{eq:contact-facial-identity}
	in view of \eqref{eq:universal-polar-inclusion}. The last assertion
	follows from Proposition~\ref{prop:dsp-implies-extreme}.
\end{proof}

Thus the contact-separator property makes condition $(ii)$ of
Proposition~\ref{prop:sufficient} automatic, and the DSP can only fail through
the second implication in \eqref{eq:chain}, as in Example~\ref{ex:type1}; a
failure as in Example~\ref{ex:type2} cannot occur.

\subsection{\texorpdfstring{Spaces $C(K,Z)$ with $Z$ strictly convex}{Spaces C(K,Z) with Z strictly convex}}

\begin{proposition}[Contact formula for $C(K,Z)$]
	\label{prop:CKZ-contact}
	Let $K$ be a non-empty compact Hausdorff space and let $Z$ be a non-zero
	strictly convex Banach space. For $e\in S_{C(K,Z)}$ with contact set
	$M_e=\left\{t\in K:\|e(t)\|=1\right\}$,
	\[
	\Sph_{_{C(K,Z)}}^2\left(\Sph_{_{C(K,Z)}}^2\left(e\right)\right)
	={\left\{e\right\}'}_{\prime}
	=\left\{a\in B_{C(K,Z)}:a|_{M_e}=e|_{M_e}\right\}.
	\]
	Moreover,
	$\Sph_{_{C(K,Z)}}^2\left(\left\{-\varphi\right\}_{\prime}\right)=\left\{\varphi\right\}_{\prime}$ for every
	$\varphi\in\ext{\left\{e\right\}'}$.
\end{proposition}

\begin{proof}
	It suffices to verify the contact-separator property 
	\eqref{eq:contact-separator}.  Let $a\in S_{C(K,Z)}$ and suppose that
	$a(t_0)\neq e(t_0)$ at some $t_0\in M_e$.  Put $u=e(t_0)$.  Strict convexity
	gives $\|a(t_0)+u\|<2$, so there are an open neighbourhood $U$ of $t_0$ and
	$0<\varepsilon<1$ such that $\|a(s)+u\|\leq2-\varepsilon$ $(s\in U)$.

	By Urysohn's lemma, we can choose $h\in C(K,[0,1])$ with $h(t_0)=1$ and
	$\supp(h)\subseteq U$, and define $b(s)=-h(s)u$.  Then $b\in S_{C(K,Z)}$
	and $b(t_0)=-e(t_0)$.  For $s\in U$,
	\[
		\|a(s)-b(s)\|
		\leq h(s)\|a(s)+u\|+(1-h(s))\|a(s)\|
		\leq h(s)(2-\varepsilon)+1-h(s)
		\leq2-\varepsilon,
	\]
	while outside $U$ the norm is at most $1$.  Thus $\|b-a\|<2$, and
	Proposition~\ref{prop:contact-separators} applies.
\end{proof}

\begin{lemma}
	\label{lem:CKX-norm-one}
	Let $K$ be a non-empty compact Hausdorff space and let $Z$ be a non-zero Banach space. If
	$e \in \ext{B_{C(K,Z)}}$, then $\|e(t)\|=1$ for every $t\in K$.
\end{lemma}

\begin{proof}
	Suppose that $\|e(t_0)\|<1$ for some $t_0 \in K$. There are an open neighbourhood $U$ of
	$t_0$ and $\eta>0$ such that $\|e(t)\|\leq 1-\eta$ on $U$. Choose a
	non-zero function $\varphi\in C(K,[0,1])$ with
	$\supp(\varphi)\subseteq U$, fix $u\in S_Z$, and put
	$h(t)=\eta\varphi(t)u$. Then $h\neq0$ and $e\pm h\in B_{C(K,Z)}$,
	contradicting the extremality of $e$.
\end{proof}

\begin{corollary}
	\label{cor:CKZ-dsp}
	If $K$ is a non-empty compact Hausdorff space and $Z$ is a non-zero
	strictly convex Banach space,
	then $C(K,Z)$ has the DSP.
\end{corollary}

\begin{proof}
	If $e\in\ext{B_{C(K,Z)}}$, Lemma~\ref{lem:CKX-norm-one} gives
	$M_e=K$.  Proposition~\ref{prop:CKZ-contact} then reduces the double
	sphere of $e$ to the singleton $\left\{e\right\}$.
\end{proof}

For $Z = \K$, this recovers the DSP of $C(K)$ (Corollary~\ref{cor:CK}).

\subsection{The disk algebra}
\label{subsec:disk}

We now show that the DSP fails for a natural infinite-dimensional uniform
algebra: the disk algebra $A(\D)$ of continuous functions on $\overline{\D}$
that are holomorphic on $\D$, with the supremum norm. By the maximum modulus
principle, $A(\D)$ embeds isometrically into $C(\T)$; $m$ denotes the
normalized arc-length measure on $\T$. Notice that the extremality
criterion \cite[pp.~138--139]{Hoffman1962} involves
$\log(1 - |f|)$, which can be non-integrable for a function whose contact set
is a single point.

\begin{proposition}[Contact formula for the disk algebra]
	\label{prop:disk-algebra-contact}
	For $f$ in the unit sphere of the disk algebra $A(\D)$, let us consider
	$M_f=\left\{\zeta\in\T:|f(\zeta)|=1\right\}$, the contact set of $f$. Then
	\[
	\Sph_{_{A(\D)}}^2\left(\Sph_{_{A(\D)}}^2\left(f\right)\right)
	={\left\{f\right\}'}_{\prime}
	=\left\{a\in B_{A(\D)}:a|_{M_f}=f|_{M_f}\right\}.
	\]
	In addition,
	$\Sph_{_{A(\D)}}^2\left(\left\{-\varphi\right\}_{\prime}\right)=\left\{\varphi\right\}_{\prime}$ for every
	$\varphi\in\ext{\left\{f\right\}'}$.
\end{proposition}

\begin{proof}
	It suffices to verify the contact-separator property
	\eqref{eq:contact-separator} for $A(\D) \subseteq C(\T)$. Let us choose $f,a \in S_{A(\D)}$, and let $\omega \in M_f$ such that
	$a(\omega)\neq f(\omega)$. Consider the peak function
$p_\omega(z)=\frac{1+\overline\omega z}{2}$ ($z \in \overline\D$).
	Put $b=-f(\omega)p_\omega$.  Then $b(\omega)=-f(\omega)$ and
	$b\in S_{A(\D)}$.  We have
	$|a(\omega)-b(\omega)|=|a(\omega)+f(\omega)|<2$, while, for
	$\zeta\neq\omega$, $
	|a(\zeta)-b(\zeta)|\leq1+|p_\omega(\zeta)|<2$.
	The continuous function $|a-b|$ is therefore strictly smaller than $2$
	on the compact set $\T$, and hence $\|b-a\|<2$.  The result follows
	from Proposition~\ref{prop:contact-separators}.
\end{proof}

\begin{proposition}
	\label{prop:disk-algebra-fails-dsp}
	The disk algebra $A(\D)$ does not have the double sphere property.
	More precisely, there exist $f \in \ext{B_{A(\D)}}$ and
	$a \in S_{A(\D)}$ with $a \neq f$ such that
	\[
	a \in \Sph_{_{A(\D)}}^2\left(\Sph_{_{A(\D)}}^2\left(f\right)\right).
	\]
\end{proposition}

\begin{proof}
		We construct an extreme point $f$ of $B_{A(\D)}$ whose contact set with
	the unit circle is a single point. Choose a non-negative $C^\infty$ function
	$u$ on $\T$ with $u(1) = 0$, $u(\zeta) > 0$ for $\zeta \in \T \setminus \left\{1\right\}$
	and, putting $\zeta = e^{i\theta}$ around $1$,
	$u(e^{i\theta}) = e^{-\frac{1}{|\theta|}}$ for $0 < |\theta| < \eta$, for some small
	$\eta > 0$. Then $u \in C^\beta(\T)$ for every $0 < \beta < 1$, and
	$\int_\T \log u \, dm = -\infty$, because
	$\log u(e^{i\theta}) = -\frac{1}{|\theta|}$ near $\theta = 0$.
	
	Let $h = -u$. Since $h \in C^\beta(\T)$, the Plemelj--Privalov theorem
	\cite[Theorem~5.8]{Duren1970}
	implies that the harmonic conjugate of the Poisson integral of
	$h$ has a continuous, indeed H\"older, boundary extension. Thus the
	analytic function
	\[
	F(z) = \int_\T \frac{\zeta + z}{\zeta - z}\, h(\zeta)\, dm(\zeta)
	\qquad (z \in \D)
	\]
	extends continuously to $\overline{\D}$, with
	$\Ree F(\zeta) = h(\zeta) = -u(\zeta)$ on $\T$. Setting
	$f = \exp(F) \in A(\D)$, we have $|f(\zeta)| = e^{-u(\zeta)}$ on
	$\T$. Multiplying by a unimodular constant, we may assume that $f(1) = 1$;
	this affects neither membership in
	$A(\D)$, nor extremality, nor the contact set $M_f$. Since $u$ vanishes only
	at $1$, we deduce that $M_f = \left\{\zeta \in \T : |f(\zeta)| = 1\right\} = \left\{1\right\}$.
	
	We show $f \in \ext{B_{A(\D)}}$. By \cite[pp.~138--139]{Hoffman1962}, a function $p\in S_{A(\D)}$ is extreme in $B_{A(\D)}$ if and only if
	$\int_\T \log(1 - |p|)\, dm = -\infty$.
	
	Here
	$0<1 - |f(\zeta)| = 1 - e^{-u(\zeta)}\leq u(\zeta)$ for $\zeta\neq1$.
	Thus $\log(1 - |f|)\leq\log u$ a.e., and since
	$\int_\T \log u\, dm = -\infty$ we obtain
	$\int_\T \log(1 - |f|)\, dm = -\infty$. The characterization gives $f \in \ext{B_{A(\D)}}$.
	
	Finally, let $a = \one$ be the constant function $1$. Then
	$a \in S_{A(\D)}$, $a \ne f$, and $a|_{M_f} = f|_{M_f}$ (as
	$M_f = \left\{1\right\}$ and $f(1) = 1$). Using
	Proposition~\ref{prop:disk-algebra-contact},
	we conclude that $a \in \Sph_{_{A(\D)}}^2\left(\Sph_{_{A(\D)}}^2\left(f\right)\right)$ with $a \ne f$,
	so the double sphere property fails for $A(\D)$.
\end{proof}

\begin{remark}
		\label{rem:disk-smooth}
	As in Example~\ref{ex:type1}, the extreme point $f$ is smooth: if
	$\varphi\in\left\{f\right\}'$, a norm-preserving extension of $\varphi$ to $C(\T)$ is
	given by a measure $\mu$ with $|\mu|\left(\T\right)=1$, and equality in
	$1 = |\int_\T f \, d\mu| \le \int_\T |f| \, d|\mu| \le 1$ forces $|\mu|$ to
	be supported on $M_f = \left\{1\right\}$, so $\mu = \delta_1$. Thus
	${\left\{f\right\}'}_{\prime} = \left\{g \in B_{A(\D)} : g(1) = 1\right\} \ni \one$, and it is the
	second implication of \eqref{eq:chain} that does not reverse.
\end{remark}

\begin{remark}
	\label{rem:disk-dichotomy}
	For every $f \in \ext{B_{A(\D)}}$,
	\[
	\Sph_{_{A(\D)}}^2\left(\Sph_{_{A(\D)}}^2\left(f\right)\right) = \left\{f\right\}
	\iff
	m\left(M_f\right) > 0.
	\]
	By Proposition~\ref{prop:disk-algebra-contact}, the double sphere around $f$ is
	the set of all $a \in B_{A(\D)}$ with $a|_{M_f} = f|_{M_f}$. If $m\left(M_f\right) > 0$,
	such an $a$ satisfies $a = f$, since $a - f$ vanishes on a subset of $\T$ of
	positive measure \cite[Theorem~2.2]{Duren1970} (every $p \in S_{A(\D)}$ with
	$m\left(M_p\right) > 0$ is extreme, as $\log(1 - |p|) = -\infty$ on $M_p$; see
	\cite[p.~138]{Hoffman1962}).

	Suppose now that $m\left(M_f\right) = 0$. Then $M_f$ is a non-empty closed subset of
	$\T$ of measure zero, and the construction of Fatou used in the proof of
	Rudin's extension theorem \cite[pp.~80--81]{Hoffman1962} provides a peak
	function $q \in A(\D)$ with $q = 1$ on $M_f$ and $|q| < 1$ on
	$\overline{\D} \setminus M_f$. Then $a = \tfrac12 f(\one + q) \in B_{A(\D)}$
	agrees with $f$ on $M_f$, and $a \ne f$: otherwise $f(\one - q) = 0$, and the
	identity theorem would give $q = \one$, which is impossible because
	$M_f \ne \T$.

	Thus the DSP fails exactly at the extreme points with null contact set,
	whose extremality is witnessed only by the divergence of
	$\int_\T \log(1 - |f|)\, dm$, which the double sphere cannot see.
\end{remark}

\subsection{Permanence properties}
\label{sec:permanence}

Throughout this subsection, $\Gamma\neq\emptyset$ is an index set, $(X_\gamma)_\gamma$
is a family of non-zero Banach spaces indexed by $\Gamma$ over the same 
field $\K\in\left\{\R,\C\right\}$, and $\iota_\mu : X_\mu \hookrightarrow \bigoplus_\gamma X_\gamma$
denotes the natural inclusion. We use the convention $\sup\emptyset=0$.

\subsubsection{\texorpdfstring{$\ell_1$- and $\ell_\infty$-sums}
	{l1- and linfinity-sums}}

\begin{lemma}
	\label{lem:ell1-sum}
	$X = \bigoplus_\gamma^{\ell_1} X_\gamma$ has the double sphere property if and only
	if each $X_\gamma$ has the double sphere property.
\end{lemma}

\begin{proof}
	($\Leftarrow$) The extreme points of $B_X$ are the $\iota_\mu(e_\mu)$
	with $e_\mu \in \ext{B_{X_\mu}}$. Let $e = \iota_\mu(e_\mu)$ be one of them and
	$x \in \Sph_{_{X}}^2\left(\Sph_{_{X}}^2\left(e\right)\right)$, and put
	$s = \sum_{\gamma \ne \mu} \|x_\gamma\| = 1 - \|x_\mu\|$. If $s > 0$, the
	vector $w$ with $w_\mu = 0$ and $w_\gamma = x_\gamma/s$ for $\gamma \ne \mu$
	satisfies $\|e - w\|_1 = 2$ but $\|x - w\|_1 = 2(1-s) < 2$, a contradiction.
	Hence $x = \iota_\mu(x_\mu)$ with $\|x_\mu\| = 1$. For every
	$y_\mu \in \Sph_{_{X_\mu}}^2\left(e_\mu\right)$ we have
	$\iota_\mu(y_\mu) \in \Sph_{_{X}}^2\left(e\right)$, and therefore
	$\|x_\mu - y_\mu\| = \|x - \iota_\mu(y_\mu)\|_1 = 2$.
	As $y_\mu$ was arbitrary, we have
	$x_\mu \in \Sph_{_{X_\mu}}^2\left(\Sph_{_{X_\mu}}^2\left(e_\mu\right)\right) = \left\{e_\mu\right\}$, so
	$x = e$.
	
	($\Rightarrow$) Suppose that some $X_{\gamma_0}$ fails the DSP, with
	$v \in \ext{B_{X_{\gamma_0}}}$ and $w \neq v$ in the double sphere of $v$.
	Let $e = \iota_{\gamma_0}(v) \in \ext{B_X}$ and $x = \iota_{\gamma_0}(w)$;
	we show that $x$ lies in the double sphere of $e$. Indeed, let $y = (y_\gamma)_{\gamma} \in \Sph_{_{X}}^2\left(e\right)$ and put
	$s = \sum_{\gamma \ne \gamma_0} \|y_\gamma\|$,
	so $\|y_{\gamma_0}\| + s = 1$. From
	$\|e - y\|_1 = 2$ we get $\|v - y_{\gamma_0}\| + s = 2$, that is,
	$\|v - y_{\gamma_0}\| = 1 + \|y_{\gamma_0}\|$. If $y_{\gamma_0} \ne 0$, put
	$r = \|y_{\gamma_0}\|$ and $u = \frac{y_{\gamma_0}}{r}$. Since $0 < r \leq 1$ and
	$v-ru=(1-r)v+r(v-u)$, we have
	\[
	1+r=\|v-ru\|\leq(1-r)+r\|v-u\|\leq1+r.
	\]
	It follows that $\|v-u\|=2$, that is,
	$u \in \Sph_{_{X_{\gamma_0}}}^2\left(v\right)$, and hence $\|w-u\|=2$. Therefore,
	by the triangle inequality and its reverse,
	\[
	1+r=2-(1-r)=\|w-u\|-\|u-ru\|\leq\|w-ru\|\leq1+r.
	\]
	Thus $\|w-y_{\gamma_0}\|=1+\|y_{\gamma_0}\|$; if
	$y_{\gamma_0} = 0$, $w \in S_{X_{\gamma_0}}$ gives $\|w\| = 1$, the same identity. In any case
	\[
	\|x - y\|_1 = \|w - y_{\gamma_0}\| + s = (1 + \|y_{\gamma_0}\|) + s = 2.
	\]
	As $y$ was arbitrary, $x \in \Sph_{_{X}}^2\left(\Sph_{_{X}}^2\left(e\right)\right)$, and $X$
	fails the DSP.
\end{proof}

\begin{lemma}
	\label{lem:ellinfty-sum}
	If each $X_\gamma$ has the double sphere property, then
	$X = \bigoplus_\gamma^{\ell_\infty} X_\gamma$ has the double sphere
	property.
\end{lemma}

\begin{proof}
	The extreme points of $B_X$ are the elements $e = (e_\gamma)_{\gamma}$ with
	$e_\gamma \in \ext{B_{X_\gamma}}$ for every $\gamma$. Let $e$ be one of them, let
	$x = (x_\gamma)_{\gamma} \in \Sph_{_{X}}^2\left(\Sph_{_{X}}^2\left(e\right)\right)$ and fix an index $\gamma_0$.
	
	For each antipode $u \in \Sph_{_{X_{\gamma_0}}}^2\left(e_{\gamma_0}\right)$, define
	$y \in X$ by $y_{\gamma_0} = u$ and $y_\gamma = x_\gamma$ for $\gamma \ne \gamma_0$. Then
	$\|y\|_\infty = 1$ and
	$\|y - e\|_\infty = \max\left\{\|u - e_{\gamma_0}\|, \sup_{\gamma \ne \gamma_0}\|x_\gamma - e_\gamma\|\right\}
	= 2$, so $y \in \Sph_{_{X}}^2\left(e\right)$. Since
	$x \in \Sph_{_{X}}^2\left(\Sph_{_{X}}^2\left(e\right)\right)$,
	\[
	2 = \|x - y\|_\infty
	= \max\left\{\|x_{\gamma_0} - u\|,\ 0\right\}
	= \|x_{\gamma_0} - u\|.
	\]
	As $\|u\| = 1$, this forces $\|x_{\gamma_0}\| = 1$. Since 
	$\|x_{\gamma_0} - u\| = 2$ for every
	$u \in \Sph_{_{X_{\gamma_0}}}^2\left(e_{\gamma_0}\right)$, we obtain
	$x_{\gamma_0} \in \Sph_{_{X_{\gamma_0}}}^2\left(\Sph_{_{X_{\gamma_0}}}^2\left(e_{\gamma_0}\right)\right) =
	\left\{e_{\gamma_0}\right\}$. As $\gamma_0$ was arbitrary, $x = e$.
\end{proof}

\begin{remark}
	\label{rem:ellinfty-converse}
	For $X = \bigoplus_\gamma^{\ell_\infty} X_\gamma$, the converse of
	Lemma~\ref{lem:ellinfty-sum} holds if
	\begin{equation}\label{eq:nonempty-hypothesis}
	\ext{B_{X_\gamma}} \ne \emptyset \quad \text{for every} \quad \gamma \in \Gamma,
	\end{equation}
	but not in general. Indeed, assume \eqref{eq:nonempty-hypothesis} and let
	$v \in \ext{B_{X_{\gamma_0}}}$ and $w \neq v$ in the double sphere of $v$.
	Choose $e \in \ext{B_X}$ with $e_{\gamma_0} = v$, and let $x$ agree with $e$
	off $\gamma_0$, with $x_{\gamma_0} = w$. If $y \in \Sph_{_{X}}^2\left(e\right)$, either
	$\sup_{\gamma \ne \gamma_0} \|y_\gamma - e_\gamma\| = 2$, or
	$\|y_{\gamma_0} - v\| = 2$ and then $\|w - y_{\gamma_0}\| = 2$; in both cases
	$\|x - y\|_\infty = 2$. Thus $x \ne e$ lies in the double sphere of $e$, and
	$X$ fails the DSP. Without \eqref{eq:nonempty-hypothesis}, since
	$\ext{B_X} = \prod_\gamma \ext{B_{X_\gamma}}$, the space
	$A(\D) \oplus^{\ell_\infty} c_0$ has no extreme points, and therefore has the
	DSP, although $A(\D)$ does not
	(Proposition~\ref{prop:disk-algebra-fails-dsp}).
\end{remark}

\subsubsection{\texorpdfstring{$\ell_p$-sums, $1 < p < \infty$}
	{lp-sums, 1 < p < infinity}}

\begin{lemma}[Minkowski's equality]
	\label{lem:minkowski-bochner}
	Let $1 < p < \infty$, let $(\Omega, \Sigma, \mu)$ be a measure space, let $Z$
	be a Banach space, and let $X$ be either $\bigoplus_\gamma^{\ell_p} X_\gamma$
	or $L_p(\mu, Z)$. If $F, G \in S_X$ satisfy $\|F - G\|_p = 2$, then
	$\|F(t)\| = \|G(t)\|$ and $\|F(t) - G(t)\| = 2\|F(t)\|$ for every
	$t \in \Gamma$, respectively for almost every $t \in \Omega$.
\end{lemma}

\begin{proof}
	We write the proof for $L_p(\mu, Z)$; for $\bigoplus_\gamma^{\ell_p} X_\gamma$,
	take the counting measure on $\Gamma$. From
	$\|F(t) - G(t)\| \le \|F(t)\| + \|G(t)\|$ and the triangle inequality in $L_p$,
	\[
	2 = \|F - G\|_p
	\le \bigl\|\, \|F(\cdot)\| + \|G(\cdot)\| \,\bigr\|_{L_p}
	\le \|F\|_p + \|G\|_p = 2.
	\]
	Equality throughout and strict convexity of the scalar $L_p$ space
	give $\|F(t)\|=\|G(t)\|$ a.e. (equivalently, use equality in
	Minkowski's inequality \cite[Theorem~198]{HardyLittlewoodPolya}).
	The non-negative function
	$(\|F(t)\|+\|G(t)\|)^p-\|F(t)-G(t)\|^p$ has integral zero, so it vanishes; therefore we have
	$\|F(t) - G(t)\| = \|F(t)\| + \|G(t)\| = 2\|F(t)\|$ a.e.
\end{proof}

\begin{proposition}
	\label{prop:ellp-sum}
	Let $1 < p < \infty$. Then
	$X = \bigoplus_\gamma^{\ell_p} X_\gamma$ has the double sphere
	property if and only if each $X_\gamma$ has the double sphere property.
\end{proposition}

\begin{proof}
	($\Leftarrow$) An element $e = (e_\gamma)_{\gamma}$ is an extreme point of
	$B_X$ if and only if
	$(\|e_\gamma\|)_{\gamma} \in \ext{B_{\ell_p(\Gamma)}}$ and
	$e_\gamma/\|e_\gamma\| \in \ext{B_{X_\gamma}}$ whenever $e_\gamma \ne 0$. Let
	$e$ be extreme, put $t_\gamma = \|e_\gamma\|$, and let
	$v_\gamma = e_\gamma/t_\gamma$ when $t_\gamma > 0$. We claim that
	\begin{equation}\label{eq:first-sphere-lp}
	\Sph_{_{X}}^2\left(e\right)
	= \left\{y\in X:
	\begin{array}{ll}
	y_\gamma=0 & \text{if }t_\gamma=0,\\
	y_\gamma=t_\gamma u_\gamma,\quad
	u_\gamma\in\Sph_{_{X_\gamma}}^2\left(v_\gamma\right) & \text{if }t_\gamma>0
	\end{array}\right\}.
	\end{equation}
	Indeed, if $y \in S_X$ and $\|e - y\|_p = 2$, Lemma~\ref{lem:minkowski-bochner}
	gives $\|y_\gamma\|=t_\gamma$ and $\|e_\gamma-y_\gamma\|=2t_\gamma$ for every
	$\gamma$, so $y$ belongs to the right-hand side; the converse inclusion is a
	direct computation. Now take $x$ in the double sphere of $e$.
	Applying the same lemma to $x$ and any $y$ in the first sphere gives $\|x_\gamma\|=t_\gamma$ and
	$\|x_\gamma-y_\gamma\|=2t_\gamma$ for every $\gamma$. For
	$t_\gamma>0$, varying $y_\gamma/t_\gamma$ over the antipodes of
	$v_\gamma$ shows that $x_\gamma/t_\gamma$ belongs to its double
	sphere, hence equals $v_\gamma$ by the DSP. Thus $x=e$.

	($\Rightarrow$) If $X_{\gamma_0}$ fails the DSP, take
	$v\in\ext{B_{X_{\gamma_0}}}$ and $w\ne v$ in its double sphere.
	Put $e=\iota_{\gamma_0}(v)$ and $x=\iota_{\gamma_0}(w)$. For
	$y\in\Sph_{_{X}}^2\left(e\right)$, \eqref{eq:first-sphere-lp} forces
	$y = \iota_{\gamma_0}(u)$ with $u \in \Sph_{_{X_{\gamma_0}}}^2\left(v\right)$; hence
	$\|x - y\| = \|w - u\| = 2$. Thus
	$x \in \Sph_{_{X}}^2\left(\Sph_{_{X}}^2\left(e\right)\right) \setminus \left\{e\right\}$, and $X$ fails
	the DSP.
\end{proof}

\subsubsection{Vector-valued sequence spaces}

\begin{corollary}
	\label{cor:ellp-vector}
	Let $Z$ be a non-zero Banach space and $\Gamma \ne \emptyset$. For every
	$1 \le p \le \infty$,
	\[
	\ell_p(\Gamma, Z)\text{ has the DSP}
	\iff
	Z\text{ has the DSP}.
	\]
\end{corollary}

\begin{proof}
	The identification
	$\ell_p(\Gamma,Z)=\bigoplus_{\gamma\in\Gamma}^{\ell_p}Z$
	and Lemma~\ref{lem:ell1-sum} and Proposition~\ref{prop:ellp-sum}
	give the equivalence for $1\leq p<\infty$.
	For $p=\infty$, Lemma~\ref{lem:ellinfty-sum} gives the
	transfer from $Z$ to $\ell_\infty(\Gamma,Z)$. Conversely, if $Z$
	fails the DSP, Remark~\ref{rem:trivial} implies
	$\ext{B_Z}\neq\emptyset$. Every summand therefore has an extreme
	point, so Remark~\ref{rem:ellinfty-converse} shows that
	$\ell_\infty(\Gamma,Z)$ also fails the DSP.
\end{proof}

\subsubsection{Continuous vector-valued functions}

Corollary~\ref{cor:CKZ-dsp} settles the case of a strictly convex codomain.
For a non-empty compact Hausdorff space $K$ and a general Banach space $X$, the
DSP passes from $C(K,X)$ to $X$, and the converse holds
under two different sufficient conditions (Propositions~\ref{prop:CKX}
and~\ref{prop:CKX-facial-control}); the general case is open
(Problem~\ref{prob:CKX}). An extreme function need not take extreme values, but
the double sphere admits an exact pointwise description.

\begin{proposition}
	\label{prop:CKX-fiberwise}
	Let $K$ be a non-empty compact Hausdorff space and $X$ a non-zero Banach
	space. For $e\in S_{C(K,X)}$, put $M_e=\left\{t\in K:\|e(t)\|=1\right\}$.
	Then for every $a\in B_{C(K,X)}$,
	\[
	 \operatorname{dist}\left(a,\Sph_{_{C(K,X)}}^2\left(e\right)\right)
	 =\inf_{t\in M_e}\operatorname{dist}\left(a(t),\Sph_{_{X}}^2\left(e(t)\right)\right).
	\]
	In particular the double sphere of $e \in S_{C(K,X)}$ consists of the elements $a\in B_{C(K,X)}$
	such that $a(t)\in\Sph_{_{X}}^2\left(\Sph_{_{X}}^2\left(e(t)\right)\right)$ for every $t\in M_e$.
\end{proposition}

\begin{proof}
	Each antipode $g$ of $e$ satisfies $\|g(t)-e(t)\|=2$ at some
	$t\in M_e$ by compactness, giving the lower bound. Conversely, fix
	$t\in M_e$ and $z\in\Sph_{_{X}}^2\left(e(t)\right)$. Put $d=\|a(t)-z\|$.
	For $d>0$ define
	\[
	 g(s)=a(s)+\frac{d}{\max\left\{d,\|z-a(s)\|\right\}}\,(z-a(s))\qquad(s\in K).
	\]
	Then $g$ is continuous, takes values in $B_X$, satisfies $g(t)=z$
	and $\|g-a\|_\infty=d$. For $d=0$ take $g=a$. This proves the
	upper bound, and the final assertion follows since membership in the
	double sphere means that the distance to the first sphere is $2$.
\end{proof}

Recall that $B_X$ is called \emph{stable} \cite[Definition~1.2]{ClausingPapadopoulou1978} if its midpoint map
\[
B_X\times B_X\rightarrow B_X,\qquad (x,y)\mapsto\frac{x+y}{2},
\]
is open for the relative norm topologies.

\begin{proposition}
	\label{prop:CKX}
	Let $K$ be a non-empty compact Hausdorff space and $X$ a non-zero Banach space.
	\begin{enumerate}[$(i)$]
		\item If $C(K,X)$ has the DSP, then $X$ has the DSP.
		\item Suppose that, for every $e\in\ext{B_{C(K,X)}}$, the set
		$\left\{t\in K:e(t)\in\ext{B_X}\right\}$ is dense in $K$. If $X$ has the DSP, then $C(K,X)$ has the DSP.
	\end{enumerate}
	Consequently, if $B_X$ is stable, then $C(K,X)$ has the DSP if and
	only if $X$ does.
\end{proposition}

\begin{proof}
	For $(i)$, let $x\in\ext{B_X}$. The constant function $e\equiv x$ is
	extreme in $B_{C(K,X)}$: if $e=\frac{f+g}{2}$ with $f,g\in B_{C(K,X)}$, then
	$x=\frac{f(t)+g(t)}{2}$ for every $t\in K$, so the extremality of $x$ gives
	$f(t)=g(t)=x$ for every $t$ and hence $f=g=e$. Given
	$y\in\Sph_{_{X}}^2\left(\Sph_{_{X}}^2\left(x\right)\right)$, the constant function
	$a\equiv y$ belongs to
	$\Sph_{_{C(K,X)}}^2\left(\Sph_{_{C(K,X)}}^2\left(e\right)\right)$ by
	Proposition~\ref{prop:CKX-fiberwise}. The DSP of $C(K,X)$ gives
	$a=e$, and hence $y=x$.

	For $(ii)$, let $e\in\ext{B_{C(K,X)}}$ and
	$a\in\Sph_{_{C(K,X)}}^2\left(\Sph_{_{C(K,X)}}^2\left(e\right)\right)$. By
	Lemma~\ref{lem:CKX-norm-one} and
	Proposition~\ref{prop:CKX-fiberwise}, we have $a(t)\in\Sph_{_{X}}^2\left(\Sph_{_{X}}^2\left(e(t)\right)\right)$ for all $t\in K$.
		At every point where $e(t)$ is extreme, the DSP of $X$ gives
	$a(t)=e(t)$. These points are dense by hypothesis, so continuity gives
	$a=e$.

	Finally, if $B_X$ is stable, the pointwise characterization stated in
	\cite[p.~74, item~5]{Grzaslewicz1991} gives
	\[
	\ext{B_{C(K,X)}}
	=\left\{e\in C(K,X):e(t)\in\ext{B_X}\text{ for every }t\in K\right\}.
	\]
	If $X$ is complex, the result can be applied to the underlying real Banach
	space. In any case, $(ii)$ applies, while $(i)$ gives the converse.
\end{proof}

\begin{remark}
	\label{rem:CKX-pointwise-failure}
	The density hypothesis in Proposition~\ref{prop:CKX}$(ii)$ is not automatic.
	Blumenthal, Lindenstrauss and Phelps
	\cite[pp.~755--756]{BlumenthalLindenstraussPhelps1965} constructed a
	four-dimensional real space $F$ and an extreme operator
	$T:F\to C([0,1])$; under the isometric identification of such operators
	with $C([0,1],F^*)$, $T\mapsto(t\mapsto T^*(\delta_t))$, this gives
	$f\in\ext{B_{C([0,1],E)}}$, $E = F^*$, with $f(t)\notin\ext{B_E}$ for every
	$t$; see Problem~\ref{prob:CKX}.
\end{remark}

A second sufficient condition does not require extreme functions to be
pointwise extreme. The idea is to prolong the segment from $a(t)$ to $e(t)$
beyond $e(t)$; Baire's theorem provides an open set on which a common length
works.

\begin{proposition}
	\label{prop:CKX-facial-control}
	Let $K$ be a non-empty compact Hausdorff space, let $X$ be a non-zero
	Banach space, and suppose that
	\[
	\Sph_{_{X}}^2\left(\Sph_{_{X}}^2\left(x\right)\right)
	\subseteq\face_{B_X}(x)
	\qquad(x\in S_X).
	\]
	Then $C(K,X)$ has the DSP, and $X$ also has the DSP.
\end{proposition}

\begin{proof}
	The DSP of $X$ follows from the hypothesis, since
	$\face_{B_X}(x)=\left\{x\right\}$ for every $x\in\ext{B_X}$.
	
	For $C(K, X)$, let us consider $e\in\ext{B_{C(K,X)}}$ and
	$a\in\Sph_{_{C(K,X)}}^2\left(\Sph_{_{C(K,X)}}^2\left(e\right)\right)$. Let $d=a-e$ and
	suppose that the open set
	\[
	U=\left\{t\in K:d(t)\neq0\right\}
	\]
	is non-empty. Fix $t\in U$. By Lemma~\ref{lem:CKX-norm-one},
	$e(t)\in S_X$, while Proposition~\ref{prop:CKX-fiberwise} gives
	\[
	a(t)\in\Sph_{_{X}}^2\left(\Sph_{_{X}}^2\left(e(t)\right)\right).
	\]
	The hypothesis therefore yields $a(t)\in\face_{B_X}(e(t))$, and
	Lemma~\ref{lem:CKX-minimal-face} gives $r_t>0$ such that
	$e(t)-r_td(t)\in B_X$; by convexity, $e(t)-\frac1m d(t)\in B_X$ for every
	integer $m \ge 1/r_t$. Therefore
	\[
	U=\bigcup_{m=1}^{\infty}F_m,
	\qquad
	F_m=\left\{t\in U:
	\left\|e(t)-\frac1m d(t)\right\|\leq1\right\}.
	\]
	Each $F_m$ is closed in $U$, and the open subset $U$ of $K$ is locally
	compact, hence a Baire space, so some $F_n$ has non-empty interior in $U$. Choose a non-zero
	$\varphi\in C(K,[0,1])$ whose support is contained in $\interior_U\left(F_n\right)$ and
	put $h(t)=\tfrac{\varphi(t)}{n}d(t)$. On the support of $\varphi$,
	\begin{align*}
	e(t)+h(t)
	&=\left(1-\frac{\varphi(t)}n\right)e(t)
	  +\frac{\varphi(t)}n a(t),\\
	e(t)-h(t)
	&=(1-\varphi(t))e(t)
	  +\varphi(t)\left(e(t)-\tfrac1n d(t)\right).
	\end{align*}
	Thus $e \pm h \in B_{C(K,X)}$ by convexity, and outside the support of $\varphi$
	both equal $e$. But $h\neq0$, which
	contradicts the extremality of $e$. Therefore $U=\emptyset$ and $a=e$.
\end{proof}

By Proposition~\ref{prop:polyhedral}, the hypothesis of
Proposition~\ref{prop:CKX-facial-control} holds in real polyhedral spaces.

\begin{corollary}
	\label{cor:polyhedral-CKX}
	Let $K$ be a non-empty compact Hausdorff space and let $X$ be a real
	polyhedral Banach space. Then $C(K,X)$ has the DSP.
\end{corollary}

\subsection{\texorpdfstring{Lebesgue--Bochner}{Lebesgue-Bochner} spaces \texorpdfstring{$L_p(\mu, X)$}{Lp(mu,X)}}
\label{subsec:bochner}\label{app:bochner}

Throughout this subsection, $(\Omega, \Sigma, \mu)$ is a complete,
$\sigma$-finite, non-null measure space; see \cite{DiestelUhl} for the general
theory. We obtain a clean answer for the DSP when $X$ is separable, although separability is
not needed for $p = 1$. Recall that an \emph{atom} is a set $A \in \Sigma$ with
$\mu\left(A\right) > 0$ such that every measurable $B \subseteq A$ satisfies
$\mu\left(B\right) = 0$ or $\mu\left(A \setminus B\right) = 0$. If $A$ is an atom, then
$\mu\left(A\right) < \infty$,
and every strongly measurable function on $A$ is a.e.\ constant (simple
functions are). Hence restriction to $A$ and to $\Omega \setminus A$ gives
isometric decompositions
\begin{equation}
	\label{eq:bochner-1-atomic-decomposition}
	L_1(\mu,X)\cong X\oplus^{\ell_1}L_1(\mu|_{\Omega\setminus A},X),
	\qquad
	L_\infty(\mu,X)\cong X\oplus^{\ell_\infty}L_\infty(\mu|_{\Omega\setminus A},X),
\end{equation}
in which $y \in X$ corresponds to $\frac{\chi_A}{\mu\left(A\right)}y$ and to $\chi_A y$,
respectively. Besides Lemma~\ref{lem:minkowski-bochner}, we need a measurable
selection lemma.

For a separable $X$ and $1 < p < \infty$, Johnson's pointwise
characterization \cite[Corollary~5]{Johnson1974} (see also
\cite[Ch.~IV, \S6]{DiestelUhl}) states that, for $f \in S_{L_p(\mu, X)}$,
\begin{equation}\label{eq:extremes-bochner-separable}
f \in \ext{B_{L_p(\mu, X)}}
\iff
\frac{f(t)}{\|f(t)\|_X} \in \ext{B_X}
\text{ a.e. in the set } \left\{t \in \Omega : f(t) \ne 0\right\}.
\end{equation}

The pointwise antipodes are chosen measurably by the next lemma.

\begin{lemma}
	\label{lem:selection-bochner}
	Let $X$ be a separable Banach space, $(\Omega, \Sigma, \mu)$ a complete
	$\sigma$-finite measure space, and let $u : \Omega \to S_X$ and
	$a : \Omega \to B_X$ be measurable maps.  For each $0 < \eta \leq 2$, the set
	\[
	E_\eta := \left\{t \in \Omega : \exists\, v \in S_X,\
	\|u(t) - v\| = 2,\ \|a(t) - v\| \le 2 - \eta\right\}
	\]
	is $\mu$-measurable, and there is a measurable map
	$v : E_\eta \to S_X$ such that
	\begin{equation}\label{eq:selection-conditions}
	\|u(t)-v(t)\|=2,
	\qquad
	\|a(t)-v(t)\|\le 2-\eta
	\qquad(t\in E_\eta).
	\end{equation}
\end{lemma}

\begin{proof}
		Since $X$ is separable, $S_X$ is a Polish space.  The two functions on
	$\Omega\times S_X$ given by
	\[
	(t,w)\mapsto\|u(t)-w\|,
	\qquad
	(t,w)\mapsto\|a(t)-w\|
	\]
	are measurable in $t$ and continuous in $w$, hence jointly measurable
	\cite[Lemma~4.50]{AliprantisBorder}.
	Thus
	\[
	\Gamma_\eta:=\left\{(t,w)\in\Omega\times S_X:
	\|u(t)-w\|=2,\ \|a(t)-w\|\le2-\eta\right\}
	\]
	belongs to $\Sigma\otimes\mathcal B\left(S_X\right)$ (that is, the product
	$\sigma$-algebra for $\Omega\times S_X$, where $\mathcal B\left(S_X\right)$ is
	the Borel $\sigma$-algebra of $S_X$ for the norm topology).
	
	The projection theorem
	\cite[Theorem~17.24]{AliprantisBorder}, applied with the
	Polish space $S_X$ and the $\sigma$-finite measure $\mu$, gives $E_\eta=\operatorname{proj}_\Omega\left(\Gamma_\eta\right)\in\Sigma$.
	Indeed, the theorem places $E_\eta$ in the $\mu$-completion of
	$\Sigma$, which is $\Sigma$ itself because the measure space is complete.
	
	For $t\in E_\eta$ put
	\[
	\Phi_\eta(t):=\left\{w\in S_X:(t,w)\in\Gamma_\eta\right\}.
	\]
	These sets are non-empty and closed.  Furthermore, for every open
	subset $U\subseteq S_X$, a second application of the projection
	theorem gives
	\[
	\left\{t\in E_\eta:\Phi_\eta(t)\cap U\ne\emptyset\right\}
	=\operatorname{proj}_\Omega
	\left(\Gamma_\eta\cap(E_\eta\times U)\right)\in\Sigma.
	\]
	Therefore the multifunction $\Phi_\eta$ is weakly measurable.  The
	Kuratowski--Ryll-Nardzewski selection theorem
	\cite[Theorem~17.13]{AliprantisBorder}, applied with the Polish space $S_X$, now
	provides a measurable selection $v : E_\eta \to S_X$ such that $v(t)\in\Phi_\eta(t)$ ($t \in E_\eta$).
	Since $X$ is separable, this selection is also strongly measurable.
\end{proof}

\begin{proposition}
	\label{prop:bochner-p}
	Let $1 < p < \infty$, let $(\Omega, \Sigma, \mu)$ be a complete, $\sigma$-finite,
	non-null measure space, and let $X \neq \left\{0\right\}$ be a separable Banach
	space. Then $L_p(\mu, X)$ has the DSP if and only if $X$ does.
\end{proposition}

\begin{proof}\emergencystretch=3em
		($\Leftarrow$) Let $f \in \ext{B_{L_p(\mu, X)}}$ and
	$a \in \Sph_{_{L_p(\mu,X)}}^2\left(\Sph_{_{L_p(\mu,X)}}^2\left(f\right)\right)$; we show that
	$a = f$. Since $-f \in \Sph_{_{L_p(\mu,X)}}^2\left(f\right)$, we have
	$\|a + f\|_p = 2$, so Lemma~\ref{lem:minkowski-bochner} applied to $a$
	and $-f$ gives $\|a(t)\|_X = \|f(t)\|_X$ a.e. Write
	$\beta(t) = \|f(t)\|_X$ ($t \in \Omega$), $E = \left\{\beta > 0\right\}$, and on $E$ set
	$u(t) = \frac{f(t)}{\beta(t)}$, $w(t) = \frac{a(t)}{\beta(t)}$; then
	$u(t) \in \ext{B_X}$ a.e. by \eqref{eq:extremes-bochner-separable}, and $w(t) \in S_X$ a.e.
	After possibly redefining $w(t)=u(t)$ on a null set, we regard $u, w:E\to S_X$ as measurable maps.
	
	Suppose $a \ne f$. Then $F = \left\{t \in E : w(t) \ne u(t)\right\}$ has positive
	measure and $\beta > 0$ on $F$; therefore
	$\int_F \beta^p \, d\mu > 0$. Since $X$ has the double
	sphere property and $u(t)$ is extreme almost everywhere,
	$\Sph_{_{X}}^2\left(\Sph_{_{X}}^2\left(u(t)\right)\right) = \left\{u(t)\right\}$ a.e.
	
	Thus $w(t) \notin \Sph_{_{X}}^2\left(\Sph_{_{X}}^2\left(u(t)\right)\right)$ for almost every
	$t \in F$; that is, there is
	$v \in \Sph_{_{X}}^2\left(u(t)\right)$ with $\|w(t) - v\| < 2$, so we can pick
	$n \in \mathbb{N}$ with $\|w(t) - v\| \le 2 - \frac1n$. Let
	\[
	E_n := \left\{t \in E : \exists\, v \in S_X,\
	\|u(t) - v\| = 2,\ \|w(t) - v\| \le 2 - \tfrac{1}{n}\right\}.
	\]
	By Lemma~\ref{lem:selection-bochner} (on $(E,\Sigma|_E,\mu|_E)$), every
	$E_n$ is measurable and carries a measurable selection with these bounds,
	and $F \subseteq \bigcup_n E_n$ up to a null set. Hence some $E_n$ satisfies
	$\int_{E_n} \beta^p \, d\mu > 0$. Fix such an $n$ and a corresponding
	selection $v:E_n\to S_X$; thus $\|u(t)-v(t)\|=2$ and
	$\|w(t)-v(t)\|\le 2-\frac1n$ on $E_n$.
	
	Extend $v$ to $E$ by $v(t) = -u(t)$ on $E \setminus E_n$, and put
	$g = \beta v$ on $E$, $g = 0$ outside $E$. Then $\|g(t)\|_X = \beta(t)$
	for all $t \in \Omega$, so $\|g\|_p = 1$; and on $E$,
	$\|f(t) - g(t)\|_X = \beta(t)\|u(t) - v(t)\| = 2\beta(t)$. From here,
	$\|f - g\|_p = 2$ and $g \in \Sph_{_{L_p(\mu,X)}}^2\left(f\right)$. Since
	$a$ lies in the double sphere around $f$, we have $\|a - g\|_p = 2$. However,
	\[
	\|a(t) - g(t)\|_X = \beta(t)\|w(t) - v(t)\| \le \left(2 - \frac1n\right)\beta(t)
	\]
	on $E_n$,
	while $\|a(t) - g(t)\|_X \le 2\beta(t)$ off $E_n$.
	
	As
	$\int_{E_n} \beta^p \, d\mu > 0$, this gives
	\[
	{\|a-g\|_p}^p
	\le
	\left(2-\frac1n\right)^p\int_{E_n}\beta^p\,d\mu
	+2^p\int_{\Omega\setminus E_n}\beta^p\,d\mu
	= 2^p-
	\left(2^p-\left(2-\frac1n\right)^p\right)
	\int_{E_n}\beta^p\,d\mu
	<2^p
	\]
	and thus $\|a - g\|_p < 2$, a
	contradiction. Hence $w = u$ a.e., so $a = f$.
	
	($\Rightarrow$) Suppose $X$ fails the DSP: there are $u \in \ext{B_X}$
	and $w \in \Sph_{_{X}}^2\left(\Sph_{_{X}}^2\left(u\right)\right)$ with $w \ne u$. Fix
	$\beta \in S_{L_p(\mu)}$ with $\beta \ge 0$, and set $f = \beta u$,
	$a = \beta w \neq f$. By the extreme-point characterization in \eqref{eq:extremes-bochner-separable},
	$f \in \ext{B_{L_p(\mu,X)}}$. Choose any
	$g \in \Sph_{_{L_p(\mu,X)}}^2\left(f\right)$.
	Since $\|g-f\|_p=2$, Lemma~\ref{lem:minkowski-bochner}
	gives
	\[
	\|g(t)\|_X= \|f(t)\|_X = \beta(t),\qquad
	\|g(t)-\beta(t)u\|_X=2\beta(t)\qquad \text{a.e.}
	\]
	Define $v(t)=\frac{g(t)}{\beta(t)}$ when $\beta(t)>0$ and
	$v(t)=-u$ otherwise. Then for almost all $t \in \Omega$ we have $g(t)=\beta(t) v(t)$ and
	$v(t)\in\Sph_{_{X}}^2\left(u\right)$, so
	$\|w - v(t)\| = 2$ a.e.\ and
	\[
	{\|a - g\|_p}^p = \int_\Omega \beta(t)^p \|w - v(t)\|^p \, d\mu
	= 2^p.
	\]
	Thus $a \in \Sph_{_{L_p(\mu,X)}}^2\left(\Sph_{_{L_p(\mu,X)}}^2\left(f\right)\right) \setminus
	\left\{f\right\}$, and $L_p(\mu, X)$ fails the DSP.
\end{proof}

\begin{proposition}
	\label{prop:bochner-1}
	Let $(\Omega, \Sigma, \mu)$ be a complete, $\sigma$-finite, non-null measure
	space and let $X$ be a non-zero real or complex Banach space.
	\begin{enumerate}[$(i)$]
		\item If $X$ has the DSP, then $L_1(\mu, X)$ has the DSP.
		\item If $\mu$ has an atom, then $L_1(\mu, X)$ has the DSP if and
		only if $X$ does.
		\item If $\mu$ has no atoms, then $\ext{B_{L_1(\mu, X)}} = \emptyset$
		and the DSP holds trivially for $L_1(\mu, X)$.
	\end{enumerate}
\end{proposition}

\begin{proof}
	The extreme points of $B_{L_1(\mu, X)}$ are the functions
	$f = \frac{\chi_A}{\mu\left(A\right)} x$ with $A$ an atom and $x \in \ext{B_X}$ (for
	regular Borel measures see \cite[Proposition~1]{Sundaresan1970}). Indeed,
	such functions are extreme by \eqref{eq:bochner-1-atomic-decomposition}.
	Conversely, if $f$ is extreme, the probability measure
	$\nu\left(E\right)=\int_E\|f(t)\|_X\,d\mu(t)$ is $\left\{0,1\right\}$-valued: otherwise, if
	$\alpha=\nu\left(E\right)\in(0,1)$ and
	$q=\varepsilon\bigl((1-\alpha)\chi_E-\alpha\chi_{\Omega\setminus E}\bigr)$
	with $0<\varepsilon<1$, then $f=\frac12\bigl((1+q)f+(1-q)f\bigr)$ with
	$(1\pm q)f$ distinct and of norm one. Thus $A=\left\{\|f(\cdot)\|_X>0\right\}$ is an
	atom, $f$ is a.e.\ constant on $A$, and $f=\frac{\chi_A}{\mu\left(A\right)}x$ with
	$x\in\ext{B_X}$. This gives $(iii)$. Under
	\eqref{eq:bochner-1-atomic-decomposition}, $\frac{\chi_A}{\mu\left(A\right)}x$ and
	$\frac{\chi_A}{\mu\left(A\right)}y$ correspond to $(x,0)$ and $(y,0)$, so $(i)$ and $(ii)$
	follow from Lemmas~\ref{lem:iso-invariance} and~\ref{lem:ell1-sum} (and its
	proof).
\end{proof}

For $p=\infty$ the essential supremum allows a different argument.
A single antipode in $X$ suffices, even if the corresponding values
of the functions occur only on a null set.

\begin{proposition}
	\label{prop:bochner-infty}
	Let $(\Omega, \Sigma, \mu)$ be a complete, $\sigma$-finite, non-null measure
	space and let $X$ be a non-zero separable Banach space with the DSP. Then
	$L_\infty(\mu,X)$ has the DSP.
\end{proposition}

\begin{proof}
	Let $f$ be extreme and let $a$ belong to its double sphere.
	By \cite[Corollary~4]{Johnson1974}, $f(t)\in\ext{B_X}$ a.e.
	Almost every $t$ has the property that the inverse image under $(f,a)$
	of every neighbourhood of $(f(t),a(t))$ has positive measure.
	Indeed, one need only discard the null inverse images of members of a
	countable base of $X\times X$.

	If $a\ne f$, choose such a $t$ with $u=f(t)$ extreme, $b=a(t)\in B_X$
	and $b\ne u$. By the DSP there is $v\in\Sph_{_{X}}^2\left(u\right)$ with
	$\|b-v\|<2$ (take $-u$ if $\|b\|<1$). Choose
	$0<r<2-\|b-v\|$ and put $g=v$ on $D=\left\{s:\|a(s)-b\|<r\right\}$ and
	$g=a$ elsewhere. Then $\|a-g\|_\infty\le\|b-v\|+r<2$.
	Yet for every $\eta>0$ the set
	$D\cap\left\{s:\|f(s)-u\|<\eta\right\}$ has positive measure, so
	$\|f-g\|_\infty=2$. This contradicts the choice of $a$.
\end{proof}

\begin{corollary}
	\label{cor:bochner-infty-with-atom}
	Let $(\Omega, \Sigma, \mu)$ be a complete, $\sigma$-finite measure space with
	at least one atom, and let $X$ be a non-zero Banach space. If $L_\infty(\mu,X)$ has the DSP, then $X$ has the DSP. If, in
	addition, $X$ is separable or $\mu$ is purely atomic, then the converse
	holds as well.
\end{corollary}

\begin{proof}
	Let $A$ be an atom and $Z=L_\infty(\mu|_{\Omega\setminus A},X)$, so that
	$L_\infty(\mu,X)\cong X\oplus^{\ell_\infty}Z$. If $Z \neq \left\{0\right\}$ and $X$
	fails the DSP at $e\in\ext{B_X}$, the constant function $e$ is extreme in
	$B_Z$, so Remark~\ref{rem:ellinfty-converse} shows that $L_\infty(\mu,X)$
	fails the DSP; the case $Z = \left\{0\right\}$ is immediate. For the converse, use
	Proposition~\ref{prop:bochner-infty} if $X$ is separable. If $\mu$ is purely
	atomic, its atoms have pairwise disjoint representatives
	$(A_\gamma)_{\gamma \in \Gamma}$ with conull union and $\Gamma$ countable,
	and $L_\infty(\mu,X)$ is isometric to $\ell_\infty(\Gamma,X)$, so
	Corollary~\ref{cor:ellp-vector} applies.
\end{proof}

\begin{remark}
	\label{rem:greim}
	For $1<p\le\infty$, Johnson's pointwise description of
	$\ext{B_{L_p(\mu, X)}}$ \cite[Corollaries~4 and~5]{Johnson1974} requires
	separability. Greim \cite[Example~1, Theorem~2 and Corollary~3]{Greim1982}
	constructed a non-separable space $V$ and $f:[0,1]\to S_V$ which is extreme
	in $B_{L_p([0,1],V)}$ for every $1<p\le\infty$ (for $p=\infty$, via the
	isometry induced by the Stone representation \cite[p.~66]{Greim1982}),
	although no value $f(t)$ is extreme in $B_V$. The pointwise
	extremality used above can therefore fail without separability
	(Problem~\ref{prob:bochner-nonseparable}).
\end{remark}

\begin{remark}\label{subsec:linfty-l1}\label{prop:linfty-l1}
	The proof of Proposition~\ref{prop:bochner-infty} only needs
	separability and pointwise extremality almost everywhere. In particular,
	$L_\infty(\mu,\ell_1)$ has the DSP for every complete non-null
	measure space, without $\sigma$-finiteness. Indeed, an extreme $f$
	has norm one a.e.\ (otherwise perturb it on a set with uniform slack).
	If two coordinates are non-zero on a set of positive measure, some
	fixed pair $i,j$ has this property on a measurable set $D$ of positive
	measure. On $D$ put $r=\frac12\min\left\{|f_i|,|f_j|\right\}$ and
	$h=r((f_i/|f_i|)e_i-(f_j/|f_j|)e_j)$, and put $h=0$ elsewhere.
	Then $f\pm h$ are contractions, a contradiction. Thus $f$ takes
	values in $\ext{B_{\ell_1}}$ a.e., and $\ell_1$ has the DSP by
	Corollary~\ref{cor:ellp-vector}.
\end{remark}

\section{\texorpdfstring{C$^*$}{C*}-algebras, \texorpdfstring{JB$^*$}{JB*}-triples and their preduals}
\label{sec:cstar}

Throughout this section, $A$ denotes a non-zero C$^*$-algebra, and we use the
standard notation and terminology \cite[Ch.~1]{Sakai1971}: $\Asa$ is the real space of
self-adjoint elements, $A^+$ the positive cone, and $p$ is a
\emph{projection} if $p = p^* = p^2$, $v$ a \emph{partial isometry} if
$v^*v$ is a projection, and $s \in \Asa$ a \emph{symmetry} if $s^2 = \one$. The
three convex bodies $B_A$, $B_{\Asa}$ and $B_{A^+}$ correspond to three
classical theorems of Kadison \cite{Kadison1951}; note that extremality depends
on the body: in $M_2(\C)$, $p=\operatorname{diag}(1,0)$ is extreme in
$B_{A^+}$, but not in $B_{\Asa}$ or $B_A$.

\subsection{\texorpdfstring{JB$^*$}{JB*}-triples and tripotents}
\label{subsec:cstar-full}

The facial structure of the unit ball of a C$^*$-algebra \cite{AkemannPedersen1992} depends only on its
triple product, so we work with real or complex JB$^*$-triples $E$ from the
start. We recall the facts that we need, referring to \cite[\S1]{PeraltaSvarc2025} and
\cite[\S\S1 and~3]{CuetoPeraltaHilbert} for surveys with the corresponding references.

\medskip\noindent\textbf{Complex JB$^*$-triples.}
A \emph{(complex) JB$^*$-triple} is a complex Banach space $E$ with a triple
product $\{a,b,c\}$, linear and symmetric in $a$ and $c$ and conjugate-linear
in $b$, such that the operators $L(a,b) = \{a,b,\cdot\,\}$ are continuous,
depend continuously on $(a,b)$, satisfy
\[
[L(a,b), L(c,d)] = L(\{a,b,c\},d) - L(c,\{d,a,b\}) \qquad (a,b,c,d \in E),
\]
and every $L(a,a)$ is hermitian, with non-negative spectrum and norm
$\|a\|^2$ (equivalently, $\|\{a,a,a\}\| = \|a\|^3$; see
\cite[\S2.2.27]{CabreraRodriguez2014} and \cite[p.~5]{PeraltaSvarc2025}). Every C$^*$-algebra $A$ is a JB$^*$-triple
with respect to
\begin{equation}\label{eq:cstar-triple-product}
	\{a,b,c\} = \tfrac12(ab^*c + cb^*a) \qquad (a,b,c \in A),
\end{equation}
and so is every space $B(H,K)$ of bounded operators between complex Hilbert
spaces. The bidual $E^{**}$ of a JB$^*$-triple $E$ is a JB$^*$-triple whose
triple product extends that of $E$ and is separately weak$^*$-continuous
\cite[Theorem~5.7.18]{CabreraRodriguez2018}; in particular, $E^{**}$ is a
JBW$^*$-triple. A linear bijection between JB$^*$-triples is an isometry if
and only if it is a triple isomorphism by Kaup's Banach--Stone theorem (\cite[Theorem~2.2.28]{CabreraRodriguez2014}; see also
\cite[p.~6]{PeraltaSvarc2025}).

An element $e$ of a JB$^*$-triple $E$ is a \emph{tripotent} if $\{e,e,e\} = e$. If $e \in E$ is a tripotent,
it induces on $E$ the \emph{Peirce decomposition} 
\[
E = E_0(e) \oplus E_1(e) \oplus E_2(e),
\]
where $E_k(e) = \left\{x \in E : \{e,e,x\} = \tfrac{k}{2}x\right\}$, and the projection
onto $E_0(e)$ is
\[
P_0(e) = \mathrm{id}_E - 2L(e,e) + Q(e)^2,
\qquad Q(e)(x) = \{e,x,e\};
\]
see \cite[p.~6]{PeraltaSvarc2025}. A tripotent $e$ is \emph{complete} if
$E_0(e) = \left\{0\right\}$. The extreme points of $B_E$ are the complete
tripotents of $E$ (\cite[Theorem~4.2.34]{CabreraRodriguez2014}; see also
\cite[Corollary~2.5]{FernandezPoloMartinezPeralta2004} and
\cite[Corollary~5.4]{FernandezPoloPeralta2018survey}).
Since $P_0(e)$ is defined through the triple product, for a tripotent
$e \in E$ the Peirce-$0$ projection of $e$ in $E^{**}$ extends $P_0(e)$, and
therefore
\begin{equation}\label{eq:peirce-zero-bidual}
	E \cap E^{**}_0(e) = E_0(e).
\end{equation}

For a C$^*$-algebra $A$ with the product \eqref{eq:cstar-triple-product}, the
tripotents are the partial isometries, and
$A_0(v) = (\one - vv^*)A(\one - v^*v)$, with $\one$ the unit of $A^{**}$. We
say that $v$ is \emph{maximal} if $A_0(v) = \left\{0\right\}$; thus the maximal partial isometries
are the complete tripotents of $A$ \cite[p.~7]{PeraltaSvarc2025}, and for
unital $A$ this is Kadison's description of $\ext{B_A}$
\cite[Theorem~1]{Kadison1951}.

\medskip\noindent\textbf{Real JB$^*$-triples.}
For a complex JB$^*$-triple $F$ and a conjugate-linear triple automorphism
$\tau : F \to F$ with $\tau^2 = \mathrm{id}_F$, the \emph{real part} of $F$
with respect to $\tau$ is the set of fixed points
\[
F^\tau := \left\{x \in F : \tau(x) = x\right\}.
\]
 A \emph{real JB$^*$-triple} is a real Banach space $E$ with a continuous
real-trilinear product that is real-linearly and isometrically
triple-isomorphic to the real part of a complex JB$^*$-triple.

We identify a real JB$^*$-triple $E$ with the real part of a compatible
complexification $E_{\C}$, with conjugation $\tau$, and $E^{**}$ with the
real part of $E_{\C}^{**}$ for the weak$^*$-continuous conjugation
$\tau^{**}$ \cite[p.~883]{CuetoPeraltaHilbert}; see
\cite[\S1]{CuetoPeraltaHilbert}, \cite[\S2]{PeraltaStacho} and
\cite[\S4.2.4]{CabreraRodriguez2014}. Every complex JB$^*$-triple is also a real
JB$^*$-triple.

Tripotents, Peirce spaces and complete tripotents are defined as in the
complex case; the Peirce projections of a tripotent $e \in E$ commute with
$\tau$ and restrict to the real ones, and similarly in $E^{**}$. Thus
\eqref{eq:peirce-zero-bidual} also holds for real JB$^*$-triples. The extreme
points of $B_E$ are again the complete tripotents of $E$
\cite[Theorem~4.2.57]{CabreraRodriguez2014}.

If $A$ is a C$^*$-algebra, then $\tau(a) = a^*$ is a conjugate-linear triple
automorphism of $A$, so $\Asa = A^\tau$ is a real JB$^*$-triple, with the product
\begin{equation}\label{eq:Asa-triple-product}
\{a,b,c\} = \tfrac12(abc + cba) \qquad (a,b,c \in \Asa).
\end{equation}

\medskip\noindent\textbf{Faces of the unit ball and tripotents.}
Let $E$ be a complex or real JB$^*$-triple. Following \eqref{eq:polar}, and
regarding $E^*$ as the predual of $E^{**}$ (so that, as in \eqref{eq:polar},
the subscript prime always produces a subset of the predual), for a tripotent
$u \in E^{**}$ we put
\[
\left\{u\right\}_{\prime} := \left\{\varphi \in B_{E^*} : u(\varphi) = 1\right\},
\qquad
F_u := \left(\left\{u\right\}_{\prime}\right)_{\prime} \subseteq B_E.
\]
If $u \in E$, we can view $u$ inside $E^{**}$ via the canonical inclusion $E \hookrightarrow E^{**}$, giving $\left\{u\right\}_{\prime} = \left\{u\right\}'$ and $F_u = {\left\{u\right\}'}_{\prime}$.
The \emph{support tripotent} of $a \in S_E$, denoted by $\ust(a)$, is the weak$^*$ limit in
$E^{**}$ of the odd powers $a^{[2n-1]}$, defined by $a^{[1]}=a$ and
$a^{[2n+1]}=\{a,a,a^{[2n-1]}\}$; in the real case it is computed in
$E_{\C}^{**}$ and belongs to $E^{**}$ \cite[pp.~882--883]{CuetoPeraltaHilbert}.

A tripotent $u \in E^{**}$ is \emph{compact} (relative to $E$) if $u = 0$ or
$u$ is the weak$^*$ limit of a decreasing net of support tripotents of
elements of $S_E$ \cite[p.~8]{PeraltaSvarc2025},
\cite[p.~883]{CuetoPeraltaHilbert}. In particular, every support tripotent
is compact; and if $e \in S_E$ is a tripotent, then $\ust(e) = e$ and $e$ is compact.

The following theorem recalls two well-known results on the convex geometry of the closed unit ball of JB$^*$-triples.

\begin{theorem}
	\label{thm:jb-faces}
	Let $E$ be a real or complex JB$^*$-triple.
	\begin{enumerate}[$(a)$]
		\item Every norm-closed face of $B_E$ is norm-semi-exposed. Moreover,
		for each compact tripotent $u \in E^{**}$ we have $F_u = (u + B_{E^{**}_0(u)}) \cap E$, and the correspondence
		$u \mapsto F_u$ is an anti-order
		isomorphism from the compact tripotents of $E^{**}$ onto the
		non-empty norm-closed faces of $B_E$.
		\item Every proper norm-closed face of $B_E$ is the intersection of
		the maximal proper faces of $B_E$ containing it.
	\end{enumerate}
\end{theorem}

\begin{proof}
	Part $(a)$ is \cite{EdwardsFernandezPoloHoskinPeralta2010} (see also \cite[Theorem~1.1]{PeraltaSvarc2025}) in the complex case and
	\cite[Theorem~3.5]{CuetoPeraltaHilbert} in the real case. For $(b)$, let
	$\varphi_0 \in \ext{B_{E^*}}$. The singleton $\left\{\varphi_0\right\}$ is a proper
	weak$^*$-closed face of $B_{E^*}$, and hence it is weak$^*$-semi-exposed:
	in the complex case by \cite[Corollary~1]{FernandezPoloPeralta2010}, and in
	the real case because \cite[Theorem~3.7]{CuetoPeraltaHilbert} gives a
	compact tripotent $u \in E^{**}$ with $\left\{\varphi_0\right\} = \left\{u\right\}_{\prime}$,
	which is weak$^*$-semi-exposed by
	\cite[Proposition~3.2]{CuetoPeraltaHilbert}.
	
	Since the non-empty proper
	norm-closed faces of $B_E$ are norm-semi-exposed by $(a)$,
	we can apply Proposition~\ref{prop:premaximal}. The assertion also holds
	for the empty face: for any maximal convex $M \subseteq S_E$, we have $\emptyset = M \cap (-M)$. For complex $E$, $(b)$ is also recorded in \cite[p.~9]{PeraltaSvarc2025}.
\end{proof}

By Lemma~\ref{lem:maximal-faces}, the maximal proper faces of $B_E$ are the
maximal convex subsets of $S_E$.

\begin{lemma}
	\label{lem:jb-tripotent-face}
	Let $E$ be a real or complex JB$^*$-triple and let $e \in S_E$ be a
	tripotent. Then
	\[
	{\left\{e\right\}'}_{\prime} = e + B_{E_0(e)}.
	\]
\end{lemma}

\begin{proof}
	Since $e \in E$ is a compact tripotent, Theorem~\ref{thm:jb-faces}$(a)$ gives us
	${\left\{e\right\}'}_{\prime} = F_e = (e + B_{E^{**}_0(e)}) \cap E$. If $x \in {\left\{e\right\}'}_{\prime}$, then $x - e \in E \cap B_{E^{**}_0(e)}$, which is contained in
	$B_{E_0(e)}$ by \eqref{eq:peirce-zero-bidual}. Conversely, if
	$z \in B_{E_0(e)}$, then $z \in B_{E^{**}_0(e)}$ and $e + z \in E$, so
	$e + z \in {\left\{e\right\}'}_{\prime}$.
\end{proof}

For complex $E$, Lemma~\ref{lem:jb-tripotent-face} can also be derived from
\cite[Proposition~1 and Lemma~1.6]{FriedmanRusso1985}, as in the proof of
Lemma~\ref{lem:predual-DS}$(a)$; see \cite{Peralta2015Expo} for a direct proof
of \cite[Lemma~1.5]{FriedmanRusso1985}, on which
\cite[Lemma~1.6]{FriedmanRusso1985} rests. Its counterpart for the
weak$^*$-closed faces of the unit ball of a JBW$^*$-triple is
\cite[Theorem~4.6]{EdwardsRuttimann1988}.

\begin{proposition}
	\label{prop:jb-double-sphere}
	Let $E$ be a real or complex JB$^*$-triple. For every $x \in S_E$,
	\[
	\Sph_{_{E}}^2\left(\Sph_{_{E}}^2\left(x\right)\right) = {\left\{x\right\}'}_{\prime},
	\]
	and this set is the smallest norm-closed face of $B_E$ containing $x$.
\end{proposition}

\begin{proof}
	The set $F = {\left\{x\right\}'}_{\prime}$ is a norm-closed face of $B_E$
	containing $x$ and it is contained in $S_E$, hence $F$ is a proper face. By the proof of
	Corollary~\ref{cor:double-sphere-face}$(a)$, every
	$M \in \mathcal{M}_{_{E}}(x)$ contains $F$; conversely, every maximal convex
	subset of $S_E$ containing $F$ contains $x$. Thus $\mathcal{M}_{_{E}}(x)$ is
	exactly the family of maximal proper faces of $B_E$ containing $F$.
	Proposition~\ref{prop:double-sphere-maximal} and Theorem~\ref{thm:jb-faces}$(b)$ give
	\[
	\Sph_{_{E}}^2\left(\Sph_{_{E}}^2\left(x\right)\right)
	= \bigcap_{M \in \mathcal{M}_{_{E}}(x)} M = F.
	\]
	Finally, if $G$
	is a norm-closed face of $B_E$ containing $x$, then $G' \subseteq \left\{x\right\}'$,
	and since $G$ is norm-semi-exposed by Theorem~\ref{thm:jb-faces}$(a)$,
	we conclude that $F \subseteq \left(G'\right)_{\prime} = G$.
\end{proof}

\begin{corollary}
	\label{cor:jb-dsp}
	Every real or complex JB$^*$-triple $E$ has the double sphere property.
	More precisely, for $e \in S_E$,
	$\Sph_{_{E}}^2\left(\Sph_{_{E}}^2\left(e\right)\right) = \left\{e\right\}$ if and only if $e$ is a complete
	tripotent.
\end{corollary}

\begin{proof}
	If $e$ is a complete tripotent, then
	$\Sph_{_{E}}^2\left(\Sph_{_{E}}^2\left(e\right)\right) = e + B_{E_0(e)} = \left\{e\right\}$ by  Proposition~\ref{prop:jb-double-sphere}
	and Lemma~\ref{lem:jb-tripotent-face}. Conversely, a
	point whose double sphere is a singleton is extreme by
	Proposition~\ref{prop:dsp-implies-extreme},
	hence a complete tripotent \cite[Theorems~4.2.34 and~4.2.57]{CabreraRodriguez2014}.
\end{proof}

\subsection{\texorpdfstring{C$^*$}{C*}-algebras: partial isometries}
\label{subsec:cstar-pi}

For an element $a$ of a C$^*$-algebra $A$, let us write $|a| = (a^*a)^{1/2}$, with
$\sigma(|a|)$ computed in the unitization $\widetilde{A}$ if $A$ is not unital.

\begin{theorem}
	\label{thm:cstar}
	Let $A$ be a C$^*$-algebra and $e \in S_A$. Then
	$\Sph_{_{A}}^2\left(\Sph_{_{A}}^2\left(e\right)\right) = \left\{e\right\}$ if and only if $e$ is a maximal
	partial isometry; in other words, $A$ has the double sphere property (with
	respect to $B_A$). Moreover, for every partial isometry $v \in S_A$,
	\[
	\Sph_{_{A}}^2\left(\Sph_{_{A}}^2\left(v\right)\right) = v + B_{A_0(v)},
	\qquad A_0(v) = (\one - vv^*)A(\one - v^*v).
	\]
\end{theorem}

\begin{proof}
	The partial isometries are the tripotents of $A$, so this follows from
	Corollary~\ref{cor:jb-dsp}, Proposition~\ref{prop:jb-double-sphere} and
	Lemma~\ref{lem:jb-tripotent-face}.
\end{proof}

For unital $A$, Theorem~\ref{thm:cstar} is a metric counterpart of Kadison's
description of $\ext{B_A}$. If $A$ is not unital, then
$\ext{B_A} = \emptyset$ \cite[p.~576]{AkemannRusso1970}.

\begin{corollary}
	\label{cor:LH}
	If $H$ is a non-zero real or complex Hilbert space, then $B(H)$ has the DSP.
\end{corollary}

\begin{proof}
	If $H$ is complex, $B(H)$ is a unital C$^*$-algebra, and
	Theorem~\ref{thm:cstar} applies. If $H$ is real, $B(H)$ is a real
	C$^*$-algebra, hence a real JB$^*$-triple \cite[Example~4.2.51$(b)$]{CabreraRodriguez2014}, and Corollary~\ref{cor:jb-dsp}
	applies.
\end{proof}

\subsection{Self-adjoint part: symmetries}
\label{subsec:cstar-sa}

Let $A$ be a non-zero C$^*$-algebra. We take $K = B_{\Asa}$, so that $P = \SA = S_A \cap \Asa$ and $\alpha = 2$. The
real JB$^*$-triple $\Asa$ has as tripotents the self-adjoint partial
isometries $s = p - q$, with $p, q$ orthogonal projections, and
$P_0(s)(h) = (\one - s^2)h(\one - s^2)$ ($h \in \Asa$), computed in
$\widetilde{A}$.

\begin{lemma}
	\label{lem:cstar-sa-extreme}
	Let $A$ be a C$^*$-algebra. If $A$ is unital, then the extreme points of $B_{\Asa}$ are the symmetries
	of $A$. If $A$ is not unital, then $\ext{B_{\Asa}} = \emptyset$.
\end{lemma}

\begin{proof}
	By \cite[Theorem~4.2.57]{CabreraRodriguez2014}, $\ext{B_{\Asa}}$ is the set of
	complete tripotents $s$ of $\Asa$, that is, those with
	$(\one - s^2)\Asa(\one - s^2) = \left\{0\right\}$. If $A$ is unital, then
	$\one - s^2 \in \Asa$ is a projection, so this means $s^2 = \one$. If $A$ is
	not unital, $p = s^2 \in A$ satisfies $(\one - p)A(\one - p) = \left\{0\right\}$; for
	$b \in A^+$ this gives $\|b^{1/2}(\one - p)\|^2 = \|(\one-p)b(\one-p)\| = 0$,
	so $b = bp = pb$, and $p$ would be a unit for $A$.
\end{proof}

For unital $A$, the lemma also follows from Kadison's description of
$\ext{B_{A^+}}$ \cite[Theorem~4]{Kadison1951} through the affine bijection
$a \mapsto \frac12(\one + a)$ of $B_{\Asa}$ onto $B_{A^+}$, which, however,
does not map $\SA$ onto $S_{A^+}$.

\begin{theorem}
	\label{thm:sa}
	Let $A$ be a unital C$^*$-algebra and $a \in \SA$. Then
	\[
	\Sph_{_{\SA}}^2\left(\Sph_{_{\SA}}^2\left(a\right)\right) = \left\{a\right\}
	\]
	if and only if $a$ is a symmetry. That is, $A$ has the double sphere property with
	respect to $B_{\Asa}$. For non-unital $A$ this property holds vacuously.
\end{theorem}

\begin{proof}
	Apply Corollary~\ref{cor:jb-dsp} to $\Asa$ and Lemma~\ref{lem:cstar-sa-extreme}.
\end{proof}

\begin{corollary}
	\label{prop:Linfty}\label{cor:CK}
	Let $K$ be a non-empty compact Hausdorff space and let $(\Omega, \Sigma, \mu)$
	be a non-null measure space. Then the real and complex spaces $C(K)$ and
	$L_\infty(\mu)$ have the DSP.
\end{corollary}

\begin{proof}
	The complex spaces $C(K)$ and $L_\infty(\mu)$ are unital commutative
	C$^*$-algebras, and the real ones are their self-adjoint parts, so
	Theorems~\ref{thm:cstar} and~\ref{thm:sa} apply.
\end{proof}

\subsection{Positive part: projections}
\label{subsec:cstar-positive}

Let $A$ be a non-zero C$^*$-algebra. We take $K = B_{A^+}$ and $P = S_{A^+}$. If $A \not\cong \C$, the diameter of
$P$ is $\alpha = 1$. Indeed, $-\one\le x-y\le\one$ in $\widetilde A$ for
$x,y\in S_{A^+}$. If $A$ is unital, functional calculus applied to a
self-adjoint non-scalar element produces $h \in S_{A^+}$ with
$\|\one-h\|=1$. If $A$ is not unital, it is infinite-dimensional, so it contains
a positive norm-one element $a$ with infinite spectrum
\cite[Theorem~1.4]{DhompongsaFupinwongLawton2011}; for
$t_0 \in \sigma(a)\setminus \left\{0,1\right\}$ and a continuous
$g\colon [0,1]\to[0,1]$ with $g(0)=g(1)=0$ and $g(t_0)=1$, we get
$\|a-g(a)\|=1$. If $A\cong\C$, then $P=\left\{\one\right\}$ and $\alpha=0$; in
\cite[Remark~2.6]{PeraltaSaavedra2026bis} we used radius $1$ and the convention
$\Sph_{_{P}}^1\left(\emptyset\right)=P$ instead.

The extreme points of $B_{A^+}$ are the projections of $A$
\cite[Theorem~4]{Kadison1951}; in the non-unital case, note that
$B_{A^+}$ is a face of $B_{\widetilde A^+}$, because $A$ is hereditary in
$\widetilde A$.

\begin{theorem}[{\cite[Theorem~2.5 and Remark~2.6]{PeraltaSaavedra2026bis}}]
	\label{thm:positive}
	Let $A$ be a C$^*$-algebra, let $\alpha = 1$ if $A \not\cong \C$ and $\alpha = 0$ if $A \cong \C$, and let $e \in S_{A^+}$. Then
	$\Sph_{_{S_{A^+}}}^\alpha\left(\Sph_{_{S_{A^+}}}^\alpha\left(e\right)\right) = \left\{e\right\}$ if and only if $e$ is a non-zero projection.
	Consequently, every C$^*$-algebra $A$ has the double sphere property
	with respect to $B_{A^+}$; for $A\cong\C$ the property holds trivially.
\end{theorem}

In the three environments, the double sphere detects the extreme points of a
natural convex body of a non-zero C$^*$-algebra $A$, and the algebraic characterization arises by
identifying those extreme points:

\begin{center}
	\renewcommand{\arraystretch}{1.5}
	\begin{tabular}{llccl}
		\hline
		Environment & Convex body ($K$) & Sphere ($P$) & $\alpha$ & Extreme points in $P$\\
		\hline
		Positive & $B_{A^+}$ & $S_{A^+}$ & $1^{(*)}$ & non-zero projections\\
		Self-adjoint & $B_{\Asa}$ & $\SA$ & $2$ & symmetries\\
		Full unit ball & $B_A$ & $S_A$ & $2$ & maximal partial isometries\\
		\hline
	\end{tabular}
\end{center}
\noindent $(*)$ The diameter $\alpha$ is $1$ if $A \not\cong \C$; otherwise $\alpha = 0$.

For non-unital $A$, the DSP with respect to $B_A$ or $B_{\Asa}$ is vacuous,
whereas for $B_{A^+}$ it is non-vacuous precisely when $A$ contains
a non-zero projection. Compare $K(\ell_2)$ with $C_0((0,1))$.

\subsection{Preduals}
\label{subsec:preduals}

Every real or complex JBW$^*$-triple $W$, in particular every von Neumann
algebra, is a dual Banach space with a unique predual $W_*$
\cite[Theorem~5.7.38]{CabreraRodriguez2018}, \cite{MartinezPeralta2000, Sakai1971}. Using the facial
structure of $B_W$ and $B_{W_*}$ due to Edwards and R\"{u}ttimann, we show that
$W_*$ has the DSP; in particular, this holds for the preduals of real and
complex von Neumann algebras and for the trace class operators. We also study
the Schatten classes.

\subsubsection{Preduals of \texorpdfstring{JBW$^*$}{JBW*}-triples}

For a real or complex JBW$^*$-triple $W$, we apply the polar notation
\eqref{eq:polar} with $X = W_*$ and $X^* = W$;
thus $\left\{\varphi\right\}' = \left\{y \in B_W : \varphi(y) = 1\right\}$ for $\varphi \in S_{W_*}$,
$\left\{x\right\}_{\prime} = \left\{\psi \in B_{W_*} : \psi(x) = 1\right\}$ for $x \in B_W$, and
weak$^*$-semi-exposed faces of $B_W$ refer to $\sigma(W, W_*)$. For a
tripotent $u \in W$ we write $F_u = u + B_{W_0(u)}$. We use two facts.
\begin{enumerate}[label=\textup{(F\arabic*)}]
	\item The extreme points of $B_W$ are the complete tripotents of $W$
	\cite[Theorems~4.2.34 and~4.2.57]{CabreraRodriguez2014}.
	\item For every tripotent $u \in W$, the set $F_u$ is a weak$^*$-closed face
	of $B_W$ with $F_u = \left(\left(F_u\right)_{\prime}\right)'$; and every non-empty
	proper norm-closed face of $B_{W_*}$ is of the form $\left\{x\right\}_{\prime}$ for some
	$x \in B_W$ \cite{EdwardsRuttimann1988} (see \cite[Theorems~3.7 and~3.9, Corollary~3.11]{EdwardsRuttimann2001}
	for real JBW$^*$-triples).
\end{enumerate}

\begin{theorem}
	\label{thm:JBW-predual}
	Let $W \neq \left\{0\right\}$ be a real or complex JBW$^*$-triple with predual $W_*$.
	Then
	\[
	\Sph_{_{W_*}}^2\left(\Sph_{_{W_*}}^2\left(\varphi\right)\right) = {\left\{\varphi\right\}'}_{\prime}
	\qquad (\varphi \in S_{W_*}).
	\]
	Moreover, $\Sph_{_{W_*}}^2\left(\Sph_{_{W_*}}^2\left(\varphi\right)\right) = \left\{\varphi\right\}$ for every
	$\varphi \in \ext{B_{W_*}}$. Consequently, $W_*$ has the double sphere property.
\end{theorem}

\begin{proof}
	We first check the hypothesis of Proposition~\ref{prop:premaximal} for
	$X = W_*$. Let $v \in \ext{B_W}$. By (F1), $v$ is a complete tripotent, so
	$W_0(v) = \left\{0\right\}$ and $F_v = \left\{v\right\}$. By (F2),
	\[
	\left(\left\{v\right\}_{\prime}\right)' = \left(\left(F_v\right)_{\prime}\right)' = F_v = \left\{v\right\},
	\]
	that is, the face $\left\{v\right\}$ of $B_W$ is weak$^*$-semi-exposed.
	Proposition~\ref{prop:premaximal} then gives
	\[
	\Sph_{_{W_*}}^2\left(\Sph_{_{W_*}}^2\left(\varphi\right)\right) = {\left\{\varphi\right\}'}_{\prime}
	\]
	for every $\varphi \in S_{W_*}$.
	
	Now let $\varphi \in \ext{B_{W_*}}$. Then $\left\{\varphi\right\}$ is a non-empty
	norm-closed face of $B_{W_*}$, which is proper because
	$0 \notin \left\{\varphi\right\}$, so by (F2) there is $x \in B_W$ with
	$\left\{\varphi\right\} = \left\{x\right\}_{\prime}$. In particular $\varphi(x) = 1$, that is,
	$x \in \left\{\varphi\right\}'$, and therefore
	${\left\{\varphi\right\}'}_{\prime} \subseteq \left\{x\right\}_{\prime} = \left\{\varphi\right\}$. Hence the double
	sphere of $\varphi$ is $\left\{\varphi\right\}$.
\end{proof}

\subsubsection{Preduals of von Neumann algebras and trace class operators}

Every von Neumann algebra $M$ is a JBW$^*$-triple for the product
\eqref{eq:cstar-triple-product}, with the same predual $M_*$, the space of
normal functionals \cite[Theorem~1.13.2]{Sakai1971}. A \emph{real von Neumann
algebra} is a real $^*$-algebra of the form
$R = M^\sigma = \left\{x \in M : \sigma(x) = x\right\}$, where $M$ is a von Neumann
algebra and $\sigma$ is a conjugate-linear $^*$-automorphism of $M$ with
$\sigma^2 = \mathrm{id}$ (see \cite{Li2003}). Since $\sigma$ and $\sigma^{-1}$
preserve the order, $\sigma$ preserves suprema of bounded increasing nets and
is weak$^*$-continuous, and it preserves the triple product
\eqref{eq:cstar-triple-product}; so $R$ is a real JBW$^*$-triple. For instance,
if $H$ is a real Hilbert space and $J$ is the conjugation of its
complexification $H_{\C}$, then $B(H)$, identified with the set of operators
$T \in B(H_{\C})$ with $JTJ = T$, is a real von Neumann algebra. For a non-zero real or complex Hilbert space
$H$, the space $C_1(H)$ of trace class operators, with $\|a\|_1 = \tr|a|$, is
the predual of $B(H)$ via $a \mapsto \tr(a\,\cdot\,)$
\cite[Theorem~1.15.3]{Sakai1971} (for real $H$, restrict the complex duality
to the operators commuting with the conjugation of $H_{\C}$).
Theorem~\ref{thm:JBW-predual} therefore gives the following result.

\begin{corollary}
	\label{thm:predual}\label{prop:C1H}
	Let $R$ be a non-zero real or complex von Neumann algebra. Then $R_*$ has
	the DSP. In particular, if $H$ is a non-zero real or complex Hilbert space,
	then $C_1(H)$ has the DSP.
\end{corollary}

Recall that the extreme points of $B_{L_1(\mu)}$ are the functions
$\lambda\frac{\chi_A}{\mu\left(A\right)}$ with $A$ an atom of finite measure and
$|\lambda| = 1$ (see the proof of Proposition~\ref{prop:bochner-1}).

\begin{corollary}
	\label{prop:L1}
	Let $(\Omega, \Sigma, \mu)$ be a measure space with
	$L_1(\mu) \neq \left\{0\right\}$. Then the real and complex spaces $L_1(\mu)$
	have the DSP.
\end{corollary}

\begin{proof}
	If $\mu$ is $\sigma$-finite, $L_1(\mu)$ is the predual of the von Neumann
	algebra $L_\infty(\mu)$ or, in the real case, of the real von Neumann algebra
	$L_\infty(\mu, \R)$, the fixed points of $f \mapsto \overline{f}$, and
	Corollary~\ref{thm:predual} applies. In general, let $e \in \ext{B_{L_1(\mu)}}$
	and let $x$ lie in the double sphere of $e$. The union $E$ of the sets where
	$e$ and $x$ do not vanish has $\sigma$-finite measure, and the subspace $F$ of
	the functions vanishing a.e.\ off $E$ is isometric to $L_1(\mu|_E)$. By
	Lemma~\ref{lem:local}, $e \in \ext{B_F}$ and $x$ lies in the double sphere of
	$e$ in $F$, which is $\left\{e\right\}$ by the $\sigma$-finite case.
\end{proof}

\begin{remark}
	\label{rem:JBW-predual}
	For a von Neumann algebra $M$, the extreme points of $B_{M_*}$ are the
	functionals $\omega$ such that
	$|\omega|$ is a normal pure state
	\cite[Proposition~2.1 and Theorem~2.1]{AkemannRusso1970}; if $H$ is a
	complex Hilbert space, those of $B_{C_1(H)}$ are the operators $\eta \otimes \xi$ with
	$\|\eta\| = \|\xi\| = 1$
	\cite[\S2]{FernandezPoloGarcesPeraltaVillanueva2017}.
\end{remark}

\begin{remark}
	\label{rem:ellp-preduals}
	Let $1 \le p, q \le \infty$, let $\Gamma \neq \emptyset$ be a set, let $\mu$ be a
	measure with $L_q(\mu) \neq \left\{0\right\}$, let $H \neq \left\{0\right\}$ be a real or complex Hilbert space,
	let $M \neq \left\{0\right\}$ be a von Neumann algebra, and let
	$W \neq \left\{0\right\}$ be a real or complex JBW$^*$-triple. By
	Corollary~\ref{cor:ellp-vector}, Proposition~\ref{prop:strict-convex} and the
	results of this section, the spaces $\ell_p(\Gamma, L_q(\mu))$,
	$\ell_p(\Gamma, C_1(H))$, $\ell_p(\Gamma, M_*)$ and $\ell_p(\Gamma, W_*)$ have
	the DSP.
\end{remark}

\subsubsection{Schatten classes}
\label{subsubsec:schatten}

For a non-zero real or complex Hilbert space $H$ and $1 \le p < \infty$, let
$C_p(H)$ be the Schatten class of compact operators $a$ on $H$ with
$\|a\|_p = (\tr|a|^p)^{1/p} < \infty$, and let $C_\infty(H) = K(H)$ be the
space of compact operators with the operator norm. We write
$s_1(a) \ge s_2(a) \ge \cdots$ for the singular values of $a$. For real $H$,
the map $a \mapsto a_{\C}$ is a real-linear isometry from $C_p(H)$ into
$C_p(H_{\C})$, since $a$ and $a_{\C}$ have the same singular values.

\begin{proposition}
	\label{prop:schatten}
	Let $H$ be a non-zero real or complex Hilbert space.
	\begin{enumerate}[$(a)$]
		\item For $1 < p < \infty$, the space $C_p(H)$ is uniformly convex. It has
		the DSP and the UDSP, and $\rho_{_{C_p(H)}} = 0$ on $S_{C_p(H)}$. One can take
		the UDSP modulus $\delta(\varepsilon) = 2 - 2\bigl(1 - (\varepsilon/2)^p\bigr)^{1/p}$
		if $p \ge 2$, and $\delta(\varepsilon) = \frac14(p - 1)\varepsilon^2$ if
		$1 < p \le 2$.
		\item $K(H)$ has the DSP. If $\dim H = \infty$, then
		$\ext{B_{K(H)}} = \emptyset$.
	\end{enumerate}
\end{proposition}

\begin{proof}
	$(a)$ For $a, b \in B_{C_p(H)}$, the Clarkson--McCarthy inequality
	\cite{McCarthy1967} gives
	$\|\frac{a+b}{2}\|_p^p + \|\frac{a-b}{2}\|_p^p \le 1$ when $p \ge 2$, and the
	sharp $2$-uniform convexity inequality of Ball, Carlen and Lieb
	\cite{BallCarlenLieb1994} gives
	$\|\frac{a+b}{2}\|_p^2 + (p - 1)\|\frac{a-b}{2}\|_p^2 \le 1$ when
	$1 < p \le 2$; by the remark before the statement, both also hold for real $H$.
	Hence $C_p(H)$ is uniformly convex, with modulus of convexity at least
	$1 - (1 - (\varepsilon/2)^p)^{1/p}$, respectively
	$1 - (1 - \frac14(p-1)\varepsilon^2)^{1/2} \ge \frac18(p-1)\varepsilon^2$.
	Propositions~\ref{prop:strict-convex} and~\ref{prop:uc-implies-udsp} give the
	DSP and the UDSP, and $\rho_{_{C_p(H)}} = 0$ because every double sphere is a
	singleton.

	$(b)$ $K(H)$ is a C$^*$-algebra, and a real C$^*$-algebra, hence a real
	JB$^*$-triple, if $H$ is real; so it has the DSP by Corollary~\ref{cor:jb-dsp}.
	If $\dim H = \infty$, a partial isometry $v \in K(H)$ has finite rank, so
	$\one - vv^*$ and $\one - v^*v$ are non-zero and
	$(\one - vv^*)K(H)(\one - v^*v) \neq \left\{0\right\}$; thus no partial isometry is
	maximal and $\ext{B_{K(H)}} = \emptyset$.
\end{proof}

\section{Measures of eccentricity of the double sphere and of the first sphere}
\label{sec:eccentricity}

The DSP only records whether the double sphere is trivial. We now study two
finer invariants, the measures of eccentricity of the double sphere and of the
first sphere. In JB$^*$-triples they detect the tripotents and the minimal
tripotents. In a JBW$^*$-triple predual they reflect the weights
of the functional on parts of its support and the completeness of
that support. In both classes, they also detect the points of strong
subdifferentiability and of Fr\'echet differentiability of the norm
(Theorem~\ref{thm:eccentricity-differentiability}).

\subsection{Definitions and general properties}
\label{subsec:eccentricity-general}

Let $X$ be a Banach space and $e \in S_X$. The measures of eccentricity
$\rho_{_{X}}(e)$ and $\kappa_{_{X}}(e)$ of the double sphere and of the first
sphere around $e$ were defined in \eqref{eq:eccentricities}. Notice that
$\rho_{_{X}}(e)$ is the supremum of the distances from $e$ to the elements of
its double sphere, and, since $-e \in \Sph_{_{X}}^2\left(e\right)$,
$\kappa_{_{X}}(e)$ is the supremum of the distances from $-e$ to the elements of
the first sphere of $e$. Clearly $0 \le \rho_{_{X}}(e) \le 2$, and $\rho_{_{X}}(e) = 0$ if and only if the double
sphere of $e$ is $\left\{e\right\}$; thus $X$ has the DSP if and only if
$\rho_{_{X}}^{-1}\left(\left\{0\right\}\right) = \ext{B_X}$. By Proposition~\ref{prop:double-sphere-maximal},
$\rho_{_{X}}(e)$ is the radius of the smallest closed ball centred at $e$ containing
the face $\bigcap_{M \in \mathcal{M}_{_{X}}(e)} M$. Since $e$ need not be a centre of
this face, we speak of a measure of eccentricity rather than a radius
(Example~\ref{ex:eccentricity-ellinfty2}). Surjective isometries
$\Delta : S_X \to S_Y$ satisfy $\rho_{_{Y}}(\Delta(e)) = \rho_{_{X}}(e)$ by
Corollary~\ref{cor:isometry},
whereas bijections satisfying only \eqref{eq:preserves-distance-two} need not
(see Remark~\ref{rem:jb-tingley-distance-two}).

In any Banach space the value $2$ can never be attained in the
supremum defining $\rho_{_{X}}(e)$. Indeed, an antipode of $e$
belonging to its double sphere would be at distance $2$ from itself.

\begin{example}
	\label{ex:eccentricity-ellinfty2}
	Let $X = \ell_\infty^2$ over $\R$; see Figure~\ref{fig:plane}(a),(b). The
	maximal proper faces of the square $B_X$ are its four edges. If
	$e = (1,t)$ with $|t| < 1$, the only edge containing $e$ is
	$\left\{1\right\} \times [-1,1]$; its antipodes form the opposite edge, and
	Proposition~\ref{prop:double-sphere-maximal} gives
	\[
	\Sph_{_{X}}^2\left(\Sph_{_{X}}^2\left(e\right)\right) = \left\{1\right\} \times [-1,1],
	\qquad \rho_{_{X}}(e) = 1 + |t|.
	\]
	In contrast, the Chebyshev radius of this edge, with centres in the edge, is $1$.
	For a vertex $e$, the antipodes are the two edges meeting at $-e$, the two
	edges through $e$ meet only at $e$, and $\rho_{_{X}}(e) = 0$. Thus $\rho_{_{X}}$
	vanishes on $\ext{B_X}$, equals $1$ at $(\pm1, 0)$ and $(0, \pm1)$, and takes
	values in $(1,2)$ elsewhere on $S_X$.
\end{example}

A point $e \in S_X$ is a \emph{rotund point} of $B_X$ if $y = e$ whenever
$y \in B_X$ and $\|e + y\| = 2$ \cite{AizpuruGarciaPacheco2005}, and it is a
\emph{smooth point} of $B_X$ if $\left\{e\right\}'$ is a singleton.

\begin{proposition}
	\label{prop:first-eccentricity}
	Let $X$ be a Banach space and let $e \in S_X$.
	\begin{enumerate}[$(a)$]
		\item We have
		\[
		-\Sph_{_{X}}^2\left(e\right) = \mathrm{st}\left(e,B_X\right)
		= \bigcup_{M \in \mathcal{M}_{_{X}}(e)} M;
		\]
		hence $\kappa_{_{X}}(e) = \sup\left\{\|y - e\| : y \in B_X,\ \|y + e\| = 2\right\}$.
		\item $\Sph_{_{X}}^2\left(\Sph_{_{X}}^2\left(e\right)\right) \subseteq -\Sph_{_{X}}^2\left(e\right)$,
		and hence $\rho_{_{X}}(e) \le \kappa_{_{X}}(e)$.
		\item $\Sph_{_{X}}^2\left(\Sph_{_{X}}^2\left(e\right)\right) = -\Sph_{_{X}}^2\left(e\right)$
		if and only if $e$ lies in exactly one maximal convex subset of $S_X$. This
		is the case if $e$ is a smooth point of $B_X$, and then
		$\kappa_{_{X}}(e) = \rho_{_{X}}(e)$.
		\item $\kappa_{_{X}}(e) = 0$ if and only if $\Sph_{_{X}}^2\left(e\right) = \left\{-e\right\}$, if
		and only if $e$ is a rotund point of $B_X$. In that case
		$\Sph_{_{X}}^2\left(\Sph_{_{X}}^2\left(e\right)\right) = \left\{e\right\}$.
		\item If $Y$ is a Banach space, every bijection $\Delta:S_X\to S_Y$ that
		preserves points at antipodal distance \textup{(}that is, at distance
		$2$\textup{)} in both directions maps $\mathrm{st}(e,B_X)$ onto
		$\mathrm{st}(\Delta(e),B_Y)$. In particular,
		$\kappa_{_{Y}}(\Delta(e)) = \kappa_{_{X}}(e)$ if $\Delta$ is a surjective
		isometry.
	\end{enumerate}
\end{proposition}

\begin{proof}
	$(a)$ The first equality is the identity
	$\Sph_{_{X}}^2\left(e\right) = -\mathrm{st}\left(e,B_X\right)$ of
	Remark~\ref{rem:starlike}. The proof of
	Proposition~\ref{prop:double-sphere-maximal} shows that
	$-M \subseteq \Sph_{_{X}}^2\left(e\right)$ for every $M \in \mathcal{M}_{_{X}}(e)$, and that
	$-y$ belongs to some $M \in \mathcal{M}_{_{X}}(e)$ for every
	$y \in \Sph_{_{X}}^2\left(e\right)$. This gives the second equality, and the formula for
	$\kappa_{_{X}}(e)$ follows with $y = -x$.
	
	$(b)$ Since $\mathcal{M}_{_{X}}(e) \neq \emptyset$, the intersection of its members
	is contained in their union, and the inclusion follows from $(a)$ and
	Proposition~\ref{prop:double-sphere-maximal}. If $x$ lies in the double sphere
	of $e$, then $-x \in \Sph_{_{X}}^2\left(e\right)$ and $\|-x + e\| = \|x - e\|$; so
	$\rho_{_{X}}(e) \le \kappa_{_{X}}(e)$.
	
	$(c)$ By $(a)$ and Proposition~\ref{prop:double-sphere-maximal}, the equality
	means that the intersection and the union of the non-empty family
	$\mathcal{M}_{_{X}}(e)$ coincide, that is, that $\mathcal{M}_{_{X}}(e)$ has exactly one
	member. If $\left\{e\right\}' = \left\{\varphi\right\}$ and $M \in \mathcal{M}_{_{X}}(e)$, then
	$M = \left\{\psi\right\}_{\prime}$ for some $\psi \in S_{X^*}$ by
	Lemma~\ref{lem:maximal-faces}$(a)$; since $e \in M$, we have
	$\psi \in \left\{e\right\}' = \left\{\varphi\right\}$, so $M = \left\{\varphi\right\}_{\prime}$. If the equality holds,
	then $\kappa_{_{X}}(e) = \rho_{_{X}}(e)$, as in $(b)$.
	
	$(d)$ Since $-e \in \Sph_{_{X}}^2\left(e\right)$, we have $\kappa_{_{X}}(e) = 0$ if and only
	if $\Sph_{_{X}}^2\left(e\right) = \left\{-e\right\}$, that is, by $(a)$, if and only if
	$\mathrm{st}\left(e,B_X\right) = \left\{e\right\}$. The last assertion follows from $(b)$.

	$(e)$ For $y\in S_X$ we have
	\[
	 y\in\mathrm{st}(e,B_X)
	 \quad\Longleftrightarrow\quad
	 \left\{e,y\right\}\subseteq\Sph_{_{X}}^2\left(\Sph_{_{X}}^2\left(z\right)\right)\ \text{for some }z\in S_X.
	\]
	Indeed, if $\|e+y\|=2$, the double sphere of $z=\frac12(e+y)$ is a face
	containing $z$, and hence both $e$ and $y$.
	Conversely, the double sphere of $z$ is convex and contained in $S_X$ by
	Corollary~\ref{cor:double-sphere-face}. Now use Corollary~\ref{cor:isometry}
	and the distance formula in $(a)$.
\end{proof}

Note that no preservation of antipodality is required in $(e)$, that is, we
do not assume that, for every $x \in S_X$, $\Delta(-x) = -\Delta(x)$.

In
Example~\ref{ex:eccentricity-ellinfty2}, $\kappa_{_{X}}(e) = \rho_{_{X}}(e) = 1 + |t|$ at
the smooth points $e = (1,t)$ with $|t| < 1$, whereas at a vertex $e$ the set
$-\Sph_{_{X}}^2\left(e\right)$ is the union of the two edges passing through $e$, and we have
$\kappa_{_{X}}(e) = 2 > 0 = \rho_{_{X}}(e)$. Every point of the unit sphere of a strictly
convex space is rotund, so $\kappa_{_{X}} = 0$ there. If $B_X$ is a regular hexagon
in $\R^2$, each edge has length $1$ for the norm of $X$, and $\kappa_{_{X}}$ takes
every value in $[\frac12, 1]$; the values in $(0,1)$ do not occur in
JB$^*$-triples or in preduals of JBW$^*$-triples
(Theorems~\ref{thm:jb-first-eccentricity}
and~\ref{thm:predual-first-eccentricity}).

\subsection{\texorpdfstring{JB$^*$}{JB*}-triples and \texorpdfstring{C$^*$}{C*}-algebras}
\label{subsec:jb-eccentricity}

To compute the measure of eccentricity $\rho_{_{E}}$, we use the functional calculus in the
subtriple generated by a single element.

\medskip\noindent\textbf{Triple functional calculus.}
Let $E$ be a real or complex JB$^*$-triple and $a \in E$, and let $E_a$
denote the closed subtriple of $E$ generated by $a$, that is, the closed
linear span of the odd triple powers of $a$. The \emph{(positive) triple spectrum} of $a$ is
\[
\Omega_a := \left\{t > 0 : t^2 \in
\sigma\bigl(L(a,a)|_{E_a}\bigr)\right\}.
\]
The triple spectrum $\Omega_a$ is
a locally compact subset of $(0,\|a\|]$, $\Omega_a \cup \left\{0\right\}$ is compact and,
if $a \neq 0$, $\|a\| \in \Omega_a$; for $a = 0$ we have $E_a = \left\{0\right\}$ and
$\Omega_a = \emptyset$. In particular, $\Omega_a \subseteq (0,1]$ and $1 \in \Omega_a$
for $a \in S_E$.

Suppose first that $E$ is complex. By the local Gelfand theory
\cite[p.~7]{PeraltaSvarc2025}, \cite[p.~882]{CuetoPeraltaHilbert}, there is
an isometric triple isomorphism $\Psi_a : E_a \to C_0(\Omega_a)$ with
$\Psi_a(a)(t) = t$, where $C_0(\Omega_a)$ carries the triple product
$\{f,g,h\} = f\overline{g}h$; the functions live on $\Omega_a$ because, under
$\Psi_a$, the operator $L(a,a)$ becomes multiplication by $t^2$. For
$h \in C_0(\Omega_a)$ we write $h(a) := \Psi_a^{-1}(h)$.

If $E = (E_\C)^\tau$ is real, the closed subtriple of $E_{\C}$ generated by
$a$ is $E_a \oplus iE_a$, and $L(a,a)$ on it is the complexification of
$L(a,a)|_{E_a}$, so $\Omega_a$ is the same in $E$ and in $E_{\C}$. The
conjugation $\tau$ is isometric (it is a linear triple isomorphism onto the
conjugate space, so Kaup's Banach--Stone theorem applies). Hence
$\Psi_a \tau \Psi_a^{-1}$ is a conjugate-linear triple automorphism of
$C_0(\Omega_a)$ fixing $t \mapsto t$, hence every odd monomial, and by density
it is $f \mapsto \overline{f}$. Consequently, $\Psi_a$ restricts to an isometric
real triple isomorphism from $E_a$ onto $C_0(\Omega_a,\R)$. Since
$\Psi_a(\{a,a,a\})$ is the function $t \mapsto t^3$, in both cases
\begin{equation}\label{eq:tripotent-spectrum}
	a \text{ is a tripotent} \iff \Omega_a = \left\{1\right\}
	\qquad (a \neq 0).
\end{equation}
For $a \in S_E$ we put
\[
\beta(a) \coloneqq \sup\left(\Omega_a \setminus \left\{1\right\}\right),
\qquad\text{with } \sup\emptyset = 0.
\]
Since $\Omega_a$ is determined by the subtriple $E_a$, the number $\beta(a)$
does not depend on the JB$^*$-triple containing $a$, and, by
\eqref{eq:tripotent-spectrum}, $\beta(a) = 0$ if and only if $a$ is a tripotent.

\begin{lemma}
	\label{lem:jb-support}
	Let $E$ be a real or complex JB$^*$-triple, let $a \in S_E$ and put
	$u = \ust(a)$. Then
	\[
	a - u \in E^{**}_0(u), \qquad
	\|a - u\| = \beta(a),
	\]
	and $\left\{a\right\}' = \left\{u\right\}_{\prime}$ in $E^*$. Consequently,
	${\left\{a\right\}'}_{\prime} = F_u = (u + B_{E^{**}_0(u)}) \cap E$.
\end{lemma}

\begin{proof}
	Assume first that $E$ is complex. The map $\Psi_a^{**}$ is a
	weak$^*$-continuous isometric isomorphism from $E_a^{**}$ onto
	$C_0(\Omega_a)^{**}$, and $E_a^{**}$ is identified, isometrically and
	weak$^*$-homeomorphically, with the weak$^*$-closure of $E_a$ in $E^{**}$.
	Since the triple products of $E^{**}$ and of $C_0(\Omega_a)^{**}$ are
	separately weak$^*$-continuous \cite[Theorem~5.7.18]{CabreraRodriguez2018},
	weak$^*$ density shows that $\Psi_a^{**}$ is an isometric triple isomorphism; compare
	\cite[p.~882]{CuetoPeraltaHilbert}.
	
	A bounded Borel function $g$ on $\Omega_a$ defines the element
	$\nu \mapsto \int g\,d\nu$ of $C_0(\Omega_a)^{**}$, of norm
	$\sup_{\Omega_a}|g|$ (use Dirac measures), and this embeds the bounded Borel
	functions, with their pointwise operations, into the commutative von
	Neumann algebra $C_0(\Omega_a)^{**}$. By dominated
	convergence, the functions $t^{2n-1}$ converge weak$^*$ to
	$\chi_{\left\{1\right\}}$; thus $\Psi_a^{**}(u) = \chi_{\left\{1\right\}}$ and
	$\Psi_a^{**}(a - u) = t\,\chi_{\Omega_a \setminus \left\{1\right\}}$. In
	$C_0(\Omega_a)^{**}$, $P_0(\chi_{\left\{1\right\}})$ is
	multiplication by $\chi_{\Omega_a \setminus \left\{1\right\}}$, which fixes
	$t\,\chi_{\Omega_a\setminus\left\{1\right\}}$; applying $(\Psi_a^{**})^{-1}$, we get $P_0(u)(a-u) = a-u$, so
	\[
	a - u \in E^{**}_0(u), \qquad \|a - u\| = \|t\,\chi_{\Omega_a \setminus \left\{1\right\}}\| = \sup_{t \in \Omega_a \setminus \left\{1\right\}} t.
	\]
	Finally,
	$\left\{a\right\}' = \left\{u\right\}_{\prime}$ is \cite[p.~882]{CuetoPeraltaHilbert}.

	If $E$ is real, we apply the complex case to $E_{\C}$. We have $u \in E^{**}$, the set $\Omega_a$ is the same in $E$ and in
	$E_{\C}$, and $a - u \in E^{**} \cap (E_{\C}^{**})_0(u) = E^{**}_0(u)$. The
	identity $\left\{a\right\}' = \left\{u\right\}_{\prime}$ in $E^*$ is
	\cite[eq.~(8)]{CuetoPeraltaHilbert}.
	In both cases $u$ is compact because it is a support tripotent, so the last assertion follows from
	Theorem~\ref{thm:jb-faces}$(a)$.
\end{proof}

Combining Lemma~\ref{lem:jb-support} with
Proposition~\ref{prop:jb-double-sphere}, we obtain
\begin{equation}\label{eq:general-double-sphere-triple}
\Sph_{_{E}}^2\left(\Sph_{_{E}}^2\left(x\right)\right)=F_{\ust(x)}
\qquad(x\in S_E).
\end{equation}

The measure of eccentricity $\rho_{_{E}}$ detects all the non-zero tripotents, not only the complete
ones.

\begin{theorem}
	\label{thm:jb-eccentricity}
	Let $E$ be a real or complex JB$^*$-triple, and let $x \in S_E$. Then
	\begin{equation}\label{eq:rho-E-cases}
	\rho_{_{E}}(x) =
	\begin{cases}
		0, & \text{if $x$ is a complete tripotent},\\[1pt]
		1, & \text{if $x$ is a non-complete non-zero tripotent},\\[1pt]
		1 + \beta(x), & \text{if $x$ is not a tripotent}.
	\end{cases}
	\end{equation}
	Consequently:
	\begin{enumerate}[$(a)$]
		\item $x$ is a tripotent if and only if $\rho_{_{E}}(x) \le 1$; moreover,
		$\rho_{_{E}}(x) = 1$ if $x$ is a tripotent which is not complete, and
		$1 < \rho_{_{E}}(x) \le 2$ if $x$ is not a tripotent;
		\item $\rho_{_{E}}(x) = 2$ if and only if $1$ is an accumulation point of
		$\Omega_x$;
		\item the supremum defining $\rho_{_{E}}(x)$ is attained if and only if $\rho_{_{E}}(x)<2$.
	\end{enumerate}
\end{theorem}

\begin{proof}
	Let $x \in S_E$. Recall that $\beta(x) = 0$ if and only if $x$ is a
	tripotent. If $x = e$ is a
	tripotent, we have $\ust(e) = e$ and 
	consequently $\Sph_{_{E}}^2\left(\Sph_{_{E}}^2\left(e\right)\right) = F_e = e + B_{E_0(e)}$ by
	\eqref{eq:general-double-sphere-triple}. Hence
	$\rho_{_{E}}(e) = \sup\left\{\|z\| : z \in B_{E_0(e)}\right\}$, which equals $0$ if
	$E_0(e) = \left\{0\right\}$ and $1$ otherwise; the supremum is attained
	at $e$ itself in the first case and at any $e + z$ with
	$z \in S_{E_0(e)}$ in the second.
	
	Assume now that $x$ is not a tripotent (so that $\beta(x) > 0$), and put $u = \ust(x)$.
	
	Let $b \in \Sph_{_{E}}^2\left(\Sph_{_{E}}^2\left(x\right)\right)$. By
	Proposition~\ref{prop:jb-double-sphere} and Lemma~\ref{lem:jb-support}, we have
	$b - u \in B_{E^{**}_0(u)}$ and $\|x - u\| = \beta(x)$. Hence
	$\|x - b\| \le \|x - u\| + \|u - b\| \le 1 + \beta(x)$, so $\rho_{_{E}}(x) \leq 1 + \beta(x)$.
	
	For the converse inequality, fix $t_0 \in \Omega_x \setminus \left\{1\right\}$, which is
	possible because $\beta(x) > 0$. Choose a continuous function
	$g : [0,1] \to [-1,1]$ with $g(0) = 0$, $g(t_0) = -1$ and $g(1) = 1$, let
	$h = g|_{\Omega_x}$, which is real-valued and belongs to $C_0(\Omega_x)$,
	and put $y = h(x) \in E_x$ (in the real case, $y$ belongs to $E_x$ because $h$ is real). Then $\|y\| = \|h\|_\infty = 1$ and
	\[
	\|x - y\| = \sup_{t \in \Omega_x} |t - h(t)| \ge |t_0 - h(t_0)| = 1 + t_0.
	\]
	We claim that $y \in {\left\{x\right\}'}_{\prime}$. Let $\varphi \in \left\{x\right\}'$. The
	functional $\varphi \circ \Psi_x^{-1}$ on $C_0(\Omega_x)$, or on
	$C_0(\Omega_x,\R)$ in the real case, has norm at most one, so by the
	Riesz--Markov theorem it is given by a regular Borel measure $\mu$ on
	$\Omega_x$, complex or real, with $|\mu|\left(\Omega_x\right) \le 1$. Since
	$\Psi_x(x)$ is the function $t \mapsto t$,
	\[
	1 = \varphi(x) = \int_{\Omega_x} t \, d\mu(t)
	\le \int_{\Omega_x} t \, d|\mu|(t) \le |\mu|\left(\Omega_x\right) \le 1.
	\]
	Thus $\int_{\Omega_x} (1 - t)\, d|\mu|(t) = 0$, so $|\mu|$ is
	concentrated on $\left\{1\right\}$ and $\mu = c\,\delta_1$; moreover
	$\int_{\Omega_x} t \, d\mu(t) = 1$ gives $c = 1$. Therefore
	$\varphi(y) = \int_{\Omega_x} h \, d\mu = h(1) = 1$. Since $\varphi \in \left\{x\right\}'$ was
	arbitrary and $y \in B_E$, we deduce that $y \in {\left\{x\right\}'}_{\prime} \subseteq \Sph_{_{E}}^2\left(\Sph_{_{E}}^2\left(x\right)\right)$ (using Corollary~\ref{cor:double-sphere-face}$(a)$).
	Hence $\rho_{_{E}}(x) \ge 1 + t_0$, and taking the supremum over $t_0$ gives
	$\rho_{_{E}}(x) \ge 1 + \beta(x)$.
	
	This proves \eqref{eq:rho-E-cases}. Claim $(a)$ follows from it and
	\eqref{eq:tripotent-spectrum}. Since $\Omega_x$ is closed in $(0,1]$, we
	have $\beta(x) = 1$ if and only if $1$ is an accumulation point of
	$\Omega_x$; this gives $(b)$. For $(c)$,
	the tripotent case was treated above. If $x$ is not a tripotent and
	$\beta(x) < 1$, then $\beta(x) \in \Omega_x$ because $\Omega_x$ is closed in
	$(0,1]$, and the choice $t_0 = \beta(x)$ as above produces
	$y \in {\left\{x\right\}'}_{\prime}$ with $\rho_{_{E}}(x) \geq \|x - y\| \ge 1 + \beta(x) = \rho_{_{E}}(x)$.
	This proves $(c)$ in view of the observation
	preceding Example~\ref{ex:eccentricity-ellinfty2}.
\end{proof}

In this proof, the lower bound $\rho_{_{E}}(x) \geq 1 + \beta(x)$ uses only the
functional calculus in $E_x$ and the inclusion
\eqref{eq:face-contained-in-double-sphere}, 
whereas the upper bound rests on Theorem~\ref{thm:jb-faces}. When $\rho_{_{E}}(x) = 2$ the supremum need not be
attained: for $x(t) = t$ in $C([0,1])$, $\Omega_x = (0,1]$, the double sphere of
$x$ is $\left\{b \in B_{C([0,1])} : b(1) = 1\right\}$ by
Proposition~\ref{prop:CKZ-contact}, and $|t - b(t)| < 2$ for every $t$.

\begin{corollary}
	\label{cor:cstar-eccentricity}
	Let $A$ be a C$^*$-algebra.
	\begin{enumerate}[$(a)$]
		\item An element $v \in S_A$ is a partial isometry if and only if
		$\rho_{_{A}}(v) \le 1$. If $a \in S_A$ is not a maximal partial isometry, then
		\begin{equation}\label{eq:rho-A-value}
		\rho_{_{A}}(a) = 1 + \beta(|a|) = 1 + \sup\left(\sigma(|a|) \setminus \left\{1\right\}\right),
		\end{equation}
		with the convention $\sup\emptyset = 0$.
		\item An element $a \in \SA$ is a partial isometry if and only if
		$\rho_{_{\Asa}}(a) \le 1$, and, if $a$ is not a symmetry, $\rho_{_{\Asa}}(a)$ is
		also given by \eqref{eq:rho-A-value}.
		\item If $H$ is a real or complex Hilbert space with $\dim H = \infty$,
		then $\rho_{_{K(H)}}(v) = 1$ for every non-zero partial isometry $v \in K(H)$,
		and $\rho_{_{K(H)}}(a) = 1 + \max\left(\sigma(|a|) \setminus \left\{1\right\}\right) < 2$
		for every other $a \in S_{K(H)}$.
	\end{enumerate}
\end{corollary}

\begin{proof}
	$(a)$ The partial isometries are the tripotents of $A$, so, by
	Theorem~\ref{thm:jb-eccentricity}, it suffices to show that
	$\Omega_a = \sigma(|a|) \setminus \left\{0\right\}$ for $a \in S_A$
	\cite[(4.20)--(4.21)]{FernandezPoloPeralta2018survey}. Briefly:
	$a^{[2n+1]} = a(a^*a)^n$, so for every polynomial $p$, $\Psi_a(a\,p(a^*a))$
	is $t\,p(t^2)$ and
	\begin{equation}\label{eq:suprema-equality-Omega-a}
	\sup_{t \in \Omega_a} |t\,p(t^2)| = \|a\,p(a^*a)\|
	= \sup_{t \in \sigma(|a|)} |t\,p(t^2)|;
	\end{equation}
	since $t \mapsto t^2$ is injective on $[0,1]$, the Stone--Weierstrass theorem
	shows that the closed sets $\Omega_a \cup \left\{0\right\}$ and $\sigma(|a|) \cup \left\{0\right\}$
	coincide. Applied to $|a| \in S_A$, this gives
	$\Omega_{|a|} = \Omega_a$, so
	$\beta(a) = \beta(|a|) = \sup\left(\sigma(|a|) \setminus \left\{1\right\}\right)$.

	$(b)$ The closed subtriple of $A$ generated by $a \in \SA$ is the
	complexification of the one generated in $\Asa$, so $\Omega_a$ is the same in
	$\Asa$ and in $A$; and the complete tripotents of $\Asa$ are the symmetries of
	$A$ (Lemma~\ref{lem:cstar-sa-extreme} and
	\cite[Theorem~4.2.57]{CabreraRodriguez2014}). Theorem~\ref{thm:jb-eccentricity}
	applies to $\Asa$.

	$(c)$ No non-zero partial isometry of $K(H)$ is maximal
	(Proposition~\ref{prop:schatten}$(b)$). By Theorem~\ref{thm:jb-eccentricity} and
	the identity $\Omega_a = \sigma(|a|) \setminus \left\{0\right\}$ of $(a)$, applied in
	$K(H_{\C})$ if $H$ is real, $\rho_{_{K(H)}}(v) = 1$ for every non-zero partial
	isometry $v$, and \eqref{eq:rho-A-value} holds otherwise. Since the singular
	values of a compact operator can only accumulate at $0$, the supremum is a
	maximum, and it is smaller than $1$.
\end{proof}

These results transfer along suitable bijections between unit spheres.

\begin{corollary}
	\label{cor:jb-tingley}
	Let $E$ and $F$ be real or complex JB$^*$-triples.
	\begin{enumerate}[$(a)$]
		\item If $\Delta : S_E \to S_F$ is a bijection preserving distance $2$ in both directions
		\eqref{eq:preserves-distance-two}, then
		$\Delta\left({\left\{x\right\}'}_{\prime}\right) = {\left\{\Delta(x)\right\}'}_{\prime}$ for
		every $x \in S_E$, and $\Delta$ maps the complete tripotents of $E$
		onto the complete tripotents of $F$.
		\item If $\Delta : S_E \to S_F$ is a bijection satisfying
		\begin{equation}\label{eq:preserves-large-distances}
			\|\Delta(x) - \Delta(y)\| = \|x - y\|
			\quad\text{whenever}\quad
			\max\left\{\|x - y\|, \|\Delta(x) - \Delta(y)\|\right\} \ge 1
			\quad (x, y \in S_E),
		\end{equation}
		then $\rho_{_{F}}(\Delta(x)) = \rho_{_{E}}(x)$ and
		$\beta(\Delta(x)) = \beta(x)$
		for every $x \in S_E$, and $\Delta$
		maps the non-zero tripotents of $E$ onto the non-zero tripotents of
		$F$; moreover, $\Delta\left(e + B_{E_0(e)}\right) = \Delta(e) + B_{F_0(\Delta(e))}$
		for every tripotent $e \in S_E$.
	\end{enumerate}
\end{corollary}

\begin{proof}
	$(a)$ The identity $\Delta\left({\left\{x\right\}'}_{\prime}\right) = {\left\{\Delta(x)\right\}'}_{\prime}$ follows from Proposition~\ref{prop:jb-double-sphere} and Corollary~\ref{cor:isometry}.
	By Corollary~\ref{cor:jb-dsp},
	the complete tripotents are the points whose double sphere is a
	singleton, and $\Delta$ preserves this property in both directions.

	$(b)$ Both $\Delta$ and its inverse preserve distance $2$. By $(a)$,
	$\rho_{_{F}}(\Delta(x))=0$ if and only if $\rho_{_{E}}(x)=0$. Elsewhere the
	suprema defining $\rho_{_{E}}(x)$ and $\rho_{_{F}}(\Delta(x))$ can be
	restricted to distances that are at least $1$, by
	Theorem~\ref{thm:jb-eccentricity} (including attainment at $1$).
	Thus \eqref{eq:preserves-large-distances} gives
	$\rho_{_{F}}(\Delta(x))=\rho_{_{E}}(x)$. Since
	$\beta(x)=\max\left\{0,\rho_{_{E}}(x)-1\right\}$, and similarly in $F$, $\Delta$ also
	preserves $\beta$ and the non-zero tripotents. The last identity
	follows from $(a)$ and Lemma~\ref{lem:jb-tripotent-face}.
\end{proof}

\begin{remark}
	\label{rem:jb-tingley-distance-two}
	In $(b)$, \eqref{eq:preserves-large-distances} cannot be weakened to
	\eqref{eq:preserves-distance-two}. For example, in $E = \C \oplus^{\ell_\infty} \C$, the
	points $e = (1,0)$ and $y = (1,\tfrac12)$ have the same norming functionals,
	hence the same first sphere (Lemma~\ref{lem:polar}), so the bijection of $S_E$
	exchanging them satisfies \eqref{eq:preserves-distance-two}. It maps the
	tripotent $e$, with $\rho_{_{E}}(e) = 1$, to $y$, with $\rho_{_{E}}(y) = \tfrac32$
	(Theorem~\ref{thm:jb-eccentricity}, since $\Omega_y = \left\{\tfrac12, 1\right\}$); indeed,
	for $z = (0,-1)$,
	$\|e - z\| = 1$ but $\|y - z\| = \tfrac32$.
\end{remark}

Corollary~\ref{cor:jb-tingley} is close in spirit to the methods used for
Tingley's problem in JB$^*$-triples \cite[Lemma~1.2]{PeraltaSvarc2025}. For
surjective isometries, $(b)$ also follows from the positive solution to
Tingley's problem in \cite{OpenAI2026} and
\cite[Theorem~5.2]{FernandezPoloPeralta2018survey}; however, a bijection satisfying
\eqref{eq:preserves-distance-two} or \eqref{eq:preserves-large-distances} need
not be an isometry.

\subsection{Preduals of \texorpdfstring{JBW$^*$}{JBW*}-triples}
\label{subsubsec:predual-eccentricity}

Let $W$ be a complex JBW$^*$-triple. For a tripotent $e \in W$, the
Peirce-$2$ subspace $W_2(e)$ is a JBW$^*$-algebra with unit $e$, product
$x \circ_e y = \{x, e, y\}$ and involution $x^{*_e} = \{e, x, e\}$. For
tripotents $u, e \in W$, we have $u \le e$ if and only if $u$ is a projection
of $W_2(e)$, equivalently, $P_2(u)(e) = u$ (see
\cite[Corollary~1.7]{FriedmanRusso1985} and
\cite[p.~591]{JamjoomSiddiquiTahlawiPeralta2015}). If $\psi \in W_*$ and a
tripotent $u$ satisfy $\|\psi\| = \psi(u) = 1$, then $\psi = \psi \circ P_2(u)$
\cite[Proposition~1]{FriedmanRusso1985}. For $0 \neq \varphi \in W_*$, the
\emph{support tripotent} $s(\varphi)$ is the unique tripotent $e \in W$ such
that $\varphi = \varphi \circ P_2(e)$ and the restriction of $\varphi$ to
$W_2(e)$ is a faithful positive normal functional
\cite[Proposition~2]{FriedmanRusso1985}; the hypothesis there that the
quadratic operators $Q(e)$ be weak$^*$-continuous holds in every
JBW$^*$-triple \cite[Theorem~5.7.20]{CabreraRodriguez2018}.

We also use the following standard facts on a unital JB$^*$-algebra $J$ with
unit $\one$ \cite[Proposition~3.3.13 and Corollary~3.4.3]{CabreraRodriguez2014},
\cite{HancheOlsenStormer1984}. The self-adjoint part
$J_{\sa}$ is a JB-algebra, the involution is isometric, and the closed
subalgebra generated by $\one$ and $k \in J_{\sa}$ is a commutative
C$^*$-algebra, so that $\|\one + ik\| = (1 + \|k\|^2)^{1/2}$. Hence a
\emph{state} of $J$, that is, a functional $\omega$ with
$\|\omega\| = \omega(\one) = 1$, is hermitian and positive, since its restriction
to each of these subalgebras is a state of a C$^*$-algebra. If $J$ is a
JBW$^*$-algebra and $\omega \in J_*$ is hermitian, then
$\|\omega\| = \|\omega|_{J_{\sa}}\|$, because
$|\omega(x)| = \omega\bigl(\Ree(\theta x)\bigr)$ for $x \in B_J$ and a suitable
$|\theta| = 1$. By the Krein--Milman theorem, $\omega|_{J_{\sa}}$ attains its
norm at an extreme point of the weak$^*$-compact convex set $B_{J_{\sa}}$, that
	is, at a symmetry $2p-\one$. Indeed, an extreme point must remain
	extreme in the unital commutative JBW-algebra it generates, which
	is isometrically isomorphic to some $C(K,\R)$
	\cite[4.1.11]{HancheOlsenStormer1984} (compare
	\cite[Lemma~4.4.6]{HancheOlsenStormer1984}). This gives a projection $p\in J$
such that
\begin{equation}\label{eq:normal-Jordan}
\|\omega\| = \omega(p) - \omega(\one - p).
\end{equation}

Now let $W$ be a real JBW$^*$-triple. Then $W = (W_{\C})^\tau$ for a complex
JBW$^*$-triple $W_{\C}$ and a weak$^*$-continuous conjugate-linear triple
automorphism $\tau$ of $W_{\C}$ with $\tau^2 = \mathrm{id}$
\cite[\S2]{PeraltaStacho}. For a tripotent
$e \in W$, $W_k(e) = W \cap (W_{\C})_k(e)$, and $\tau$ restricts to a
conjugate-linear Jordan $^*$-automorphism of $J_{\C} = (W_{\C})_2(e)$; we call
$J = W_2(e) = (J_{\C})^\tau$ a \emph{real JBW$^*$-algebra}. Its self-adjoint
part $J_{\sa} = J \cap (J_{\C})_{\sa}$, the fixed-point set of
$\tau|_{(J_{\C})_{\sa}}$, is a JBW-algebra, and $J = J_{\sa} \oplus J_{\mathrm{sk}}$, where
$J_{\mathrm{sk}} = \left\{k \in J : k^{*_e} = -k\right\} \subseteq i(J_{\C})_{\sa}$. As in
the complex case, $u \le e$ means that $e - u$ is a tripotent orthogonal
to $u$, and a \emph{normal state} of $J$ is an element $\omega \in J_*$ with
$\|\omega\| = \omega(e) = 1$.

\begin{lemma}
	\label{lem:predual-real}
	Let $W = (W_{\C})^\tau$ be a real JBW$^*$-triple.
	\begin{enumerate}[$(a)$]
		\item For $\varphi \in W_*$, the functional
		$\widetilde{\varphi}(x + iy) = \varphi(x) + i\varphi(y)$ $(x, y \in W)$
		lies in $(W_{\C})_*$, satisfies
		$\widetilde{\varphi} \circ \tau = \overline{\widetilde{\varphi}}$ and
		$\|\widetilde{\varphi}\| = \|\varphi\|$. Every $\psi \in (W_{\C})_*$ with
		$\psi \circ \tau = \overline{\psi}$ is of this form.
		\item For $0 \neq \varphi \in W_*$, the tripotent
		$s(\varphi) := s(\widetilde{\varphi})$ belongs to $W$; moreover
		$\varphi = \varphi \circ P_2(s(\varphi))$, and $\varphi(h) > 0$ for every
		non-zero positive $h \in W_2(s(\varphi))$.
		\item Let $J = W_2(e)$ for a tripotent $e \in W$. Every normal state
		$\omega$ of $J$ vanishes on $J_{\mathrm{sk}}$ and satisfies $\omega(h) \ge 0$
		for every positive $h \in J$. If $\omega \in J_*$ vanishes on
		$J_{\mathrm{sk}}$, then $\|\omega\| = \|\omega|_{J_{\sa}}\|$, and
		\eqref{eq:normal-Jordan} holds for some projection $p \in J$.
		\item If $e \neq 0$, then $W_2(e)$ has a normal state.
	\end{enumerate}
\end{lemma}

\begin{proof}
	$(a)$ The map $x + iy \mapsto x = \frac12\bigl(z + \tau(z)\bigr)$, $z = x + iy$,
	is weak$^*$-continuous, so $\widetilde{\varphi}$ is normal, and clearly
	$\widetilde{\varphi}\circ\tau = \overline{\widetilde{\varphi}}$. Given
	$z \in B_{W_{\C}}$, choose $|\theta| = 1$ with
	$\theta\widetilde{\varphi}(z) \ge 0$ and put $w = \theta z$. Then
	$\widetilde{\varphi}(\tau(w)) = \overline{\widetilde{\varphi}(w)} = \widetilde{\varphi}(w)$,
	so $|\widetilde{\varphi}(z)| = \varphi\bigl(\frac12(w + \tau(w))\bigr)
	\le \|\varphi\|$, because $\tau$ is isometric. The converse is clear.

	$(b)$ Put $e = s(\widetilde{\varphi})$. The map $\tau$ is a conjugate-linear
	Jordan $^*$-isomorphism from $(W_{\C})_2(e)$ onto $(W_{\C})_2(\tau(e))$ that
	maps $e$ to $\tau(e)$ and positive elements to positive elements, and
	$P_2(\tau(e)) = \tau P_2(e) \tau$. Hence $\tau(e)$ is the support tripotent of
	$\overline{\widetilde{\varphi} \circ \tau} = \widetilde{\varphi}$, and
	$\tau(e) = e$ by uniqueness. The remaining assertions follow from the
	properties of $s(\widetilde{\varphi})$, since $\varphi$ is the restriction of
	$\widetilde{\varphi}$ to $W$.

	$(c)$ By $(a)$, applied to $J$ and $\omega$, the functional $\widetilde{\omega}$
	is a normal state of $J_{\C}$, hence hermitian and positive. If
	$k \in J_{\mathrm{sk}}$, then $k = ih$ with $h \in (J_{\C})_{\sa}$, and
	$\omega(k) = i\widetilde{\omega}(h)$ is both real and purely imaginary, so it
	vanishes; and $\omega(h) = \widetilde{\omega}(h) \ge 0$ for positive $h \in J$.
	If $\omega$ vanishes on $J_{\mathrm{sk}}$ and $x \in B_J$, then
	$\omega(x) = \omega\bigl(\frac12(x + x^{*_e})\bigr)$ with
	$\|\frac12(x + x^{*_e})\| \le 1$, so $\|\omega\| = \|\omega|_{J_{\sa}}\|$, and the
	argument given in the complex case, applied to the JBW-algebra $J_{\sa}$,
	gives \eqref{eq:normal-Jordan}.

	$(d)$ If $\omega_0$ is a normal state of $J_{\C}$, then
	$\frac12\bigl(\omega_0 + \overline{\omega_0 \circ \tau}\bigr)$ is a normal
	state of $J_{\C}$ which is the extension of its restriction $\omega$ to $J$,
	and $\omega$ is a normal state of $J$ by $(a)$.
\end{proof}

\begin{lemma}
	\label{lem:predual-DS}
	Let $W$ be a real or complex JBW$^*$-triple, let $\varphi \in S_{W_*}$, and
	put $e = s(\varphi)$ and $J = W_2(e)$. Then:
	\begin{enumerate}[$(a)$]
		\item $\left\{\varphi\right\}' = e + B_{W_0(e)}$;
		\item $\Sph_{_{W_*}}^2\left(\Sph_{_{W_*}}^2\left(\varphi\right)\right) = \left\{\psi \in B_{W_*} : \psi(e) = 1\right\}$,
		and the map $\psi \mapsto \psi|_J$ is an affine isometry from the double
		sphere of $\varphi$ onto the normal state space of $J$, with inverse
		$\omega \mapsto \omega \circ P_2(e)$.
	\end{enumerate}
	In particular, the double sphere of $\varphi$ only depends on $s(\varphi)$.
\end{lemma}

\begin{proof}
	Assume first that $W$ is complex.

	$(a)$ Let $x \in B_W$ with $\varphi(x) = 1$, and put $y = P_2(e)(x) \in B_J$.
	Then $\varphi(y) = \varphi(x) = 1$. Write $y = h + ik$ with $h, k \in J_{\sa}$.
	Since $\varphi|_J$ is positive, it is hermitian, so $\varphi(h) = 1$. Since
	$\|h\| \le 1$, we have $e - h \ge 0$, and the faithfulness of $\varphi|_J$
	gives $h = e$. Then $\|e + ik\| = (1 + \|k\|^2)^{1/2} \le 1$ forces $k = 0$,
	so $P_2(e)(x) = e$. By \cite[Lemma~1.6]{FriedmanRusso1985} (see
	\cite[Lemma~5.1]{FernandezPoloPeralta2018survey}), $x = e + P_0(e)(x)$, with
	$\|P_0(e)(x)\| \le 1$. Conversely, if $z \in B_{W_0(e)}$, then
	$\|e + z\| = \max\left\{1, \|z\|\right\} = 1$ and
	$\varphi(e + z) = \varphi(P_2(e)(e + z)) = \varphi(e) = 1$.

	$(b)$ By Theorem~\ref{thm:JBW-predual} and $(a)$, the double sphere of $\varphi$
	is $\left(e + B_{W_0(e)}\right)_{\prime}$. Every element of this set satisfies
	$\psi(e) = 1$. Conversely, if $\psi \in B_{W_*}$ and $\psi(e) = 1$, then
	$\psi = \psi \circ P_2(e)$, so $\psi(e + z) = 1$ for every $z \in W_0(e)$. For
	such $\psi$, the restriction $\psi|_J$ is a normal functional with
	$\|\psi|_J\| = \psi(e) = 1$, that is, a normal state of $J$. If $\psi_1, \psi_2$
	lie in the double sphere, then $\psi_1 - \psi_2 = (\psi_1 - \psi_2) \circ P_2(e)$.
	Since $P_2(e)$ is a contractive projection onto $J$, this gives
	$\|\psi_1 - \psi_2\| = \|(\psi_1 - \psi_2)|_J\|$. Finally, if $\omega$ is a normal
	state of $J$, then $\omega \circ P_2(e)$ is normal, because $P_2(e)$ is
	weak$^*$-continuous \cite[Theorem~5.7.20]{CabreraRodriguez2018}. It has norm at most $1$ and
	takes the value $1$ at $e$.

	If $W = (W_{\C})^\tau$ is real, then $e \in W$ by
	Lemma~\ref{lem:predual-real}$(b)$, and $(a)$ follows from the complex case
	applied to $\widetilde{\varphi}$, because $\left\{\varphi\right\}' = \left\{\widetilde{\varphi}\right\}' \cap W$
	and $W \cap (e + B_{(W_{\C})_0(e)}) = e + B_{W_0(e)}$; in $(b)$, $\psi(e) = 1$
	gives $\|\widetilde{\psi}\| = \widetilde{\psi}(e) = 1$
	(Lemma~\ref{lem:predual-real}$(a)$), hence $\psi = \psi \circ P_2(e)$, and the
	rest of the argument is unchanged.
\end{proof}

For a real or complex JBW$^*$-triple $W$ and $\varphi \in S_{W_*}$ we put
\[
m(\varphi) \coloneqq \inf\left\{\varphi(u) : u \text{ is a tripotent of } W,\ 0 \neq u \le s(\varphi)\right\} \in [0, 1].
\]
Every such $u$ is a non-zero projection of $W_2(s(\varphi))$, so
$\varphi(u) > 0$ by faithfulness (see Lemma~\ref{lem:predual-real}$(b)$ for the
real case). The infimum need not be attained.

\begin{theorem}
	\label{thm:predual-eccentricity}
	Let $W$ be a real or complex JBW$^*$-triple and let $\varphi \in S_{W_*}$.
	Then
	\[
	\rho_{_{W_*}}(\varphi) = 2\bigl(1 - m(\varphi)\bigr).
	\]
	Moreover, the supremum defining $\rho_{_{W_*}}(\varphi)$ is attained if and only if
	the infimum defining $m(\varphi)$ is attained.
\end{theorem}

\begin{proof}
	Put $e=s(\varphi)$. By Lemma~\ref{lem:predual-DS} we work in the
	normal state space of $J=W_2(e)$. For any other normal state $\psi$,
	\eqref{eq:normal-Jordan} applied to $\psi-\varphi$
	(Lemma~\ref{lem:predual-real}$(c)$ over $\R$) gives a projection $p$
	with
	\[
	 \|\psi-\varphi\|=2(\psi(p)-\varphi(p))\le2(1-m(\varphi)).
	\]
	Indeed $p\ne0$ if the states differ, and equality then requires
	$\varphi(p)=m(\varphi)$. If the eccentricity is zero the lower bound below
	gives $m(\varphi)=1=\varphi(e)$.

	Conversely, for every non-zero projection $p\in J$ take a normal
	state of $W_2(p)$ (Lemma~\ref{lem:predual-real}$(d)$ over $\R$)
	and compose with $P_2(p)$ to obtain $\psi$ with $\psi(p)=\psi(e)=1$.
	Testing on $2p-e$ gives $\|\psi-\varphi\|\ge2(1-\varphi(p))$.
	Taking the supremum proves both the formula and the attainment claim.
\end{proof}

A non-zero tripotent $u$ of a real or complex JB$^*$-triple $E$ is
\emph{minimal} if $E_2(u) = \C u$ in the complex case, and
$E_2(u)_{\sa} = \R u$ in the real case, where $E_2(u)_{\sa}$ is the
self-adjoint part of $E_2(u)$ for the involution $x \mapsto \{u, x, u\}$. If
$E = W$ is a JBW$^*$-triple, this means that $0$ and $u$ are the only
tripotents below $u$, because a JBW-algebra is generated by its projections:
every self-adjoint element is a norm limit of real linear combinations of
projections \cite[Proposition~4.2.3]{HancheOlsenStormer1984}. If $u \in E$,
then $P_2(u)$ and the involution of $E^{**}_2(u)$ are weak$^*$-continuous
\cite[Theorem~5.7.20]{CabreraRodriguez2018}, so $E_2(u)$ and $E_2(u)_{\sa}$ are weak$^*$-dense in
$E^{**}_2(u)$ and in $E^{**}_2(u)_{\sa}$, respectively; hence $u$ is minimal in
$E$ if and only if it is minimal in $E^{**}$.

\begin{corollary}
	\label{cor:predual-eccentricity-values}
	Let $W$ be a real or complex JBW$^*$-triple and let $\varphi \in S_{W_*}$.
	\begin{enumerate}[$(a)$]
		\item $\rho_{_{W_*}}(\varphi) = 0$ if and only if $s(\varphi)$ is a minimal
		tripotent, if and only if $\varphi \in \ext{B_{W_*}}$.
		\item If $\varphi \notin \ext{B_{W_*}}$, then
		$1 \le \rho_{_{W_*}}(\varphi) \le 2$. Thus $\rho_{_{W_*}}$ takes values in
		$\left\{0\right\} \cup [1, 2]$.
		\item $\rho_{_{W_*}}(\varphi) = 1$ if and only if $s(\varphi)$ is not minimal and
		$\varphi(u) = \frac12$ for every tripotent $u$ with $0 \neq u \le s(\varphi)$
		and $u \neq s(\varphi)$. In that case every such $u$ is minimal, and
		$s(\varphi) = u + (s(\varphi) - u)$ is the sum of two orthogonal minimal
		tripotents.
		\item $\rho_{_{W_*}}(\varphi) = 2$ if and only if $m(\varphi) = 0$; this happens
		if $s(\varphi)$ majorizes an infinite family of mutually orthogonal non-zero
		tripotents. The value $2$ is never attained.
	\end{enumerate}
\end{corollary}

\begin{proof}
	Put $e = s(\varphi)$. If $u \le e$ is a tripotent, then so is $e - u$, and
	$e - u \le e$; moreover, the relation $\le$ is a partial order on the
	tripotents \cite{FriedmanRusso1985}.

	$(a)$ If $e$ is minimal, the only non-zero tripotent below $e$ is $e$ itself,
	so $m(\varphi) = 1$. If $e$ is not minimal, there is a tripotent $u \le e$
	with $u \notin \left\{0, e\right\}$, and then
	$m(\varphi) \le \min\left\{\varphi(u), \varphi(e - u)\right\} \le \frac12$, because
	$\varphi(u) + \varphi(e - u) = 1$. Hence $\rho_{_{W_*}}(\varphi) = 0$ if and only if
	$e$ is minimal. The equivalence with extremality follows from
	Theorem~\ref{thm:JBW-predual}, since $\rho_{_{W_*}}(\varphi) = 0$ means that the
	double sphere of $\varphi$ is $\left\{\varphi\right\}$. In the complex case this recovers
	\cite[Proposition~4]{FriedmanRusso1985}: the atoms of $W$, that is, the
	extreme points of $B_{W_*}$, are exactly the norm-one functionals whose
	support tripotent is minimal.

	$(b)$ This follows from the estimate $m(\varphi) \le \frac12$ in the proof of
	$(a)$ and from Theorem~\ref{thm:predual-eccentricity}.

	$(c)$ We have $\rho_{_{W_*}}(\varphi) = 1$ if and only if $m(\varphi) = \frac12$.
	Suppose $m(\varphi) = \frac12$. Then $e$ is not minimal by $(a)$. For every
	tripotent $u$ with $0 \neq u \le e$ and $u \neq e$, the tripotent $e - u$ is
	also non-zero and below $e$. So $\varphi(u) \ge \frac12$ and
	$\varphi(e - u) \ge \frac12$, and since they add up to $1$, $\varphi(u) = \frac12$.
	If such a $u$ were not minimal, it would be the sum of two non-zero
	orthogonal tripotents $u_1, u_2 \le e$ with
	$\varphi(u_1) + \varphi(u_2) = \frac12$, which is impossible. The converse is
	clear, since $\varphi(e) = 1$.

	$(d)$ The first equivalence follows from
	Theorem~\ref{thm:predual-eccentricity}. If $(u_n)$ is an infinite family of
	mutually orthogonal non-zero tripotents below $e$, then their finite sums are
	tripotents below $e$. So $\sum_n \varphi(u_n) \le 1$, and
	$\inf_n \varphi(u_n) = 0$. Since $\varphi(u) > 0$ for every non-zero tripotent
	$u \le e$, the infimum $m(\varphi) = 0$ is never attained, and neither is
	$\rho_{_{W_*}}(\varphi) = 2$, by Theorem~\ref{thm:predual-eccentricity}.
\end{proof}

The values of the measure of eccentricity in $(1,2)$ are governed by the rank
of $s(\varphi)$. A
non-zero tripotent $e$ has \emph{finite rank} if it is the sum of finitely
many mutually orthogonal minimal tripotents. For a tripotent $e$ of a real or complex JBW$^*$-triple $W$,
$J = W_2(e)$ and a projection $p$ of $J$, the restriction of $P_2(p)$ to $J$ is
the operator $U_p(x)=\{p,x,p\}^{*_e}$, which maps $J^+$ into the
positive part of $W_2(p)=U_p(J)$
\cite[4.1.13]{HancheOlsenStormer1984} (on self-adjoint elements).

\begin{lemma}
	\label{lem:finite-rank}
	Let $W$ be a real or complex JBW$^*$-triple and let $e \in W$ be a non-zero
	tripotent.
	\begin{enumerate}[$(a)$]
		\item $e$ has finite rank if and only if $e$ does not majorize an infinite
		family of mutually orthogonal non-zero tripotents.
		\item Suppose that $e = u_1 + \cdots + u_r$, with $u_1, \ldots, u_r$ mutually
		orthogonal minimal tripotents. Then every non-zero tripotent below $e$
		majorizes a minimal tripotent, every family of mutually orthogonal non-zero
		tripotents below $e$ has at most $r$ elements, and every minimal tripotent
		below $e$ belongs to a family of $r$ mutually orthogonal minimal
		tripotents with sum $e$. In particular, the number $r = r(e)$, the
		\emph{rank} of $e$, does not depend on the decomposition.
		\item In the situation of $(b)$, let $J = W_2(e)$ and define
		$c_i(x) \in \R$ by $P_2(u_i)(x) = c_i(x)\,u_i$ $(x \in J_{\sa})$. Then
		$c_i \ge 0$ on $J^+$, $c_i(u_j) = \delta_{ij}$, and
		$\sum_{i=1}^r c_i(v) = 1$ for every minimal tripotent $v \le e$.
	\end{enumerate}
\end{lemma}

\begin{proof}
	If $e$ does not majorize an infinite family of mutually orthogonal non-zero
	tripotents, then every non-zero tripotent $p_0 \le e$ majorizes a minimal
	tripotent: otherwise we could write $p_0 = q_1 + p_1$ with $q_1, p_1$ non-zero
	orthogonal tripotents, then $p_1 = q_2 + p_2$ in the same way, and so on,
	obtaining an infinite family $q_1, q_2, \ldots$ of mutually orthogonal
	non-zero tripotents below $e$. We refer to this as the \emph{splitting argument}.
	
	$(c)$ Each $c_i$ is well defined, since $P_2(u_i)$ maps
	$J_{\sa}$ into $W_2(u_i)_{\sa} = \R u_i$, and it is positive and normal. Let
	$v \le e$ be a minimal tripotent. Then $U_v(u_i) = P_2(v)(u_i) = t_i v$ for
	some $t_i \ge 0$, and $\sum_i t_i v = P_2(v)(e) = v$ because $v \le e$
	\cite[Corollary~1.7]{FriedmanRusso1985}; so $\sum_i t_i = 1$. The JB-algebra
	generated by the projections $u_i$ and $v$ of $J_{\sa}$ is special by the
	Shirshov--Cohn theorem \cite[Theorem~7.2.5]{HancheOlsenStormer1984}, and for
	projections $p, q$ of a JC-algebra, $\|pqp\| = \|qp\|^2 = \|qpq\|$; hence
	$t_i = \|U_v(u_i)\| = \|U_{u_i}(v)\| = c_i(v)$, and
	$\sum_i c_i(v) = 1$. Finally, $c_i(u_j) = \delta_{ij}$, because
	$u_j \in W_0(u_i)$ for $j \neq i$.
	
	$(b)$ Assume first that $W$ is complex, and let $p \neq 0$ be a tripotent with
	$p \le e$. Since $\sum_i P_2(p)(u_i) = P_2(p)(e) = p$, there is $i$ with
	$a = P_2(p)(u_i) \neq 0$. By \cite[Proposition~6]{FriedmanRusso1985},
	$a = \lambda w$ for a minimal tripotent $w$ of $W$ and some
	$\lambda \in \C \setminus \left\{0\right\}$. Moreover $a$ is positive in $W_2(p)$, and
	$a^3 = \{a, a, a\} = |\lambda|^2 a$, so $q = a/|\lambda|$ is a projection of
	$W_2(p)$, that is, a tripotent $q \le p$, and $q = (\lambda/|\lambda|)w$ is
	minimal.
	
	If $W = (W_{\C})^\tau$ is real, put $J_i = W_2(u_i)$, so that
	$(J_i)_{\sa} = \R u_i$ and $(W_{\C})_2(u_i) = J_i \oplus iJ_i$. If $p$ is a
	projection of $(W_{\C})_2(u_i)$, then so is $\tau(p)$, and $p + \tau(p)$ is
	self-adjoint and fixed by $\tau$, so $p + \tau(p) = \lambda u_i$ for some
	$\lambda \in \R$. Squaring $\tau(p) = \lambda u_i - p$ we get
	$\lambda(\lambda - 1)u_i = 2(\lambda - 1)p$; hence either $p \in \left\{0, u_i\right\}$ or
	$\tau(p) = u_i - p$. If $p$ and $p'$ are orthogonal projections not in
	$\left\{0, u_i\right\}$, then $u_i - p = \tau(p)$ and $u_i - p' = \tau(p')$ are orthogonal,
	so $u_i \le p + p'$, that is, $p + p' = u_i$. Therefore each $u_i$ is the sum
	of at most two orthogonal minimal tripotents of $W_{\C}$. The counting
	argument below, which only uses $(c)$ and the complex case, shows in $W_{\C}$
	that $e$ does not majorize an infinite family of mutually orthogonal non-zero
	tripotents of $W_{\C}$, hence of $W$, and the splitting argument shows that
	every non-zero tripotent of $W$ below $e$ majorizes a minimal tripotent of
	$W$.
	
	Now, in both cases, let $p_1, \ldots, p_k$ be mutually orthogonal non-zero
	tripotents below $e$, and choose minimal tripotents $v_j \le p_j$. The $v_j$
	are mutually orthogonal, $v_1 + \cdots + v_k \le e$, and $(c)$ gives
	$k = \sum_{i,j} c_i(v_j) \le \sum_i c_i(e) = r$. If $v \le e$ is minimal, a
	maximal family of mutually orthogonal minimal tripotents below $e$
	containing $v$ is finite; its sum $s$ equals $e$, since otherwise $e - s$
	would be a non-zero tripotent below $e$ majorizing a minimal tripotent
	orthogonal to the family; and the family has $\sum_i c_i(e) = r$ elements.
	
	$(a)$ One implication follows from $(b)$. Conversely, if $e$ does not majorize
	an infinite family of mutually orthogonal non-zero tripotents, the
	splitting argument shows, as in $(b)$, that a maximal family of mutually
	orthogonal minimal tripotents below $e$, which is finite, has sum $e$.
\end{proof}

\begin{theorem}
	\label{thm:predual-rank}
	Let $W$ be a real or complex JBW$^*$-triple, let $\varphi \in S_{W_*}$ and
	$e = s(\varphi)$.
	\begin{enumerate}[$(a)$]
		\item If $e$ has finite rank $r$, then $m(\varphi)$ is the minimum of
		$\varphi(v)$ over the minimal tripotents $v \le e$, $m(\varphi) \le \frac1r$,
		and
		\[
		2 - \frac{2}{r} \le \rho_{_{W_*}}(\varphi) < 2,
		\]
		the supremum defining $\rho_{_{W_*}}(\varphi)$ being attained. Moreover,
		$\rho_{_{W_*}}(\varphi) = 2 - \frac2r$ if and only if $\varphi(v) = \frac1r$ for
		every minimal tripotent $v \le e$.
		\item If $e$ does not have finite rank, then $\rho_{_{W_*}}(\varphi) = 2$, and
		the supremum is not attained.
		\item Let $u_1, \ldots, u_r$ be mutually orthogonal minimal tripotents, let
		$\omega_i$ be a normal state of $W_2(u_i)$, and let $\lambda_i > 0$ with
		$\sum_i \lambda_i = 1$. Then $\varphi = \sum_i \lambda_i\,\omega_i \circ P_2(u_i)$
		has norm one, $s(\varphi) = u_1 + \cdots + u_r$ and
		$\rho_{_{W_*}}(\varphi) = 2\bigl(1 - \min_i \lambda_i\bigr)$.
	\end{enumerate}
	Consequently, $\rho_{_{W_*}}(\varphi) < 2$ if and only if $s(\varphi)$ has finite
	rank, if and only if the supremum defining $\rho_{_{W_*}}(\varphi)$ is attained;
	$\rho_{_{W_*}}(\varphi) = 1$ if and only if $r(s(\varphi)) = 2$ and $\varphi$
	takes the value $\frac12$ at every minimal tripotent below $s(\varphi)$; and
	$1 < \rho_{_{W_*}}(\varphi) < 2$ if and only if either $3 \le r(s(\varphi)) < \infty$,
	or $r(s(\varphi)) = 2$ and $\varphi(v) \neq \frac12$ for some minimal tripotent
	$v \le s(\varphi)$. If $W$ contains two orthogonal minimal tripotents, then
	$\rho_{_{W_*}}$ takes every value in $[1,2)$.
\end{theorem}

\begin{proof}
	$(a)$ Put $J = W_2(e)$. By Lemma~\ref{lem:finite-rank}$(b)$, every non-zero
	tripotent $u \le e$ majorizes a minimal tripotent $v$, and
	$\varphi(u) = \varphi(v) + \varphi(u - v) \ge \varphi(v)$; so $m(\varphi)$ is the
	infimum of $\varphi(v)$ over the minimal tripotents $v \le e$. Choose such
	$v_k$ with $\varphi(v_k) \to m(\varphi)$, and let $x \in J_{\sa}$ be a
	weak$^*$-cluster point of $(v_k)$. Then $0 \le x \le e$, $\varphi(x) = m(\varphi)$
	and, with the notation of Lemma~\ref{lem:finite-rank}$(c)$,
	$\sum_i c_i(x) = 1$, because $\varphi$ and the $c_i$ are normal.
	Since $J_{\sa}$
	contains no infinite family of mutually orthogonal non-zero projections, the
	JBW-algebra generated by $x$ and $e$, which is isomorphic to some $C(X)$
	\cite[4.1.11]{HancheOlsenStormer1984}, is finite-dimensional: an infinite
	extremally disconnected compact space contains infinitely many disjoint
	non-empty clopen sets. Hence $x = \sum_j \lambda_j q_j$ for mutually orthogonal
	non-zero projections $q_j \le e$ and $\lambda_j \in [0,1]$, and decomposing
	each $q_j$ by Lemma~\ref{lem:finite-rank}$(a)$ we get
	$x = \sum_k \mu_k w_k$ with mutually orthogonal minimal tripotents
	$w_k \le e$ and $\mu_k \ge 0$. By Lemma~\ref{lem:finite-rank}$(c)$,
	$\sum_k \mu_k = \sum_i c_i(x) = 1$, so
	\[
	m(\varphi) = \varphi(x) = \sum_k \mu_k\,\varphi(w_k) \ge m(\varphi),
	\]
	and $\varphi(w_k) = m(\varphi)$ whenever $\mu_k > 0$. Thus the infimum is a
	minimum, and $m(\varphi) > 0$ because $\varphi$ is faithful on $J$
	(Lemma~\ref{lem:predual-real}$(b)$ in the real case). If $e = v_1 + \cdots + v_r$
	with minimal $v_j$, then $\sum_j \varphi(v_j) = 1$, so
	$m(\varphi) \le \frac1r$. Theorem~\ref{thm:predual-eccentricity} gives the
	bounds and the attainment. Finally, $m(\varphi) = \frac1r$ means that
	$\varphi(v) \ge \frac1r$ for every minimal $v \le e$; since every such $v$ is
	a member of a family of $r$ mutually orthogonal minimal tripotents with
	sum $e$ (Lemma~\ref{lem:finite-rank}$(b)$), on which $\varphi$ adds up to $1$,
	this happens if and only if $\varphi(v) = \frac1r$ for every minimal $v \le e$.
	
	$(b)$ By Lemma~\ref{lem:finite-rank}$(a)$, $e$ majorizes an infinite family of
	mutually orthogonal non-zero tripotents, and
	Corollary~\ref{cor:predual-eccentricity-values}$(d)$ applies.
	
	$(c)$ Put $e = u_1 + \cdots + u_r$ and $J = W_2(e)$. For $x \in J_{\sa}$ we have
	$\varphi(x) = \sum_i \lambda_i c_i(x)$, with $c_i$ as in
	Lemma~\ref{lem:finite-rank}$(c)$. Since $\|\varphi\| \le 1 = \varphi(e)$, the
	functional $\varphi$ has norm one and $\varphi = \varphi \circ P_2(e)$
	\cite[Proposition~1]{FriedmanRusso1985} (in the real case, apply it to
	$\widetilde{\varphi}$), and $\varphi|_J$ is a normal state. It is faithful: if
	$x \in J^+$ and $c_i(x) = 0$, that is, $U_{u_i}(x) = 0$, then
	$x = U_{e - u_i}(x)$, as one sees in the special JB-algebra generated by
	$x^{1/2}$ and $u_i$ \cite[Theorem~7.2.5]{HancheOlsenStormer1984}; doing this for
	$i = 1, \ldots, r$ gives $x = U_0(x) = 0$. Hence $s(\varphi) = e$ (in the real
	case, $\widetilde{\varphi}$ is faithful on $(W_{\C})_2(e)$, because $h + \tau(h)$
	lies in $J^+$ for every positive $h \in (W_{\C})_2(e)$). For a minimal
	tripotent $v \le e$, Lemma~\ref{lem:finite-rank}$(c)$ gives
	$\varphi(v) = \sum_i \lambda_i c_i(v) \ge \min_i \lambda_i$, with equality for
	$v = u_{i_0}$, where $\lambda_{i_0} = \min_i \lambda_i$; so
	$m(\varphi) = \min_i \lambda_i$ by $(a)$, and
	Theorem~\ref{thm:predual-eccentricity} gives the formula.
	
	The consequences follow from $(a)$, $(b)$ and
	Corollary~\ref{cor:predual-eccentricity-values}: a tripotent of rank $1$ is
	minimal, and $2 - \frac2r > 1$ for $r \ge 3$. For the last assertion, apply
	$(c)$ with $r = 2$ and $\lambda_1 = t \in (0, \frac12]$, which gives
	$\rho_{_{W_*}}(\varphi) = 2 - 2t$.
\end{proof}

The rank of the support tripotent can also be recovered from distances.

\begin{proposition}
	\label{prop:rank-distances}
	Let $W$ be a real or complex JBW$^*$-triple and let $\varphi\in S_{W_*}$.
	Then the rank of $s(\varphi)$, with all infinite ranks denoted by
	$\infty$, is the supremum of the sizes of the finite subsets of
	$\Sph_{_{W_*}}^2\left(\Sph_{_{W_*}}^2\left(\varphi\right)\right)$ whose distinct
	points are at distance $2$.
\end{proposition}

\begin{proof}
	Put $e=s(\varphi)$ and identify the double sphere with the normal state space of
	$J=W_2(e)$ by Lemma~\ref{lem:predual-DS}. Orthogonal non-zero
	projections $p_i$ in $J$ give normal states $\psi_i$ with
	$\psi_i(p_i)=1$ as in Theorem~\ref{thm:predual-eccentricity}.
	Testing on $2p_i-e$ gives $\|\psi_i-\psi_j\|=2$ for $j\ne i$.
	Conversely, two such states at distance $2$ are separated by a
	projection $p$ with $\psi_i(p)=\psi_j(e-p)=1$, by the symmetry
	formula for their difference. Viewing them again in $W_*$,
	Lemma~\ref{lem:predual-DS}$(a)$ gives $s(\psi_i)\le p$ and
	$s(\psi_j)\le e-p$, since a tripotent in $u+B_{W_0(u)}$
	majorizes $u$ by orthogonality. Thus the supports are pairwise
	orthogonal below $e$, and Lemma~\ref{lem:finite-rank} applies.
\end{proof}

\subsection{The measure of eccentricity of the first sphere}
\label{subsec:first-eccentricity}

We now compute the measure of eccentricity of the first sphere
\eqref{eq:eccentricities} in JB$^*$-triples and in preduals of
JBW$^*$-triples.

\begin{lemma}
	\label{lem:jb-smooth}
	\begin{enumerate}[$(a)$]
		\item Let $W$ be a real or complex JBW$^*$-triple and let $u \in W$ be a
		non-zero tripotent. Then the set
		$\left\{\psi \in B_{W_*} : \psi(u) = 1\right\}$ is a singleton if and only
		if $u$ is minimal.
		\item Let $E$ be a real or complex JB$^*$-triple and let $a \in S_E$. Then
		$a$ is a smooth point of $B_E$ if and only if $\ust(a)$ is a minimal
		tripotent of $E^{**}$.
		\item If, in $(b)$, $1$ is an isolated point of $\Omega_a$, then
		$u = \ust(a)$ belongs to $E$, $a - u \in E_0(u)$ and
		$\|a - u\| = \beta(a) < 1$.
	\end{enumerate}
\end{lemma}

\begin{proof}
	$(a)$ As in the proof of Lemma~\ref{lem:predual-DS}$(b)$, the map
	$\psi \mapsto \psi|_J$ is a bijection from this set onto the normal state
	space of $J = W_2(u)$, with inverse $\omega \mapsto \omega \circ P_2(u)$. If
	$u$ is minimal, then $J = \C u$ in the complex case, while in the real case
	$J_{\sa} = \R u$ and every normal state of $J$ vanishes on $J_{\mathrm{sk}}$
	(Lemma~\ref{lem:predual-real}$(c)$); in both cases a normal state of $J$ is
	determined by its value $1$ at $u$. If $u$ is not minimal, there is a
	tripotent $p \le u$ with $p \notin \left\{0, u\right\}$, and $u - p$ is a non-zero
	tripotent below $u$. Choose normal states $\omega_1$ of $W_2(p)$ and
	$\omega_2$ of $W_2(u - p)$ (Lemma~\ref{lem:predual-real}$(d)$ in the real
	case). As in the proof of Theorem~\ref{thm:predual-eccentricity}, the
	functionals $\psi_1 = \omega_1 \circ P_2(p)$ and
	$\psi_2 = \omega_2 \circ P_2(u - p)$ lie in $B_{W_*}$ and take the value $1$
	at $u$, whereas $\psi_1(p) = 1$ and $\psi_2(p) = 0$, because
	$p \in W_0(u - p)$.

	$(b)$ In the complex case, this is \cite[Theorem~3.1]{EdwardsRuttimann1996}.
	In general, by Lemma~\ref{lem:jb-support},
	$\left\{a\right\}' = \left\{\ust(a)\right\}_{\prime}$, which is the set in $(a)$ for
	$W = E^{**}$ and $W_* = E^*$.

	$(c)$ Since $1$ is isolated in $\Omega_a$, the real function
	$\chi_{\left\{1\right\}}$ belongs to $C_0(\Omega_a)$, and the proof of
	Lemma~\ref{lem:jb-support} gives
	$u = \Psi_a^{-1}(\chi_{\left\{1\right\}}) \in E_a$ (in the real case, $\Psi_a$
	maps $E_a$ onto $C_0(\Omega_a, \R)$). The rest follows from
	Lemma~\ref{lem:jb-support}, because $E^{**}_0(u) \cap E = E_0(u)$ and
	$\Omega_a \setminus \left\{1\right\} \subseteq (0, 1 - \delta]$ for some
	$\delta > 0$.
\end{proof}

\begin{theorem}
	\label{thm:jb-first-eccentricity}
	Let $E$ be a real or complex JB$^*$-triple, let $a \in S_E$, and put
	$u = \ust(a)$.
	\begin{enumerate}[$(a)$]
		\item If $a$ is a smooth point of $B_E$, that is, if $u$ is a minimal
		tripotent of $E^{**}$, then we have
		$-\Sph_{_{E}}^2\left(a\right) = \Sph_{_{E}}^2\left(\Sph_{_{E}}^2\left(a\right)\right) = F_u$
		and $\kappa_{_{E}}(a) = \rho_{_{E}}(a)$.
		\item If $a$ is not a smooth point of $B_E$, then $\kappa_{_{E}}(a) = 2$.
	\end{enumerate}
	Consequently,
	\begin{equation}\label{eq:kappa-E-cases}
	\kappa_{_{E}}(a) =
	\begin{cases}
		0, & \text{if $a$ is a complete minimal tripotent},\\[1pt]
		1, & \text{if $a$ is a minimal tripotent which is not complete},\\[1pt]
		1 + \beta(a), & \text{if $a$ is not a tripotent and $u$ is minimal in $E^{**}$},\\[1pt]
		2, & \text{if $u$ is not minimal in $E^{**}$},
	\end{cases}
	\end{equation}
	and:
	\begin{enumerate}[$(a)$, start=3]
		\item $a$ is a minimal tripotent if and only if $\kappa_{_{E}}(a) \le 1$; $a$ is a
		complete minimal tripotent if and only if $\kappa_{_{E}}(a) = 0$, if and only if
		$a$ is a rotund point of $B_E$; and $\kappa_{_{E}}$ takes values in
		$\left\{0\right\} \cup [1,2]$;
		\item $\kappa_{_{E}}(a) < 2$ if and only if $a = v + c$ for a minimal tripotent
		$v \in E$ and an element $c \in E_0(v)$ with $\|c\| < 1$; in that case
		$v = u$, $\kappa_{_{E}}(a) = \rho_{_{E}}(a)$, and the supremum defining
		$\kappa_{_{E}}(a)$ is attained;
		\item $\kappa_{_{E}} = 2$ on $S_E$ if and only if $E$ contains no minimal
		tripotents, if and only if $E$ has the Daugavet property
		\cite[Proposition~3.9]{BecerraMartin2005}.
	\end{enumerate}
\end{theorem}

\begin{proof}
	$(a)$ By Lemma~\ref{lem:jb-smooth}$(b)$ and
	Proposition~\ref{prop:first-eccentricity}$(c)$, $-\Sph_{_{E}}^2\left(a\right)$ is the
	double sphere of $a$, which is $F_u$ by
	\eqref{eq:general-double-sphere-triple}, and $\kappa_{_{E}}(a) = \rho_{_{E}}(a)$.

	$(b)$ If $1$ is an accumulation point of $\Omega_a$, then $\rho_{_{E}}(a) = 2$ by
	Theorem~\ref{thm:jb-eccentricity}$(b)$, and $\kappa_{_{E}}(a) = 2$ by
	Proposition~\ref{prop:first-eccentricity}$(b)$. Otherwise, by
	Lemma~\ref{lem:jb-smooth}$(c)$, $u \in E$ and $c = a - u \in E_0(u)$
	satisfies $\|c\| < 1$. Since $u$ is not minimal in $E^{**}$, it is not
	minimal in $E$, so the JB-algebra $J = E_2(u)_{\sa}$, with unit $u$ and
	product $x \circ y = \{x, u, y\}$, is not $\R u$ (in the complex case,
	$E_2(u) = J + iJ$). Choose $k \in J \setminus \R u$. The closed subalgebra
	of $J$ generated by $u$ and $k$ is the closure of the real polynomials
	in $k$; it is associative, so it is isometrically isomorphic to
	$C(\sigma(k), \R)$ \cite[Theorem~3.2.4]{HancheOlsenStormer1984}, with $u$
	corresponding to the constant function $1$, and $\sigma(k)$ has at least
	two points because $k \notin \R u$. Let $h \in J$ correspond to a continuous
	function $\sigma(k) \to [-1,1]$ taking the values $1$ and $-1$. Then
	$\|h\| = 1$ and $\|u + h\| = \|u - h\| = 2$. As $u \pm h \in E_2(u)$ and
	$c \in E_0(u)$ are orthogonal, \cite[Lemma~1.3]{FriedmanRusso1985} shows
	that $y = h + c$ satisfies
	\[
	\|y\| = \max\left\{1, \|c\|\right\} = 1, \qquad
	\|y + a\| = \|(u + h) + 2c\| = 2, \qquad
	\|a - y\| = \|u - h\| = 2.
	\]
	Thus $-y \in \Sph_{_{E}}^2\left(a\right)$ and $\kappa_{_{E}}(a) \ge \|a - y\| = 2$.

	The values in \eqref{eq:kappa-E-cases} follow from $(a)$, $(b)$ and
	\eqref{eq:rho-E-cases}, because a tripotent $e \in S_E$ satisfies
	$\ust(e) = e$, and it is minimal in $E$ if and only if it is minimal in
	$E^{**}$.

	$(c)$ This follows from \eqref{eq:kappa-E-cases}, since
	$\beta(a) > 0$ when $a$ is not a tripotent
	\eqref{eq:tripotent-spectrum}, and from
	Proposition~\ref{prop:first-eccentricity}$(d)$.

	$(d)$ If $\kappa_{_{E}}(a) < 2$, then $a$ is a smooth point by $(b)$, and
	$\rho_{_{E}}(a) = \kappa_{_{E}}(a) < 2$ by $(a)$. By
	Theorem~\ref{thm:jb-eccentricity}$(b)$, $1$ is an isolated point of
	$\Omega_a$, so Lemma~\ref{lem:jb-smooth}$(c)$ gives $u \in E$ and
	$c = a - u \in E_0(u)$ with $\|c\| < 1$, and $u$ is minimal in $E$.
	Conversely, let $a = v + c$ be as in the statement. By Peirce orthogonality,
	$a^{[2n-1]} = v + c^{[2n-1]}$, and
	$\|c^{[2n-1]}\| = \|c\|^{2n-1} \to 0$, so $u = v$ is minimal in $E^{**}$, and
	$\kappa_{_{E}}(a) = \rho_{_{E}}(a)$ by $(a)$. Moreover
	$\rho_{_{E}}(a) \le 1 + \|a - v\| < 2$ by \eqref{eq:rho-E-cases} and
	Lemma~\ref{lem:jb-support}. Finally, by
	Theorem~\ref{thm:jb-eccentricity}$(c)$, some $x$ in the double sphere of $a$
	satisfies $\|x - a\| = \rho_{_{E}}(a)$, and then
	$-x \in \Sph_{_{E}}^2\left(a\right)$ attains the supremum defining $\kappa_{_{E}}(a)$.

	$(e)$ A minimal tripotent $v$ satisfies $\kappa_{_{E}}(v) \le 1$ by $(c)$, and
	$(d)$ gives the converse.
\end{proof}

Thus a norm-one element $a$ of $E$ is a minimal tripotent if and only if
$\|x + a\| \le 1$ for every $x \in S_E$ with $\|x - a\| = 2$, in the spirit of
the geometric characterizations of partial isometries and tripotents in
\cite{AkemannWeaver2002,FernandezPoloMartinezPeralta2004}
(Section~\ref{sec:AW}). The converse of $(b)$ fails: in $C([0,1])$, the
function $x(t) = t$ is a smooth point with $\kappa_{_{C([0,1])}}(x) = \rho_{_{C([0,1])}}(x) = 2$ (see the
paragraph after Theorem~\ref{thm:jb-eccentricity}). If $A$ is a complex
C$^*$-algebra, a partial isometry $v \in A$ is minimal if and only if $vv^*$ is
a minimal projection of $A$, because $x \mapsto xv^*$ maps
$A_2(v) = vv^*Av^*v$ onto $vv^*Avv^*$; and
$A_0(v) = (\one - vv^*)A(\one - v^*v)$.

We turn to preduals.

\begin{theorem}
	\label{thm:predual-first-eccentricity}
	Let $W$ be a real or complex JBW$^*$-triple, let $\varphi \in S_{W_*}$, and
	put $e = s(\varphi)$.
	\begin{enumerate}[$(a)$]
		\item $\varphi$ is a smooth point of $B_{W_*}$ if and only if $e$ is a
		complete tripotent. In that case $-\Sph_{_{W_*}}^2\left(\varphi\right)$ is the double
		sphere of $\varphi$, and
		$\kappa_{_{W_*}}(\varphi) = \rho_{_{W_*}}(\varphi) = 2\bigl(1 - m(\varphi)\bigr)$.
		\item If $e$ is not complete, then $\kappa_{_{W_*}}(\varphi) = 2$, and the
		supremum defining $\kappa_{_{W_*}}(\varphi)$ is attained.
	\end{enumerate}
	Consequently, $\kappa_{_{W_*}}$ takes values in $\left\{0\right\} \cup [1,2]$, and:
	\begin{enumerate}[$(a)$, start=3]
		\item $\kappa_{_{W_*}}(\varphi) = 0$ if and only if $e$ is a complete minimal
		tripotent, if and only if $\varphi$ is a rotund point of $B_{W_*}$;
		\item $\kappa_{_{W_*}}(\varphi) < 2$ if and only if $e$ is a complete tripotent
		of finite rank;
		\item $\kappa_{_{W_*}} = 2$ on $S_{W_*}$ if and only if $W$ contains no complete
		tripotent of finite rank. This holds if $W_*$ has the Daugavet property,
		that is \cite[Theorem~3.2]{BecerraMartin2005}, if $B_{W_*}$ has no extreme
		points.
	\end{enumerate}
\end{theorem}

\begin{proof}
	$(a)$ By Lemma~\ref{lem:predual-DS}$(a)$,
	$\left\{\varphi\right\}' = e + B_{W_0(e)}$, which is a singleton if and only if
	$W_0(e) = \left\{0\right\}$. The rest follows from
	Proposition~\ref{prop:first-eccentricity}$(c)$ and
	Theorem~\ref{thm:predual-eccentricity}.

	$(b)$ Since $P_0(e)$ is weak$^*$-continuous, $W_0(e) \neq \left\{0\right\}$ is a
	JBW$^*$-triple. By the Krein--Milman theorem its closed unit ball has an
	extreme point, which is a non-zero tripotent $w$
	\cite[Theorems~4.2.34 and~4.2.57]{CabreraRodriguez2014}. Choose a normal state $\omega$ of
	$W_2(w)$ (Lemma~\ref{lem:predual-real}$(d)$ in the real case) and put
	$\psi = \omega \circ P_2(w)$, so that $\|\psi\| = \psi(w) = 1$. Since $e$ and
	$w$ are orthogonal, $v = e + w$ is a tripotent, $\|e - w\| = 1$
	\cite[Lemma~1.3]{FriedmanRusso1985}, $P_2(e)(v) = e$ and $P_2(w)(v) = w$.
	Since $\varphi = \varphi \circ P_2(e)$ and $\psi = \psi \circ P_2(w)$, we get
	$\varphi(v) = \psi(v) = 1$ and $\varphi(w) = \psi(e) = 0$. Hence
	\[
	\|\varphi + \psi\| \ge (\varphi + \psi)(v) = 2,
	\qquad
	\|\varphi - \psi\| \ge (\varphi - \psi)(e - w) = 2,
	\]
	so $-\psi \in \Sph_{_{W_*}}^2\left(\varphi\right)$ and $\|-\psi + \varphi\| = 2$.

	The values of $\kappa_{_{W_*}}$ follow from $(a)$, $(b)$ and
	Corollary~\ref{cor:predual-eccentricity-values}$(b)$.

	$(c)$ By $(a)$ and $(b)$, $\kappa_{_{W_*}}(\varphi) = 0$ if and only if $e$ is
	complete and $\rho_{_{W_*}}(\varphi) = 0$, that is, by
	Corollary~\ref{cor:predual-eccentricity-values}$(a)$, if and only if $e$ is
	complete and minimal. The last equivalence is
	Proposition~\ref{prop:first-eccentricity}$(d)$.

	$(d)$ Similarly, $\kappa_{_{W_*}}(\varphi) < 2$ if and only if $e$ is complete
	and $\rho_{_{W_*}}(\varphi) < 2$, and Theorem~\ref{thm:predual-rank} applies.

	$(e)$ If $e' = u_1 + \cdots + u_r$ is a complete tripotent, with mutually
	orthogonal minimal tripotents $u_i$, then
	Theorem~\ref{thm:predual-rank}$(c)$ gives $\varphi' \in S_{W_*}$ with
	$s(\varphi') = e'$, and $\kappa_{_{W_*}}(\varphi') < 2$ by $(d)$. The converse
	follows from $(d)$. If $B_{W_*}$ has no extreme points, then $W$ has no
	minimal tripotents, since, for a minimal tripotent $u$, the set in
	Lemma~\ref{lem:jb-smooth}$(a)$ is a face of $B_{W_*}$ reduced to one point;
	so $W$ has no tripotents of finite rank.
\end{proof}

For von Neumann algebras, $m(\varphi)$ is computed from the absolute value
of $\varphi$.

\begin{corollary}
	\label{cor:vN-predual-eccentricity}\label{cor:first-eccentricity-examples}\label{cor:vN-predual-first-eccentricity}
	Let $R$ be a real or complex von Neumann algebra and let $\varphi \in S_{R_*}$.
	There are a positive normal functional $|\varphi|$ on $R$ with
	$|\varphi|(\one) = 1$ and a partial isometry $v \in R$ with
	$v^*v = s(|\varphi|)$, the support projection of $|\varphi|$, such that
	$\varphi(x) = |\varphi|(xv)$ $(x \in R)$, and
	\[
	\rho_{_{R_*}}(\varphi) = 2\Bigl(1 - \inf\left\{|\varphi|(p) : p \text{ is a projection of } R,\ 0 \neq p \le s(|\varphi|)\right\}\Bigr).
	\]
	Moreover, $\kappa_{_{R_*}}(\varphi) = \rho_{_{R_*}}(\varphi)$ if
	$(\one - v^*v)R(\one - vv^*) = \left\{0\right\}$, and $\kappa_{_{R_*}}(\varphi) = 2$
	otherwise. In particular:
	\begin{enumerate}[$(i)$]
		\item for a real or complex Hilbert space $H$ and $a \in S_{C_1(H)}$,
		$\rho_{_{C_1(H)}}(a) = 2(1 - s_{\min}(a))$, where $s_{\min}(a)$ is the smallest
		non-zero singular value of $a$ if $a$ has finite rank, and
		$s_{\min}(a) = 0$ otherwise. Hence $\rho_{_{C_1(H)}}(a) = 1$ if and only if
		$|a| = \frac12 q$ for a rank-two projection $q$, and
		$\rho_{_{C_1(H)}}(a) \in (1,2)$ if and only if
		$3 \le \operatorname{rank}(a) < \infty$, or $\operatorname{rank}(a) = 2$ and
		$s_1(a)\ne s_2(a)$. For each finite $r$ with $2\le r\le\dim H$,
		the range of $\rho_{_{C_1(H)}}$ on rank-$r$ elements of the sphere
		is $[2-2/r,2)$. Moreover,
		$\kappa_{_{C_1(H)}}(a) = 2\bigl(1 - s_n(a)\bigr)$ if $\dim H = n < \infty$, and
		$\kappa_{_{C_1(H)}}(a) = 2$ if $\dim H = \infty$;
		\item for a $\sigma$-finite measure $\mu$ and $f \in S_{L_1(\mu)}$, real or
		complex, with $A = \left\{f \neq 0\right\}$, $\rho_{_{L_1(\mu)}}(f) = 2(1 - m(f))$. Here
		$m(f) = \min_j \int_{A_j} |f|\,d\mu$ if $A$ is, up to a null set, a finite union
		of atoms $A_1, \ldots, A_k$, and $m(f) = 0$ otherwise. Moreover,
		$\kappa_{_{L_1(\mu)}}(f) = \rho_{_{L_1(\mu)}}(f)$ if $f \neq 0$ almost
		everywhere, and $\kappa_{_{L_1(\mu)}}(f) = 2$ otherwise. For instance,
		$\kappa_{_{\ell_1^n}}(f) = 2\bigl(1 - \min_j |f_j|\bigr)$ for $f \in S_{\ell_1^n}$,
		and $\kappa_{_{\ell_1}} = 2$ on $S_{\ell_1}$.
	\end{enumerate}
\end{corollary}

\begin{proof}
	Suppose first that $R = M$ is complex. The polar decomposition
	\cite[\S1.14]{Sakai1971} gives $|\varphi|$ and $v$. Put $s = v^*v$ and
	$e = v^*$, so that $ee^* = s$, $e^*e = vv^*$ and $M_2(e) = sMvv^*$. The map
	$\Phi(x) = xv$ is a Jordan $^*$-isomorphism from $M_2(e)$, with the product
	$x \circ_e y = \frac12(xvy + yvx)$ and involution $x^{*_e} = v^*x^*v^*$, onto the
	von Neumann algebra $sMs$, and $\Phi(e) = s$. Since
	$\varphi(x) = |\varphi|(\Phi(x))$ for $x \in M_2(e)$, and $|\varphi|$ is faithful
	on $sMs$, the restriction of $\varphi$ to $M_2(e)$ is faithful and positive.
	Moreover $\varphi(e) = |\varphi|(s) = 1 = \|\varphi\|$, so
	$\varphi = \varphi \circ P_2(e)$ \cite[Proposition~1]{FriedmanRusso1985}.
	Hence $s(\varphi) = e$. The tripotents $u \le e$ are the projections of
	$M_2(e)$, and $\Phi$ maps them onto the projections $p \le s$, with
	$\varphi(u) = |\varphi|(p)$. Theorem~\ref{thm:predual-eccentricity} gives the
	formula.

	If $R = M^\sigma$ is real, let $\widetilde{\varphi} \in M_*$ be the extension
	of $\varphi$ (Lemma~\ref{lem:predual-real}$(a)$), with polar decomposition
	$\widetilde{\varphi} = |\widetilde{\varphi}|(\,\cdot\,v)$. The functional
	$\omega(x) = \overline{|\widetilde{\varphi}|(\sigma(x))}$ is positive and
	normal, with support $\sigma(s(|\widetilde{\varphi}|))$, and
	$\widetilde{\varphi}(x) = \overline{\widetilde{\varphi}(\sigma(x))}
	= \omega(x\sigma(v))$, with $\sigma(v)^*\sigma(v) = \sigma(v^*v)$. By the
	uniqueness of the polar decomposition, $\omega = |\widetilde{\varphi}|$ and
	$\sigma(v) = v$. Hence $v \in R$, $s(|\widetilde{\varphi}|) \in R$, and
	$|\varphi| := |\widetilde{\varphi}|\,|_R$ is as required. The argument of the
	complex case, carried out in $R$ (note that $\Phi$ commutes with $\sigma$),
	shows that $s(\varphi) = v^*$ and that the tripotents of $R$ below $v^*$
	correspond to the projections of $R$ below $s(|\varphi|)$.

	In both cases $s(\varphi) = v^*$ and $R_0(v^*) = (\one - v^*v)R(\one - vv^*)$, so
	the assertion on $\kappa_{_{R_*}}$ follows from
	Theorem~\ref{thm:predual-first-eccentricity}$(a)$,$(b)$.

	$(i)$ The map $a \mapsto \operatorname{tr}(a\,\cdot\,)$ is an isometric
	isomorphism from $C_1(H)$ onto $B(H)_*$, and double spheres and
	measures of eccentricity are invariant under surjective linear isometries
	(Lemma~\ref{lem:iso-invariance}). If $a = w|a|$ is the polar decomposition,
	then $\operatorname{tr}(ax) = \operatorname{tr}(|a|\,xw)$. So
	$|\varphi| = \operatorname{tr}(|a|\,\cdot\,)$, $v = w$, and $s(|\varphi|)$ is the
	support projection of $|a|$.
	
	If $a$ has finite rank, then
	$\operatorname{tr}(|a|p) \ge s_{\min}(a)$ for every non-zero projection
	$p\le s(|\varphi|)$, with equality for the projection onto the span
	of a unit eigenvector for $s_{\min}(a)$. In infinite rank, projections
	onto individual singular directions of $|a|$ give values $s_n(a)\to0$.
	The eigenvectors may be chosen real when $H$ is real.
	The assertions on the values of $\rho_{_{C_1(H)}}$ follow from
	$\sum_n s_n(a) = \|a\|_1 = 1$. Since $pB(H)q \neq \left\{0\right\}$ for non-zero
	projections $p$ and $q$, the condition
	$(\one - w^*w)B(H)(\one - ww^*) = \left\{0\right\}$ means that $a$ or $a^*$ is
	injective. If $\dim H = n < \infty$, this means that $a$ is invertible, that
	is, $s_n(a) > 0$, and $\kappa_{_{C_1(H)}}(a) = 2(1 - s_n(a))$ in both cases. If
	$\dim H = \infty$ and $a$ or $a^*$ is injective, then $a$ has infinite rank,
	so $\kappa_{_{C_1(H)}}(a) = \rho_{_{C_1(H)}}(a) = 2$.

	$(ii)$ Here $R = L_\infty(\mu)$, $|\varphi| = |f|\,d\mu$, and $s(|\varphi|) = \chi_A$;
	the non-zero projections below $\chi_A$ are the $\chi_B$ with $B \subseteq A$
	and $\mu\left(B\right) > 0$. The infimum of $\int_B |f|\,d\mu$ over these $B$ is $0$ if
	$A$ contains a non-null set without atoms or infinitely many disjoint atoms,
	and $\min_j \int_{A_j}|f|\,d\mu$ if $A$ is, up to a null set, a finite union
	of atoms $A_1, \ldots, A_k$. Since $R$ is commutative, $v^*v = vv^* = \chi_A$,
	so the condition in the assertion on $\kappa_{_{L_1(\mu)}}$ means that
	$f \neq 0$ almost everywhere. The examples follow with the counting measure.
\end{proof}

\begin{remark}
	\label{rem:first-eccentricity-duality}\label{rem:predual-vs-triple-eccentricity}
	\begin{enumerate}[$(1)$]
		\item Theorems~\ref{thm:jb-eccentricity} and~\ref{thm:predual-eccentricity},
		as well as Theorems~\ref{thm:jb-first-eccentricity}
		and~\ref{thm:predual-first-eccentricity}, are dual to each other, with the
		roles of minimal and complete tripotents interchanged: $\rho_{_{E}}$ vanishes
		at the complete tripotents of a JB$^*$-triple $E$, $\rho_{_{W_*}}$ at the
		functionals with minimal support tripotent in the predual of a
		JBW$^*$-triple $W$, and the smooth points are the elements of $S_E$ with
		minimal support tripotent and the functionals in $S_{W_*}$ with complete
		support tripotent. For a Hilbert space $H$, $\rho_{_{K(H)}}$ sees the largest
		singular value below $1$, and $\rho_{_{C_1(H)}}$ the smallest non-zero one
		(Corollaries~\ref{cor:cstar-eccentricity} and~\ref{cor:vN-predual-eccentricity}).
		\item For a JB$^*$-triple $E$, $\kappa_{_{E}} = 2$ on $S_E$ is the Daugavet
		property (Theorem~\ref{thm:jb-first-eccentricity}$(e)$); for the predual of
		a JBW$^*$-triple $W$, $\kappa_{_{W_*}} = 2$ on $S_{W_*}$ is strictly weaker: it holds in
		$\ell_1$ and, if $H$ is an infinite-dimensional Hilbert space, in $C_1(H)$
		(Corollary~\ref{cor:first-eccentricity-examples}), which fail the Daugavet
		property because $\ell_\infty$ and $B(H)$ contain minimal tripotents
		(Lemma~\ref{lem:jb-smooth}$(a)$ and
		\cite[Theorem~3.2]{BecerraMartin2005}).
		\item For real JBW$^*$-triples,
		Corollary~\ref{cor:predual-eccentricity-values}$(a)$ is the real counterpart
		of \cite[Proposition~4]{FriedmanRusso1985}; see \cite{PeraltaStacho} for the
		atomic decomposition of real JBW$^*$-triples.
	\end{enumerate}
\end{remark}

\subsection{Differentiability of the norm}
\label{subsec:differentiability}

When $X$ is a JB$^*$-triple or the predual of a JBW$^*$-triple, the conditions
$\rho_{_{X}} < 2$ and $\kappa_{_{X}} < 2$ have a classical meaning. Let $X$ be a
Banach space and
let $e \in S_X$. The norm of $X$ is \emph{strongly subdifferentiable} at $e$ if the
limit
\begin{equation}\label{eq:ssd}
\lim_{t \to 0^+} \frac{\|e + ty\| - 1}{t}
\end{equation}
exists uniformly in $y \in B_X$. This limit always exists for a fixed $y$, and
its value is $\max\left\{\Ree\varphi(y) : \varphi \in \left\{e\right\}'\right\}$. The norm is
Fr\'echet differentiable at $e$ if and only if it is strongly subdifferentiable at
$e$ and $e$ is a smooth point of $B_X$ \cite[p.~508]{BecerraPeralta2004}. We use
the following characterization of strong subdifferentiability.

\begin{lemma}[{\cite[Theorem~1.2]{FranchettiPaya1993}}]
	\label{lem:ssd}
	Let $X$ be a Banach space and let $e \in S_X$. The norm of $X$ is strongly
	subdifferentiable at $e$ if and only if
	$\operatorname{dist}\left(\varphi_n, \left\{e\right\}'\right) \to 0$ for every sequence
	$(\varphi_n)_n$ in $B_{X^*}$ with $\varphi_n(e) \to 1$.
\end{lemma}

This is a local norm-attainment condition. At a fixed $e$, functionals
nearly taking the value $1$ at $e$ can be approximated in norm by
functionals taking the value $1$ there, without moving $e$.

\begin{theorem}
	\label{thm:eccentricity-differentiability}
	Let $X$ be a real or complex JB$^*$-triple, or the predual of a real or complex
	JBW$^*$-triple, and let $x \in S_X$.
	\begin{enumerate}[$(a)$]
		\item $\rho_{_{X}}(x) < 2$ if and only if the norm of $X$ is strongly
		subdifferentiable at $x$.
		\item $\kappa_{_{X}}(x) < 2$ if and only if the norm of $X$ is Fr\'echet
		differentiable at $x$.
	\end{enumerate}
\end{theorem}

\begin{proof}
	$(a)$ Let $X = E$ be a JB$^*$-triple. By
	Theorem~\ref{thm:jb-eccentricity}$(b)$, $\rho_{_{E}}(x) < 2$ if and only if $1$ is an
	isolated point of $\Omega_x$. This is equivalent to the strong
	subdifferentiability of the norm at $x$ by \cite{ContrerasPayaWerner1996} for
	C$^*$-algebras, \cite[Theorem~2.7]{BecerraRodriguez2003} for complex
	JB$^*$-triples and \cite[Corollary~2.5]{BecerraPeralta2004} for real ones.

	Let now $X = W_*$ for a JBW$^*$-triple $W$, and put $\varphi = x$,
	$e = s(\varphi)$ and $J = W_2(e)$. By Lemma~\ref{lem:predual-DS}$(a)$,
	$\left\{\varphi\right\}'=e+B_{W_0(e)}$. More generally, whenever the double
	sphere of $x$ equals $\left(\left\{x\right\}'\right)_{\prime}$, strong subdifferentiability
	at $x$ forces $\rho_{_{X}}(x)<2$. Otherwise choose $z_n$ in that
	face with $\|x-z_n\|\to2$, and norm $x-z_n$ by $f_n\in S_{X^*}$.
	Then $f_n(x)\to1$ and $f_n(z_n)\to-1$, whereas every member of
	$\left\{x\right\}'$ takes value $1$ at $z_n$, contradicting Lemma~\ref{lem:ssd}.
	Apply this observation to $W_*$ by Theorem~\ref{thm:JBW-predual}.

	Suppose, conversely, that $\rho_{_{W_*}}(\varphi) < 2$, so that $m(\varphi) > 0$
	and $e$ has finite rank by Theorem~\ref{thm:predual-rank}. We claim that
	\begin{equation}\label{eq:finite-rank-domination}
	m(\varphi)\,\|z\| \le \varphi(z) \qquad (z \in J^+).
	\end{equation}
	Indeed, as in the proof of Theorem~\ref{thm:predual-rank}$(a)$, we can write
	$z = \sum_k \mu_k w_k$ with mutually orthogonal minimal tripotents $w_k \le e$
	and $\mu_k \ge 0$, so
	$\varphi(z) = \sum_k \mu_k\,\varphi(w_k) \ge m(\varphi)\sum_k \mu_k
	\ge m(\varphi)\max_k \mu_k = m(\varphi)\|z\|$.

	Let $(y_n)$ be a sequence in $B_W$ with $\varphi(y_n) \to 1$. Write
	$P_2(e)(y_n) = h_n + k_n$ with $h_n \in J_{\sa}$ and $k_n^{*_e} = -k_n$. Then
	$\|h_n\| \le 1$, so $e - h_n \ge 0$, and
	$\varphi(h_n) = \Ree\varphi(y_n) \to 1$, because $\varphi|_J$ is hermitian (in the
	real case, it vanishes on $J_{\mathrm{sk}}$ by
	Lemma~\ref{lem:predual-real}$(c)$). By \eqref{eq:finite-rank-domination},
	$\|e - h_n\| \le (1 - \varphi(h_n))/m(\varphi) \to 0$. Moreover, $k_n = ig_n$ with
	$g_n$ self-adjoint in $J$, or in $J_{\C}$ in the real case, and
	\[
	h_n^2 + g_n^2 = (h_n + ig_n) \circ_e (h_n + ig_n)^{*_e} \le e ,
	\]
	so $0 \le g_n^2 \le e - h_n^2$ and $\|k_n\|^2 = \|g_n^2\| \le \|e - h_n^2\| \to 0$.
	Hence $P_2(e)(y_n) \to e$.

	Let $Q$ be the quotient of the JB$^*$-triple $\ell_\infty(W)$ by its closed
	ideal $c_0(W)$, which, regarded as a real space, is a real JB$^*$-triple
	\cite[p.~318]{IsidroKaupRodriguez1995}. Let $\widehat{e}, \widehat{y} \in Q$ be the
	classes of the constant sequence $e$ and of $(y_n)$. Then $\widehat{e}$ is a
	tripotent, $\|\widehat{y}\| \le 1$ and $P_2(\widehat{e})(\widehat{y}) = \widehat{e}$, so
	$P_1(\widehat{e})(\widehat{y}) = 0$ by \cite[Lemma~2.1$(c)$]{BecerraPeralta2004} (see
	\cite[Lemma~1.6]{FriedmanRusso1985}). In other words, $P_1(e)(y_n) \to 0$, and thus
	$\|y_n - (e + P_0(e)(y_n))\| \to 0$. Since
	$e + P_0(e)(y_n) \in e + B_{W_0(e)} = \left\{\varphi\right\}'$, Lemma~\ref{lem:ssd} shows
	that the norm of $W_*$ is strongly subdifferentiable at $\varphi$.

	$(b)$ By Theorems~\ref{thm:jb-first-eccentricity}
	and~\ref{thm:predual-first-eccentricity}, $\kappa_{_{X}}(x) = \rho_{_{X}}(x)$ if
	$x$ is a smooth point of $B_X$, and $\kappa_{_{X}}(x) = 2$ otherwise. So
	$\kappa_{_{X}}(x) < 2$ if and only if $x$ is a smooth point and
	$\rho_{_{X}}(x) < 2$, and $(a)$ applies.
\end{proof}

For JB$^*$-triples, $(b)$ and
Theorem~\ref{thm:jb-first-eccentricity}$(d)$ recover the description of the points of
Fr\'echet differentiability in \cite[Lemma~3.1]{BecerraMartin2005}, and
Theorem~\ref{thm:jb-first-eccentricity}$(e)$ says that $E$ has the Daugavet
property if and only if its norm is not Fr\'echet differentiable at any point
\cite[Theorem~3.10]{BecerraMartin2005}. Thus $\kappa_{_{E}}$ refines this global
statement, as $\rho_{_{E}}$ refines strong subdifferentiability.

In fact, if $X$ and $Y$ are spaces as in
Theorem~\ref{thm:eccentricity-differentiability} and $\Delta : S_X \to S_Y$ is a
bijection satisfying \eqref{eq:preserves-large-distances}, then
$\rho_{_{Y}}\circ\Delta = \rho_{_{X}}$ and $\kappa_{_{Y}}\circ\Delta = \kappa_{_{X}}$.
It preserves double spheres and starlike sets by
Corollary~\ref{cor:isometry} and Proposition~\ref{prop:first-eccentricity}$(e)$.
For either supremum, every positive value is at least $1$, and the value
$1$ is attained. Thus distances at least $1$ suffice to compute both.
Consequently such a map preserves both types of differentiability
and, between JB$^*$-triples, the minimal tripotents.

\begin{example}
	\label{ex:differentiability}
	Let $H$ be a non-zero real or complex Hilbert space. By
	Theorem~\ref{thm:eccentricity-differentiability} and
	Corollary~\ref{cor:vN-predual-eccentricity}$(i)$, the norm of $C_1(H)$ is
	strongly subdifferentiable at $a \in S_{C_1(H)}$ if and only if $a$ has finite rank,
	and it is Fr\'echet differentiable at $a$ if and only if $\dim H < \infty$ and $a$
	is invertible. If $\dim H = \infty$, the norm of $K(H)$ is strongly
	subdifferentiable at every point of $S_{K(H)}$ by
	Corollary~\ref{cor:cstar-eccentricity}$(c)$.
\end{example}

\begin{remark}
	\label{rem:differentiability-general}
	Theorem~\ref{thm:eccentricity-differentiability} fails in general Banach spaces.
	Let $X$ be $\ell_1$ with the norm $\|x\| = \|x\|_1 + \|x\|_2$. This norm is
	strictly convex, so $\rho_{_{X}} = \kappa_{_{X}} = 0$ on $S_X$, but it is not
	strongly subdifferentiable at any $x \in S_X$ with $x_n \neq 0$ for every $n$. Indeed, $\|\cdot\|_2$ is
	Fr\'echet differentiable at $x$, whereas, for $y_n = -\frac{x_n}{2|x_n|}e_n$ and
	$t_n = 4|x_n| \to 0$, we have $\|x + t_ny_n\|_1 = \|x\|_1$, although the
	directional derivative of $\|\cdot\|_1$ at $x$ along $y_n$ is $-\frac12$.
\end{remark}

\section{Comparison with known metric characterizations of tripotents}
\label{sec:AW}

Akemann and Weaver \cite[Theorem~1]{AkemannWeaver2002} gave the first
characterization of partial isometries in a C$^*$-algebra that uses only the
norm, and Fern\'andez-Polo, Mart\'{\i}nez Moreno and Peralta extended it to
tripotents in real and complex JB$^*$-triples
\cite[Theorems~2.1 and~2.3]{FernandezPoloMartinezPeralta2004}; see also
\cite[\S\S3 and~5]{FernandezPoloPeralta2018survey}. For $x \in S_X$ they
consider
\begin{align*}
D_1(x) &\coloneqq \left\{y \in X : \text{there exists } \alpha > 0 \text{ with }
\|x + \alpha y\| = \|x - \alpha y\| = 1\right\},\\
D_2(x) &\coloneqq \left\{y \in X : \|x + s y\| = \max\left\{1, \|s y\|\right\}
\text{ for all } s \in \R\right\}.
\end{align*}
We let $s$ range over $\R$, as in
\cite[(3.1)]{FernandezPoloPeralta2018survey}; letting $s$ range over $\C$
\cite{AkemannWeaver2002, FernandezPoloMartinezPeralta2004} can only make
$D_2(x)$ smaller. Always $D_2(x) \subseteq D_1(x)$, and a norm-one element $e$
of a real or complex JB$^*$-triple $E$ is a tripotent if and only if
$D_1(e) = D_2(e)$, in which case both sets equal $E_0(e)$
\cite[Theorem~5.2]{FernandezPoloPeralta2018survey}. Both sets use linear
combinations, whereas the double sphere uses only distance $2$ inside $S_X$.
We show that the two constructions agree at tripotents and that, elsewhere,
the measure of eccentricity $\rho_{_{X}}$ quantifies how far $D_1(x)$ is from $D_2(x)$.

\begin{proposition}
	\label{prop:AW-chain}
	Let $X$ be a Banach space and let $x \in S_X$.
	\begin{enumerate}[$(a)$]
		\item $D_1(x)$ is a real-linear subspace of $X$, and
		$\face_{B_X}(x) = B_X \cap \bigl(x + D_1(x)\bigr)$.
		\item $\varphi(y) = 0$ for every $\varphi \in \left\{x\right\}'$ and every
		$y \in D_1(x)$.
		\item The following inclusions hold:
		\[
		x + \bigl(D_2(x) \cap B_X\bigr)
		\subseteq \face_{B_X}(x)
		\subseteq {\left\{x\right\}'}_{\prime}
		\subseteq \Sph_{_{X}}^2\left(\Sph_{_{X}}^2\left(x\right)\right).
		\]
	\end{enumerate}
\end{proposition}

\begin{proof}
	If $\|x \pm \alpha y\| \le 1$, then $1 = \|x\| \le \tfrac12(\|x + \alpha y\| +
	\|x - \alpha y\|) \le 1$, so both norms are equal to $1$. Hence
	$y \in D_1(x)$ if and only if $x \pm \alpha y \in B_X$ for some $\alpha > 0$.
	This condition is stable under multiplication of $y$ by real scalars and,
	taking the smaller of the two values of $\alpha$ together with convexity, under
	sums. If $z \in B_X$ and $z - x \in D_1(x)$, then
	$x - \alpha(z - x) \in B_X$ for some $\alpha > 0$, so $z \in \face_{B_X}(x)$
	by Lemma~\ref{lem:CKX-minimal-face}. Conversely, if $z \in \face_{B_X}(x)$,
	Lemma~\ref{lem:CKX-minimal-face} gives $r > 0$ with
	$x - r(z - x) \in B_X$; since also $x + (z - x) = z \in B_X$, convexity gives
	$x \pm \min\left\{1, r\right\}(z - x) \in B_X$, that is, $z - x \in D_1(x)$. This
	proves $(a)$.
	
	For $(b)$, let $\varphi \in \left\{x\right\}'$ and $y \in D_1(x)$, with $\alpha$ as in the
	definition. Then $|1 \pm \alpha\varphi(y)| = |\varphi(x \pm \alpha y)| \le 1$
	for both signs. Hence $\Ree\varphi(y) = 0$, and then
	$|1 \pm i\alpha\operatorname{Im}\varphi(y)| \le 1$ forces $\varphi(y) = 0$.
	
	For $(c)$, let $y \in D_2(x)$ with $\|y\| \le 1$. Taking $s = 1$ and
	$s = -r$ with $0 < r \le 1$ in the definition of $D_2(x)$ gives
	$x + y \in B_X$ and $x - r(x + y - x) \in B_X$, so
	$x + y \in \face_{B_X}(x)$ by Lemma~\ref{lem:CKX-minimal-face}. The second
	inclusion holds because ${\left\{x\right\}'}_{\prime}$ is a face of $B_X$ containing
	$x$. The third one is Corollary~\ref{cor:double-sphere-face}$(a)$.
\end{proof}

In a general Banach space all three inclusions can be strict. In
$E = \C \oplus^{\ell_\infty} \C$ and $x = (1,t)$ with $0 < t < 1$, one has
$D_2(x) = \left\{0\right\}$ and $D_1(x) = \left\{0\right\} \oplus \C$, so the first inclusion is
strict, while
$\face_{B_E}(x) = \left\{(1,z) : |z| \le 1\right\} = \Sph_{_{E}}^2\left(\Sph_{_{E}}^2\left(x\right)\right)$
(Proposition~\ref{prop:CKZ-contact}, since $E = C(\left\{1,2\right\})$). In $C([0,1])$ and for $x(t) = t$, the
function $b(t) = 1 - 2\sqrt{1 - t}$ satisfies $b(1) = 1$, so it lies in the
double sphere of $x$ (Proposition~\ref{prop:CKZ-contact}). It does not lie in
$\face_{B_{C([0,1])}}(x)$, because $t + r\bigl(t - b(t)\bigr) > 1$ for $t$ close
to $1$, whatever the value of $r > 0$. In the space of Example~\ref{ex:type2},
the third inclusion is strict at $e$. \newpage

\begin{proposition}
	\label{prop:AW-jb}
	Let $E$ be a real or complex JB$^*$-triple, let $x \in S_E$, and put
	$u = \ust(x)$.
	\begin{enumerate}[$(a)$]
		\item $D_1(x) \subseteq E \cap E^{**}_0(u)$, and equality holds if
		$\beta(x) < 1$.
		\item If $x = e$ is a tripotent, then all the sets in
		Proposition~\ref{prop:AW-chain}$(c)$ coincide, and
		\[
		\Sph_{_{E}}^2\left(\Sph_{_{E}}^2\left(e\right)\right)
		= e + B_{E_0(e)}
		= e + \bigl(D_1(e) \cap B_E\bigr)
		= e + \left\{y \in E : \|e + y\| = \|e - y\| = 1\right\}.
		\]
		\item In all cases,
		\begin{equation}\label{eq:AW-defect}
		\sup_{y \in D_1(x)} \Bigl(\|x + y\| - \max\left\{1, \|y\|\right\}\Bigr) = \beta(x).
		\end{equation}
	\end{enumerate}
\end{proposition}

\begin{proof}
		$(a)$ Let $y \in D_1(x)$, with $\alpha$ as in the definition. By
	Proposition~\ref{prop:AW-chain}$(b)$, $x + \alpha y \in {\left\{x\right\}'}_{\prime}$,
	and ${\left\{x\right\}'}_{\prime} = (u + B_{E^{**}_0(u)}) \cap E$ by
	Lemma~\ref{lem:jb-support}. Since $x - u \in E^{**}_0(u)$ by the same
	lemma, we get $\alpha y \in E^{**}_0(u)$. Conversely, suppose that
	$\beta(x) < 1$ and $0 \ne y \in E \cap E^{**}_0(u)$. For
	$0 < \alpha \le (1 - \beta(x))/\|y\|$, the element $x - u \pm \alpha y$ lies
	in $E^{**}_0(u)$ and has norm at most $\beta(x) + \alpha\|y\| \le 1$. The
	Peirce rules \textup{(}see \cite[Lemma~1.3]{FriedmanRusso1985} and
	\cite[(4.6)]{FernandezPoloPeralta2018survey}, applied in $E^{**}$, or in
	$E_{\C}^{**}$ in the real case\textup{)} give
	$\|u + w\| = \max\left\{\|u\|, \|w\|\right\}$ for $w \in E^{**}_0(u)$. Therefore
	$\|x \pm \alpha y\| = \max\left\{1, \|x - u \pm \alpha y\|\right\} = 1$.
	
	$(b)$ By \cite[Theorems~2.1 and~2.3]{FernandezPoloMartinezPeralta2004}
	\textup{(}see also \cite[Theorem~5.2]{FernandezPoloPeralta2018survey}\textup{)},
	$D_2(e) = D_1(e) = E_0(e)$. Hence the first set in
	Proposition~\ref{prop:AW-chain}$(c)$ is $e + B_{E_0(e)}$. The last set is
	$e + B_{E_0(e)}$ as well, by Proposition~\ref{prop:jb-double-sphere} and
	Lemma~\ref{lem:jb-tripotent-face}, so all the sets coincide. If
	$\|e \pm y\| = 1$, then $y \in D_1(e) = E_0(e)$ and
	$\|y\| \le \tfrac12(\|e + y\| + \|e - y\|) = 1$. Conversely, every
	$z \in B_{E_0(e)}$ satisfies $\|e \pm z\| = \max\left\{1, \|z\|\right\} = 1$. This last
	description is \cite[Corollary~5.5]{FernandezPoloPeralta2018survey}.
	
	$(c)$ Taking $y = 0$ shows that the left-hand side of \eqref{eq:AW-defect} is
	non-negative. Let $y \in D_1(x)$. By $(a)$, $x - u + y \in E^{**}_0(u)$, and
	Lemma~\ref{lem:jb-support} gives $\|x - u\| = \beta(x)$. Hence
	\[
	\|x + y\| = \max\left\{1, \|x - u + y\|\right\} \le \max\left\{1, \beta(x) + \|y\|\right\}
	\le \beta(x) + \max\left\{1, \|y\|\right\}.
	\]
	This proves the inequality $\le$, which already gives \eqref{eq:AW-defect}
	when $\beta(x) = 0$. If $\beta(x) > 0$, fix $t_0 \in \Omega_x \setminus \left\{1\right\}$
	and $t_0 < t_1 < 1$. Choose a continuous function
	$g : [0,1] \to [0,1]$ with $g(0) = 0$, $g(t_0) = 1$ and $g = 0$ on
	$[t_1, 1]$, and put $y = g(x) \in E_x$ (the function is real-valued, so this
	also makes sense in the real case). For $0 < \alpha \le 1 - t_1$ and
	$t \in \Omega_x$ we have $-1 \le t - \alpha g(t)$ and
	$t + \alpha g(t) \le 1$, so $\|x \pm \alpha y\| = 1$. Thus
	$y \in D_1(x)$, $\|y\| = 1$, and
	$\|x + y\| \ge t_0 + g(t_0) = 1 + t_0$. Taking the supremum over $t_0$ gives
	the reverse inequality.
\end{proof}

\begin{corollary}
	\label{cor:AW-tripotents}
	Let $E$ be a real or complex JB$^*$-triple and let $x \in S_E$. The
	following statements are equivalent:
	\begin{enumerate}[$(i)$]
		\item $x$ is a tripotent;
		\item $D_1(x) = D_2(x)$;
		\item $\|x + y\| \le \max\left\{1, \|y\|\right\}$ for every $y \in D_1(x)$;
		\item $\Sph_{_{E}}^2\left(\Sph_{_{E}}^2\left(x\right)\right) = x + \bigl(D_2(x) \cap B_E\bigr)$;
		\item $\rho_{_{E}}(x) \le 1$.
	\end{enumerate}
	Moreover, if $x$ is not a complete tripotent, then
	\[
	\rho_{_{E}}(x) = 1 + \sup_{y \in D_1(x)} \Bigl(\|x + y\| - \max\left\{1, \|y\|\right\}\Bigr).
	\]
\end{corollary}

\begin{proof}
	$(i)\Leftrightarrow(ii)$ is
	\cite[Theorems~2.1 and~2.3]{FernandezPoloMartinezPeralta2004}, while
	$(i)\Leftrightarrow(iii)$ follows from \eqref{eq:AW-defect} and
	\eqref{eq:tripotent-spectrum}. $(i)\Rightarrow(iv)$ is
	Proposition~\ref{prop:AW-jb}$(b)$. $(iv)\Rightarrow(v)$ holds because every
	point of $x + (D_2(x) \cap B_E)$ is at distance at most $1$ from $x$.
	$(v)\Rightarrow(i)$ is Theorem~\ref{thm:jb-eccentricity}$(a)$. The final
	formula follows from Theorem~\ref{thm:jb-eccentricity} and
	\eqref{eq:AW-defect}.
\end{proof}

\begin{remark}
	\label{rem:AW-comparison}
	\begin{enumerate}[$(1)$]
		\item By Corollary~\ref{cor:AW-tripotents}, the measure of eccentricity
		$\rho_{_{E}}$ gives a quantitative form of the Akemann--Weaver criterion.
		The maximal excess in \eqref{eq:AW-defect} is
		$\max\left\{0,\rho_{_{E}}(x)-1\right\}$. The elements used in the proofs of
		Theorem~\ref{thm:jb-eccentricity} and Proposition~\ref{prop:AW-jb}$(c)$ are
		of the same kind as those in \cite[Theorem~1]{AkemannWeaver2002},
		\cite[Theorem~2.1]{FernandezPoloMartinezPeralta2004} and
		\cite[Theorem~5.2]{FernandezPoloPeralta2018survey}.
		\item The sets $D_1$ and $D_2$ are suited to linear isometries (they give a
		proof of Kaup's Banach--Stone theorem and of the preservation of cubes
		\cite[Theorems~2.2 and~2.6]{FernandezPoloMartinezPeralta2004}), whereas
		Corollaries~\ref{cor:isometry} and~\ref{cor:jb-tingley} apply to
		bijections between unit spheres under assumptions on specified distances.
		\item By \cite[Corollary~2.5]{FernandezPoloMartinezPeralta2004} and
		Corollary~\ref{cor:jb-dsp}, for $e \in S_E$ we have
		$\Sph_{_{E}}^2\left(\Sph_{_{E}}^2\left(e\right)\right) = \left\{e\right\}$ if and only if $D_1(e) = \left\{0\right\}$, if
		and only if $e$ is a complete tripotent.
	\end{enumerate}
\end{remark}

\section{The \texorpdfstring{$\lambda$}{lambda}-function, quasi-invertibility and the double sphere}
\label{sec:lambda}

Let $X$ be a Banach space. When $\ext{B_X}\ne\emptyset$, Aron and Lohman
\cite{AronLohman1987} defined the \emph{$\lambda$-function} of $X$ as follows.
For $x \in B_X$, let $\lambda(x)$ be the supremum of all $\lambda \in (0,1]$
for which there are $e \in \ext{B_X}$ and $y \in B_X$ with
$x=\lambda e+(1-\lambda)y$. We set $\lambda(x)=0$ if no such decomposition
exists, or when $\ext{B_X}=\emptyset$. Following Aron and Lohman, we say that
$X$ has the \emph{$\lambda$-property} if every $x \in B_X$ satisfies
$\lambda(x) > 0$, and the \emph{uniform $\lambda$-property} if
$\inf\left\{\lambda(x) : x \in B_X\right\} > 0$. If $\ext{B_X}\ne\emptyset$,
every decomposition gives
$\|x - e\| = (1 - \lambda)\|y - e\| \le 2(1 - \lambda)$, therefore
\begin{equation}\label{eq:lambda-general-bound}
\lambda(x) \le 1 - \tfrac12\operatorname{dist}\left(x, \ext{B_X}\right)
\qquad (x \in B_X)
\end{equation}
for every Banach space $X$.

Pedersen \cite{Pedersen1991} computed the $\lambda$-function of von Neumann
algebras. For a unital C$^*$-algebra $A$, Brown and Pedersen
\cite{BrownPedersen1995, BrownPedersen1997} introduced the set
$A^{-1}_q = A^{-1}\ext{B_A}A^{-1}$ of \emph{quasi-invertible} elements,
$\alpha_q(a) = \operatorname{dist}\left(a, A^{-1}_q\right)$ and
$m_q(a) = \operatorname{dist}\left(a, A \setminus A^{-1}_q\right)$, which equals
$\min\left(\sigma(|a|)\setminus\left\{0\right\}\right)$ for $a \in A^{-1}_q$
\cite[Proposition~1.5]{BrownPedersen1995}. They proved that
\begin{equation}\label{eq:BP-lambda}
\lambda(a) =
\begin{cases}
\tfrac12\bigl(1 + m_q(a)\bigr), & a \in B_A \cap A^{-1}_q,\\[2pt]
\tfrac12\bigl(1 - \alpha_q(a)\bigr), & a \in B_A \setminus A^{-1}_q,
\end{cases}
\end{equation}
together with the formulas for $\operatorname{dist}\left(a, \ext{B_A}\right)$ recalled
below in the setting of JB$^*$-triples
\cite[Theorems~2.3 and~3.7]{BrownPedersen1997}.

For a complex JB$^*$-triple $E$, Jamjoom, Siddiqui, Tahlawi and Peralta
\cite{JamjoomSiddiquiTahlawiPeralta2015} used the \emph{Brown--Pedersen
quasi-invertible} elements $E^{-1}_q$, that is, the von Neumann regular
elements whose range tripotent is complete. For $x\ne0$, regularity
means that $\inf\Omega_x>0$, and then $r(x)$ corresponds to the constant
function $1$ on $\Omega_x$ under the triple functional calculus
\cite[\S4.1]{FernandezPoloPeralta2018survey}. In contrast, for
$\|x\|=1$ the support $\ust(x)$ corresponds to $\chi_{\left\{1\right\}}$ in
the bidual. In C$^*$-algebras these quasi-invertible elements are
precisely those of Brown and Pedersen. With
$\alpha_q(x) = \operatorname{dist}\left(x, E^{-1}_q\right)$ and
$m_q(x) = \operatorname{dist}\left(x, E \setminus E^{-1}_q\right)$, they proved the
following:
\begin{itemize}
	\item $m_q(x) = \min \Omega_x > 0$ for every $x \in E^{-1}_q$
	\cite[p.~593 and Theorem~3.1]{JamjoomSiddiquiTahlawiPeralta2015};
	\item for $x \in E^{-1}_q$,
	$\operatorname{dist}\left(x, \ext{B_E}\right) = \max\left\{1 - m_q(x), \|x\| - 1\right\}$, and
	this distance is attained at the range tripotent $r(x)$
	\cite[Proposition~3.2]{JamjoomSiddiquiTahlawiPeralta2015};
	\item for $x \in B_E \cap E^{-1}_q$, $\lambda(x) = \tfrac12(1 + m_q(x))$
	\cite[Theorem~3.4]{JamjoomSiddiquiTahlawiPeralta2015};
	\item if $\ext{B_E} \neq \emptyset$ and $x \in B_E \setminus E^{-1}_q$, then
	$\operatorname{dist}\left(x, \ext{B_E}\right) = 1 + \alpha_q(x)$ and
	$\lambda(x) \le \tfrac12(1 - \alpha_q(x))$
	\cite[Theorem~4.5 and Corollary~3.7]{JamjoomSiddiquiTahlawiPeralta2015};
	\item if $e \in \ext{B_E}$ and $\|x - e\| < 1$, then $x \in E^{-1}_q$
	\cite[Corollary~2.4]{JamjoomSiddiquiTahlawiPeralta2015}.
\end{itemize}
Moreover, \eqref{eq:BP-lambda} holds on the whole unit ball of a JBW$^*$-triple
$W \neq \left\{0\right\}$, where $\alpha_q = 0$ and
$\operatorname{dist}\left(a, \ext{B_W}\right) = 1 - m_q(a)$ on $B_W$
\cite[Proposition~4.1 and Theorem~4.2]{JamjoomSiddiquiTahlawiPeralta2015}.

\subsection{Real JB\texorpdfstring{$^*$}{*}-triples}

For a real JB$^*$-triple $E$ we define $E^{-1}_q$, $m_q$ and $\alpha_q$ in the
same way, with distances taken in $E$. The results recalled above transfer
through the complexification, with the exception noted in
Remark~\ref{rem:lambda-real}. \newpage

\begin{proposition}
	\label{prop:lambda-real}
	Let $E$ be a real JB$^*$-triple, identified with the real part
	$(E_{\C})^\tau$ of its complexification.
	\begin{enumerate}[$(a)$]
		\item $E^{-1}_q = E \cap (E_{\C})^{-1}_q$, and
		$m_q(x) = \min\Omega_x > 0$ for every $x \in E^{-1}_q$. In particular,
		$m_q$ coincides on $E$ with the corresponding function of $E_{\C}$.
		\item If $e \in \ext{B_E}$ and $x \in E$ satisfy $\|x - e\| < 1$, then
		$x \in E^{-1}_q$.
		\item For $x \in E^{-1}_q$,
		$\operatorname{dist}\left(x, \ext{B_E}\right) = \max\left\{1 - m_q(x), \|x\| - 1\right\}
		= \|x - r(x)\|$. For $x \in B_E \cap E^{-1}_q$,
		$\lambda(x) = \frac12(1 + m_q(x))$.
		\item If $\ext{B_E} \neq \emptyset$ and $x \in B_E \setminus E^{-1}_q$,
		then $\operatorname{dist}\left(x, \ext{B_E}\right) = 1 + \alpha_q(x)$ and
		$\lambda(x) \le \frac12(1 - \alpha_q(x))$.
	\end{enumerate}
\end{proposition}

\begin{proof}
	$(a)$ Each $x \in E$ is von Neumann regular in $E$ if and only if it is
	regular in $E_{\C}$, and then its range tripotent $r(x)$ lies in $E$
	\cite[\S4.1]{FernandezPoloPeralta2018survey}. For a tripotent $e \in E$, the
	Peirce projections of $e$ in $E_{\C}$ commute with $\tau$, so
	$(E_{\C})_0(e) = E_0(e) \oplus iE_0(e)$, so $e$ is complete in $E$ if and
	only if it is complete in $E_{\C}$, and
	$E^{-1}_q = E \cap (E_{\C})^{-1}_q$. The set $\Omega_x$ is the same in $E$
	and in $E_{\C}$.

	Let $x \in E^{-1}_q$. Since $x$ is regular, $\Omega_x$ is compact and
	$m = \min\Omega_x > 0$. Since
	$E \setminus E^{-1}_q \subseteq E_{\C} \setminus (E_{\C})^{-1}_q$, we get
	$m_q(x) \ge \operatorname{dist}\left(x, E_{\C} \setminus (E_{\C})^{-1}_q\right) = m$
	\cite[Theorem~3.1]{JamjoomSiddiquiTahlawiPeralta2015}. Conversely, in the
	identification $E_x \cong C(\Omega_x, \R)$, where $r(x)$ corresponds to the
	constant $1$, the element $y = x - m\,r(x) \in E$ corresponds to the
	function $t - m$, which vanishes at $m \in \Omega_x$.
	
	If $m$ is isolated in
	$\Omega_x$, then $\chi_{\left\{m\right\}}(x)$ is a non-zero tripotent orthogonal to $y$,
	so $y \notin (E_{\C})^{-1}_q$ by
	\cite[Lemma~2.1]{JamjoomSiddiquiTahlawiPeralta2015}. Otherwise, the triple
	spectrum of $y$ accumulates at $0$, so $y$ is not regular. In both cases
	$y \in E \setminus E^{-1}_q$, and $m_q(x) \le \|x - y\| = m$.

	$(b)$ The element $e$ is a complete tripotent of $E$
	\cite[Theorem~4.2.57]{CabreraRodriguez2014}, hence of $E_{\C}$, so
	$x \in (E_{\C})^{-1}_q$ by
	\cite[Corollary~2.4]{JamjoomSiddiquiTahlawiPeralta2015}, and $x \in E^{-1}_q$
	by $(a)$.

	$(c)$ In $E_x \cong C(\Omega_x, \R)$ we have
	$\|x - r(x)\| = \max_{t \in \Omega_x}|t - 1| = \max\left\{1 - m_q(x), \|x\| - 1\right\}$,
	and $r(x) \in \ext{B_E}$. Every extreme point of $B_E$ is a complete
	tripotent of $E_{\C}$, hence an extreme point of $B_{E_{\C}}$, so
	$\operatorname{dist}\left(x, \ext{B_E}\right) \ge \operatorname{dist}\left(x, \ext{B_{E_{\C}}}\right)
	= \max\left\{1 - m_q(x), \|x\| - 1\right\}$ by
	\cite[Proposition~3.2]{JamjoomSiddiquiTahlawiPeralta2015} and $(a)$. Now let
	$\|x\| \le 1$, so that $\Omega_x \subseteq [m_q(x), 1]$. The upper bound
	$\lambda(x) \le \frac12(1 + m_q(x))$ follows from
	\eqref{eq:lambda-general-bound}. If $m_q(x) = 1$, then $x = r(x)$ is extreme
	and $\lambda(x) = 1$. If $m_q(x) < 1$ and $0 < \lambda \le \frac12(1 + m_q(x))$,
	the element $y = (1 - \lambda)^{-1}(x - \lambda r(x)) \in E_x$ corresponds to
	the function $(t - \lambda)/(1 - \lambda)$. This function takes values in
	$[-1, 1]$ on $\Omega_x$, because $2\lambda - 1 \le m_q(x) \le t \le 1$. Hence
	$x = \lambda r(x) + (1 - \lambda)y$ with $r(x) \in \ext{B_E}$ and
	$y \in B_E$, and $\lambda(x) \ge \frac12(1 + m_q(x))$.

	$(d)$ We follow \cite[Theorems~3.6 and~4.5]{JamjoomSiddiquiTahlawiPeralta2015}.
	The function $m_q$ is $1$-Lipschitz, and by $(a)$ we have $m_q(s e) = s$
	for $e \in \ext{B_E}$ and $s > 0$. It also gives
	$m_q(b + s r(b)) = m_q(b) + s$ for $b \in E^{-1}_q$, since
	$b + s r(b)$ corresponds to $t + s$ in $E_b \cong C(\Omega_b, \R)$.
	Also $\alpha_q(x)\le\|x\|\le1$ by approximation of $0$ by positive
	multiples of a fixed extreme point.
	Let $e \in \ext{B_E}$ and $s > \|x - e\|$. By $(b)$, $s \ge 1$. Since
	$m_q((s - 1)e + x) \ge m_q(s e) - \|x - e\| > 0$, the element
	$(s - 1)e + x$ lies in $E^{-1}_q$, so $\alpha_q(x) \le s - 1$. Hence
	$\operatorname{dist}\left(x, \ext{B_E}\right) \ge 1 + \alpha_q(x)$.

	For the reverse inequality, if $\alpha_q(x) = 1$ then
	$\operatorname{dist}\left(x, \ext{B_E}\right) \le 1 + \|x\| \le 2$. If $\alpha_q(x) < 1$,
	take $\alpha_q(x) < s < \delta < 1$ and $b \in E^{-1}_q$ with
	$\|x - b\| < s$. Then $z = x + \delta r(b)$ satisfies
	$m_q(z) \ge m_q(b) + \delta - \|x - b\| > \delta - s > 0$, so
	$z \in E^{-1}_q$ and $r(z) \in \ext{B_E}$. By $(c)$,
	\[
	\|x - r(z)\| \le \delta + \max\left\{1 - m_q(z), \|z\| - 1\right\}
	\le \delta + \max\left\{1 - \delta + s, \delta\right\} = \max\left\{1 + s, 2\delta\right\}.
	\]
	Letting $s, \delta \downarrow \alpha_q(x)$ gives
	$\operatorname{dist}\left(x, \ext{B_E}\right) \le 1 + \alpha_q(x)$. The bound on
	$\lambda(x)$ follows from \eqref{eq:lambda-general-bound}.
\end{proof}

In JBW$^*$-triples, a short argument gives the whole $\lambda$-function (cf. \cite[Theorem~4.2]{JamjoomSiddiquiTahlawiPeralta2015}).

\begin{proposition}
	\label{prop:lambda-JBW}
	Let $W \neq \left\{0\right\}$ be a real or complex JBW$^*$-triple. Then, for every
	$a \in B_W$,
	\[
	\lambda(a) = \tfrac12\bigl(1 + m_q(a)\bigr)
	= 1 - \tfrac12\operatorname{dist}\left(a, \ext{B_W}\right) \ge \tfrac12,
	\]
	and $\alpha_q(a) = 0$ if $a \notin W^{-1}_q$. In particular, $W$ has the
	uniform $\lambda$-property.
\end{proposition}

\begin{proof}
	We use that the triple product of $W$ is separately weak$^*$-continuous
	\cite[Theorem~5.7.20]{CabreraRodriguez2018}, \cite{MartinezPeralta2000}. In the real case we also use
	that $W = (W_{\C})^\tau$ for a JBW$^*$-triple $W_{\C}$ and a
	weak$^*$-continuous conjugation $\tau$ (see \cite[\S2]{PeraltaStacho}).
	
	\emph{Step 1: every tripotent $u \in W$ satisfies $u \le e$ for some complete
		tripotent $e \in W$.} The Peirce projection $P_0(u)$ is weak$^*$-continuous,
	so $W_0(u)$ is weak$^*$-closed. If $W_0(u) = \left\{0\right\}$, take $e = u$. Otherwise,
	the Krein--Milman theorem gives an extreme point $w$ of the unit ball of the
	real or complex JB$^*$-triple $W_0(u)$, which is a complete tripotent of
	$W_0(u)$ \cite[Theorems~4.2.34 and~4.2.57]{CabreraRodriguez2014}. Then $u \perp w$ and $e = u + w$
	is a tripotent with $u, w \le e$, so $u, w \in W_2(e)$. If $x \in W_0(e)$,
	the Peirce rule $\{W_2(e), W_0(e), W\} = 0$ gives $x \perp u$ and
	$x \perp w$, that is,
	$x \in W_0(u) \cap W_0(w) = \bigl(W_0(u)\bigr)_0(w) = \left\{0\right\}$. Thus $e$ is
	complete.
	
	\emph{Step 2: $\lambda(a) \ge \frac12$ and
		$\operatorname{dist}\left(a, \ext{B_W}\right) \le 1$.} Let $r = r(a) \in W$ be the
	range tripotent of $a$, the weak$^*$ limit of the odd roots
	$a^{[1/(2n-1)]}$ (computed in $W_{\C}$ in the real case; it lies in $W$
	because the odd roots do and $W$ is weak$^*$-closed in $W_{\C}$). Then
	$a \in W_2(r)$. The elements $2a - a^{[1/(2n-1)]}$ and $a - a^{[1/(2n-1)]}$
	correspond to the functions $2t - t^{1/(2n-1)}$ and $t - t^{1/(2n-1)}$ on
	$\Omega_a \subseteq (0,1]$, which take values in $[-1, 1]$.
	
	By weak$^*$
	lower semicontinuity of the norm, $\|2a - r\| \le 1$ and $\|a - r\| \le 1$.
	By Step~1, choose a complete tripotent $e \ge r$ and put $w = e - r$, so
	that $w \in W_0(r)$ and $w \perp W_2(r)$. Orthogonal elements satisfy
	$\|y + z\| = \max\left\{\|y\|, \|z\|\right\}$ \cite[Lemma~1.3]{FriedmanRusso1985}, so
	\[
	\|2a - e\| = \|(2a - r) - w\| \le 1,
	\qquad
	\|a - e\| = \|(a - r) - w\| \le 1.
	\]
	Hence $a = \frac12 e + \frac12(2a - e)$, with $e \in \ext{B_W}$ and
	$2a - e \in B_W$, and $\operatorname{dist}\left(a, \ext{B_W}\right) \le 1$.
	
	\emph{Step 3.} If $a \in W^{-1}_q$, the formula follows from
	Proposition~\ref{prop:lambda-real}$(c)$ in the real case and from the
	results recalled above in the complex case. If $a \notin W^{-1}_q$, then
	$\frac12 \le \lambda(a) \le \frac12(1 - \alpha_q(a))$ by Step~2 and
	Proposition~\ref{prop:lambda-real}$(d)$ (respectively
	\cite[Corollary~3.7]{JamjoomSiddiquiTahlawiPeralta2015}). Hence
	$\alpha_q(a) = 0$ and $\lambda(a) = \frac12 = \frac12(1 + m_q(a))$. Finally,
	$$1 = 1 + \alpha_q(a) \le \operatorname{dist}\left(a, \ext{B_W}\right) \le 1.$$
\end{proof}

\begin{example}
	\label{ex:lambda-real-CK}
	Let $K$ be a non-empty compact Hausdorff space. The extreme points of the
	unit ball of $C(K, \R)$ are the continuous functions with values in
	$\left\{-1, 1\right\}$: such functions are clearly extreme, and the converse holds by
	Lemma~\ref{lem:CKX-norm-one}. For such $e$ and
	$a \in B_{C(K,\R)}$ we have $|a(t) - e(t)| = 1 - e(t)a(t)$. If
	$0 < d = \|a - e\| < 2$ and $\lambda = 1 - \frac d2$, then
	$y = (1 - \lambda)^{-1}(a - \lambda e)$ satisfies
	$e(t)y(t) = (e(t)a(t) - \lambda)/(1 - \lambda) \in [-1, 1]$, because
	$e(t)a(t) \ge 1 - d = 2\lambda - 1$. Hence $a = \lambda e + (1 - \lambda)y$ with
	$y \in B_{C(K,\R)}$, so $\lambda(a) \ge 1 - \frac12\|a - e\|$ for every such
	$e$ (and trivially if $a = e$). Together with
	\eqref{eq:lambda-general-bound}, this gives
	\[
	\lambda(a) = 1 - \tfrac12\operatorname{dist}\left(a, \ext{B_{C(K,\R)}}\right)
	\qquad (a \in B_{C(K,\R)}).
	\]
	Now let $K = [0,1]$ and $a(t) = 2t - 1$. The only extreme points are the
	constants $\pm 1$, and $\|a \mp 1\| = 2$, so $\lambda(a) = 0$. By
	Proposition~\ref{prop:lambda-real}$(d)$, $\alpha_q(a) = 1$. In the
	complexification $C([0,1])$, the elements $a + i\varepsilon$ are invertible,
	so $\alpha_q(a) = 0$ and $\lambda(a) = \frac12$ there, by \eqref{eq:BP-lambda}.
	Thus $C([0,1], \R)$ fails the $\lambda$-property, and the functions
	$\alpha_q$ and $\lambda$ of a real JB$^*$-triple $E$ can differ from those of its
	complexification at elements that are not quasi-invertible. On $E^{-1}_q$
	they coincide, by Proposition~\ref{prop:lambda-real}.
\end{example}

\begin{remark}
	\label{rem:lambda-real}
	\begin{enumerate}[$(1)$]
		\item In the complex case, every $x \in B_E \cap E^{-1}_q$ is
		$\lambda e + (1 - \lambda)u$ with $e, u$ extreme for every
		$\lambda \in [\frac12, \frac12(1 + m_q(x))]$
		\cite[Theorem~3.4]{JamjoomSiddiquiTahlawiPeralta2015}. This fails in real
		JB$^*$-triples: for $E = \R$ and $x = t \in (0,1)$, we have $m_q(x) = t$, but
		the only such $\lambda$ are $\frac12(1 - t)$ and $\frac12(1 + t)$, since
		$\pm 1$ are the only extreme points of $B_{\R}$; so $\frac12(1 + t)$ is the
		only one in $[\frac12, \frac12(1 + t)]$.
		\item Outside $E^{-1}_q$, the equality
		$\lambda = \frac12(1 - \alpha_q)$ is open in general
		(Problem~\ref{prob:lambda-domination}).
	\end{enumerate}
\end{remark}
\newpage

\subsection{Amenable extreme points lie in the double sphere}

\begin{proposition}
	\label{prop:lambda-face}
	Let $X$ be a Banach space, let $x \in S_X$, and suppose that
	$x = \lambda e + (1 - \lambda)y$ with $0 < \lambda \le 1$,
	$e \in \ext{B_X}$ and $y \in B_X$. Then
	\[
	e \in \face_{B_X}(x) \subseteq \Sph_{_{X}}^2\left(\Sph_{_{X}}^2\left(x\right)\right).
	\]
	If, moreover, $\lambda < 1$, then also $y \in \face_{B_X}(x)$, so $y \in S_X$.
	Consequently,
	\begin{equation}\label{eq:lambda-dist-DS}
	\lambda(x) \le 1 - \tfrac12\operatorname{dist}\left(x,\ \ext{B_X} \cap
	\Sph_{_{X}}^2\left(\Sph_{_{X}}^2\left(x\right)\right)\right)
	\le 1 - \tfrac12\operatorname{dist}\left(x, \ext{B_X}\right),
	\end{equation}
	with the convention $\operatorname{dist}\left(x, \emptyset\right) = 2$. In particular,
	$\lambda(x) = 0$ if the double sphere of $x$ contains no extreme point of
	$B_X$.
\end{proposition}

\begin{proof}
	The face $\face_{B_X}(x)$ is proper, because $\|x + r x\| > 1$ for $r > 0$, so
	$0 \notin \face_{B_X}(x)$; hence $\face_{B_X}(x) \subseteq S_X$ (last part of
	Lemma~\ref{lem:maximal-faces}), and it is contained in the double sphere of
	$x$ by Proposition~\ref{prop:AW-chain}$(c)$. If $\lambda = 1$, then
	$e = x \in \face_{B_X}(x)$, and $y$ can be any point of $B_X$ (take
	$X = \R$, $x = e = 1$ and $y = 0$). If $\lambda < 1$ and $y = e$, then
	$x = e = y$. Otherwise $0 < \lambda < 1$ and $x$ lies in the open segment
	between $e$ and $y$. Explicitly, $x + \frac{\lambda}{1-\lambda}(x - e) = y$
	and $x + \frac{1-\lambda}{\lambda}(x - y) = e$, so
	$e, y \in \face_{B_X}(x)$ by Lemma~\ref{lem:CKX-minimal-face}. Since
	$\lambda \le 1 - \frac12\|x - e\|$ (see \eqref{eq:lambda-general-bound}),
	taking the supremum over all such decompositions gives
	\eqref{eq:lambda-dist-DS}.
\end{proof}

While $\lambda(x)$ optimizes the weight of some extreme point, $\rho_{_{X}}(x)$
gives the best weight common to all the points of the double sphere.

\begin{proposition}
\label{prop:common-weight}
Let $X$ be a real or complex JB$^*$-triple, or the predual of a real or complex
JBW$^*$-triple, and let $x\in S_X$.
\begin{enumerate}[$(a)$]
\item We have
\[
1-\tfrac12\rho_{_{X}}(x)
=\max\left\{t\in[0,1]:
\begin{array}{l}
x\in tz+(1-t)B_X\\
\text{for every }z\in\Sph_{_{X}}^2\left(\Sph_{_{X}}^2\left(x\right)\right)
\end{array}\right\}.
\]
\item The identity
$\face_{B_X}(x)=\Sph_{_{X}}^2\left(\Sph_{_{X}}^2\left(x\right)\right)$ holds if and
only if $\rho_{_{X}}(x)<2$, that is, if and only if the norm of $X$ is strongly
subdifferentiable at $x$.
\end{enumerate}
\end{proposition}

\begin{proof}
$(a)$ Any such $t$ gives $\|x-z\|\le2(1-t)$ for every $z$ in the double
sphere of $x$. Conversely, put
$t=1-\rho_{_{X}}(x)/2$ and let $z$ be in the double sphere of $x$. The
singleton case is trivial. In a JB$^*$-triple,
put $u=\ust(x)$. By Lemma~\ref{lem:jb-support} and
Theorem~\ref{thm:jb-eccentricity}, orthogonality gives
\[
 \|x-tz\|\le\max\left\{1-t,\beta(x)+t\right\}=1-t.
\]
In a predual, $t=m(x)$ by Theorem~\ref{thm:predual-eccentricity}.
On $W_2(s(x))$ we have $(x-tz)(p)\ge0$ for every projection $p$,
since $x(p)\ge m(x)=t$ if $p\ne0$, and $z$ is a normal state there. Thus
$\|x-tz\|=1-t$ by
\eqref{eq:normal-Jordan} and Lemma~\ref{lem:predual-DS} (also Lemma~\ref{lem:predual-real}$(c)$ over $\R$).

$(b)$ The second equivalence is
Theorem~\ref{thm:eccentricity-differentiability}$(a)$. If $\rho_{_{X}}(x)<2$, the
weight in $(a)$ is positive, so every point of the double sphere belongs to
$\face_{B_X}(x)$. The other inclusion is
Proposition~\ref{prop:AW-chain}$(c)$.
If $\rho_{_{X}}(x)=2$, choose
$z_n\in\Sph_{_{X}}^2\left(\Sph_{_{X}}^2\left(x\right)\right)$ and $f_n\in S_{X^*}$
with $\Ree f_n(x-z_n)>2-4^{-n}$ for $n\ge1$. Then
$z=\sum_{n\ge1}2^{-n}z_n$ belongs to the double sphere of $x$ by closed
convexity, but
$x\in sz+(1-s)B_X$ for $0<s\le1$ would give
\[
 4^{-n}>1-\Ree f_n(x)\ge s(1-\Ree f_n(z))
 \ge s2^{-n}(1-\Ree f_n(z_n))\ge s2^{-n}
\]
for every $n$. Thus $z\notin\face_{B_X}(x)$ by
Lemma~\ref{lem:CKX-minimal-face}.
\end{proof}

The last argument shows that, in any Banach space $X$, $\rho_{_{X}}(x)=2$ for a given $x \in S_X$ implies that
$\face_{B_X}(x)\neq\Sph_{_{X}}^2\left(\Sph_{_{X}}^2\left(x\right)\right)$.

Recall that, for tripotents $u, e$, $u \le e$ means that $e - u$ is a
tripotent orthogonal to $u$.

\begin{lemma}
	\label{lem:ext-in-DS}
	Let $E$ be a real or complex JB$^*$-triple and let $x \in S_E$, with
	$u = \ust(x) \in E^{**}$. Then
	\[
	\ext{B_E} \cap \Sph_{_{E}}^2\left(\Sph_{_{E}}^2\left(x\right)\right)
	= \left\{e \in E : \begin{array}{l}
	e \text{ is a complete tripotent of } E\\
	\text{and } u \le e \text{ in } E^{**}
	\end{array}\right\}.
	\]
	Consequently, if $\ext{B_E} \neq \emptyset$ and $\lambda(x) > 0$, then
	$u \le e$ for some complete tripotent $e$ of $E$.
\end{lemma}

\begin{proof}
	The extreme points of $B_E$ are the complete tripotents of $E$. By
	\eqref{eq:general-double-sphere-triple}, the double sphere of $x$ is
	$F_u = (u + B_{E^{**}_0(u)}) \cap E$. Let $e$ be a complete tripotent in
	$F_u$ and put $w = e - u \in E^{**}_0(u)$. Then $u \perp w$ in $E^{**}$, so
	$u + w = e = \{e,e,e\} = \{u,u,u\} + \{w,w,w\} = u + \{w,w,w\}$; thus $w$
	is a tripotent orthogonal to $u$, that is, $u \le e$. Conversely,
	if $e$ is a complete tripotent of $E$ with $u \le e$, then $w = e - u$ is a
	tripotent orthogonal to $u$. Hence $w \in E^{**}_0(u)$ and $\|w\| \le 1$,
	so $e \in F_u$. The last assertion follows from
	Proposition~\ref{prop:lambda-face}.
\end{proof}

\subsection{Spectral domination and the \texorpdfstring{$\lambda$}{lambda}-function}
\label{subsec:lambda-domination}

Outside JBW$^*$-triples, the value of $\lambda$ at the elements of the unit ball
which are not Brown--Pedersen quasi-invertible is known only in particular
cases: unital C$^*$-algebras \eqref{eq:BP-lambda}, $C(K,\R)$
(Example~\ref{ex:lambda-real-CK}), and extremally rich JB$^*$-triples, where
$\lambda = \frac12$ at these elements of the open unit ball
\cite{JamjoomPeraltaSiddiquiTahlawi2015}. We give a sufficient condition in
terms of spectral tripotents.

Let $E$ be a real or complex JB$^*$-triple and
$x \in E$. For a Borel set $D \subseteq (0, \infty)$, let $\chi_D(x)$ be the
tripotent of $E^{**}$ that corresponds to $\chi_D|_{\Omega_x}$ in the
identification of the weak$^*$-closure of $E_x$ in $E^{**}$ with
$C_0(\Omega_x)^{**}$ used in the proof of Lemma~\ref{lem:jb-support} (computed
in $E_{\C}^{**}$ in the real case; since $\chi_D$ is real-valued, it lies in
$E^{**}$). For instance, $\chi_{\left\{1\right\}}(x) = \ust(x)$ when $\|x\| = 1$.

\begin{theorem}
	\label{thm:lambda-domination}
	Let $E$ be a real or complex JB$^*$-triple, let $x \in B_E$ and
	$0 < \delta < 1$, and suppose that $\chi_{[\delta,1]}(x) \le e$ in $E^{**}$
	for some complete tripotent $e \in E$. Then
	\[
	x = \tfrac12(1 - \delta)\,e + \tfrac12(1 + \delta)\,y
	\]
	for some $y \in B_E$. In particular, $\lambda(x) \ge \frac12(1 - \delta)$.
\end{theorem}

\begin{proof}
	Assume first that $E$ is complex, and put $\lambda = \frac12(1 - \delta)$.
	In $C_0(\Omega_x)^{**}$, regarded inside $E^{**}$, let
	$w = \chi_{[\delta,1]}(x)$, and let $x_1$ and $x_2$ correspond to the
	functions $t\,\chi_{[\delta,1]}(t)$ and $t\,\chi_{(0,\delta)}(t)$, so that
	$x = x_1 + x_2$. Since the triple product there is $f\overline{g}h$, we have
	$\{w, w, x_1\} = x_1$ and $\{w, w, x_2\} = 0$, that is, $x_1 \in E^{**}_2(w)$
	and $x_2 \in E^{**}_0(w)$. The tripotent $e' = e - w$ is orthogonal to $w$,
	so $e' \in E^{**}_0(w)$. Hence
	\[
	x - \lambda e = (x_1 - \lambda w) + (x_2 - \lambda e'),
	\]
	with the first summand in $E^{**}_2(w)$ and the second one in $E^{**}_0(w)$,
	and \cite[Lemma~1.3]{FriedmanRusso1985} gives
	$\|x - \lambda e\| = \max\left\{\|x_1 - \lambda w\|, \|x_2 - \lambda e'\|\right\}$. As in
	the proof of Lemma~\ref{lem:jb-support}, the norm of a bounded Borel function
	in $C_0(\Omega_x)^{**}$ is at most its supremum, so
	\[
	\|x_1 - \lambda w\| \le \sup_{\delta \le t \le 1}|t - \lambda|
	= \max\left\{1 - \lambda, \lambda - \delta\right\} = 1 - \lambda,
	\qquad
	\|x_2 - \lambda e'\| \le \delta + \lambda = 1 - \lambda.
	\]
	Therefore $y = (1 - \lambda)^{-1}(x - \lambda e)$ lies in $B_E$, and
	$x = \lambda e + (1 - \lambda)y$. In the real case the same computation takes
	place in $E_{\C}^{**}$, where $w$, $x_1$, $x_2$ and $e$ belong to $E^{**}$.
\end{proof}

The hypothesis of Theorem~\ref{thm:lambda-domination} can be read in the
double sphere. Let $E$ and $x$ be as in that theorem, suppose that
$\Omega_x \cap [\delta, 1] \neq \emptyset$, and let
$g : [0,1] \to [0,1]$ be continuous, with $g(0) = 0$, $g = 1$ on $[\delta,1]$
and $g < 1$ on $[0,\delta)$. Then $\|g(x)\| = 1$ and
$\ust(g(x)) = \chi_{[\delta,1]}(x)$, since the odd powers $g^{2n-1}$ converge
weak$^*$ to $\chi_{[\delta,1]}$. By Lemma~\ref{lem:ext-in-DS}, the hypothesis
says exactly that the double sphere of $g(x)$ contains an extreme point of
$B_E$; by Proposition~\ref{prop:lambda-face}, this holds if
$\lambda(g(x)) > 0$.

\begin{corollary}
	\label{cor:lambda-domination}
	Let $E$ be a real or complex JB$^*$-triple with $\ext{B_E} \neq \emptyset$,
	let $x \in B_E \setminus E^{-1}_q$, and let $\delta_0(x)$ be the infimum of
	the numbers $\delta \in (0,1)$ such that $\chi_{[\delta,1]}(x)$ is majorized
	by a complete tripotent of $E$ (with $\inf\emptyset = 1$). Then
	$\alpha_q(x) \le \delta_0(x)$ and
	\[
	\tfrac12\bigl(1 - \delta_0(x)\bigr) \le \lambda(x) \le \tfrac12\bigl(1 - \alpha_q(x)\bigr)
	= 1 - \tfrac12\operatorname{dist}\left(x, \ext{B_E}\right).
	\]
	In particular, $\lambda(x) = \frac12(1 - \alpha_q(x))$ whenever
	$\delta_0(x) = \alpha_q(x)$. This is the case for every
	$x \in B_E \setminus E^{-1}_q$ if $E$ is a unital C$^*$-algebra or, for a non-empty compact Hausdorff
	space $K$, the space $C(K, \R)$.
\end{corollary}

\begin{proof}
	If $\delta' \le \delta$, then $\chi_{[\delta,1]}(x) \le \chi_{[\delta',1]}(x)$, so
	Theorem~\ref{thm:lambda-domination} gives $\lambda(x) \ge \frac12(1 - \delta)$
	for every $\delta \in (\delta_0(x), 1)$. The upper bound and the distance
	formula are \cite[Theorem~4.5 and Corollary~3.7]{JamjoomSiddiquiTahlawiPeralta2015}
	in the complex case and Proposition~\ref{prop:lambda-real}$(d)$ in the real
	case; together they give $\alpha_q(x) \le \delta_0(x)$.

	Let $A$ be a unital C$^*$-algebra, $T \in B_A \setminus A^{-1}_q$ with polar
	decomposition $T = V|T|$ in $A^{**}$, and $\alpha_q(T) < \delta < \delta' < 1$.
	By \cite[Theorem~2.2]{BrownPedersen1995}, there is $U \in \ext{B_A}$ with
	$UE_\delta = VE_\delta$, where $E_\delta = \chi_{]\delta,\infty[}(|T|)$; thus
	$VE_\delta$ is a partial isometry with $VE_\delta \le U$. In the
	triple sense, $\chi_{[\delta',1]}(T) = V\chi_{[\delta',1]}(|T|)$, which is a
	partial isometry below $VE_\delta$, so $\chi_{[\delta',1]}(T) \le U$. Hence
	$\delta_0(T) \le \alpha_q(T)$. For $C(K, \R)$, if $b$ is quasi-invertible,
	that is, $b$ has no zeros, and $\|x - b\| < \delta$, then the continuous
	function $e = b/|b|$ is an extreme point of the unit ball which coincides
	with $x/|x|$ on $\left\{|x| \ge \delta\right\}$, that is,
	$\chi_{[\delta,1]}(x) \le e$.
\end{proof}

\begin{remark}
	\label{rem:BP-approximants-in-DS}
	The extremal approximants of Brown and Pedersen lie in the double sphere.
	Let $A$ be a unital C$^*$-algebra. For $T \in S_A \setminus A^{-1}_q$, the
	extreme point $U$ in the proof of
	Corollary~\ref{cor:lambda-domination} satisfies
	$\ust(T) = V\chi_{\left\{1\right\}}(|T|) \le VE_\delta \le U$, so it lies in the double sphere
	of $T$ by Lemma~\ref{lem:ext-in-DS}; in the proof of
	\cite[Theorem~2.3]{BrownPedersen1997} it satisfies $\|T - U\| \le 1 + \delta$.
	Hence, if $\alpha_q(T) < 1$, \cite[Theorem~2.3]{BrownPedersen1997} gives
	$\operatorname{dist}\left(T, \ext{B_A}\right) = \operatorname{dist}\left(T, \ext{B_A}
	\cap \Sph_{_{A}}^2\left(\Sph_{_{A}}^2\left(T\right)\right)\right)$. For $T \in A^{-1}_q \cap S_A$ this is
	immediate, since $V = r(T) \ge \ust(T)$ is extreme and
	$\|T - V\| = 1 - m_q(T)$.
\end{remark}

Thus, for a real or complex JB$^*$-triple $E$ whose unit ball has extreme
points, the formula $\lambda = \frac12(1 - \alpha_q)$ on $B_E \setminus E^{-1}_q$
would follow from the equality $\delta_0 = \alpha_q$, a JB$^*$-triple version of \cite[Theorem~2.2]{BrownPedersen1995}
(Problem~\ref{prob:lambda-domination}).

\subsection{The \texorpdfstring{$\lambda$}{lambda}-function as a metric invariant}

We collect the cases in which \eqref{eq:lambda-general-bound} yields an
exact metric formula.

\begin{proposition}
	\label{prop:lambda-distance}
	\begin{enumerate}[$(a)$]
		\item Let $K$ be a non-empty compact Hausdorff space, and let $E$ be a
		unital C$^*$-algebra, a non-zero real or complex JBW$^*$-triple, or
		$C(K, \R)$.
		Then $\lambda(a) = 1 - \frac12\operatorname{dist}\left(a, \ext{B_E}\right)$ for
		every $a \in B_E$.
		\item Let $E$ be a real or complex JB$^*$-triple. Then
		$\lambda(a) = 1 - \frac12\operatorname{dist}\left(a, \ext{B_E}\right)$ for
		$a \in B_E \cap E^{-1}_q$.
		\item In the situations of $(a)$ and $(b)$,
		\[
		\lambda(a) = 1 - \tfrac12\operatorname{dist}\left(a,\ \left\{e \in S_E :
		\Sph_{_{E}}^2\left(\Sph_{_{E}}^2\left(e\right)\right) = \left\{e\right\}\right\}\right).
		\]
		In particular, for $a \in S_E$ the value $\lambda(a)$ depends only on the
		metric space $S_E$.
		\item Let $E$ be a real or complex JB$^*$-triple and $x \in B_E$. Then
		$x \in E^{-1}_q$ if and only if $\operatorname{dist}\left(x, \ext{B_E}\right) < 1$,
		and in that case $m_q(x) = 1 - \operatorname{dist}\left(x, \ext{B_E}\right)$.
	\end{enumerate}
\end{proposition}

\begin{proof}
	For $a \in E^{-1}_q$ with $\|a\| \le 1$, we have
	$0 < m_q(a) = \min\Omega_a \le \|a\| \le 1$. Hence
	$\max\left\{1 - m_q(a), \|a\| - 1\right\} = 1 - m_q(a)$, and
	$1 - \frac12(1 - m_q(a)) = \frac12(1 + m_q(a))$. This proves $(b)$, and the
	quasi-invertible case of $(a)$; in the real case we use
	Proposition~\ref{prop:lambda-real}. If $E$ is a unital C$^*$-algebra and
	$a \in B_E \setminus E^{-1}_q$, then
	$\operatorname{dist}\left(a, \ext{B_E}\right) = 1 + \alpha_q(a)$ and
	$1 - \frac12(1 + \alpha_q(a)) = \frac12(1 - \alpha_q(a)) = \lambda(a)$. If
	$E$ is a real or complex JBW$^*$-triple, we use
	Proposition~\ref{prop:lambda-JBW}, and for $C(K,\R)$ we use
	Example~\ref{ex:lambda-real-CK}. In the remaining cases we use the results
	recalled at the beginning of this section.

	For $(c)$, the set on the right is $\ext{B_E}$ by Corollary~\ref{cor:jb-dsp}
	(Theorem~\ref{thm:cstar} for C$^*$-algebras).

	For $(d)$, if $x \in E^{-1}_q$ then
	$\operatorname{dist}\left(x, \ext{B_E}\right) = 1 - m_q(x) < 1$, by the first paragraph.
	Conversely, if $\|x - e\| < 1$ for some $e \in \ext{B_E}$, then
	$x \in E^{-1}_q$ by \cite[Corollary~2.4]{JamjoomSiddiquiTahlawiPeralta2015}
	(Proposition~\ref{prop:lambda-real}$(b)$ in the real case).
\end{proof}

\subsection{\texorpdfstring{$\lambda$}{lambda} and \texorpdfstring{$\rho$}{rho} embrace the triple spectrum}

For a C$^*$-algebra $A$ and a JB$^*$-triple $E$, the conorm
$\gamma(a) = \inf\left(\sigma(|a|) \setminus \left\{0\right\}\right)$ of $a \in S_A$
\cite[Theorem~2.9]{FernandezPoloPeralta2018survey} and the quadratic conorm
$\gamma^q(x) = (\inf\Omega_x)^2$ of $x \in S_E$
\cite[Theorem~4.9]{FernandezPoloPeralta2018survey} see the bottom of the triple
spectrum, and $x$ is a tripotent if and only if they equal $1$
\cite[Theorems~2.10 and~4.10]{FernandezPoloPeralta2018survey}, whereas
$\rho_{_{E}}$ sees the top of $\Omega_x \setminus \left\{1\right\}$; thus
$\Omega_x \subseteq [\sqrt{\gamma^q(x)}, \rho_{_{E}}(x) - 1] \cup \left\{1\right\}$ when $x$
is not a tripotent. For $x \in E^{-1}_q$, the bottom is also seen by the
$\lambda$-function, since $m_q(x) = \min\Omega_x$.

\begin{theorem}
	\label{thm:lambda-rho}
	Let $E$ be a real or complex JB$^*$-triple and let $x \in S_E$ be an
	element that is not a complete tripotent. Then
	\[
	2\lambda(x) \le \rho_{_{E}}(x).
	\]
	If moreover $x \in E^{-1}_q$, then $\Omega_x \setminus \left\{1\right\} \neq \emptyset$,
	\[
	2\lambda(x) - 1 = \min\Omega_x = \min\left(\Omega_x \setminus \left\{1\right\}\right),
	\qquad
	\rho_{_{E}}(x) - 1 = \beta(x).
	\]
	In addition, $[2\lambda(x) - 1, \rho_{_{E}}(x) - 1]$ is the smallest closed interval
	containing $\Omega_x \setminus \left\{1\right\}$.
	
	Moreover, for a quasi-invertible element $x$, equality
	$2\lambda(x) = \rho_{_{E}}(x)$ holds if and only if $\Omega_x = \left\{t, 1\right\}$ for some
	$0 < t < 1$. This happens if and only if $x = e_1 + te_2$, where $e_1, e_2$
	are non-zero orthogonal tripotents of $E$ and $e_1 + e_2$ is complete.
	If $x\notin E^{-1}_q$, equality $2\lambda(x)=\rho_{_{E}}(x)$ holds
	exactly when $x$ is a tripotent majorized by a complete tripotent in $E$.
\end{theorem}

\begin{proof}
	Suppose first that $x \in E^{-1}_q$. Then $x$ is not a tripotent: a
	tripotent $e$ satisfies $r(e) = e$, and for $e \in E^{-1}_q$ the range
	tripotent is complete. Since $1 \in \Omega_x$, \eqref{eq:tripotent-spectrum}
	gives $\Omega_x \setminus \left\{1\right\} \neq \emptyset$. Thus
	$\rho_{_{E}}(x) = 1 + \beta(x)$ by
	Theorem~\ref{thm:jb-eccentricity}. Moreover,
	$\lambda(x) = \frac12(1 + m_q(x))$ and $m_q(x) = \min\Omega_x$, as recalled
	above (Proposition~\ref{prop:lambda-real} in the real case). The minimum $\min\Omega_x$ is not $1$, since $\Omega_x \neq \left\{1\right\}$, so
	it is also the minimum of $\Omega_x \setminus \left\{1\right\}$. This proves the two
	identities, the inequality and the statement about the interval. Equality
	means that $\min$ and $\sup$ of $\Omega_x \setminus \left\{1\right\}$ coincide, that
	is, $\Omega_x \setminus \left\{1\right\} = \left\{t\right\}$ for some $0 < t < 1$.

	If $\Omega_x = \left\{t, 1\right\}$, then $E_x \cong C(\left\{t,1\right\})$, with real-valued
	functions in the real case. The
	elements $e_1 = \chi_{\left\{1\right\}}(x)$ and $e_2 = \chi_{\left\{t\right\}}(x)$ are non-zero
	orthogonal tripotents of $E_x \subseteq E$ with $x = e_1 + te_2$, and
	$e_1 + e_2$ is the unit of $C(\Omega_x)$, that is, the range tripotent
	$r(x)$, which is complete. Conversely, let $x = e_1 + te_2$ with such
	$e_1, e_2$ and $0 < t < 1$. Then $E_x = \K e_1 \oplus \K e_2$, and
	$L(x,x)$ acts on $E_x$ as $e_1 \mapsto e_1$ and $e_2 \mapsto t^2 e_2$. So
	$\Omega_x = \left\{t, 1\right\}$, $x$ is von Neumann regular and $r(x) = e_1 + e_2$ is
	complete, that is, $x \in E^{-1}_q$.

	If $x \notin E^{-1}_q$, then $\rho_{_{E}}(x) \ge 1$ by
	Theorem~\ref{thm:jb-eccentricity}, because $x$ is not a complete tripotent.
	If $\ext{B_E} \neq \emptyset$, then
	$\lambda(x) \le \frac12(1 - \alpha_q(x)) \le \frac12$
	\cite[Corollary~3.7]{JamjoomSiddiquiTahlawiPeralta2015}
	(Proposition~\ref{prop:lambda-real}$(d)$ in the real case). Otherwise
	$\lambda(x)=0$ by convention. Thus $2\lambda(x)\le1\le\rho_{_{E}}(x)$.
	Equality forces $\rho_{_{E}}(x)=1$ and $\lambda(x)>0$, so $x$ is a
	tripotent majorized by a complete tripotent $e$ by
	Lemma~\ref{lem:ext-in-DS}. Conversely, in that case
	$\|2x-e\|=\|x-(e-x)\|=1$ by orthogonality. Hence
	$\lambda(x)\ge1/2$ and $\rho_{_{E}}(x)=1$.
\end{proof}

\begin{corollary}
	\label{cor:lambda-rho-cstar}
	Let $A$ be a unital C$^*$-algebra, or a unital real C$^*$-algebra regarded
	as a real JB$^*$-triple, and let $a \in S_A$ be invertible but not
	unitary. Then $\sigma(|a|)\setminus\left\{1\right\} \neq \emptyset$,
	\[
	2\lambda(a) - 1 = \min\sigma(|a|) = \|a^{-1}\|^{-1}
	= \operatorname{dist}\left(a, A \setminus A^{-1}\right),
	\qquad
	\rho_{_{A}}(a) - 1 = \sup\left(\sigma(|a|) \setminus \left\{1\right\}\right),
	\]
	and $\sigma(|a|) \subseteq [2\lambda(a) - 1, \rho_{_{A}}(a) - 1] \cup \left\{1\right\}$.
\end{corollary}

\begin{proof}
	If $\sigma(|a|) = \left\{1\right\}$, then $a^*a = \one$, and since $a$ is invertible,
	$a$ is unitary. Invertible elements are quasi-invertible, and an
	invertible element is not a partial isometry unless it is unitary. In the
	polar decomposition $a = V|a|$ the factor $V$ is unitary, so
	$\|a^{-1}\| = \||a|^{-1}\| = (\min\sigma(|a|))^{-1}$. Moreover,
	$a - \|a^{-1}\|^{-1}V$ is not invertible, while every $b$ with
	$\|a - b\| < \|a^{-1}\|^{-1}$ is invertible by the Neumann series; this
	gives
	\[
	\operatorname{dist}\left(a, A \setminus A^{-1}\right) = \|a^{-1}\|^{-1}.
	\]
	
	Since
	$\Omega_a = \sigma(|a|) \setminus \left\{0\right\} = \sigma(|a|)$ (see the proof of
	Corollary~\ref{cor:cstar-eccentricity}; in the real case, apply it in the complexification
	$A_{\C}$, where $\sigma(|a|)$ and $\Omega_a$ are computed),
	Theorems~\ref{thm:lambda-rho} and~\ref{thm:jb-eccentricity} give the
	remaining assertions.
\end{proof}

\begin{remark}
	\label{rem:schatten-lambda}
	Let $H$ be a Hilbert space. In the strictly convex spaces $C_p(H)$,
	$1 < p < \infty$, we have
	$\lambda(a) = \frac12(1 + \|a\|_p)$ \cite{AronLohman1987}. For complex $H$ and
	$a \in B_{C_1(H)}$, $\lambda(a) = \frac12(1 - \|a\|_1 + 2\|a\|)$
	\cite{Peralta2018lambda}, so $\lambda(a) = s_1(a)$ on the unit sphere, whereas
	in a unital C$^*$-algebra $2\lambda(a) - 1 = \min\sigma(|a|)$ at the invertible
	norm-one elements (for non-unitaries see Corollary~\ref{cor:lambda-rho-cstar}).
	Thus on the unit sphere of $C_1(H)$, $\lambda$ gives the largest
	singular value and $\rho_{_{C_1(H)}}$ determines the smallest positive one in
	finite rank. On invertible non-unitaries of norm one in $B(H)$,
	$\lambda$ gives the spectral minimum of $|a|$ and $\rho_{_{B(H)}}$ determines
	the supremum of its spectrum below $1$.
\end{remark}

\subsection{Bijections between unit spheres}

\begin{corollary}
	\label{cor:sphere-isometries-qinv}
	Let $E$ and $F$ be real or complex JB$^*$-triples with
	$\ext{B_E} \neq \emptyset$,
	and let $\Delta : S_E \to S_F$ be a bijection that preserves distance $2$ in
	both directions \eqref{eq:preserves-distance-two}. Suppose also that
	$\|\Delta(x) - \Delta(e)\| = \|x - e\|$ for all $x \in S_E$ and
	$e \in \ext{B_E}$; this holds, for instance, for every surjective isometry.
	Then $\Delta\left(\ext{B_E}\right) = \ext{B_F}$, and:
	\begin{enumerate}[$(a)$]
		\item $\Delta\left(E^{-1}_q \cap S_E\right) = F^{-1}_q \cap S_F$;
		\item $m_q(\Delta(x)) = m_q(x)$ for every $x \in S_E$, and
		$\alpha_q(\Delta(x)) = \alpha_q(x)$ for every
		$x \in S_E \setminus E^{-1}_q$;
		\item $\lambda(\Delta(x)) = \lambda(x)$ for every $x \in E^{-1}_q \cap S_E$.
		The same holds for every $x \in S_E$ if each of $E$ and $F$ is a
		C$^*$-algebra, a real or complex JBW$^*$-triple, or, for some
		non-empty compact Hausdorff space $K$, the space $C(K,\R)$.
	\end{enumerate}
	If $\Delta$ also satisfies \eqref{eq:preserves-large-distances}, then it
	preserves the interval $[2\lambda(x) - 1, \rho_{_{E}}(x) - 1]$ of
	Theorem~\ref{thm:lambda-rho} for every $x \in E^{-1}_q \cap S_E$ that is not
	a complete tripotent.
\end{corollary}

\begin{proof}
	Both spaces have the DSP (Corollary~\ref{cor:jb-dsp}), so
	$\Delta\left(\ext{B_E}\right) = \ext{B_F}$ by Corollary~\ref{cor:isometry}; in
	particular $\ext{B_F} \neq \emptyset$. By hypothesis,
	$\operatorname{dist}\left(\Delta(x), \ext{B_F}\right) = \operatorname{dist}\left(x, \ext{B_E}\right)$
	for every $x \in S_E$. Now $(a)$ and the first part of $(b)$ follow from
	Proposition~\ref{prop:lambda-distance}$(d)$, using $m_q = 0$ outside the
	quasi-invertible elements. The second part of $(b)$ follows from the
	identity $\operatorname{dist}\left(x, \ext{B_E}\right) = 1 + \alpha_q(x)$ outside the
	quasi-invertible elements of $E$, and its analogue in $F$
	\cite[Theorem~4.5]{JamjoomSiddiquiTahlawiPeralta2015}
	(Proposition~\ref{prop:lambda-real}$(d)$ in the real case), together with $(a)$.
	Part $(c)$ follows from Proposition~\ref{prop:lambda-distance}$(a)$ and~$(b)$,
	together with $(a)$. If $E$ or $F$ is a C$^*$-algebra, it is unital, because
	its unit ball has extreme points. For the last statement, let
	$x \in E^{-1}_q \cap S_E$ be not a complete tripotent. By $(a)$,
	$\Delta(x) \in F^{-1}_q \cap S_F$, and $\Delta(x)$ is not a complete tripotent,
	because $\Delta$ is injective and maps the complete tripotents of $E$, that is,
	the extreme points of $B_E$, onto those of $F$. Thus
	Theorem~\ref{thm:lambda-rho} applies to $x$ and to $\Delta(x)$, and the claim
	follows from $(c)$ and Corollary~\ref{cor:jb-tingley}$(b)$.
\end{proof}

\section{Spaces of operators}
\label{sec:operators}

For a non-zero Banach space $Y$, we study when the space $B(Y)$ of bounded
operators on $Y$ has the DSP; the Hilbert space case was settled in
Corollary~\ref{cor:LH}. Besides positive results, we construct a
two-dimensional uniformly convex and uniformly smooth space $Y$ for which
$B(Y)$ fails the DSP.

\subsection{Finite-dimensional domains}

Let $Y$ be a finite-dimensional strictly convex Banach space. The isometric
embedding
\begin{equation}\label{eq:BY-isometric-embedding}
B(Y)\rightarrow C(S_Y,Y),\qquad T \mapsto T|_{S_Y},
\end{equation}
places $B(Y)$ in the framework of Subsection~\ref{sec:contact}, with contact
sets
\[
M_T = \left\{y \in S_Y : \|T(y)\| = 1\right\} \neq \emptyset
\]
for $T\in S_{B(Y)}$; by Lemma~\ref{lem:contact-first-sphere},
$R\in\Sph_{_{B(Y)}}^2\left(T\right)$ if and only if $R(y)=-T(y)$ for some
$y\in M_T$.

\begin{proposition}[Contact formula for $B(Y)$]
	\label{prop:BY-exact}
	Let $Y$ be a finite-dimensional strictly convex Banach space. Then, for
	every $T\in S_{B(Y)}$,
	\begin{equation}
		\label{eq:BY-exact}
		\Sph_{_{B(Y)}}^2\left(\Sph_{_{B(Y)}}^2\left(T\right)\right)
		={\left\{T\right\}'}_{\prime}
		=
		\left\{A\in B_{B(Y)}:A|_{M_T} = T|_{M_T}\right\}.
	\end{equation}
	The set on the right is contained in $S_{B(Y)}$.
	
	Moreover,
	$\Sph_{_{B(Y)}}^2\left(\left\{-\varphi\right\}_{\prime}\right)=\left\{\varphi\right\}_{\prime}$ for every
	$\varphi\in\ext{\left\{T\right\}'}$.
\end{proposition}

\begin{proof}
	We only need to verify the contact-separator property \eqref{eq:contact-separator}.  Let $A\in S_{B(Y)}$, fix
	$y\in M_T$, and suppose that $A(y)\neq T(y)$.  Choose $f\in S_{Y^*}$ with
	$f(y)=1$, and define
	\[
	R_y(x)=-f(x)T(y)\qquad(x\in Y).
	\]
	Then $R_y(y)=-T(y)$ and $R_y\in S_{B(Y)}$.  We claim that
	$\|A-R_y\|<2$.  Otherwise, since $Y$ is finite-dimensional, norm attainment would
	give $z\in S_Y$ such that
	\[
	2=\|(A-R_y)(z)\|=\|A(z)+f(z)T(y)\|
	\leq\|A(z)\|+|f(z)|\leq2.
	\]
	Thus $\lambda=f(z)$ is unimodular, and $\overline\lambda z \in \left\{f\right\}_\prime = \left\{y\right\}$
	by strict convexity, so $z=\lambda y$ and $2=\|A(y)+T(y)\|$. Strict convexity
	would give $A(y)=T(y)$, contrary to our choice of $y$.
	Hence $R_y$ is the required contact separator for \eqref{eq:contact-separator}, and
	Proposition~\ref{prop:contact-separators} proves all the assertions.
\end{proof}

\begin{corollary}
	\label{cor:BY-criterion}
	Let $Y$ be a finite-dimensional strictly convex Banach space. Then
	$B(Y)$ has the double sphere property if and only if, for every
	$T\in\ext{B_{B(Y)}}$, the only operator $A\in B(Y)$ satisfying
	\[
	\|A\|\leq1
	\quad\hbox{and}\quad
	A(y)=T(y)\quad\hbox{for every }y\in M_T
	\]
	is $T$ itself. In other words, $B(Y)$ has the DSP if and only if
	\begin{equation}\label{eq:BY-extreme-implication}
		T\in\ext{B_{B(Y)}} \quad \Longrightarrow \quad \left\{A\in B_{B(Y)}: A|_{M_T}=T|_{M_T}\right\}=\left\{T\right\}.
	\end{equation}
\end{corollary}

\begin{proof}
	By Proposition~\ref{prop:BY-exact}, the implication
	\[
	T\in\ext{B_{B(Y)}} \; \Longrightarrow \; \Sph_{_{B(Y)}}^2\left(\Sph_{_{B(Y)}}^2\left(T\right)\right) = \left\{T\right\}
	\]
	is equivalent to \eqref{eq:BY-extreme-implication}.
\end{proof}

\begin{corollary}
	\label{cor:LY-findim}
	Let $Y$ be a finite-dimensional strictly convex Banach space. Suppose
	that every $T\in\ext{B_{B(Y)}}$ satisfies
	$\operatorname{span}\left(M_T\right)=Y$. Then $B(Y)$ has the double sphere property.
\end{corollary}

\begin{proof}
	If $T$ is extreme, every operator $A \in \Sph_{_{B(Y)}}^2\left(\Sph_{_{B(Y)}}^2\left(T\right)\right)$
	agrees with $T$ on
	$M_T$ by Proposition~\ref{prop:BY-exact}, and hence on $Y$.
\end{proof}

Even for very regular two-dimensional spaces $Y$, an extreme contraction need
not be determined by its values on $M_T$.

\begin{theorem}
	\label{thm:BY-counterexample}
	Over each scalar field $\K\in\left\{\R,\C\right\}$ there is a two-dimensional
	uniformly convex and uniformly smooth Banach space $Y$ for which $B(Y)$
	does not have the DSP.
\end{theorem}

\begin{proof}
	We construct an extreme contraction $T$ with $\operatorname{span}\left(M_T\right)$
	one-dimensional, and a rank-one $A \neq T$ with $A|_{M_T} = T|_{M_T}$. Along
	a line through $M_T$, $T$ loses norm like $r^4$, while any perturbation
	$T \pm H$ with $H \neq 0$ gains a term of order $r^2$. Fix $0<\theta<1$ and, on $Y = \K^2$, let
	\[
	R=\tfrac1{\sqrt2}
	\begin{pmatrix}
		1&-1\\
		1& 1
	\end{pmatrix},
	\qquad T=\theta R,
	\qquad \phi(s,t)=s,
	\]
	and define
	\begin{equation}
		\label{eq:BY-norm}
		\|z\|_Y=
		\left(\sum_{n=0}^{\infty}|\phi(T^nz)|^4\right)^{\frac14}
		\qquad(z\in\K^2).
	\end{equation}
	Since $R$ is Euclidean-unitary, the series converges, and
	$z\mapsto(\phi(T^nz))_{n\geq0}$ is an injective linear map into $\ell_4$
	($\phi(z)=\phi(T(z))=0$ implies $z=0$), so $\|\cdot\|_Y$ is a strictly convex
	norm. Put $e_1 = (1,0)$ and $e_2 = (0, 1)$.
	
	Let $Q(z)={\|z\|_Y}^4$. Since $R^4=-\one$, grouping the terms of the series
	modulo $4$ gives
	\begin{equation}
		\label{eq:BY-Q}
		Q(s,t)=
		\frac{|s|^4+\frac{\theta^4}{4}|s-t|^4+\theta^8|t|^4
			+\frac{\theta^{12}}4|s+t|^4}{1-\theta^{16}}.
	\end{equation}
	The series \eqref{eq:BY-norm} also gives the shift identity
	\begin{equation}
		\label{eq:BY-shift}
		Q(T(z))=Q(z)-|\phi(z)|^4 \qquad(z\in\K^2).
	\end{equation}
	Hence $\|T\| = 1$, and $T$ attains its norm exactly at
	\begin{equation}
		\label{eq:BY-MT}
		M_T=S_Y\cap\ker\phi = \T \tfrac{e_2}{\|e_2\|_Y} \neq \emptyset,
	\end{equation}
	where $\T = \left\{\lambda \in \K : |\lambda| = 1\right\}$.
	
	We show that $T \in \ext{B_{B(Y)}}$. Suppose
	$T=\frac{T_1+T_2}{2}$, with $\|T_1\|,\|T_2\|\leq1$, and put
	$H=\frac{T_1-T_2}{2}$. Applying \eqref{eq:BY-shift} at $z = e_2$, we have
	$\|T(e_2)\|_Y=\|e_2\|_Y$; since $T(e_2)$ is the midpoint of $T_1(e_2)$ and
	$T_2(e_2)$, which lie in the closed ball of radius $\|e_2\|_Y$, strict
	convexity gives $T_1(e_2)=T_2(e_2)$, that is, $H(e_2)=0$. Write
	\[
	h=H(e_1),\qquad t_1=T(e_1),\qquad t_2=T(e_2).
	\]
	For every $r\in\R$, contractivity of $T\pm H$ and
	\eqref{eq:BY-shift} yield
	\[
	Q\bigl(t_2+r(t_1\pm h)\bigr) = Q\bigl((T\pm H)(e_2 + re_1)\bigr)
	\leq Q(e_2+re_1) =Q(t_2+rt_1)+r^4.
	\]
	Hence, by \eqref{eq:BY-Q}, the functions
	\[
	p_\pm(r)=Q\bigl(t_2+r(t_1\pm h)\bigr)-Q(t_2+rt_1)-r^4
	\]
	are real polynomials which are non-positive and vanish at $0$; hence
	$p_\pm'(0)=0$ and $p_\pm''(0)\leq0$.
	
	Writing $D^2Q(x)[v,w]$ for the second derivative of $Q$ on the underlying
	real space, $p_\pm''(0) =D^2Q(t_2)[t_1\pm h,t_1\pm h]-D^2Q(t_2)[t_1,t_1]$, and
	adding $p_+''(0)\leq0$ and $p_-''(0)\leq0$ gives
	\begin{equation}
		\label{eq:BY-hessian-ineq}
		2D^2Q(t_2)[h,h]\leq0.
	\end{equation}
	On the other hand, for $\alpha,\beta\in\K$, direct differentiation gives
	\[
	\left.\frac{d^2}{dr^2}|\alpha+r\beta|^4\right|_{r=0}
	=4|\alpha|^2|\beta|^2
	+8\bigl(\Ree(\overline\alpha\beta)\bigr)^2.
	\]
	Write $h=(h_1,h_2)$ and recall that
	$t_2=\frac{\theta}{\sqrt2}(-1,1)$. Each term in
	\eqref{eq:BY-Q} has non-negative second derivative in every real
	direction. Keeping only the contributions of $|s|^4$ and
	$\theta^8|t|^4$ gives
	\begin{equation}\label{eq:BY-Hess-series}
		D^2Q(t_2)[h,h]
		\geq\frac{2\theta^2}{1-\theta^{16}}
		\left(|h_1|^2+\theta^8|h_2|^2\right) \geq 0.
	\end{equation}
	Thus \eqref{eq:BY-hessian-ineq} and \eqref{eq:BY-Hess-series}
	force $h=0$, over either scalar field, and hence
	$H=0$. This proves that $T$ is extreme in $B_{B(Y)}$.
	
	Let $x= e_2/\|e_2\|_Y \in M_T$, choose $f\in S_{Y^*}$ with $f(x)=1$, and put
	$A(z)=f(z)T(x)$. Then $\|A\|=1$, $A$ agrees with $T$ on $M_T$ by
	\eqref{eq:BY-MT}, and $A\neq T$ since $A$ has rank one. By
	Proposition~\ref{prop:BY-exact}, $A$ lies in the double sphere of $T$, and
	$B(Y)$ fails the DSP. Finally, $Q$ is a positive quartic polynomial, so
	$\|\cdot\|_Y$ is $C^\infty$ away from $0$; in finite dimensions this, together
	with strict convexity, gives uniform smoothness and uniform convexity.
\end{proof}

\begin{remark}
	As for the disk algebra $A(\D)$, the obstruction is that an extreme point is not
	determined by its values on its contact set: condition~$(i)$ of
	Proposition~\ref{prop:sufficient} fails, while $(ii)$ holds by
	Propositions~\ref{prop:disk-algebra-contact} and~\ref{prop:BY-exact}.
\end{remark}

\begin{proposition}
	\label{prop:Lellpn}
	The following spaces of operators have the double sphere property:
	\begin{enumerate}[$(i)$]
		\item $B(\ell_2^n(\K))$ for every $n\geq1$ and
		$\K\in\left\{\R,\C\right\}$;
		\item $B(\ell_p^2(\R))$ for every $1<p<\infty$.
	\end{enumerate}
\end{proposition}

\begin{proof}
	Part $(i)$ is a particular case of Corollary~\ref{cor:LH}.

	For $(ii)$, let $p\neq2$, write $\psi \otimes y$ for the operator
	$z\mapsto \psi(z)y$, and $e_1=(1,0)$, $e_2=(0,1)$. The classification in \cite[Theorem~2.2(iv)]{BandyopadhyayRoy1994}
	says that every operator $T \in \ext{B_{B(\ell_p^2(\R))}}$ satisfies one
	of the following:
	\begin{enumerate}[$(a)$]
		\item $T$ attains its norm at two linearly independent vectors;
		\item $p>2$ and $T=\pi_i\otimes y$, where $y\in S_{\ell_p^2}$, both coordinates of
		$y$ are non-zero and $\pi_i$ is the map
		$\pi_i(z_1,z_2)=z_i$;
		\item $p<2$ and $T=\varphi_x\otimes e_j$, where $x\in S_{\ell_p^2}$,
		both coordinates of $x$ are non-zero and
		$\varphi_x$ is the unique (by smoothness) norming functional of $x$.
	\end{enumerate}

	In case $(a)$, $M_T$ spans $\ell_p^2$, so \eqref{eq:BY-extreme-implication}
	holds. Let $R_1(z_1,z_2)=(z_1,-z_2)$ and $R_2(z_1,z_2)=(-z_1,z_2)$. In
	$(b)$, $M_T=\left\{\pm e_i\right\}$. Let $A \in B_{B(\ell_p^2(\R))}$ agree with $T$
	on $M_T$.
	Then $A\circ R_i$ is a contraction and
	\[
	T=\tfrac12(A+A\circ R_i).
	\]
	Extremality of $T$ gives $A=T$.

	In case $(c)$, the strict convexity of $\ell_p^2(\R)$ implies that
	$\left\{\varphi_x\right\}_\prime = \left\{x\right\}$, therefore $M_T=\left\{\pm x\right\}$.
	If $A \in B_{B(\ell_p^2(\R))}$ agrees
	with $T$ on $M_T$, we have $A(x)=T(x)=e_j$, so
	$A^*(\pi_j)(x) = \pi_j(A(x)) = 1$, and thus $A^*(\pi_j)$ is a norming functional for $x$. Smoothness
	of $\ell_p^2$ gives $A^*(\pi_j)=\varphi_x$, hence
	\[
	T=\tfrac12(A+R_j\circ A).
	\]
	Again extremality gives $A=T$, and Corollary~\ref{cor:BY-criterion} applies.
\end{proof}

\subsection{Operators on \texorpdfstring{$\ell_1(\Gamma)$ and $\ell_\infty(\Gamma)$}{l1 and linfty}}

\begin{lemma}
	\label{lem:operator-identifications}
	Let $Z$ be a Banach space and $\Gamma \ne \emptyset$. There are
	isometric isomorphisms
	\[
	B(\ell_1(\Gamma), Z) \cong \ell_\infty(\Gamma, Z),
	\qquad
	B(Z, \ell_\infty(\Gamma)) \cong \ell_\infty(\Gamma, Z^*),
	\]
	given by $T \mapsto (T(e_\gamma))_{\gamma}$ and
	$T \mapsto (\pi_\gamma \circ T)_{\gamma}$ respectively, where
	$\pi_\gamma$ is the $\gamma$-th coordinate on
	$\ell_\infty(\Gamma)$.
\end{lemma}

\begin{proof}
	This follows from $\|T\| = \sup_\gamma \|T(e_\gamma)\|$ for
	$T : \ell_1(\Gamma) \to Z$ and $\|T\| = \sup_\gamma \|\pi_\gamma \circ T\|$ for
	$T : Z \to \ell_\infty(\Gamma)$.
\end{proof}

By Corollary~\ref{cor:ellp-vector}, if $Z \neq \left\{0\right\}$, then
$B(\ell_1(\Gamma), Z)$ has the DSP if and only if $Z$ has it, and
$B(Z, \ell_\infty(\Gamma))$ has the DSP if and only if $Z^*$ has it. Thus we obtain the following two results.

\begin{proposition}
	\label{prop:Lell1}
	Let $\Gamma$ be a non-empty set. Then $B(\ell_1(\Gamma))$ has the double
	sphere property.
\end{proposition}

\begin{proof}
	By Lemma~\ref{lem:operator-identifications},
	$B(\ell_1(\Gamma)) \cong \ell_\infty(\Gamma, \ell_1(\Gamma))$, which has the DSP
	by Corollary~\ref{prop:L1} and Corollary~\ref{cor:ellp-vector}.
\end{proof}

\begin{proposition}
	\label{prop:Lellinfty}
	Let $\Gamma$ be a non-empty set. Then $B(\ell_\infty(\Gamma))$ has the double
	sphere property.
\end{proposition}

\begin{proof}
	The space $\ell_\infty(\Gamma)$ is a commutative C$^*$-algebra (a real
	JB$^*$-triple in the real case), so $\ell_\infty(\Gamma)^*$ is the predual of
	the JBW$^*$-triple $\ell_\infty(\Gamma)^{**}$ and has the DSP by
	Theorem~\ref{thm:JBW-predual}. By Lemma~\ref{lem:operator-identifications},
	$B(\ell_\infty(\Gamma)) \cong \ell_\infty(\Gamma, \ell_\infty(\Gamma)^*)$, and
	Corollary~\ref{cor:ellp-vector} applies.
\end{proof}

\section{The uniform double sphere property}
\label{sec:udsp}

We now ask whether the separation provided by the DSP admits a gap below $2$
depending only on the distance from the extreme point.

\begin{definition}
	\label{def:udsp}
	Let $X$ be a non-zero Banach space. We say that $X$ has the \emph{uniform
	double sphere property} (UDSP) if for every $0<\varepsilon\le2$ there
	exists a modulus $\delta = \delta(\varepsilon) > 0$ such that
	\[
	\text{whenever } e \in \ext{B_X}, \qquad a \in B_X, \qquad \|a - e\| \ge \varepsilon,
	\]
	there exists $v \in \Sph_{_{X}}^2\left(e\right)$ with $\|a - v\| \le 2 - \delta$.
\end{definition}

\begin{remark}
	We allow $a \in B_X$ rather than $a \in S_X$ because this permits pointwise
	estimates in vector-valued spaces, where $A \in S_{L_\infty(\mu,X)}$ only
	gives $A(t) \in B_X$ a.e.
\end{remark}

\begin{remark}
	\label{rem:udsp-implies-dsp}
	The UDSP implies the DSP: if $e \in \ext{B_X}$ and $a \neq e$ lies in the
	double sphere of $e$, the UDSP with $\varepsilon = \|a - e\|$ gives
	$v\in\Sph_{_{X}}^2\left(e\right)$ with $\|a-v\|<2$, a contradiction.
	There is also a necessary condition on the extreme points. If
	$e\in\ext{B_X}$, $a,b\in B_X$ and $\|a-e\|\ge\varepsilon$,
	choose $v$ as in Definition~\ref{def:udsp}. Then
	\[
	 2=\|e-v\|\le\left\|e-\frac{a+b}{2}\right\|
	  +\frac{\|a-v\|+\|b-v\|}{2}
	 \le\left\|e-\frac{a+b}{2}\right\|+2-\frac{\delta(\varepsilon)}2 .
	\]
	Thus $\ext{B_X}$ is norm closed. Indeed, if $e_n\in\ext{B_X}$
	converges to $(a+b)/2$, the estimate forces $e_n\to a$, so $a=b$.
\end{remark}

Even in dimension three the DSP need not imply the UDSP
(Proposition~\ref{prop:3d}).

\subsection{Uniform convexity}

Recall that a Banach space $X$ is \emph{uniformly convex} if for every
$\varepsilon > 0$ there is $\eta > 0$ such that for all $x, y \in B_X$ with
$\|x - y\| \ge \varepsilon$ we have $\bigl\|\tfrac{x+y}{2}\bigr\| \le
1 - \eta$; for $0<\varepsilon\le2$, the largest such $\eta$ is the
\emph{modulus of convexity}
\[
\eta_X(\varepsilon) = \inf\,\left\{1 - \bigl\|\tfrac{x+y}{2}\bigr\| :
x, y \in B_X,\ \|x - y\| \ge \varepsilon\right\}.
\]

\begin{proposition}
	\label{prop:uc-implies-udsp}
	Every uniformly convex Banach space $X$ has the UDSP, with modulus
	$\delta(\varepsilon) = 2\eta_X(\varepsilon)$, where $\eta_X$ is the
	modulus of convexity of $X$.
\end{proposition}

\begin{proof}
	Uniformly convex spaces are strictly convex, so
	$\Sph_{_{X}}^2\left(e\right) = \left\{-e\right\}$ for every $e \in S_X$. Let $a \in B_X$ and
	$e \in S_X$ with $\|a - e\| \ge \varepsilon$. Uniform convexity gives
	$\bigl\|\tfrac{a+e}{2}\bigr\| \le 1 - \eta_X(\varepsilon)$, so taking
	$v = -e \in \Sph_{_{X}}^2\left(e\right)$, we arrive at
	\[
	\|a - v\| = \|a + e\| \le 2 - 2\eta_X(\varepsilon). \qedhere
	\]
\end{proof}

\begin{proposition}
	\label{prop:udsp-iff-uc}
	Let $X$ be strictly convex. Then $X$ has the UDSP if and only if $X$ is
	uniformly convex.
\end{proposition}

\begin{proof}
	The $(\Leftarrow)$ implication is Proposition~\ref{prop:uc-implies-udsp}. Conversely,
	suppose that $X$ is strictly convex (so that $\ext{B_X} = S_X$) and it satisfies the UDSP. Since
	$\Sph_{_{X}}^2\left(e\right) = \left\{-e\right\}$, the UDSP says that for every $\varepsilon > 0$
	there is $\delta(\varepsilon) > 0$ such that
	$\|a - e\| \ge \varepsilon$ (with $a \in B_X$, $e \in S_X$) implies
	$\|a + e\| \le 2 - \delta(\varepsilon)$. Applying this to $x, y \in S_X$
	with $\|x - y\| \ge \varepsilon$ gives
	$\bigl\|\tfrac{x+y}{2}\bigr\| \le 1 - \tfrac{1}{2}\delta(\varepsilon)$,
	so $X$ is uniformly convex (by \cite[Theorem~5.2.5]{Megginson1998}, it is enough to check pairs of points of $S_X$).
\end{proof}

\begin{remark}
	Notice that, without strict convexity, the UDSP is genuinely weaker than uniform
	convexity: $C(K)$ and $L_\infty(\mu)$ have the UDSP
	(Proposition~\ref{prop:CK-udsp} and Corollary~\ref{cor:Linfty-udsp}). The UDSP
	may be understood as a relaxation of uniform convexity adapted to the
	antipodal geometry of extreme points.
\end{remark}

\subsection{Real finite-dimensional polyhedral spaces}

\begin{proposition}
	\label{prop:poly-udsp}
	Every finite-dimensional real polyhedral Banach space has the UDSP.
\end{proposition}

\begin{proof}
	The set $\ext{B_X}$ is finite. Fix $0<\varepsilon\le2$ and
	$e \in \ext{B_X}$, and let
	$K_e(\varepsilon) = \left\{a \in B_X : \|a - e\| \ge \varepsilon\right\}$, a compact
	set. The function $a \mapsto \operatorname{dist}\left(a, \Sph_{_{X}}^2\left(e\right)\right)$ is
	continuous, and it is $< 2$ on $K_e(\varepsilon)$: the value $2$ forces
	$\|a\| = 1$ and, since $\Sph_{_{X}}^2\left(e\right)$ is compact,
	$a \in \Sph_{_{X}}^2\left(\Sph_{_{X}}^2\left(e\right)\right) = \left\{e\right\}$
	(Proposition~\ref{prop:polyhedral}). Hence its maximum on
	$K_e(\varepsilon)$ is $2 - \delta_e(\varepsilon)$ with
	$\delta_e(\varepsilon) > 0$, and
	$\delta(\varepsilon) = \min_{e \in \ext{B_X}} \delta_e(\varepsilon)$ is a
	modulus for the UDSP.
\end{proof}

\subsection{Explicit moduli for classical spaces}

\begin{proposition}
	\label{prop:hilbert-udsp}
	Let $H \neq \left\{0\right\}$ be a complex or real Hilbert space.
	For $0<\varepsilon\le 2$, $H$ has the UDSP with
	$\delta_H(\varepsilon) = 2 - \sqrt{4 - \varepsilon^2}$, and this modulus is optimal in
	real dimension at least two.
\end{proposition}

\begin{proof}
 	By the parallelogram law, we have $\eta_H(\varepsilon) = 1 - \sqrt{1 - \varepsilon^2/4}$,
 	so Proposition~\ref{prop:uc-implies-udsp} gives the modulus $\delta_H$.
	To see optimality when $\dim_{\R}(H)\geq2$, regard $H$ as a real Hilbert
	space (with inner product $\Ree\langle\cdot,\cdot\rangle$ in the
	complex case), choose orthonormal vectors $e,u \in S_H$
	and put
	\[
	c=1-\frac{\varepsilon^2}{2},
	\qquad
	a=ce+\sqrt{1-c^2}\,u.
	\]
	Then $a\in S_H$, $\|a-e\|=\varepsilon$, and
	$\|a+e\|=\sqrt{4-\varepsilon^2}$. Since $-e$ is the only antipode of
	$e$, any modulus $\delta$ must satisfy
	$\sqrt{4-\varepsilon^2}\leq2-\delta(\varepsilon)$, so $\delta_H$ is optimal.
\end{proof}

\begin{proposition}
	\label{prop:lp-udsp}
	Let $1 < p < \infty$, let $\Gamma$ be a non-empty set, and let
	$(\Omega, \Sigma, \mu)$ be a measure space with $L_p(\mu)\neq\left\{0\right\}$.
	Then $\ell_p(\Gamma)$ and $L_p(\mu)$ have the UDSP.
\end{proposition}

\begin{proof}
	These spaces are uniformly convex \cite[Theorem~5.2.11]{Megginson1998}, so
	Proposition~\ref{prop:uc-implies-udsp} gives twice the corresponding
	modulus of convexity as an admissible modulus.
\end{proof}

\begin{proposition}
	\label{prop:CK-udsp}
	Let $K$ be a non-empty compact Hausdorff space. For $0<\varepsilon\le 2$,
	$C(K)$ has the UDSP, with
	$\delta(\varepsilon) = 2 - \sqrt{4 - \varepsilon^2}$ in the complex
	case and $\delta(\varepsilon) = \varepsilon$ in the real case.
\end{proposition}

\begin{proof}
	We treat the complex case. The extreme points of $B_{C(K)}$ are the functions $e$ with
	$|e(t)| = 1$ everywhere. Let $e \in \ext{B_{C(K)}}$ and $a \in B_{C(K)}$ with
	$\|a - e\|_\infty \ge \varepsilon$. If $\varepsilon = 2$, then
	$\|a - e\|_\infty = 2$ and $\|a\|_\infty = 1$, so 
	$a \in \Sph_{_{C(K)}}^2\left(e\right)$; taking $v = a$ gives
	$\|a - v\|_\infty = 0$, and we have nothing to prove. Assume therefore
	$\varepsilon < 2$, so that $M := \sqrt{4 - \varepsilon^2} > 0$. By
	compactness there is $t_0 \in K$ with $|a(t_0) - e(t_0)| \ge \varepsilon$,
	so the parallelogram law
	\[
	|a(t_0) + e(t_0)|^2 + |a(t_0) - e(t_0)|^2 = 2|a(t_0)|^2 + 2|e(t_0)|^2 \le 4
	\]
	gives $|a(t_0) + e(t_0)| \le M$. Define
	\[
	\varphi(t) = \min\left\{1, \tfrac{M}{|a(t) + e(t)|}\right\},
	\]
	with $\varphi(t) = 1$ also
	when $a(t) + e(t) = 0$, and let
	$v(t) = (1 - \varphi(t)) a(t) - \varphi(t) e(t)$. Then $v$ is
	continuous, $\|v\|_\infty \le 1$ ($v(t)$ is a convex combination
	of $a(t)$ and $-e(t)$), and $\varphi(t_0) = 1$ gives $v(t_0) = -e(t_0)$,
	so $\|v - e\|_\infty = 2$ and $v \in \Sph_{_{C(K)}}^2\left(e\right)$. Finally
	$a(t) - v(t) = \varphi(t)(a(t) + e(t))$, so
	$|a(t) - v(t)| \le M$ for all $t$ and thus $\|a - v\|_\infty \le M = \sqrt{4 -
		\varepsilon^2}$.
	
	The real case follows the same argument with $M=2-\varepsilon$
	when $\varepsilon<2$, using the inequality
	$|a(t_0) + e(t_0)| = 2 - |a(t_0) - e(t_0)| \le 2 - \varepsilon$, which
	holds because $e(t_0) = \pm 1$ and $a(t_0) \in [-1,1]$.
\end{proof}

\begin{corollary}
	\label{cor:Linfty-udsp}
	Let $\Gamma \ne \emptyset$, and let $\mu$ be a measure with
	$L_\infty(\mu) \ne \left\{0\right\}$. Then $\ell_\infty(\Gamma)$ and $L_\infty(\mu)$
	have the UDSP, with the moduli of Proposition~\ref{prop:CK-udsp}:
	$\delta(\varepsilon) = 2 - \sqrt{4 - \varepsilon^2}$ in the complex case
	and $\delta(\varepsilon) = \varepsilon$ in the real case.
\end{corollary}

\begin{proof}
	By the Gelfand representation, $\ell_\infty(\Gamma)$ and $L_\infty(\mu)$
	are isometric to spaces $C(K)$, and their real versions to $C(K,\R)$;
	surjective linear isometries preserve the UDSP and its modulus
	(Lemma~\ref{lem:iso-invariance}).
\end{proof}

\begin{lemma}
	\label{lem:K-oplus1-Z}
	Let $0<\varepsilon\le 2$, let $Z$ be a Banach space, let
	$X = \K \oplus^{\ell_1} Z$, write $\|\cdot\|_1$ for the norm of $X$, and let
	$e = (1, 0)$. Then for every $a \in B_X$ with
	$\|a - e\|_1 \ge \varepsilon$ there is $v \in \Sph_{_{X}}^2\left(e\right)$ with
	$\|a - v\|_1 \le 2 - \delta(\varepsilon)$,
	where $\delta(\varepsilon) = \varepsilon$ in the real case and
	$\delta(\varepsilon) = 2 - \sqrt{4 - \varepsilon^2}$ in the complex
	case.
\end{lemma}

\begin{proof}
	Write $a = (\alpha, z) \in B_X$, so $|\alpha| + \|z\|_Z \le 1$, put
	$s = \|z\|_Z$, and assume
	$\|a - e\|_1 = |\alpha - 1| + s \ge \varepsilon$.
	The element $v = (s - 1,\, z)$ satisfies
	$\|v\|_1 = (1 - s) + s = 1$ and
	$\|v - e\|_1 = (2 - s) + s = 2$, thus
	$v \in \Sph_{_{X}}^2\left(e\right)$, and
	\[
	\|a - v\|_1 = |\alpha - (s - 1)| = |\alpha + 1 - s|.
	\]
	In the real case $|\alpha| \le 1 - s$ gives $\alpha + 1 - s \ge 0$, so
	\[
	\|a - v\|_1 = \alpha + 1 - s
	= 2 - (1 - \alpha + s) = 2 - \|a - e\|_1
	\le 2 - \varepsilon.
	\]
	In the complex case put $r=1-s$. Since $|\alpha|\le r$ and
	$|\alpha-1|+s\le|\alpha-r|+2s$, the Euclidean triangle inequality
	and the parallelogram law give
	\[
	 \sqrt{\|a-v\|_1^2+\|a-e\|_1^2}
	 \le\sqrt{|\alpha+r|^2+|\alpha-r|^2}+2s\le 2r+2s=2 .
	\]
	This proves the required estimate.
\end{proof}

\begin{proposition}
	\label{prop:ell1-udsp}
	Let $\Gamma$ be a non-empty set and let $(\Omega, \Sigma, \mu)$ be a measure
	space with $L_1(\mu)\ne\left\{0\right\}$. Then $\ell_1(\Gamma)$ and $L_1(\mu)$
	have the UDSP (the latter trivially if $\ext{B_{L_1(\mu)}} = \emptyset$). The moduli are those of
	Lemma~\ref{lem:K-oplus1-Z}.
\end{proposition}

\begin{proof}
	Since $\ell_1(\Gamma)$ is $L_1$ of the counting measure, consider $L_1(\mu)$.
	By Lemma~\ref{lem:iso-invariance} we may assume that the extreme point is
	$e = \frac{\chi_A}{\mu\left(A\right)}$ with $A$ an atom of finite measure
	(see the paragraph before Corollary~\ref{prop:L1}), and
	$L_1(\mu) \cong \K \oplus^{\ell_1} L_1(\mu|_{\Omega \setminus A})$ with
	$e \equiv (1,0)$, so Lemma~\ref{lem:K-oplus1-Z} applies.
\end{proof}

\subsection{Matrix algebras}

Perhaps unexpectedly, the matrix algebras have the UDSP with a modulus that
does not depend on the dimension.

\begin{proposition}
	\label{prop:matrix-udsp}
	For $0 < \varepsilon \le 2$, put
	$\eta(\varepsilon) = \min\left\{\frac{\varepsilon^2}{2},\, 1\right\}$ and
	$\delta(\varepsilon) = 2 - \sqrt{4 - \eta(\varepsilon)^2}$. Then for every
	$n$, every unitary $u \in M_n(\C)$, and every $a \in B_{M_n(\C)}$ with
	$\|a - u\| \ge \varepsilon$, we can find
	$v \in \Sph_{_{M_n(\C)}}^2\left(u\right)$ with
	$\|a - v\| \le 2 - \delta(\varepsilon)$. Thus the matrix algebras
	$M_n(\C)$ have the uniform double sphere property with a modulus
	$\delta(\varepsilon)$ independent of $n$.
\end{proposition}

\begin{proof}
	Multiplying on the left by $u^*$ reduces the problem to $u=\one$.
	Let us write $h=\Ree a$, $k=\frac{a-a^*}{2i}$ and $c=1-\eta(\varepsilon)$.
	Since $(a-\one)^*(a-\one)\le 2(\one-h)$, we have
	$\min\sigma(h)\le 1-\varepsilon^2/2\le c$.
	Thus $p=\chi_{(-\infty,c]}(h)\ne0$. Put $q=\one-p$ and
	$v=-p+qaq$. This contraction satisfies $\|\one-v\|=2$.

	Now $p(a-v)=p(\one+a)$ and $q(a-v)=qap=iqkp$. Hence
	\[
	 \|p(a-v)\|^2=\|p(\one+a)(\one+a)^*p\|\le 2(1+c).
	\]
	Also $h^2+k^2=(a^*a+aa^*)/2\le\one$ and $qh^2q\ge c^2q$
	since $c\ge0$. Thus $\|q(a-v)\|^2=\|qkpkq\|\le\|qk^2q\|\le1-c^2$.
	The two ranges are orthogonal, so
	\[
	 \|a-v\|^2\le2(1+c)+1-c^2=4-\eta(\varepsilon)^2 .
	\]
	This suffices since the extreme contractions in $M_n(\C)$ are
	the unitaries.
\end{proof}

\begin{remark}
	\label{rem:matrix-normal}
	The modulus satisfies $\delta(\varepsilon)\sim\frac{\varepsilon^4}{16}$ as
	$\varepsilon\to0$. A better estimate follows when the relative
	operator is normal. Indeed, if
	$u \in \ext{B_{M_n(\C)}}$ and $a \in B_{M_n(\C)}$ are
	such that $u^*a$ is normal, then the C$^*$-subalgebra $C^*(u^*a, \one) \cong C(\sigma(u^*a))$ is commutative, and the $C(K)$
	construction of Proposition~\ref{prop:CK-udsp} applied to
	$\sigma(u^*a)$ yields the modulus
	$2 - \sqrt{4 - \varepsilon^2}$ $(\sim\frac{\varepsilon^2}{4}\text{ as }\varepsilon\to0)$,
	which is also independent of the dimension.
\end{remark}

\begin{corollary}
	\label{cor:findim-cstar-udsp}
	Let $\delta$ be the modulus of Proposition~\ref{prop:matrix-udsp}, and let
	$(n_\gamma)_\gamma$ be a non-empty family of positive integers. Then
	$\bigoplus_\gamma^{\ell_\infty} M_{n_\gamma}(\C)$ has the UDSP with modulus
	$\delta$. In particular this same modulus works for all non-zero
	finite-dimensional C$^*$-algebras and for $\prod_n M_n(\C)$.
\end{corollary}

\begin{proof}
	In general, an $\ell_\infty$-sum inherits any common continuous
	UDSP modulus $\delta$ of its summands. To see this, let $e$ be extreme and
	$\|a-e\|_\infty\ge\varepsilon$, $a\in B_X$. If some coordinate
	realizes a distance at least $\varepsilon$, change $a$ only there,
	using the UDSP at that extreme coordinate. Otherwise choose distinct
	$\gamma_j$ with $d_j=\|a_{\gamma_j}-e_{\gamma_j}\|\uparrow\varepsilon$,
	$d_j>0$, and antipodes $w_j$ of $e_{\gamma_j}$ within
	$2-\delta(d_j)$ of $a_{\gamma_j}$.
	On each segment
	$[a_{\gamma_j},w_j]$ take the point $v_{\gamma_j}$ closest to $w_j$
	among those within $2-\delta(\varepsilon)$ of $a_{\gamma_j}$.
	Then $\|v_{\gamma_j}-w_j\|\le|\delta(\varepsilon)-\delta(d_j)|\to0$.
	Set $v=a$ elsewhere. Thus $\|v-e\|_\infty=2$ and
	$\|v-a\|_\infty\le2-\delta(\varepsilon)$.
	Apply this to Proposition~\ref{prop:matrix-udsp} and use the
	finite-dimensional structure theorem for C$^*$-algebras.
\end{proof}

\subsection{Counterexamples}

\begin{proposition}
	\label{prop:sc-not-uc}\label{ex:ell1-renorm}
	There exist Banach spaces with the DSP but without the UDSP; for instance,
	$\ell_1$ with the equivalent norm $\|x\| = \|x\|_1 + \|x\|_2$.
\end{proposition}

\begin{proof}
	By Propositions~\ref{prop:strict-convex} and~\ref{prop:udsp-iff-uc}, any
	strictly convex space that is not uniformly convex works. The norm above is
	strictly convex because of the $\|\cdot\|_2$ summand, and no equivalent norm
	on the non-reflexive space $\ell_1$ is uniformly convex
	\cite[Theorem~5.2.15 and Corollary~5.2.16]{Megginson1998}. Explicitly, for each $n \geq 1$, let
	$u_n = \tfrac{1}{n}(e_1 + \cdots + e_n)$ and
	$w_n = \tfrac{1}{n}(e_{n+1} + \cdots + e_{2n})$, so
	$\|u_n\|_1 = \|w_n\|_1 = 1$ and $\|u_n\|_2 = \|w_n\|_2 = \frac{1}{\sqrt{n}}$.
	With $s_n = 1 + \frac{1}{\sqrt{n}}$, $x_n = \frac{u_n}{s_n}$, $a_n = \frac{w_n}{s_n}$, one has
	$\|x_n\| = \|a_n\| = 1$ (in particular $x_n \in S_X = \ext{B_X}$) and, by disjointness of supports,
	\[
	\|a_n - x_n\| = \|a_n + x_n\|
	=\biggl(2 + \sqrt{\tfrac2n}\biggr)\big/\left({1 + \tfrac{1}{\sqrt{n}}}\right) \rightarrow 2.
	\]
	As $\Sph_{_{X}}^2\left(x_n\right) = \left\{-x_n\right\}$, no modulus $\delta(1)$ exists.
\end{proof}

\begin{example}
	\label{ex:ellinfty-degenerate}
	Let $X_n = \ell_{q_n}^2 = (\K^2, \|\cdot\|_{q_n})$ where $q_n = 1 + \frac1n$, and
	$X = \bigoplus_{n}^{\ell_\infty} X_n$. Each $X_n$ is
	uniformly convex, and hence has the UDSP, but the
	optimal UDSP moduli degenerate as $q_n\downarrow1$. The space $X$
	has the DSP by Lemma~\ref{lem:ellinfty-sum}, but does not have the UDSP.
	This contrasts with $\prod_n M_n(\C)$, whose factors share a common
	modulus (Corollary~\ref{cor:findim-cstar-udsp}).
\end{example}

\begin{proof}
	Put $x_n = (1,0) \in X_n$. Since $\|\cdot\|_{q_n}$ is strictly convex,
	$x_n \in \ext{B_{X_n}}$ for all $n$, so
	$x = (x_n)_{n}$ is an
	extreme point of $B_X$. For each $n$ define $a^{(n)} \in X$ by
	$a^{(n)}_k = x_k$ ($k \ne n$) and $a^{(n)}_n = (0,1)$. Then
	$\|a^{(n)}\|_\infty = 1$ and
	$\|a^{(n)} - x\|_\infty = \|(0,1) - (1,0)\|_{q_n}
	= 2^{\frac{1}{q_n}} \ge \sqrt{2}$.
	
	Let $v \in \Sph_{_{X}}^2\left(x\right)$ and fix $n$. Either
	$\sup_{k \ne n} \|v_k - x_k\|_{q_k} = 2$, and then
	$\|a^{(n)} - v\|_\infty = 2$, or $\|v_n - x_n\|_{q_n} = 2$, and then
	$v_n = -x_n$ by strict convexity and
	$\|a^{(n)} - v\|_\infty \ge \|(1,1)\|_{q_n} = 2^{1/q_n}$. Thus
	$\|a^{(n)} - x\|_\infty \ge \sqrt2$ while
	$\operatorname{dist}\left(a^{(n)}, \Sph_{_{X}}^2\left(x\right)\right) \ge 2^{n/(n+1)} \to 2$, so no
	modulus $\delta(\sqrt2)$ exists. The same computation in $X_n$, with
	$y_n = (0,1)$, shows that the optimal modulus of $X_n$ at $\sqrt2$ is at most
	$2-2^{1/q_n}\to0$.
\end{proof}

Our last counterexample shows that the UDSP can fail even in finite dimension.
We construct a ball in $\R^3$ whose extreme points $c_t$ converge to a
non-extreme point as $t\to0^+$; a fixed point stays away from $c_t$ while its
distance to the antipodes of $c_t$ tends to $2$.

\begin{proposition}
	\label{prop:3d}
	There exists a three-dimensional real Banach space $X$ with the DSP but without
	the UDSP.
\end{proposition}

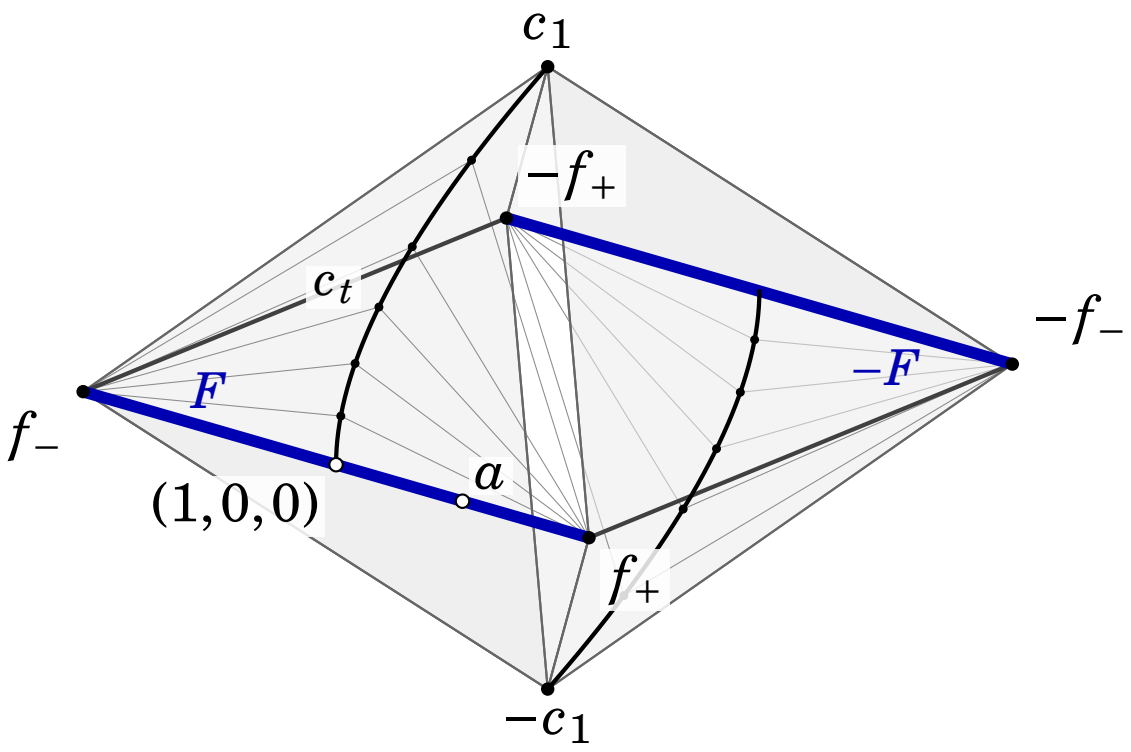
\begin{figure}[ht]
	\centering
	\begin{tikzpicture}[scale=0.7, x={(-2.0cm,-0.82cm)}, y={(2.39cm,-0.69cm)}, z={(0cm,2.94cm)},
		line cap=round, line join=round,
		flat/.style={fill=black!8, fill opacity=0.55, draw=black!55, thin},
		edge/.style={line width=2.2pt, blue!70!black},
		ruling/.style={very thin, black!45}]
		\path[flat] (0,0,-1) -- (1,1,0) -- (1,-1,0) -- cycle;
		\path[flat] (0,0,-1) -- (-1,-1,0) -- (1,-1,0) -- cycle;
		\path[flat] (0,0,-1) -- (-1,1,0) -- (1,1,0) -- cycle;
		\foreach \t in {0.15,0.3,0.45,0.6,0.8} {
			\pgfmathsetmacro{\cx}{-(1-\t*\t)}
			\pgfmathsetmacro{\cz}{-\t}
			\draw[ruling] (\cx,0,\cz) -- (-1,1,0);
			\draw[ruling] (\cx,0,\cz) -- (-1,-1,0);
		}
		\path[flat] (0,0,1) -- (-1,-1,0) -- (-1,1,0) -- cycle;
		\path[flat] (0,0,1) -- (1,-1,0) -- (-1,-1,0) -- cycle;
		\path[flat] (0,0,1) -- (1,1,0) -- (-1,1,0) -- cycle;
		\foreach \t in {0.15,0.3,0.45,0.6,0.8} {
			\pgfmathsetmacro{\cx}{1-\t*\t}
			\draw[ruling] (\cx,0,\t) -- (1,1,0);
			\draw[ruling] (\cx,0,\t) -- (1,-1,0);
		}
		\draw[black!60] (0,0,1) -- (1,1,0) (0,0,1) -- (1,-1,0)
			(0,0,1) -- (-1,1,0) (0,0,1) -- (-1,-1,0);
		\draw[black!60] (0,0,-1) -- (1,1,0) (0,0,-1) -- (1,-1,0)
			(0,0,-1) -- (-1,1,0) (0,0,-1) -- (-1,-1,0);
		\draw[black!75, thick] (1,1,0) -- (-1,1,0) (1,-1,0) -- (-1,-1,0);
		\draw[edge] (1,-1,0) -- (1,1,0);
		\draw[edge] (-1,-1,0) -- (-1,1,0);
		\draw[thick] plot[domain=0:1, samples=40] ({1-\x*\x},0,{\x});
		\draw[thick] plot[domain=0:1, samples=40] ({-(1-\x*\x)},0,{-\x});
		\foreach \t in {0.15,0.3,0.45,0.6,0.8} {
			\fill ({1-\t*\t},0,\t) circle (1.2pt);
			\fill ({-(1-\t*\t)},0,{-\t}) circle (1.2pt);
		}
		\fill (0,0,1) circle (1.8pt) node[above] {$c_1$};
		\fill (0,0,-1) circle (1.8pt) node[below] {$-c_1$};
		\fill (1,1,0) circle (1.8pt) node[below right=2pt, fill=white, fill opacity=0.85, text opacity=1, inner sep=1pt] {$f_+$};
		\fill (1,-1,0) circle (1.8pt) node[below left] {$f_-$};
		\fill (-1,1,0) circle (1.8pt) node[above right] {$-f_-$};
		\fill (-1,-1,0) circle (1.8pt) node[above right=2pt, fill=white, fill opacity=0.85, text opacity=1, inner sep=1pt] {$-f_+$};
		\draw[fill=white] (1,0,0) circle (1.8pt);
		\node[below left=2pt, fill=white, fill opacity=0.85, text opacity=1, inner sep=1pt] at (1,0,0) {$(1,0,0)$};
		\draw[fill=white] (1,0.5,0) circle (1.8pt);
		\node[above right=1pt, fill=white, fill opacity=0.85, text opacity=1, inner sep=1pt] at (1,0.5,0) {$a$};
		\node[font=\small, blue!70!black] at (1,-0.5,0.12) {$F$};
		\node[font=\small, blue!70!black] at (-1,0.5,-0.129) {$-F$};
		\node[font=\small, left=5pt, fill=white, fill opacity=0.85, text opacity=1, inner sep=1pt] at (0.75,0,0.5) {$c_t$};
	\end{tikzpicture}
	\caption{The ball in Proposition~\ref{prop:3d}. The six triangular
	facets $\pm T_+$, $\pm T_-$ and $\pm H_F$ meet the ruled surfaces
	along the boundary. The segments $G_t^\pm$ join $c_t$ to $f_\pm$.
	The extreme points $c_t$ approach the midpoint $c_0$ of $F$,
	and their antipodes approach $-F$.}
	\label{fig:3d}
\end{figure}
\begin{proof}
	We will write $\co$ for the convex
	hull, and use that if $G$ and $H$ are faces of a convex body with
	$H \cap \relint\left(G\right) \ne \emptyset$, then $G \subseteq H$.
	
	In $\R^3$ put $f_+ = (1,1,0)$, $f_- = (1,-1,0)$,
	\[
	F = \co\left(\left\{f_+, f_-\right\}\right) = \left\{(1, s, 0) : -1 \le s \le 1\right\},
	\]
	and, for $0 \le t \le 1$, $c_t = (1 - t^2, 0, t)$. Let $B$ be the convex hull of
	$F \cup (-F) \cup C \cup (-C)$, where $C = \left\{c_t : 0 < t \le 1\right\}$
	(see Figure~\ref{fig:3d}).

	\medskip\noindent\emph{Step 1: $B$ is the unit ball of a norm.} Since
	$\overline{C} = C \cup \left\{(1,0,0)\right\}$, $B$ is the convex hull of a compact set,
	hence compact; it is symmetric and contains
	$\co\left(\left\{(\pm 1, \pm 1, 0), (0,0,\pm 1)\right\}\right)$. Let $X = (\R^3, \|\cdot\|)$ with
	$B_X = B$.

	\medskip\noindent\emph{Step 2: extreme points of $B$.} Clearly
	$\ext{B}\subseteq F\cup(-F)\cup\overline C\cup(-\overline C)$, and points of
	$\relint\left(\pm F\right)$ are not extreme. The remaining candidates are exposed: $f_+$ is exposed by the functional $(x,y,z) \mapsto x + y$, 
	and $f_-$ by $(x,y,z) \mapsto x - y$ (and their
	opposites by symmetry); and, for $0 < t \le 1$, $c_t$ is exposed by
	$\varphi_t(x,y,z) = x + 2tz$, since $\varphi_t(c_s) = 1 + t^2 - (s-t)^2$
	has a strict maximum at $s = t$, while $\varphi_t = 1 < 1 + t^2$ on
	$F$ and $\varphi_t \le 0$ on $-F \cup (-C)$. Hence
	\[
	\ext{B} = \left\{\pm f_+, \pm f_-\right\} \cup \left\{\pm c_t : 0 < t \le 1\right\}.
	\]

	\medskip\noindent\emph{Step 3: exposed faces.} For $0 < t \le 1$ set
	$\varphi_t^\pm(x,y,z) = x \pm t^2 y + 2tz$. Then
	\[
	G_t^+ = \left\{\varphi_t^+ = 1 + t^2\right\} \cap B = \co\left(\left\{c_t, f_+\right\}\right),
	\qquad
	G_t^- = \left\{\varphi_t^- = 1 + t^2\right\} \cap B = \co\left(\left\{c_t, f_-\right\}\right),
	\]
	so $G_t^+ \cap G_t^- = \left\{c_t\right\}$ and $F \cap G_t^\pm = \left\{f_\pm\right\}$.
	We next determine all the norming functionals of $c_t$ when $0<t<1$.
	Let $\chi\equiv(\alpha,\beta,\gamma)\in\left\{c_t\right\}'$. The function
	\[
	s\mapsto \chi(c_s)=\alpha(1-s^2)+\gamma s \qquad (0 < s \leq 1)
	\]
	attains its maximum $1$ at $s=t$, so $\gamma=2\alpha t$, and $\chi(c_t)=1$
	gives $\alpha= \frac{1}{1+t^2}$ and $\gamma=\frac{2t}{1+t^2}$. Moreover,
	$\chi(f_\pm)\leq1$ yields
	$|\beta|\leq1-\alpha=\frac{t^2}{1+t^2}$. Consequently,
	\begin{equation}\label{eq:c-t-norming}
	\left\{c_t\right\}' = \left\{\psi_{t,\lambda} : |\lambda| \le t^2\right\},
	\qquad
	\psi_{t,\lambda}(x,y,z)
	=\tfrac{x+\lambda y+2tz}{1+t^2}.
	\end{equation}
	Conversely, the estimates $1+\lambda s\leq1+t^2$ on $F$ and
	$1-r^2+2tr=1+t^2-(r-t)^2\leq1+t^2$ on $C$, together with the fact that
	both expressions are non-negative and the symmetry of $B$, show that
	every $\psi_{t,\lambda}$ in \eqref{eq:c-t-norming} is indeed a norm-one functional
	attaining its norm at $c_t$. Its exposed face is
	\[
	\left\{\psi_{t,\lambda}\right\}_{\prime} =
	\begin{cases}
		G_t^+, & \lambda = t^2,\\
		G_t^-, & \lambda = -t^2,\\
		\left\{c_t\right\}, & |\lambda| < t^2,
	\end{cases}
	\]
	the last case holding as $\psi_{t,\lambda}(f_\pm) = \frac{1 \pm \lambda}{1+t^2}
	< 1$ for $|\lambda| < t^2$, while $c_t$ is the only maximizer on
	$C$.

	\medskip\noindent\emph{Step 4. The DSP.}
	For $0<t<1$, the preceding list shows that $G_t^+$ and $G_t^-$
	are maximal faces through $c_t$, since every maximal face is
	exposed by Lemma~\ref{lem:maximal-faces}. Their intersection is
	$\left\{c_t\right\}$. For the endpoints, the functionals $z+y$, $z-y$
	and $x-z$ expose, respectively,
	\[
	 T_\pm=\co\left(\left\{c_1,f_\pm,-f_\mp\right\}\right),\qquad
	 H_F=\co\left(\left\{f_+,f_-,-c_1\right\}\right).
	\]
	Indeed, on $C$ their values are $t,t$ and $1-t^2-t$, respectively,
	and on $\pm F$ equality is read off at the endpoints. All three
	triangles are facets. Since $T_+\cap T_-=\left\{c_1\right\}$ and
	$H_F\cap T_\pm=\left\{f_\pm\right\}$, Proposition~\ref{prop:double-sphere-maximal}
	and symmetry give the DSP.

	\medskip\noindent\emph{Step 5. Failure of the UDSP.}
	The extreme points $c_t$ converge to $c_0=(f_++f_-)/2$ as $t\to0^+$.
	Apply Remark~\ref{rem:udsp-implies-dsp}. More explicitly, for the point
	$a=(1,\tfrac12,0)$ in Figure~\ref{fig:3d}, $\|a-c_t\|\ge1/2$ by the
	second coordinate, while every $v\in\Sph_{_{X}}^2\left(c_t\right)$ satisfies
	$\|a-v\|\ge2-2\|c_t-c_0\|$ since $2c_0-a\in F$.
\end{proof}

\section{Open problems}
\label{sec:open}

The following problems concern extensions and refinements
of the results above.

\begin{problem}
	What is the optimal common UDSP modulus for the matrix algebras
	$M_n(\C)$? Does the scalar modulus $2-\sqrt{4-\varepsilon^2}$
	work without the normality hypothesis of Remark~\ref{rem:matrix-normal}?
\end{problem}

\begin{problem}
	\label{prob:cstar-udsp}
	Which real or complex JB$^*$-triples with complete tripotents
	have the UDSP? Can a common modulus be chosen for this class?
\end{problem}

\begin{problem}
	\label{prob:jb-eccentricity}
	Which values does the measure of eccentricity $\rho_{_{X}}$ take in other classes of Banach
	spaces, and which elements does it distinguish? For instance, what is
	$\rho_{_{X}}$ in an infinite-dimensional real polyhedral space,
	where the double sphere of $x$ is $\face_{B_X}(x)$
	(Proposition~\ref{prop:polyhedral-face})?
\end{problem}

\begin{problem}
	\label{prob:CKX}
	Let $K$ be a non-empty compact Hausdorff space and let $X$ be a Banach space
	with the DSP. Must $C(K,X)$ have the DSP? See Corollary~\ref{cor:CKZ-dsp},
	Propositions~\ref{prop:CKX} and~\ref{prop:CKX-facial-control},
	Corollary~\ref{cor:polyhedral-CKX} and Remark~\ref{rem:CKX-pointwise-failure}.
\end{problem}

\begin{problem}
	Characterize the Banach spaces $Y$ for which $B(Y)$ has the DSP (see
	Corollary~\ref{cor:BY-criterion} and Theorem~\ref{thm:BY-counterexample}).
\end{problem}

\begin{problem}
	\label{prob:Lellp}
	Let $1<p<\infty$, $p\neq2$. For which sets $\Gamma$ does $B(\ell_p(\Gamma))$
	have the DSP? The case $\card\left(\Gamma\right)=2$ over $\R$ is
	Proposition~\ref{prop:Lellpn}, which uses the classification of
	extreme contractions on $\ell_p^2(\R)$ in
	\cite[Theorem~2.2(iv)]{BandyopadhyayRoy1994}. For infinite $\Gamma$, neither
	Lemma~\ref{lem:operator-identifications} nor Proposition~\ref{prop:BY-exact}
	applies.
\end{problem}

\begin{problem}
	\label{prob:bochner-nonseparable}
	Let $1<p\le\infty$, let $(\Omega, \Sigma, \mu)$ be a complete, $\sigma$-finite,
	non-null measure space, and let $X$ be a non-separable Banach space with
	the DSP. Must $L_p(\mu,X)$ have the DSP (see Propositions~\ref{prop:bochner-p}
	and~\ref{prop:bochner-infty} and Remark~\ref{rem:greim})?
\end{problem}

\begin{problem}
	\label{prob:bochner-infty-converse}
	Let $(\Omega, \Sigma, \mu)$ be a complete, $\sigma$-finite, non-null measure
	space without atoms, and let $X$ be a Banach space. Does the DSP of
	$L_\infty(\mu,X)$ imply the DSP of $X$? (Corollary~\ref{cor:bochner-infty-with-atom}
	covers atoms; an essential supremum equal to $2$ need not come from exact
	antipodality on a set of positive measure.)
\end{problem}

\begin{problem}
	\label{prob:findim-udsp}
	Which finite-dimensional spaces with the DSP have the UDSP?
	Closedness of $\ext{B_X}$ is necessary by
	Remark~\ref{rem:udsp-implies-dsp}. Together with lower semicontinuity
	of $e\mapsto\Sph_{_{X}}^2\left(e\right)$ on $\ext{B_X}$ it is sufficient. Indeed,
	if $e_n\to e$ are extreme and $a_n\to a\ne e$ in the ball, an
	antipode $v$ of $e$ with $\|a-v\|<2$ can then be approximated by
	antipodes of $e_n$. Compactness gives the conclusion. The closed
	graph alone gives upper semicontinuity
	\cite[Proposition~1.4.8]{AubinFrankowska2009}.
\end{problem}

\begin{problem}
	\label{prob:polyhedral-udsp}
	Does every real polyhedral Banach space have the UDSP? This holds in finite
	dimension (Proposition~\ref{prop:poly-udsp}) and for $\R \oplus^{\ell_1} c_0$
	(Lemma~\ref{lem:K-oplus1-Z}); by the argument of Lemma~\ref{lem:local}, it
	suffices that the two-dimensional subspaces have the UDSP with a common
	modulus.
\end{problem}

\begin{problem}
	\label{prob:C1-udsp}
	Let $H$ be a non-zero Hilbert space. Does $C_1(H)$ have the UDSP? If so,
	can the modulus in Proposition~\ref{prop:ell1-udsp} be used
	independently of the dimension of $H$?
\end{problem}

\begin{problem}
	\label{prob:lambda-domination}
	Let $E$ be a real or complex JB$^*$-triple with $\ext{B_E} \neq \emptyset$
	and let $x \in B_E \setminus E^{-1}_q$. Is $\delta_0(x) = \alpha_q(x)$
	(Corollary~\ref{cor:lambda-domination})? A positive answer would give
	$\lambda(x)=\frac12(1-\alpha_q(x))$. Compare the distance question
	in \cite[Remark~4.6]{JamjoomSiddiquiTahlawiPeralta2015}.
	The equality $\delta_0=\alpha_q$ holds for unital C$^*$-algebras
	and $C(K,\R)$. In the real case one cannot simply pass to the
	complexification (Example~\ref{ex:lambda-real-CK}).
\end{problem}

\begin{problem}
	\label{prob:first-eccentricity-dichotomy}
	For which Banach spaces $X$ is $\kappa_{_{X}}(x)=2$ at every
	non-smooth point $x\in S_X$, as in
	JB$^*$-triples and in preduals of JBW$^*$-triples
	(Theorems~\ref{thm:jb-first-eccentricity} and~\ref{thm:predual-first-eccentricity})? It fails when $B_X$ is a regular hexagon in $\R^2$, where
	$\kappa_{_{X}} = 1$ at the vertices.
\end{problem}

\section*{Acknowledgements}

\begingroup
\setlength{\emergencystretch}{3em}
\noindent A.M. Peralta is supported by grant PID2021-122126NB-C31 funded by
MICIU\slash AEI\slash 10.13039\slash 501100011033 (Ministerio de Ciencia,
Innovaci{\'o}n y Universidades y Agencia Estatal de Investigaci{\'o}n) and
ERDF/EU (European Regional Development Fund), Junta de Andaluc\'ia grant
FQM375, IMAG--Mar{\'i}a de Maeztu grant
CEX2020-001105-M\slash AEI\slash 10.13039\slash 501100011033 and Bureau of Foreign
Experts Affairs, MOHRSS, PR
China grant S20250924.
\par
\endgroup
\smallskip

\noindent P. Saavedra is supported by a ``Formaci\'{o}n de Profesorado
Universitario'' (FPU) grant from the Spanish Ministry of Science,
Innovation, and Universities (Grant No. FPU23/00747).\smallskip

\noindent A.M. Peralta and P. Saavedra are supported by grant PID2025-167660NB-I00 funded by MICIU/AEI/10.13039/501100011033 and ERDF/EU.\smallskip

\smallskip\smallskip

\noindent\textbf{Data Availability} Data sharing is not applicable to this
article as no datasets were generated or analysed during the preparation
of the paper.\smallskip\smallskip

\noindent\textbf{Declarations}
\smallskip\smallskip

\noindent\textbf{Conflict of interest} The authors declare that they have
no conflict of interest.\smallskip\smallskip

\noindent\textbf{Author contributions} All authors contributed equally.\smallskip\smallskip

\noindent\textbf{Use of generative AI} Generative AI (Claude, developed by
Anthropic) was used for language editing, grammar checking, and stylistic
refinement of the text, and also as an assistant in a pre-submission review
and in testing and checking results and arguments. All results and arguments
were examined and verified by the authors, who take full responsibility for
the entire content of the manuscript.

\raggedbottom

\end{document}